\documentclass[reqno, 11pt]{article}

\usepackage{enumerate}
\usepackage{needspace}
\usepackage{latexsym}
\usepackage{amsmath}
\usepackage{amsfonts}
\usepackage{mathrsfs}
\usepackage{amsthm}
\usepackage{amssymb,mathtools}
\usepackage{newlfont}
\usepackage{graphics}
\usepackage{color}
\usepackage{float}
\usepackage{diagbox}
\usepackage{tocloft}
\usepackage{titlesec}
\usepackage{booktabs,array,longtable,enumitem,microtype}
\usepackage{extpfeil}
\usepackage{centernot}

\usepackage[linesnumbered,ruled,vlined]{algorithm2e}
\usepackage{url}

\usepackage[margin=1in]{geometry}

\usepackage[T1]{fontenc}
\usepackage{lmodern}
\usepackage{microtype}
\usepackage{rotating}
\usepackage{multirow}
\usepackage{extarrows}
\usepackage[sort,compress,numbers]{natbib}
\usepackage[utf8]{inputenc}
\usepackage{xcolor}
\usepackage{tikz}
\usetikzlibrary{arrows.meta,calc}
\usepackage{listings}
\usepackage{aliascnt}
\usepackage[pagebackref,colorlinks=true,linkcolor=blue,citecolor=red,urlcolor=blue]{hyperref}
\usepackage[nameinlink,noabbrev,capitalize]{cleveref}
\numberwithin{equation}{section}

\setlist[enumerate]{label=\textup{(\roman*)},leftmargin=*}
\newtheorem{theorem}{Theorem}[section]
\newaliascnt{proposition}{theorem}
\newtheorem{proposition}[proposition]{Proposition}
\aliascntresetthe{proposition}
\newaliascnt{lemma}{theorem}
\newtheorem{lemma}[lemma]{Lemma}
\aliascntresetthe{lemma}
\newaliascnt{corollary}{theorem}

\aliascntresetthe{corollary}

\theoremstyle{definition}
\newaliascnt{definition}{theorem}

\aliascntresetthe{definition}
\newaliascnt{remark}{theorem}

\aliascntresetthe{remark}
\newaliascnt{example}{theorem}

\aliascntresetthe{example}
\newaliascnt{conjecture}{theorem}

\aliascntresetthe{conjecture}
\newaliascnt{question}{theorem}

\aliascntresetthe{question}
\newaliascnt{problem}{theorem}
\newtheorem{problem}[problem]{Open Problem}
\aliascntresetthe{problem}
\newaliascnt{alg}{theorem}

\aliascntresetthe{alg}

\allowdisplaybreaks[4]

\SetKwInput{KwInput}{Input}                
\SetKwInput{KwOutput}{Output}              

\title{The Bell--Skandera Conjecture on Balanced Simplicial Complexes}

\author{Feihu Liu$^{\color{blue} \dag}$ and Zihao Zhang$^{\color{blue} \ddag}$
\\[2mm]
{\small $^{\color{blue} \dag}$ Center for Combinatorics, LPMC,}\\[-0.8ex]
{\small Nankai University, Tianjin 300071, P.R.~China}\\
{\small $^{\color{blue} \ddag}$ School of Mathematics and Statistics,}\\[-0.8ex]
{\small Beijing Institute of Technology, Beijing 102400, P.R.~China}\\
{\small {\color{blue} $^\dag$} Email address: liufeihu7476@163.com}\\
{\small {\color{blue} $^\ddag$} Email address: zihao-zhang@foxmail.com}\\
}

\date{\today}

\begin{document}

\maketitle

\begin{abstract}
We proved that every real-rooted polynomial with positive integer coefficients and constant term one is the face polynomial of a balanced simplicial complex. This first resolves a well-known open problem proposed by Bell and Skandera in 2007.
This result is based on the Frankl--F\"uredi--Kalai theorem on colored face vectors and is proved by making various delicate estimates.
\end{abstract}

\noindent
\begin{small}
\emph{2020 Mathematics subject classification}: Primary 05E45; Secondary 13F55; 05A20.
\end{small}

\noindent
\begin{small}
\emph{Keywords}: Real-rooted polynomial; Simplicial complex; Balanced complex; $f$-polynomial; Frankl--F\"uredi--Kalai theorem; Discriminant; Elementary symmetric function.

\end{small}

\tableofcontents

\section{Introduction}\label{bcr:section-introduction}

The main purpose of this paper is to resolve two open problems concerning simplicial complexes. 
We begin by introducing some definitions.

For a finite vertex set $V$, a \emph{simplicial complex} on $V$ is a collection $\Delta$ of subsets of $V$ satisfying the condition: If $\sigma\in \Delta$ and $\tau \in \Delta$, then $\tau \in \Delta$. 
An element $\sigma$ of $\Delta$ is called a \emph{face}. The \emph{dimension} of $\sigma$ is $\dim(\sigma)=\# \sigma -1$.
Note that the empty set $\emptyset\in \Delta$ is a face of dimension $-1$.
A maximal face is called a \emph{facet}, which is not contained in any larger face.
The dimension of $\Delta$ to be the maximum dimension of a face of $\Delta$.
We refer to \cite{BM1996,stanley96} and \cite[Chapter 12]{RP.StanleyAC} for further relevant background on simplicial complexes.

For a $(d-1)$-dimension simplicial complex $\Delta$, let $f_k(\Delta)$ be the number of faces with $k$ vertices. 
In other words, 
$$ f_k(\Delta)=\#\{\sigma\in\Delta:\# \sigma=k\}=\#\{\sigma\in \Delta: \dim\sigma=k-1 \}.$$
The vector $f_{\Delta}=(f_0(\Delta),f_1(\Delta),\ldots,f_d(\Delta))$ is called the \emph{$f$-vector} of $\Delta$.
The \emph{face polynomial} of $\Delta$, also called the \emph{$f$-polynomial}, is defined by 
$$ f_\Delta(t)=\sum_{k=0}^{d}f_k(\Delta)t^k=1+f_1(\Delta)t+\cdots+f_d(\Delta)t^{d}.$$
Although not considered in this paper, another important polynomial associated with $\Delta$, the \emph{$h$-polynomial}, is defined by $h_{\Delta}(t)=(1-t)^{d} f_{\Delta}\left(\frac{t}{1-t}\right)$.
The characterization of the $f$-polynomial of $\Delta$ is due to Kruskal \cite{Kruskal} and Katona \cite{Katona}, independently, while that of the $h$-polynomial is due to Macaulay \cite{macaulay}.

A \emph{multicomplex} on a set $\{v_1,\ldots,v_n\}$ of variables is a finite collection $\Sigma$ of monomials in $v_1,\ldots,v_n$ which satisfies: (i) $v_i\in \Sigma$ for all $i$; (ii) if the monomial $u\in \Sigma$ and $w$ divides $u$, then $w\in \Sigma$.
If each monomial in $\Sigma$ is square free, then $\Sigma$ is a simplicial complex.
The \emph{$f$-vector} of $\Sigma$ is defined as the sequence $(a_i)_{i\ge 0}$, where $a_i$ is the number of monomials of degree $i$ in $\Sigma$. Similarly, we can define its $f$-polynomial.

Many $f$-polynomials of simplicial complexes have been shown to be real-rooted, for example: a matching complex \cite{heilman}, the independent set complex of a claw-free graph \cite{chudnovsky}, a $(\mathbf{3}+\mathbf{1})$-free poset \cite{gasharov,skandera2001,stanley1998}, the distributive lattice of a series-parallel poset \cite{wagner}. This does not hold for arbitrary posets \cite{stembridge}.
Motivated by these works, Bell and Skandera posed the following open problem.

\begin{problem}{(Bell and Skandera; \cite{BellSkandera})}\label{Question-SimplicialComp}
Let $F(t)=1+c_1t+\cdots+c_dt^d \in \mathbb{N}[t]$ be a polynomial with only real roots. Is there a simplicial complex whose $f$-polynomial is $F(t)$?
\end{problem}

Bell and Skandera proved that the assertion in \cref{Question-SimplicialComp} holds for multicomplexes. 
In particular, they also obtained some sufficient conditions for \cref{Question-SimplicialComp}. 
For instance: When the real zeros of $F(t)$ lie between $-1$ and $0$, $F(t)$ is the $f$-polynomial of a simplicial complex  \cite[Proposition 4.2]{BellSkandera}.
They also proved that, for fixed $d$, there are only finitely many real-rooted polynomials of the form $F(t)$ that are not $f$-polynomials of simplicial complexes \cite[Theorem 4.8]{BellSkandera}.

Recently, many special families of polynomials have been proved to yield an affirmative answer to \cref{Question-SimplicialComp}.
Based on Murai's \cite{murai} admissible vector, Mu and Welker \cite{MuWelker} showed that the classical real-rooted polynomials (Eulerian, Stirling, derangement) are $f$-polynomials of simplicial complexes.
In particular, this was also proved for Eulerian polynomials in \cite{edelman,gasharov}.
In addition, the classical Narayana polynomial is real-rooted and arises as the $f$-polynomial of a simplicial complex, see~\cite{MuWelker26}.
Nonetheless, \cref{Question-SimplicialComp} remains open to date.

A more general problem involves balanced complexes. We begin by stating the relevant definitions.
For a $(d-1)$-dimension simplicial complex $\Delta$, a \emph{proper} coloring by $d$ colors is a map from the vertex set $V$ to $\{1,\ldots,d\}$ whose restriction to every face is injective. 
Equivalently, a coloring of the vertices is proper if the vertices of each face have distinct colors. 
A complex of dimension $d-1$ with such a coloring is called \emph{balanced}. Empty color classes are allowed.

In what follows, we follow the notation of Bell and Skandera \cite[Section 5]{BellSkandera}.
Given a finite poset $P$, let $c_i$ be the number of $i$-element chains in $P$. The $f$-polynomial of $P$ is defined by 
$f_P(t)=\sum_{i\ge 0}c_i t^i$.
This is a special case of the $f$-polynomial of a simplicial complex, since the chains of a poset form a simplicial complex \cite[Chapter 3]{RPStanleyEC1}.
A poset is called a \emph{unit interval order} if it has no induced subposet which is isomorphic to the posets $\mathbf{3}+\mathbf{1}$ or $\mathbf{2}+\mathbf{2}$, see~\cite{skandera2001}.

The following five sets of polynomials were introduced by Bell and Skandera:
\begin{align*}
U_n &= \{f_P(t) \mid P \text{ a unit interval order on } n \text{ elements}\}, \\[1ex]
R_n &= \{F(t) =1+nt+\cdots+c_dt^d \in \mathbb{N}[t] \mid F(t) \text{ has only real zeros}\}, \\[1ex]
B_n &= \{f_\Delta(t) \mid \Delta \text{ a balanced simplicial complex on } n \text{ vertices}\}, \\[1ex]
S_n &= \{f_\Delta(t) \mid \Delta \text{ a simplicial complex on } n \text{ vertices}\}, \\[1ex]
M_n &= \{f_\Sigma(t) \mid \Sigma \text{ a multicomplex on } n \text{ variables with no monomial of degree } n + 1\}.
\end{align*}
Clearly, we have the inclusion $B_n\subset S_n\subset M_n$.
According to a result of Skandera and Reed \cite{skanderaReed}, the set of $f$-polynomials of $(\mathbf{3}+\mathbf{1})$-free poset on $n$ elements is equal to $U_n$. 
Since the $f$-polynomial of a $(\mathbf{3}+\mathbf{1})$-free poset has only real zeros, we have the inclusion $U_n \subset R_n$.
The only remaining inclusion relation, $R_n\subset B_n$, is the following well-known open problem posed by Bell and Skandera.

\begin{problem}{(Bell and Skandera; \cite{BellSkandera})}\label{Question-Balanced}
Let $F(t)=1+c_1t+\cdots+c_dt^d \in \mathbb{N}[t]$ be a polynomial with only real roots. 
Is there a balanced simplicial complex whose $f$-polynomial is $F(t)$?
\end{problem}
It is clear that an affirmative answer to \cref{Question-Balanced} implies an affirmative answer to \cref{Question-SimplicialComp}.
Therefore, \cref{Question-Balanced} is rather difficult.
Frankl, F\"uredi, and Kalai \cite{FranklFurediKalai} provided a characterization of the $f$-polynomial of balanced simplicial complexes, see \cref{fd:ffk}.

The main result of this paper is the proof of \cref{Question-Balanced}, which is stated in the following theorem.
\begin{theorem}\label{thm:main}
Let $F(t)\in\mathbb{N}[t]$ have constant coefficient one and only real zeros, and let $d$ be its degree. 
There is a finite simplicial complex of dimension $d-1$ with face polynomial $F(t)$ and a proper coloring with $d$ colors.
\end{theorem}

The degree-zero case uses the complex consisting only of the empty face, with zero colors and dimension $-1$. 
We reduce the proof of \cref{thm:main} to that of the following theorem.
\begin{theorem}\label{Theorem-Introudct-Reduce}
Let $P(X)\in\mathbb Z[X]$ be monic and irreducible of degree $d\ge2$, with positive real roots $\lambda_1,\ldots,\lambda_d$ and
$\min_{1\le i\le d}\lambda_i<1$.  Then
\[ G(t)=(-t)^dP\left(-\frac{1}{t}\right)=\prod_{i=1}^d(1+\lambda_it)
\]
is the face polynomial of a balanced simplicial complex of dimension $d-1$.
\end{theorem}

An important tool in the proof of \cref{Theorem-Introudct-Reduce} is the Frankl--F\"uredi--Kalai theorem, see \cref{fd:ffk}. 
It states a necessary and sufficient condition for a nonnegative integer vector to be the $f$-vector of a $d$-colored complex.
These are some inequality conditions involving the adjacent coefficients of the polynomials.

Another main tool is the discriminant of a polynomial.
For a monic polynomial $Q(X)=\prod_{i=1}^n(X-x_i)$, its polynomial \emph{discriminant} is defined by
$$\operatorname{disc}(Q)=\prod_{1\le i<j\le n}(x_i-x_j)^2.$$
The polynomial discriminant of a monic irreducible factor is the discriminant of a totally real number field multiplied by an integer square. 
The unconditional discriminant bounds of Odlyzko, in the explicit forms recorded by van der Linden and Voight \cite{vanderLinden1982,Voight}. 
The finite free derivative inequality of Garza-Vargas, Srivastava and Stier \cite[Theorem~1.6]{GarzaVargasSrivastavaStier} transfers the discriminant bound to normalized derivatives. 

In addition, elementary symmetric functions also played an important role in the proof.

The paper is organized as follows.
In \cref{Section-Two}, we prove \cref{thm:main} under the assumption that \cref{Theorem-Introudct-Reduce} holds.
In \cref{Section-Two-CFNSB}, we introduce colored canonical representations and the associated lower-shadow and upper-growth
operators. Then we recall the Frankl--F\"uredi--Kalai theorem and related results. 
In \cref{Section=Four}, we derive bounds for the various discriminants needed in the proof of main theorem. For example, the Schur's discriminant inequality \cite[Theorem~II, Equation~(7)]{Schur1918}, various bounds on the discriminants of normalized derivative polynomials and on field discriminants.
In \cref{Section-Five} introduces elementary symmetric functions and residual functions, and then establishes monotonicity and residual estimates involving them.
The next three sections (\cref{Section-Canon-Rem-SSB,Section-Seven,sec:adjacent-comparisons}) develop the estimates used in the adjacent coefficient comparisons.
Finally, \cref{Section-nine} proves \cref{thm:reduced-irreducible-realization} by combining various previous results.

\section{Proof of the main theorem}\label{Section-Two}

The proof of \cref{thm:main} is reduced in this section to one monic irreducible integer polynomial whose smallest root is less
than one. The following constructions explain why this is enough for the original question. 

\begin{lemma}\label{fd:translation}
Suppose that a polynomial $G(t)$ is the face polynomial of a $d$-colored complex $\Delta$. For every nonnegative integer $m$,
\[(1+mt)^dG\left(\frac{t}{1+mt}\right)
\]
is also the face polynomial of a $d$-colored complex.
\end{lemma}
\begin{proof}
Let $V$ be the vertex set of $\Delta$. For each of the $d$ color classes, we adjoin $m$ distinct new vertices. Let $V'$ denote the set of these newly introduced vertices, noting that $V \cap V' = \emptyset$. We define a new collection of faces, $\widetilde{\Delta}$, comprising all unions $A \cup B$ such that $A \in \Delta$ and $B \subseteq V'$ contains at most one vertex from each color class not represented in $A$.

By construction, the inherited coloring on $\widetilde{\Delta}$ remains proper. To verify that $\widetilde{\Delta}$ is a valid simplicial complex, it suffices to show that it is closed under taking subsets. We now consider an arbitrary subset $F \subseteq A \cup B$. The disjointness of $V$ and $V'$ yields a unique decomposition $F = A' \cup B'$, where $A' \subseteq A$ and $B' \subseteq B$. Since $\Delta$ is a simplicial complex, we have $A' \in \Delta$. Moreover, the colors present in $B'$ form a subset of those in $B$. Thus, they are absent from $A$ and, consequently, absent from $A'$. Therefore, $A' \cup B' \in \widetilde{\Delta}$, confirming that $\widetilde{\Delta}$ is a simplicial complex.

To determine the face polynomial of $\widetilde{\Delta}$, fix a face $A \in \Delta$ of cardinality $i$. There are exactly $d-i$ color classes disjoint from $A$. For each such class, a valid subset $B$ may either include no vertex or exactly one of the $m$ available new vertices. Thus, the extensions of $A$ contribute $t^i(1+mt)^{d-i}$ to the face polynomial. Summing over all faces of $\Delta$ yields
\[
 f_{\widetilde{\Delta}}(t) = \sum_{i=0}^d f_i(\Delta)t^i(1+mt)^{d-i} = (1+mt)^d G\left(\frac{t}{1+mt}\right).
\]
We note that this formulation naturally holds for $m=0$, which simply recovers the original complex $\Delta$.
\end{proof}

\begin{lemma}\label{fd:join}
Let $\Delta_i$ admit a proper coloring with $d_i$ colors for $1\le i\le s$, where $s\ge1$. 
The product of their face polynomials is the face polynomial of a complex admitting a proper coloring with $d_1+\cdots+d_s$ colors. If each $\Delta_i$ has dimension $d_i-1$, the resulting complex is balanced of dimension $d_1+\cdots+d_s-1$.
\end{lemma}
\begin{proof}
Without loss of generality, we may assume that the vertex sets $V_1, \ldots, V_s$ of the complexes $\Delta_1, \ldots, \Delta_s$, as well as their respective color palettes, are pairwise disjoint. We define their simplicial join as
\[
 \Delta_1 * \cdots * \Delta_s = \{ A_1 \cup \cdots \cup A_s \mid A_i \in \Delta_i \text{ for } 1 \le i \le s \}.
\]
To verify that this join is a valid simplicial complex, we consider any subset $F \subseteq A_1 \cup \cdots \cup A_s$. Because the vertex sets $V_i$ are pairwise disjoint, $F$ uniquely decomposes as $F = F_1 \cup \cdots \cup F_s$, where $F_i = F \cap V_i \subseteq A_i$. Since each $\Delta_i$ is closed under inclusion, it follows that $F_i \in \Delta_i$, which proves the join is also closed under inclusion. Furthermore, the mutual disjointness of the color palettes guarantees that the induced union of the colorings remains proper on the join.

The disjointness of the vertex sets ensures that face cardinalities are additive: $|A_1 \cup \cdots \cup A_s| = \sum_{i=1}^s |A_i|$. Enumerating the faces by cardinality immediately shows that the face polynomial of the join factors as the product of the individual face polynomials $f_{\Delta_i}(t)$.

Finally, suppose that $\dim\Delta_i = d_i - 1$ for all $1 \le i \le s$, meaning the maximal faces of each $\Delta_i$ contain exactly $d_i$ vertices. The maximal faces of the join consequently possess exactly $\sum_{i=1}^s d_i$ vertices. This establishes that the dimension of the join is $\left(\sum_{i=1}^s d_i\right) - 1$. Since the total number of available colors is exactly $\sum_{i=1}^s d_i$, the proper coloring on the join is balanced.
\end{proof}

\begin{theorem}\label{fd:general-reduction}
Suppose that, for every integer $d\ge2$ and every monic irreducible polynomial $P(X)\in\mathbb Z[X]$ of degree $d$ with positive real roots and smallest root less than one, the polynomial $(-t)^dP\left(-\frac{1}{t}\right)$ is the face polynomial of a balanced complex of dimension $d-1$. Then every polynomial in $\mathbb Z_{\ge0}[t]$ with constant coefficient one and only real zeros is the face polynomial of a balanced complex with the number of colors equal to its degree.
\end{theorem}
\begin{proof}
The base case of degree zero corresponds to the constant polynomial $F(t)=1$, which is trivially realized by the empty complex $\{\varnothing\}$ over an empty vertex set.

Suppose $F(t)$ has positive degree $D>0$. Because $F(t)$ possesses nonnegative coefficients and a constant term of one, $F(t) > 0$ for all $t \ge 0$, ensuring that all its roots are negative. Consequently, the reciprocal polynomial 
\[
 P(X) = X^DF\left(-\frac{1}{X}\right) = \prod_{i=1}^D(X-\lambda_i), \qquad \lambda_i > 0,
\]
is a monic polynomial with integer coefficients. By Gauss's Lemma \cite[Section~9.3]{DummitFoote}, $P(X)$ factors uniquely over $\mathbb{Z}[X]$ into a product of monic irreducible integer polynomials. For any such irreducible factor $Q(X)$ of degree $d$, its roots remain positive, and its corresponding reciprocal polynomial $(-t)^dQ\left(-\frac{1}{t}\right)$ exhibits positive integer coefficients with a constant term of one. The product of these reciprocal polynomials recovers $F(t)$.

We proceed by analyzing the factors of $P(X)$ based on their degrees. A linear factor necessarily takes the form $Q(X) = X-c$ for some positive integer $c$; the corresponding polynomial $1+ct$ is naturally realized by a zero-dimensional complex consisting of $c$ isolated vertices assigned a single color. 

For an irreducible factor $Q(X)$ of degree $d \ge 2$, let $\lambda_1, \ldots, \lambda_d$ denote its roots, and define $m = \lfloor \min_{1 \le i \le d} \lambda_i \rfloor$. Since $Q(X)$ is irreducible over $\mathbb{Q}$ and has degree at least two, none of its roots can be integers (as an integer root would yield a linear factor). This guarantees $m \ge 0$. Under the integer translation $X \mapsto X+m$, the transformed polynomial $Q(X+m)$ retains its monicity, integrality, and irreducibility, as this translation acts as an automorphism of $\mathbb{Q}[X]$. The roots of $Q(X+m)$, given by $\lambda_i - m$, are all positive, with at least one root bounded in the interval $(0,1)$. 

By hypothesis, there exists a balanced $d$-colored simplicial complex whose face polynomial is
\[
 G(t) = (-t)^dQ\left(m-\frac{1}{t}\right) = \prod_{i=1}^d \big(1+(\lambda_i-m)t\big).
\]
By \cref{fd:translation}, we obtain a corresponding $d$-colored complex with face polynomial
\[
 (1+mt)^dG\left(\frac{t}{1+mt}\right) = \prod_{i=1}^d(1+\lambda_it) = (-t)^dQ\left(-\frac{1}{t}\right).
\]
Because its degree-$d$ coefficient is positive, this complex has dimension $d-1$.

To complete the proof, we instantiate a distinct realizing complex for each irreducible factor of $P(X)$ (accounting for multiplicity), ensuring that all vertex sets and color palettes are pairwise disjoint. By \cref{fd:join}, the simplicial join of these complexes yields a properly colored complex whose face polynomial is exactly the product $F(t)$. Since the total number of colors utilized across the join is $D$, and the maximal faces achieve the dimension $D-1$, the resulting complex is balanced.
\end{proof}

Therefore, to complete the proof of the main theorem, it suffices to prove the following theorem. 
Its proof is rather lengthy, and we shall devote all the remaining sections to it.

\begin{theorem}\label{thm:reduced-irreducible-realization}
Let $P(X)\in\mathbb Z[X]$ be monic and irreducible of degree $d\ge2$, with positive real roots $\lambda_1,\ldots,\lambda_d$ and
$\min_{1\le i\le d}\lambda_i<1$.  Then
\[ G(t)=(-t)^dP\left(-\frac{1}{t}\right)=\prod_{i=1}^d(1+\lambda_it)
\]
is the face polynomial of a balanced simplicial complex of dimension $d-1$.
\end{theorem}

\begin{proof}[Proof of \cref{thm:main}]
\cref{thm:reduced-irreducible-realization} establishes the foundational hypothesis required by \cref{fd:general-reduction}. 
That theorem proves the asserted realization for every polynomial in the statement, including degree zero, integer root translations, products of distinct irreducible factors, and repeated factors. This completes the proof.
\end{proof}

\section{Colored face numbers and their sharp bounds}\label{Section-Two-CFNSB}

For a tuple $a=(a_1,\ldots,a_s)$ of nonnegative real numbers, $e_k(a)$ denotes the \emph{elementary symmetric function} of degree $k$:
\[e_k(a)=\sum_{i_1=1}^{s-k+1}\sum_{i_2=i_1+1}^{s-k+2}\cdots\sum_{i_k=i_{k-1}+1}^{s}a_{i_1}\cdots a_{i_k}
\qquad(1\le k\le s).
\]
The indices are strictly increasing, so each product of $k$ distinct entries occurs once. For $k=1$ the expression is $\sum_{i=1}^{s}a_i$. The conventions are $e_0(a)=1$ and $e_k(a)=0$ for $k<0$ or $k>s$.
For integers $s\ge1$ and $n\ge0$, the balanced $s$-part tuple on $n$ vertices is
\begin{align}\label{Equation--ASN--Q1Q}
 a_s(n)=(\underbrace{q+1,\ldots,q+1}_{v\text{ entries}},\underbrace{q,\ldots,q}_{s-v\text{ entries}}),\qquad \text{where}
 \qquad n=sq+v,\quad 0\le v<s.
\end{align}
The colored binomial coefficient
\[
C_s(n,k)=e_k(a_s(n))=\sum_{\ell=0}^k\binom v\ell\binom{s-v}{k-\ell}(q+1)^\ell q^{k-\ell}
\]
counts the $k$-element faces of the complete $s$-partite complex with these part sizes. The formula also specifies the values when some parts are empty. For $k\ge1$, its value is positive precisely when $k\le\min\{n,s\}$. If $n\le s$, then $C_s(n,k)=\binom nk$.

\subsection{The Frankl--F\"uredi--Kalai theorem}

For a family $\mathcal F$ of distinct $k$-element subsets of a finite vertex set $V$, where $k\ge1$, its \emph{lower shadow} is the family
\[\partial\mathcal F=\{B\subseteq V:|B|=k-1,\ B\subseteq A\text{ for some }A\in\mathcal F\}.
\]
Thus the lower shadow records subsets of exactly one smaller cardinality; each such subset is counted once, even if several members
of $\mathcal F$ contain it. The family is \emph{$d$-colored} if there is a map $V\to\{1,\ldots,d\}$ that is injective on every member of $\mathcal F$. This coloring restricts to a proper coloring of its lower shadow.

To streamline the terminology in the subsequent sections, we establish the following conventions for the parameters of a $d$-colored family of $k$-element sets (and its corresponding canonical representations). 
We refer to the size of the sets $k$ as the \emph{rank}, and the number of available colors $d$ as the \emph{palette}. 
The difference $r = d - k$ is defined as the \emph{corank}. 
Notably, taking the lower shadow of a canonical remainder reduces both the palette and the rank by one, thereby leaving its corank invariant.

The number of colors is fixed in all operators below. The colored canonical representation lemma is stated as follows.
\begin{lemma}{\em (Frohmader; \cite[Lemma~3.6]{Frohmader})}\label{Lemma-df-canonical}
For $1\le k\le d$, every positive integer $M$ has a unique colored canonical representation
\begin{equation}\label{fd:canonical}
 M=\sum_{j=\ell}^k C_{d-k+j}(n_j,j),\qquad 1\le\ell\le k,\qquad n_\ell\ge\ell,
\end{equation}
with
\begin{equation}\label{fd:canonical-gaps}
n_j-\left\lfloor\frac{n_j}{d-k+j}\right\rfloor>n_{j-1} \qquad(\ell<j\le k).
\end{equation}
The palette of the term of degree $j$ is $d-k+j$, and therefore decreases by one whenever the degree decreases by one. The conditions imply $n_j\ge j$ for every term present in the sum.
\end{lemma}

Let $M \ge \binom{d}{k}$ be a positive integer. 
According to the colored canonical representation in \cref{Lemma-df-canonical}, $M$ can be decomposed uniquely into a sum of colored binomial coefficients. We define the \emph{head} (or \emph{leading canonical block}) of $M$, denoted by $H$, as the term of maximal degree $k$ in this expansion; that is, $H = C_d(n, k)$ for the uniquely determined canonical index $n \ge d$.

By definition, $H$ enumerates the $k$-element faces of a complete $d$-partite complex defined by the integer tuple $a_d(n)$. Because this tuple distributes the $n$ vertices as evenly as possible among the $d$ color classes---meaning its parts differ by at most one---we refer to the leading block $H$ as the \emph{balanced head}. The non-negative difference $R = M - H$ is defined as the \emph{canonical remainder} of $M$.

For the representation \eqref{fd:canonical}, the \emph{upward operator} (when $k<d$) and the \emph{downward operator} are
\begin{equation}\label{fd:operators}
 U_{k,d}(M)=\sum_{j=\ell}^k C_{d-k+j}(n_j,j+1),\qquad
 D_{k,d}(M)=\sum_{j=\ell}^k C_{d-k+j}(n_j,j-1).
\end{equation}
Their values at $M=0$ are zero. The theorem below identifies $D_{k,d}(M)$ with the minimum of $|\partial\mathcal F|$ over all
$d$-colored families $\mathcal F$ of $M$ distinct $k$-element sets.
It also identifies $U_{k,d}(M)$ with the largest possible number of $(k+1)$-element faces in a $d$-colored complex with $M$ faces of
cardinality $k$. Accordingly, $D_{k,d}$ is the \emph{lower-shadow operator} and $U_{k,d}$ is the \emph{upper-growth operator}. For $k=1$, the lower shadow of a nonempty family consists only of the empty set, so $D_{1,d}(M)=1$ for $M>0$.

\begin{theorem}{\em (Frankl--F\"uredi--Kalai; \cite[Theorem~1.2]{FranklFurediKalai})}\label{fd:ffk}
The minimum cardinality of a colored lower shadow is $D_{k,d}(M)$ in \eqref{fd:operators}, and this minimum is attained. A finite
$d$-colored complex satisfies
\[ f_{k+1}(\Delta)\le U_{k,d}(f_k(\Delta)) \qquad(1\le k<d).
\]
Conversely, a vector $(1,c_1,\ldots,c_d)$ of nonnegative integers is the face vector of one finite $d$-colored complex if
\[ c_{k+1}\le U_{k,d}(c_k)\qquad(1\le k<d).
\]
\end{theorem}

For \cref{fd:ffk}, the face-vector form, with the convention \eqref{fd:canonical}--\eqref{fd:canonical-gaps}, is also stated in
\cite[Theorem~3.7,]{Frohmader}.
In particular, the existence assertion gives a single complex with the entire specified vector.

\begin{lemma}\label{fd:pair-passage}
Let $k,d\in\mathbb Z$ with $2\le k\le d$, and let
$K,M\in\mathbb Z_{\ge0}$ satisfy
\(K\ge D_{k,d}(M).\)
Then
\( M\le U_{k-1,d}(K).\)
\end{lemma}
\begin{proof}
The case $M=0$ is immediate. Assume $M>0$.
We construct a $d$-colored simplicial complex $\Delta$
with $f_{k-1}(\Delta)=K$ and $f_k(\Delta)=M$.

By \cref{fd:ffk}, there exists a $d$-colored family $\mathcal F$
of $k$-element sets such that $|\mathcal F|=M$ and
$|\partial\mathcal F|=D_{k,d}(M)$.
Take its closure under subsets and adjoin
$K-D_{k,d}(M)$ simplices, each on $k-1$ vertices,
whose vertex sets are pairwise disjoint and disjoint from
$\bigcup_{F\in\mathcal F}F$.
Color the vertices of each added simplex injectively
using the same palette $[d]$.
Their union is a $d$-colored simplicial complex $\Delta$.

Each added simplex contributes exactly one face of size $k-1$
and no face of size $k$. Thus
$f_{k-1}(\Delta)=D_{k,d}(M)+(K-D_{k,d}(M))=K$
and $f_k(\Delta)=M$.
Applying \cref{fd:ffk} to $\Delta$ gives
$M=f_k(\Delta)\le U_{k-1,d}(f_{k-1}(\Delta))=U_{k-1,d}(K)$.
\end{proof}

\subsection{The support $B_r(d)$}

The Kruskal--Katona theorem \cite{Kruskal,Katona} states that initial segments in colexicographic order minimize the lower shadow. Here $A<B$ in colexicographic order means that the largest element of
$A\triangle B$ belongs to $B$, where  $A\triangle B=(A \setminus B) \cup (B \setminus A)$. If
\[
 N=\binom{a_r}r+\binom{a_{r-1}}{r-1}+\cdots+\binom{a_\ell}\ell, \qquad a_r>a_{r-1}>\cdots>a_\ell\ge\ell,
\]
the ordinary upper growth is $\sum_{j=\ell}^r\binom{a_j}{j+1}$. Both this upper growth and the corresponding lower-shadow formula are sharp, and an initial colexicographic segment gives the extremal family.

\begin{proposition}\label{fd:complement-duality}
Let $d,r,M\in\mathbb Z$ satisfy $1\le r<d$ and
$0\le M\le\binom dr$. Then
\[
 D_{d-r,d}(M)
 =\binom d{r+1}
  -U_{r,d}\left(\binom dr-M\right).
\]
\end{proposition}

\begin{proof}
Put $k=d-r$. We prove the identity by counting the
$(k-1)$-element sets outside a minimum lower shadow
via complementation in $[d]$.

Let $\mathcal A$ be the initial colexicographic segment of
$M$ members of $\binom{[d]}k$, and let
$$\mathcal C=\binom{[d]}r \setminus\left\{[d]\setminus A:A\in\mathcal A\right\}.$$
Since complementation reverses colexicographic order,
$\mathcal C$ is the initial colexicographic segment of
$\binom dr-M$ members of $\binom{[d]}r$.

By the Kruskal--Katona theorem and its upper-growth form,
$\mathcal A$ minimizes the lower-shadow size, and
$\mathcal C$ maximizes the number of $(r+1)$-element cliques,
among ordinary uniform families of their respective cardinalities.
Every $d$-colored family is an ordinary family, while assigning
distinct colors to the vertices of $[d]$ makes both
$\mathcal A$ and $\mathcal C$ $d$-colored.
Thus both ordinary extrema are attained within the $d$-colored
class. Consequently, $|\partial\mathcal A|=D_{k,d}(M)$,
and $\mathcal C$ has
$U_{r,d}(\binom dr-M)$ cliques of size $r+1$.

For each $T\in\binom{[d]}{k-1}$,
the condition $T\notin\partial\mathcal A$ is equivalent to
$\binom{[d]\setminus T}{r}\subseteq\mathcal C$.
Hence complementation gives a bijection between
$\binom{[d]}{k-1}\setminus\partial\mathcal A$
and the $(r+1)$-element cliques of $\mathcal C$. Therefore,
\[
 \binom d{k-1}-D_{k,d}(M)
 =U_{r,d}\left(\binom dr-M\right).
\]
The desired identity follows from $k=d-r$ and
$\binom d{k-1}=\binom d{r+1}$.
\end{proof}

For $0\le r<d$, define the \emph{support} needed in the subsequent estimates as 
\[
 B_0(d)=0,\qquad
 B_r(d)=\sum_{j=1}^r\max_{n\ge j}\left\{\frac{d-r}{r+1}\binom nj-\binom n{j+1}\right\}\quad(r\ge1),
\]
where each maximum is over integers. The expression being maximized is a polynomial in $n$ with negative leading coefficient, since $\binom{n}{j+1}$ has highest degree $j+1$ in $n$ after expansion, whereas $\binom{n}{j}$ has highest degree only $j$.
So its maximum exists. Every summand is positive, since $n=j$ gives $\frac{d-r}{r+1}$. The definition also shows that $B_r(d)$ is
nondecreasing in $d$ for fixed $r$.
Furthermore, we can prove that
\begin{align}\label{Equation=25=BRD}
B_r(d)=\sum_{j=1}^r \left(\frac{d-r}{r+1}\binom{n_j}j-\binom{n_j}{j+1}\right),\quad
 n_j=\left\lceil\frac{j(d+1)}{r+1}-1\right\rceil \quad(r\ge1).
\end{align}

\begin{proposition}\label{fd:low-count-support}
For $1\le r<d$, the number $B_r(d)$ is the exact maximum of
\[
 \frac{d-r}{r+1}N-U_{r,d}(N)\qquad\left(0\le N\le\binom dr,\ N\in\mathbb Z\right).
\]
Consequently, we have 
\[
 D_{d-r,d}(M)\le\frac{d-r}{r+1}M+B_r(d)\qquad\left(0\le M\le\binom dr\right).
\]
\end{proposition}
\begin{proof}
On the specified interval the upward operator is its ordinary binomial counterpart, as proved in \cref{fd:complement-duality}. 
In other words, when $N=\sum_{j=\ell}^r \binom{n_j}{j}$, we have 
$$U_{r,d}(N)=\sum_{j=\ell}^r \binom{n_j}{j+1}.$$
For
$t=\frac{d-r}{r+1}$, the increment identity
\[
\left(t\binom{n+1}j-\binom{n+1}{j+1}\right)-\left(t\binom nj-\binom n{j+1}\right)=\binom n{j-1}\left(t-\frac{n-j+1}j\right)
\]
shows that a maximizing index on $n\ge j$ is $n_j=\lceil j(t+1)-1\rceil$. The factor outside braces is
positive. If $j(t+1)-1$ is an integer, the next index has the same value; otherwise the displayed index is the unique point
where the increments change from positive to negative.

Since $t+1=\frac{d+1}{r+1}>1$, the indices $n_j$ increase with $j$.
They also satisfy $j\le n_j\le d-r+j-1$ since
$$j(t+1)-1= j\left(\frac{d+1}{r+1}\right) - 1= \left(\frac{j}{r+1}\right)(d-r) + j - 1<d-r+j-1.$$ 
Hence
\[ N_*=\sum_{j=1}^r\binom{n_j}j \le\sum_{j=1}^r\binom{d-r+j-1}j =\binom dr-1.
\]
The displayed representation of $N_*$ is ordinary canonical, and evaluation of its upward operator attains the sum of the independent maxima, namely $B_r(d)$.

For every other ordinary canonical representation, each term $t\binom{a_j}j-\binom{a_j}{j+1}$ is at most its independent
maximum. That maximum is positive because its value at $n=j$ is $t$. Since these independent maxima are positive, including any unrepresented terms in the expansion can only increase the overall upper bound.
This proves the maximum assertion. 
Therefore, we have 
$$\frac{d-r}{r+1}N - U_{r,d}(N) \le B_r(d) \implies U_{r,d}(N) \ge \frac{d-r}{r+1}N - B_r(d).$$
By \cref{fd:complement-duality}, we have
$$D_{d-r,d}(M) \le \binom{d}{r+1} - \left( \frac{d-r}{r+1}\left(\binom{d}{r} - M\right) - B_r(d) \right)=\frac{d-r}{r+1}M + B_r(d).$$
This completes the proof.
\end{proof}

\section{Discriminants}\label{Section=Four}

For a vector $x=(x_1,\ldots,x_n)$ with distinct coordinates, its \emph{discriminant} is
\[
 \Delta(x)=\prod_{1\le i<j\le n}(x_i-x_j)^2.
\]
For a monic polynomial $Q(X)=\prod_{i=1}^n(X-x_i)$, its polynomial \emph{discriminant} is defined by
\[
 \operatorname{disc}(Q)=\prod_{1\le i<j\le n}(x_i-x_j)^2=\Delta(x).
\]
Throughout this paper, the \emph{mean} and \emph{variance} of the roots $x_1, \ldots, x_n$ refer to their arithmetic mean $\overline x = \frac{1}{n} \sum_{i=1}^{n} x_i$ and their variance $\mathrm{Var}(Q)=\frac{1}{n} \sum_{i=1}^{n} (x_i - \overline x)^2$, respectively.
Throughout this section, let
\[ \mathscr H_n=\prod_{j=1}^n j^j,
 \qquad c_n=(n-1)\mathscr H_n^{-2/(n(n-1))}\quad(n\ge2).
\]

\subsection{Schur's inequality}

Schur's discriminant inequality \cite[Theorem~II, Equation~(7)]{Schur1918} states that if $x_1,\ldots,x_n$ are distinct real numbers with mean $\overline{x}=\frac{1}{n}\sum_{i=1}^n x_i$, then
\begin{equation}\label{eq:schur-variance}
 \Delta(x)\le \mathscr{H}_n\left(\frac{V}{n(n-1)}\right)^{n(n-1)/2},
\end{equation}
where $V=\sum_{i=1}^n(x_i-\overline{x})^2$. An immediate consequence is that the variance $V/n$ satisfies
$$\frac{V}{n}\geq c_n\Delta(x)^{2/(n(n-1))}.$$

While Schur's inequality bounds the variance, controlling the elementary symmetric functions necessitates a discriminant bound involving a product. The ensuing lemma establishes this required extension.

\begin{lemma}\label{lem:discriminant-product}
Let $x_1,\ldots,x_n$ be distinct positive real numbers for $n\ge2$. Define the arithmetic mean $\mu$, the geometric mean $G$, and  the reciprocal mean $A$ by
\[\mu=\frac{1}{n}\sum_{i=1}^n x_i,\qquad G=\left(\prod_{i=1}^n x_i\right)^{1/n},\qquad A=\frac{1}{n}\sum_{i=1}^n x_i^{-1}.
\]
Then the following inequalities hold:
\[\mu^2-G^2\ge c_n\Delta(x)^{2/(n(n-1))},\qquad A^2-G^{-2}\ge c_n\Delta(x)^{2/(n(n-1))}\cdot G^{-4}.
\]
\end{lemma}

\begin{proof}
We consider the auxiliary function $y(s)=\prod_{i=1}^n(s+x_i)^{1/n}$, which is positive for $s\ge0$. 
Let $z_i=(s+x_i)^{-1}$ and their arithmetic mean $\overline{z}=n^{-1}\sum_{i=1}^n z_i$. 
The transformed discriminant and the logarithmic derivatives of $y$ are respectively given by
\[
 \Delta(z)=\frac{\Delta(x)}{y(s)^{2n(n-1)}},\qquad
 \frac{y'(s)}{y(s)}=\frac{1}{n}\sum_{i=1}^n z_i,\qquad
 \frac{y''(s)}{y(s)}=-\frac{1}{n}\sum_{i=1}^n(z_i-\overline{z})^2.
\]
By applying Schur's inequality \eqref{eq:schur-variance} to the tuple $(z_1, \ldots, z_n)$, we obtain
$$y''(s)= -\frac{1}{n}\sum_{i=1}^n(z_i-\overline{z})^2 \cdot y(s) \leq  -c_n\Delta(z)^{2/(n(n-1))}\cdot y(s)
\le -\frac{c_n\Delta(x)^{2/(n(n-1))}}{y(s)^3}.$$ 
Because $y'(s) > 0$, the quantity $y'(s)^2 - (c_n\Delta(x)^{2/(n(n-1))})/y(s)^2$ is monotonically decreasing:
\[
\frac{d}{ds}\left(y'(s)^2-\frac{c_n\Delta(x)^{2/(n(n-1))}}{y(s)^2}\right) = 2y'(s)\left(y''(s)+\frac{c_n\Delta(x)^{2/(n(n-1))}}{y(s)^3}\right) \le 0.
\]
As $s \to \infty$, asymptotic analysis yields $y(s)/s \to 1$ and $s y'(s)/y(s) \to 1$. 
Therefore, we have $\lim_{s \to \infty} y'(s) = 1$. 
Consequently, the limit of $(y'(s))^2 - (c_n\Delta(x)^{2/(n(n-1))})/y(s)^2$ is exactly one. 
By evaluating this quantity at $s=0$, we obtain
$$G^2 A^2 - (c_n\Delta(x)^{2/(n(n-1))})/G^2 \ge 1,$$ 
which rearranges to the asserted inequality $A^2 - G^{-2} \ge (c_n\Delta(x)^{2/(n(n-1))})G^{-4}$.

To obtain the first inequality, we apply the established inequality to the inverted tuple $(x_1^{-1}, \ldots, x_n^{-1})$. The geometric and reciprocal means of this new tuple are precisely $G^{-1}$ and $\mu$, respectively, while its discriminant is $\Delta(x)/G^{2n(n-1)}$. By substituting these parameters, we obtain $\mu^2 - G^2 \ge c_n\Delta(x)^{2/(n(n-1))}$.
This completes the proof.
\end{proof}

\subsection{Discriminants under normalized differentiation}\label{Section42-Discrim}

For a monic polynomial $Q(X)$ of degree $n\ge2$ with distinct real roots, set
$$\chi_n(Q)=\frac{\log\operatorname{disc}(Q)}{n(n-1)}.$$
Observe that rescaling the roots of a polynomial by a factor $c>0$ additively shifts the parameter $\chi_n$ by $\log c$. 
Garza-Vargas, Srivastava, and Stier \cite[Theorem~1.6]{GarzaVargasSrivastavaStier} proved the inequality
\[
 \chi_n(Q)+C_n \le \chi_{n-1}(\widetilde{Q'}),\qquad n\ge 3,
\]
where $\widetilde{Q'}(X)$ denotes the monic derivative of $Q(X)$, rescaled such that the variance of its roots matches that of $Q$, i.e., $\mathrm{Var}(\widetilde{Q'})=\mathrm{Var}(Q)$.
The constant $C_n$ \cite[Appendix~A ]{GarzaVargasSrivastavaStier} is explicitly given by
\[
 C_n = \frac{1}{2}\log\frac{n-1}{n-2} + \frac{\log\mathscr{H}_{n-1}}{(n-1)(n-2)} - \frac{\log\mathscr{H}_n}{n(n-1)}.
\]
Our subsequent analysis relies exclusively on this exact expression and the displayed inequality.
In fact, the $C_n>0$, although we do not use this result

\begin{lemma}
Let $P(X)$ be a monic polynomial of degree $d \ge 2$ with distinct real roots. For each integer $k$ such that $2 \le k \le d$, define the normalized derivative $P_k(X) = \frac{k!}{d!}P^{(d-k)}(X)$. Then
\begin{equation}\label{eq:derivative-discriminant}
 \operatorname{disc}(P_k)^{2/[k(k-1)]}
 \ge \operatorname{disc}(P)^{2/[d(d-1)]}
 \frac{\mathscr{H}_k^{2/[k(k-1)]}}
      {\mathscr{H}_d^{2/[d(d-1)]}}.
\end{equation}
\end{lemma}

\begin{proof}
By hypothesis, the polynomial $P(X)$ is monic of degree $d \ge 2$ and possesses exclusively distinct real roots.
According to Rolle's theorem, we know that the normalized polynomials $P_j(X) = \frac{j!}{d!}P^{(d-j)}(X)$ for $2 \le j \le d$, also maintain distinct real roots. 
We observe from this normalization that $P_{j-1}(X) = \frac{1}{j}P_j'(X)$, meaning each $P_{j-1}(X)$ acts precisely as the monic derivative of $P_j(X)$.

Let $Q(X)$ be a monic polynomial of degree $n$.
By the results in \cite[Observation~2.4]{GarzaVargasSrivastavaStier}, $Q(X)$ and $Q'(X)$ have the same arithmetic mean, and
$$\mathrm{Var}(Q')=\mathrm{Var}\left(\frac{Q'}{n}\right)=\frac{n-2}{n-1}\mathrm{Var}(Q).$$
Let the roots of $Q'(X)$ be $y_1,y_2,\ldots,y_{n-1}$, and let their arithmetic mean be $\bar{y}$.
In other words, $Q'(X)=n(X-y_1)\cdots (X-y_{n-1})$.
We now claim that
$$\widetilde{Q'}(X)=\left(X-\sqrt{(n-1)/(n-2)}\cdot y_1\right)\cdots \left(X-\sqrt{(n-1)/(n-2)}\cdot y_{n-1}\right).$$
We verify that $\widetilde{Q'}(X)=\mathrm{Var}(Q)$ as follow. 
It is clear that the arithmetic mean of $\widetilde{Q'}(X)$ is $\widetilde{y}=\sqrt{(n-1)/(n-2)}\cdot\bar{y}$.
Therefore, we have 
\begin{align*}
\mathrm{Var}(\widetilde{Q'})&=\frac{1}{n-1} \sum_{j=1}^{n-1} \left(\sqrt{(n-1)/(n-2)} \cdot y_j - \sqrt{(n-1)/(n-2)}\cdot\bar{y}\right)^2
\\ &= \frac{n-1}{n-2}\cdot\frac{1}{n-1}  \sum_{j=1}^{n-1} \left(y_j - \bar{y}\right)^2
=\frac{n-1}{n-2}\cdot \mathrm{Var}(Q')=\mathrm{Var}(Q).
\end{align*}

By the definition of $\chi_{n}(Q)$, we have 
\begin{align*}
\chi_{n-1}(\widetilde{Q'})&= \frac{\log\operatorname{disc}(\widetilde{Q'})}{(n-1)(n-2)}
=\frac{\log\prod_{1 \le i < j \le n-1} \left(\frac{n-1}{n-2}\right)(y_i - y_j)^2}{(n-1)(n-2)}
\\& =\frac{\log\left(\frac{n-1}{n-2}\right)^{\frac{(n-1)(n-2)}{2}}\prod_{1 \le i < j \le n-1}(y_i - y_j)^2}{(n-1)(n-2)}
\\& = \chi_{n-1}(Q'/n) + \frac{1}{2}\log\frac{n-1}{n-2}.
\end{align*}
We incorporate this explicit relation into the fundamental inequality $\chi_n(Q) + C_n \le \chi_{n-1}(\widetilde{Q'})$. 
This direct substitution yields
\[\chi_n(Q) + \frac{1}{2}\log\frac{n-1}{n-2} + \frac{\log\mathscr{H}_{n-1}}{(n-1)(n-2)} - \frac{\log\mathscr{H}_n}{n(n-1)}
 \le \chi_{n-1}(Q'/n) + \frac{1}{2}\log\frac{n-1}{n-2}.
\]
Therefore, we obtain
\[\chi_{n-1}(Q'/n) - \frac{\log\mathscr{H}_{n-1}}{(n-1)(n-2)} \ge \chi_n(Q) - \frac{\log\mathscr{H}_n}{n(n-1)}.
\]

By setting $(Q,Q'/n)=(P_j, P_{j-1})$, we generate a sequence of valid bounds for the indices $j = d, d-1, \ldots, k+1$. 
This structural collapse directly bridges the endpoints $k$ and $d$:
\[
 \chi_k(P_k) - \frac{\log\mathscr{H}_k}{k(k-1)} \ge \chi_d(P_d) - \frac{\log\mathscr{H}_d}{d(d-1)}.
\]
By the definition of $\chi_k(P_k)$, we obtain
\[
\frac{\log\operatorname{disc}(P_k)}{k(k-1)} \ge \frac{\log\operatorname{disc}(P)}{d(d-1)} + \frac{\log\mathscr{H}_k}{k(k-1)} - \frac{\log\mathscr{H}_d}{d(d-1)}.
\]
By multiplying both sides of the above inequality by $2$ and exponentiating, we obtain \eqref{eq:derivative-discriminant}.
This completes the proof.
\end{proof}

\begin{proposition}\label{prop:adjacent-discriminant}
Suppose $P(X)=\prod_{i=1}^d(X-\lambda_i)$ has distinct positive real roots.
For $2\le k\le d$, the associated arithmetic mean $\mu$ and the normalized coefficient mean $p$ are defined as
\[\mu=\frac{e_1(\lambda)}d,\qquad p=\left(\frac{e_k(\lambda)}{\binom dk}\right)^{1/k}.
\]
Then we have 
\begin{align}
\mu^2-p^2&\ge\frac{k-1}{d-1}c_d\Delta(\lambda)^{2/[d(d-1)]},\label{eq:forward-reciprocal-discriminant}
\\ \frac{d-k+1}{k}\frac{e_{k-1}(\lambda)}{e_k(\lambda)}&\ge\sqrt{p^{-2}+\frac{k-1}{d-1}c_d\Delta(\lambda)^{2/[d(d-1)]}p^{-4}}.
\label{eq:forward-reciprocal-discriminant2}
\end{align}
\end{proposition}
\begin{proof}
By Rolle's theorem, the roots $b_1, \ldots, b_k$ of the normalized derivative $P_k(X) = \frac{k!}{d!}P^{(d-k)}(X)$ remain positive and distinct. 
By the definition of elementary symmetric function, we have
$$P(X) = \prod_{i=1}^d (X - \lambda_i) = \sum_{m=0}^d (-1)^m e_m(\lambda) X^{d-m},\quad P_k(X) = \prod_{i=1}^k (X - b_i) = \sum_{j=0}^k (-1)^j e_j(b) X^{k-j}$$
Since 
$$P_k(X) =\frac{k!}{d!}\sum_{m=0}^k (-1)^m e_m(\lambda) \frac{(d-m)!}{(k-m)!} X^{k-m}
=\sum_{m=0}^k (-1)^m e_m(\lambda) \frac{k!(d-m)!}{d!(k-m)!} X^{k-m},$$
we obtain
\[ e_j(b) = \frac{\binom{k}{j}}{\binom{d}{j}}e_j(\lambda) \qquad (0 \le j \le k).
\]
For the above equation,  
\begin{enumerate}
\item if $j=1$, we have $\frac{1}{k}e_1(b) = \frac{e_1(\lambda)}{d}=\mu$.

\item If $j=k$, we have $\prod_{i=1}^k b_i=e_k(b) = \frac{1}{\binom{d}{k}} e_k(\lambda)=p^k$.

\item If $j=k-1$, we have $e_{k-1}(b) = \frac{k}{\binom{d}{k-1}} e_{k-1}(\lambda)$.
\end{enumerate}
Therefore, we obtain
\begin{align}\label{Equation-K1-Ekb}
\frac{1}{k}\sum_{i=1}^k b_i^{-1}=\frac{1}{k} \frac{e_{k-1}(b)}{e_k(b)}=\frac{d-k+1}{k}\frac{e_{k-1}(\lambda)}{e_k(\lambda)}.
\end{align}
According to \cref{lem:discriminant-product}, we obtain
\[
 \mu^2 - p^2 \ge c_k\operatorname{disc}(P_k)^{2/[k(k-1)]}, \qquad
 \left(\frac{1}{k}\sum_{i=1}^k b_i^{-1}\right)^2 - p^{-2}\ge c_k\operatorname{disc}(P_k)^{2/[k(k-1)]}p^{-4}.
\]
Recall that $c_k=(k-1)\mathscr{H}_k^{-2/[k(k-1)]}$. 
By \eqref{eq:derivative-discriminant}, we obtain
$$\mu^2 - p^2 \ge (k-1) \operatorname{disc}(P)^{2/[d(d-1)]} \mathscr{H}_d^{-2/[d(d-1)]}= \frac{k-1}{d-1} c_d \Delta(\lambda)^{2/[d(d-1)]}.$$
This completes the proof of \eqref{eq:forward-reciprocal-discriminant}.
By \eqref{Equation-K1-Ekb}, we have 
$$\frac{d-k+1}{k}\frac{e_{k-1}(\lambda)}{e_k(\lambda)}\geq\sqrt{p^{-2}+c_k\operatorname{disc}(P_k)^{2/[k(k-1)]}p^{-4}}
\geq \sqrt{p^{-2}+\frac{k-1}{d-1}c_d\Delta(\lambda)^{2/[d(d-1)]}p^{-4}}.$$
This completes the proof of \eqref{eq:forward-reciprocal-discriminant2}.
\end{proof}

\subsection{Field discriminant}\label{SubSection43-log-2}

A \emph{number field} $L$ is a finite extension of $\mathbb Q$; it is \emph{totally real} if every embedding into $\mathbb C$ has image in $\mathbb R$.
For a number field $L$ of degree $d$, its ring of integers $\mathcal O_L$ consists of the elements of $L$ satisfying a monic polynomial in $\mathbb Z[X]$.
Relative to any chosen integral basis $\omega_1, \ldots, \omega_d$ of $\mathcal{O}_L$, the \emph{field discriminant} is evaluated via the determinant
\[
 \operatorname{disc}(L) = \det\bigl(\operatorname{Tr}_{L/\mathbb{Q}}(\omega_i\omega_j)\bigr)_{1\le i,j\le d},
\]
where the field trace $\operatorname{Tr}_{L/\mathbb{Q}}(u)$ is the trace of the $\mathbb Q$-linear map $x\mapsto ux$ on $L$ for $u\in L$.
This determinant constitutes a fundamental arithmetic invariant of $L$, independent of the specific integral basis chosen.
For relevant background on algebraic number theory, see \cite[pp.~31--35]{MilneANT}.

For our quantitative estimates, we will use Odlyzko's unconditional analytic bounds. 
As documented by van der Linden \cite[Theorem~5 and Table~1]{vanderLinden1982}, the discriminant of any totally real field $L$ of degree $d$ uniformly satisfies the inequalities
\[
 |\operatorname{disc}(L)| > 42.018^d e^{-13.334} \quad \text{and} \quad |\operatorname{disc}(L)| > 24.016^d e^{-6.6667}.
\]
We shall use the following rationally relaxed lower bounds:
\begin{align}\label{Equation-Disc-LTWO}
 |\operatorname{disc}(L)| > 42^d e^{-667/50} \quad \text{and} \quad |\operatorname{disc}(L)| > 24^d e^{-667/100}.
\end{align}
In the specific cases of low-degree extensions, we incorporate the refined unconditional bounds of \cite[Table~1]{Voight} as follows: 
\begin{align}\label{Equation-SICSC-5-4}
|\operatorname{disc}(L)| > (5067/1000)^4 \quad \text{for degree 4},\quad |\operatorname{disc}(L)| > (6523/1000)^5\quad \text{for degree 5}.
\end{align}
We emphasize that all subsequent proofs in this work rely entirely upon these unconditional analytic results.

If $P(X)\in\mathbb Z[X]$ is monic and irreducible polynomial with real roots.
Let $\lambda$ be any root of $P(X)$. By adjoining $\lambda$ to $\mathbb Q$, we obtain a new extension field $L=\mathbb Q(\lambda)$.
Since $P(X)$ is irreducible, the dimension of $L=\mathbb Q(\lambda)$ equals $\deg P(X)$.
Moreover, since all roots of $P(X)$ are real, every complex embedding of $L$ has image contained in $\mathbb{R}$; hence $L$ is totally real.

Since $P(X)$ is a monic polynomial with integer coefficients, its root $\lambda$ is necessarily an algebraic integer. Hence $\lambda$ lies in the ring of algebraic integers $\mathcal{O}_L$ of the number field.
Furthermore, the irreducibility of $P(X)$ over a field of characteristic zero guarantees that all its roots are mutually distinct, ensuring $\operatorname{disc}(P)\neq 0$.

Let $\deg P(X)=d$. Since $\lambda$ is an algebraic integer, the set $\{1,\lambda,\lambda^2,\ldots,\lambda^{d-1}\}$ generates the ring $\mathbb{Z}[\lambda]$. This ring is a subring of the ring of integers $\mathcal{O}_L$ of the number field $L$.
We have \cite[Remark~2.25; Proposition~2.34]{MilneANT} the fundamental discriminant identity
\[
 \operatorname{disc}(P) = [\mathcal{O}_L:\mathbb{Z}[\lambda]]^2\operatorname{disc}(L),
\]
where $[\mathcal{O}_L : \mathbb{Z}[\lambda]]$ denotes the index of this subring in $\mathcal{O}_L$; it is necessarily an integer $\ge 1$.
Therefore, we have 
$$|\operatorname{disc}(P)| \ge |\operatorname{disc}(L)|.$$
Thus each field bound above also holds for $\operatorname{disc}(P)$.
These bounds belong to the original irreducible polynomial, rather than to a derivative or a selected subset of its roots.

For convenience, we introduce a function
$$U_j(z):=2\sum_{i=0}^{j-1}\frac{z^{2i+1}}{2i+1}+\frac{2z^{2j+1}}{(2j+1)(1-z^2)},\qquad 0<z<1, \quad j\geq 1.$$
Since 
$$\log\frac{1+z}{1-z} = 2 \left( z + \frac{z^3}{3} + \frac{z^5}{5} + \frac{z^7}{7} + \cdots \right),$$
we have 
\[ 2\sum_{i=0}^{j-1}\frac{z^{2i+1}}{2i+1} <\log\frac{1+z}{1-z} <U_j(z).
\]
At $z=\frac{1}{3}$, we have 
$$\frac{9}{13}< \frac{842}{1215}=2 \left( \frac{1/3}{1} + \frac{(1/3)^3}{3} + \frac{(1/3)^5}{5} \right)< \log2 < U_1(1/3)=\frac{25}{36}.$$
At $z=\frac{1}{2}$, we have $\log 3 < \frac{11}{10}$. Since $\log 4 = 2\log 2$, we get $\log4>\frac{18}{13}>\frac{11}{8}$.
In particular, for $\log 2$, we have $\frac{69}{100}<\frac{9}{13}< \log 2 < \frac{25}{36}<\frac{7}{10}$.

\begin{lemma}\label{lem:effective-schur}
If $P\in\mathbb Z[X]$ is monic and irreducible of degree $d\ge4$
with positive roots, then
\[
 c_d\operatorname{disc}(P)^{2/[d(d-1)]}>\frac85.
\]
Consequently, for the root tuple $\lambda$ and every $2\le k\le d$,
the means $\mu,p$ defined in \cref{prop:adjacent-discriminant}
satisfy
\begin{equation}\label{eq:arithmetic-forward-reciprocal}
 \mu^2-p^2>\frac{8(k-1)}{5(d-1)},\qquad 
 \frac{d-k+1}{k}\frac{e_{k-1}(\lambda)}{e_k(\lambda)}
 >p^{-1}\sqrt{1+\frac{8(k-1)}{5(d-1)p^2}}.
\end{equation}
\end{lemma}
\begin{proof}
For $f(x)$, according to integration by parts $\int udv=uv-\int vdu$, we have
\begin{align*}
\int_j^{j+1}f(x)\,dx&= \left(\left(x-j-\frac{1}{2}\right)
f(x)\right)\Big|_{j}^{j+1}-\int_{j}^{j+1}\left(x-j-\frac{1}{2}\right)f'(x)dx
\\& =\frac{f(j)+f(j+1)}{2}-\int_{j}^{j+1}\left(x-j-\frac{1}{2}\right)f'(x)dx
\end{align*}
Using integration by parts again, we obtain
\begin{small}
\begin{align*}
\int_{j}^{j+1}\left(x-j-\frac{1}{2}\right)f'(x)dx&=\left(\frac{1}{2}(x-j)(x-j-1)f'(x)\right)\Big|_{j}^{j+1}
-\frac{1}{2}\int_{j}^{j+1}(x-j)(x-j-1)f''(x)dx
\\& =-\frac{1}{2}\int_{j}^{j+1}(x-j)(x-j-1)f''(x)dx.
\end{align*}
\end{small}
For $f(x)=x\log x$, we get
\begin{align*}
\frac{f(j)+f(j+1)}2-\int_j^{j+1}f(x)\,dx&=\frac12\int_j^{j+1}\frac{(x-j)(j+1-x)}x\,dx
\\& <\frac{1}{2j}\int_j^{j+1}(x-j)(j+1-x)\,dx=\frac1{12j}.
\end{align*}
According to 
\begin{align*}
\sum_{j=1}^{d-1}\frac{f(j)+f(j+1)}2&=\frac{f(1)+f(d)}{2}+\sum_{j=2}^{d-1}f(j)=\sum_{j=1}^d f(j) -\frac{f(1)+f(d)}{2},
\\ \sum_{j=1}^{d-1}\int_j^{j+1}f(x)\,dx &= \int_1^d x\log x dx=\left(\frac{x^2\log x}{2}-\frac{x^2}{4}\right)\Big|_1^d=\frac{d^2\log d}{2}-\frac{d^2}{4}+\frac{1}{4},
\\ \sum_{j=1}^{d-1}\frac{1}{j} =1+\sum_{j=2}^{d-1}\frac{1}{j}&<1+\sum_{j=2}^{d-1}\int_{j-1}^j \frac{1}{x}dx=1+\int_{1}^{d-1}\frac{1}{x}dx=1+\log (d-1)<1+\log d,
\end{align*}
we obtain
$$\sum_{j=1}^d f(j) -\frac{f(1)+f(d)}{2}-\left( \frac{d^2\log d}{2}-\frac{d^2}{4}+\frac{1}{4}\right)<\frac{1}{12}+\frac{\log d}{12}.$$
Recall the definition $\mathscr H_d=\prod_{j=1}^d j^j$.
We have 
\begin{align*}
\log\mathscr H_d=\sum_{j=1}^d j\log j=\sum_{j=1}^d f(j) &<\frac{d\log d}{2}+\left( \frac{d^2\log d}{2}-\frac{d^2}{4}+\frac{1}{4}\right)+\frac{1}{12}+\frac{\log d}{12}
\\ & =\frac{d(d+1)}2\log d-\frac{d^2}4+\frac13+\frac{\log d}{12}.
\end{align*}
From the power series expansion of $\log (1-x)$, we obtain
\begin{align}\label{Equation-1D-frac}
\log\left(1-\frac{1}{d}\right)=-\sum_{k\geq 1}\frac{1}{kd^k}=-\frac{1}{d}-\sum_{k\geq 2}\frac{1}{kd^k}> -\frac{1}{d}-\sum_{k\geq 2}\frac{1}{2d^k}= -\frac{1}{d}-\frac{1}{2d(d-1)}.
\end{align}

By \eqref{Equation-Disc-LTWO}, we assume that the discriminant satisfies $\operatorname{disc}(P)^{1/d}>Ae^{-E/d}$ for constants $A,E>0$.
Therefore, we have
\begin{align*}
\log\left(c_d\operatorname{disc}(P)^{2/[d(d-1)]}\right)&=\log c_d +\log\operatorname{disc}(P)^{2/[d(d-1)]}>\log c_d + \log \left(Ae^{-E/d} \right)^{2/(d-1)}
\\ & > \log c_d + \frac{2}{d-1}\log A -\frac{2E}{d(d-1)}.
\end{align*}
Recall the definition $c_d=(d-1)\mathscr H_d^{-2/[d(d-1)]}$.
We obtain
\begin{align*}
\log\left(c_d\operatorname{disc}(P)^{2/[d(d-1)]}\right)&> \log\left(c_d(Ae^{-E/d})^{2/(d-1)}\right)
\\& > \log (d-1)- \frac{2}{d(d-1)}\log(\mathscr H_d) + \frac{2}{d-1}\log A -\frac{2E}{d(d-1)}
\\& >\log (d-1)- \frac{2}{d(d-1)}\left( \frac{d(d+1)}2\log d-\frac{d^2}4+\frac13+\frac{\log d}{12}\right) 
\\ &\qquad\qquad  + \frac{2}{d-1}\log A -\frac{2E}{d(d-1)}
\\& =\log (d-1)+ \frac{2}{d-1}\log A -\frac{2E}{d(d-1)}
\\& \qquad\qquad -\frac{d+1}{d-1}\log d +\frac{d}{2(d-1)}-\frac{2}{3d(d-1)}-\frac{\log d}{6d(d-1)}.
\end{align*}
We now claim that 
\begin{align}\label{Equation-CDAEED}
\log\left(c_d(Ae^{-E/d})^{2/(d-1)}\right)>\frac12-T_{A,E}(d),
\end{align}
where 
$$T_{A,E}(x)=\frac{2\log(x/A)+1/2+2E/x}{x-1}+\frac{\log x+1}{6x(x-1)}.$$
We only need to prove
\begin{small}
\begin{align*}
\log (d-1)+ \frac{2}{d-1}\log A -\frac{2E}{d(d-1)}-\frac{d+1}{d-1}\log d +\frac{d}{2(d-1)}-\frac{2}{3d(d-1)}-\frac{\log d}{6d(d-1)}
+T_{A,E}(d) >\frac{1}{2}
\end{align*}
\end{small}
By cancellation, it remains to verify that
$$\log (d-1)+\frac{d}{2(d-1)}-\frac{2}{3d(d-1)}+\frac{1}{2(d-1)}+\frac{1}{6d(d-1)}-\log d>\frac{1}{2}.$$
That is 
$$\log (d-1)-\log d+\frac{d+1}{2(d-1)}-\frac{1}{2d(d-1)}=\log\left(1-\frac{1}{d}\right) +\frac{1}{2}+\frac{1}{d-1}-\frac{1}{2d(d-1)}>\frac{1}{2}.$$
By inequality \eqref{Equation-1D-frac}, we have thus proved the claim.

For $6\le x\le12$ and $(A,E)=(24,667/100)$, we claim that $T_{24,667/100}(x)<\frac{29}{1000}$.
We consider the function $x(x-1)(29/1000-T_{A,E}(x))$. The function is concave since its second derivative is
\[\frac{29}{500}-\frac2x+\frac1{6x^2}<0.
\]
According to $\log6<\frac{9}{5}$ and $\log12<\frac{5}{2}$, we obtain 
\[ T_{24,667/100}(6)<\frac{23}{2250}<\frac{29}{1000},\qquad T_{24,667/100}(12)<\frac{1009}{39600}<\frac{29}{1000}.
\]
Therefore, we prove $T_{24,667/100}(x)<\frac{29}{1000}$ for $6\le x\le12$ by the concavity.

For $x\ge\frac{25}{2}$ and $(A,E)=(42,667/50)$, we claim that $T_{42,667/50}(x)<\frac{29}{1000}$.
Set $t=\frac{x}{50}\ge\frac{1}{4}$. 
By differentiating $h(t)$ and analyzing its monotonicity, we can prove that
$$h(t):=\frac{13}{18}(t-1)+\frac5{18}(1-t^{-1})-\log t\geq 0.$$
Indeed $h'(t)=(t-1)(13t-5)/(18t^2)$, so its minimum is at $1$ or $1/4$.
The values there are $h\left(\frac{1}{4}\right)=\log4-\frac{11}{8}>0$ and $h(1)=0$.
By applying inequality $\log t\leq\frac{13}{18}(t-1)+\frac5{18}(1-t^{-1})$ to $T_{42,667/50}(x)$, we obtain
\[ T_{42,667/50}(x)\le\frac{13}{450}+\frac{2\log(25/21)-9/25+(\log x-419/75)/(6x)}{x-1}.
\]
According to the inequality $\log(1+z)\le z\frac{-z^2}{2(1+z)}$ for $z\ge0$, we have $\log\left(\frac{25}{21}\right)<\frac{92}{525}$. 
Since $\log x$ is concave, we consider the tangent line to $\log x$ at $x=18\ge\frac{25}{2}$ and obtain
$$\log x\leq \log 18+\frac{1}{18}(x-18)$$
Therefore, we have
$$\frac{(\log x-419/75)}{6x}<\frac{1}{108}+\frac{\log 18 -1-419/75}{6x}$$
Since $\log 18=\log 2+2\log 3<\frac{7}{10}+\frac{22}{10}<3$, we obtain $\frac{\log x-419/75}{6x}<\frac{1}{108}$.
Consequently, we have
$$T_{42,667/50}(x)<\frac{13}{450}+\frac{\frac{184}{525}-\frac9{25}+\frac1{108}}{x-1}
=\frac{13}{450}-\frac{\frac1{3780}}{x-1}<\frac{29}{1000}.$$

The bound with $(A,E)=(24,667/100)$ applies to integers $6\le d\le12$, and that with $(A,E)=(42,667/50)$ to integers $d\ge13$. Hence, for every $d\ge6$ (by \eqref{Equation-CDAEED}), we have
\[\log\left(c_d\operatorname{disc}(P)^{2/[d(d-1)]}\right)>\frac{1}{2}-\frac{29}{1000}=\frac{471}{1000}>U_2(3/13)
 =\frac{413043}{878800}>\log\left(\frac{8}{5}\right).
\]

For $d=5$, by \eqref{Equation-SICSC-5-4}, we have
$$\operatorname{disc}(P)^{1/5}\geq |\operatorname{disc}(L)|^{1/5}>\frac{6523}{1000}>\frac{13}{2}.$$
Therefore, we get
$$c_5 \operatorname{disc}(P)^{2/5\cdot 4}=c_5 \operatorname{disc}(P)^{1/10}>c_5\left(\frac{13}{2}\right)^{1/2}>\frac{8}{5}.$$
For $d=4$, by \eqref{Equation-SICSC-5-4}, we have
$$\operatorname{disc}(P)^{1/4}\geq |\operatorname{disc}(L)|^{1/4}>\frac{5067}{1000}>\frac{81}{16}.$$
Therefore, we get
$$c_4 \operatorname{disc}(P)^{2/4\cdot 3}=c_4 \operatorname{disc}(P)^{1/6}>c_4\left(\frac{81}{16}\right)^{2/3}>\frac{8}{5}.$$

We now establish that $c_d\operatorname{disc}(P)^{2/[d(d-1)]}>\frac85$ for $d\geq 4$.
By \eqref{eq:forward-reciprocal-discriminant} and \eqref{eq:forward-reciprocal-discriminant2}, the proof is complete.
\end{proof}

\section{Elementary symmetric function and residual function}\label{Section-Five}

The following inequalities will also be used for real tuples.
\begin{lemma}{\em \cite[Theorems~51--52]{HLP}}\label{Newton--Maclaurin-Ine}
For $a_1,\ldots,a_s\ge0$, then the following inequalities holds: 
\begin{align}\label{Lemma-NMI}
\left(\frac{e_j(a)}{\binom sj}\right)^2\ge\frac{e_{j-1}(a)}{\binom{s}{j-1}}\frac{e_{j+1}(a)}{\binom{s}{j+1}}
 \qquad(1\le j<s).
\end{align}
For positive entries, we have
\[ \frac{e_1(a)}s \ge \left(\frac{e_2(a)}{\binom s2}\right)^{1/2} \ge\cdots\ge e_s(a)^{1/s}.
\]
\end{lemma}

Inequality \eqref{Lemma-NMI} is referred to as the \emph{Newton--Maclaurin inequality}.
The weak inequalities for nonnegative entries follow by continuity. In particular, $e_j(a)^2\ge e_{j-1}(a)e_{j+1}(a)$, with the conventions above.

For a nonnegative tuple of length $s$, if $e_j>0$, then
\begin{align}\label{NMI-Ejjij2}
 e_j^2>e_{j-1}e_{j+1}.
\end{align}
Indeed, if either neighboring coefficient is zero, the right side is zero. Otherwise $1\le j<s$, and the normalized inequality gives
\[ e_j^2\ge\frac{\binom sj^2}{\binom{s}{j-1}\binom{s}{j+1}}e_{j-1}e_{j+1}
 =\frac{(j+1)(s-j+1)}{j(s-j)}e_{j-1}e_{j+1}>e_{j-1}e_{j+1}.
\]
The case $j=0$ follows from $e_0=1$ and $e_{-1}=0$. We shall use this
consequence for tuples from which some entries have been deleted.

For $S>d$ and $0<a\le\frac{S-1}{d-1}$, define
\[
 T_j(S,a)=e_j\bigl(\min\{a,1\},\underbrace{a,\ldots,a}_{d-2},S-\min\{a,1\}-(d-2)a\bigr).
\]
This tuple has sum $S$, and its last entry is at least $a$.
For $0<a\le1$, it is $(a^{d-1},S-(d-1)a)$, where $a^{d-1}$ means $d-1$ copies of $a$. For $1\le a\le\frac{S-1}{d-1}$, it is
$(1,a^{d-2},S-1-(d-2)a)$. We refer to these as the \emph{ordinary} and \emph{active} branches, respectively. The branches agree at $a=1$, where
\begin{align}\label{Equation=Section-5-TKS1}
 T_k(S,1)=\binom{d-1}k+(S-d+1)\binom{d-1}{k-1}=\binom dk\left(\frac{kS}{d}-k+1\right).
\end{align}

\begin{theorem}\label{thm:fixed-trace-envelope}
Let $3\le k\le d$ and $S>d$. Suppose that $x=(x_1,\ldots,x_d)$ is a positive tuple with $\sum_{i=1}^d x_i=S$ and
$\min_{1\le i\le d}x_i\le1$. There is a unique $a\in\left(0,\frac{S-1}{d-1}\right]$ such that $T_k(S,a)=e_k(x)$, and
\[ e_{k-1}(x)\ge T_{k-1}(S,a).
\]
Equality holds if and only if $x$ is a permutation of the tuple defining $T_j(S,a)$. Moreover, $a\le1$ if and only if $e_k(x)\le T_k(S,1)$.
\end{theorem}
\begin{proof}
Let $M=e_k(x)>0$. We consider the set of nonnegative tuples $z=(z_1,\ldots,z_d)$ satisfying
\[
\sum_{i=1}^d z_i=S,\qquad e_k(z)=M,\qquad\min_{1\le i\le d}z_i\le1.
\]
This set is nonempty because it contains $x$. 
It is closed, since the sum, the elementary symmetric functions, and the minimum of finitely many coordinates are continuous. 
The preimage of a closed set under a continuous function is closed.
Each coordinate lies in $[0,S]$, so the set is also bounded and therefore compact. 
Consequently, the continuous function  $e_{k-1}$ necessarily attains its minimum on this set at one or more points.

Although the set allows zero coordinates, the argument below will show that every minimizing tuple has positive coordinates. 
Every feasible tuple has at least $k$ positive entries: otherwise all products contributing to $e_k$ would be zero.

We first describe a perturbation of three entries of a minimizing tuple.
Suppose these entries are $u<v\le w$, and let $R$ be the tuple of its remaining $d-3$ entries. The three coefficients needed for the
perturbation are
$$B=e_{k-2}(R),\qquad C=e_{k-3}(R),\qquad D=e_{k-4}(R).$$
Suppose $C>0$ and either $u>0$ or $B>0$. For $\varepsilon>0$, consider
$$\tilde{P}(X) = (X-u)(X-v)(X-w) - \varepsilon(CX+B)=(X-\tilde{u})(X-\tilde{v})(X-\tilde{w}).$$
A number $t$ with $u<t<v$ satisfies $(t-u)(t-v)(t-w)>0$ and $Ct+B>0$. 
Thus the value of the perturbed cubic at $t$ remains positive when $\varepsilon>0$ is sufficiently small. 
Its value at $u$ is $-\varepsilon(Cu+B)<0$, and its value at $v$ is $-\varepsilon(Cv+B)<0$. 
Its leading coefficient is one, so its value is positive for sufficiently large $X$. 
The intermediate value theorem therefore yields a root in each of
\[
\tilde{u}\in (u,t),\qquad\tilde{v}\in(t,v),\qquad\tilde{w}\in(v,\infty).
\]
These intervals are disjoint, and the polynomial has degree three.
It consequently has exactly three distinct roots, all positive. 
This argument also applies when $v=w$ or $u=0$; in the latter case, $B>0$ ensures the required negative value at zero.

Let $\sigma_j=e_j(u,v,w)$ and $\tilde{\sigma}_j=e_j(\tilde{u},\tilde{v},\tilde{w})$ for $j=1,2,3$. The original cubic is $X^3-\sigma_1X^2+\sigma_2X-\sigma_3$. 
We also have 
$$\tilde{P}(X) = X^3 - \sigma_1 X^2 + (\sigma_2 - \varepsilon C)X - (\sigma_3 + \varepsilon B)=X^3-\tilde{\sigma}_1X^2+\tilde{\sigma}_2X-\tilde{\sigma}_3.$$
Therefore, we have 
\[
 \delta\sigma_1 := \tilde{\sigma}_1 - \sigma_1 =0,\qquad
 \delta\sigma_2 :=\tilde{\sigma}_2 - \sigma_2=-\varepsilon C,\qquad
 \delta\sigma_3 :=\tilde{\sigma}_3 - \sigma_3=\varepsilon B.
\]
For any integer $j$, according to the entries chosen from $(u,v,w)$, we obtain
$$e_j(R,u,v,w)=e_j(R)+\sigma_1e_{j-1}(R)+\sigma_2e_{j-2}(R)+\sigma_3e_{j-3}(R).$$
The conventions on elementary symmetric functions make this identity valid also when one of the indices is negative. 
In particular, the replacement preserves the total sum. Then we have
\begin{align*}
\delta e_k:&=e_k(R,\tilde{u},\tilde{v},\tilde{w})-e_k(R,u,v,w)
\\&=(\delta\sigma_1) e_{k-1}(R) + (\delta\sigma_2) e_{k-2}(R) + (\delta\sigma_3) e_{k-3}(R)=B(-\varepsilon C)+C(\varepsilon B)=0,
\end{align*}
whereas
\begin{align*}
\delta e_{k-1}:&=e_{k-1}(R,\tilde{u},\tilde{v},\tilde{w})-e_{k-1}(R,u,v,w)=(\delta\sigma_1) e_{k-2}(R) + (\delta\sigma_2) e_{k-3}(R) + (\delta\sigma_3) e_{k-4}(R)
\\& =C(-\varepsilon C)+D(\varepsilon B)=-\varepsilon(C^2-BD)<0.
\end{align*}
The inequality follows from \eqref{NMI-Ejjij2}, applied to $e_{k-3}(R)=C>0$.

Consequently, this perturbation contradicts minimality whenever the perturbed tuple still has an entry at most one.

We now order a minimizing tuple as $z_1\le\cdots\le z_d$. Its smallest entry is at most one. 

(i): Suppose first that $z_1<1$. If $z_1<z_{d-1}$, the perturbation applies to $(u,v,w)=(z_1,z_{d-1},z_d)$. The original tuple has at least $k$ positive entries, so after deleting these three entries there are at least $k-3$ positive entries. 
Hence $C=e_{k-3}(R)>0$. If $u=0$, only two positive entries have been deleted, and there are at least
$k-2$ positive entries in $R$; thus $B=e_{k-2}(R)>0$ as well.
The number $t$ in the perturbation can be chosen in $(u,\min\{v,1\})$. 
The smallest new root is then less than one.
The perturbed tuple remains feasible: its entries are nonnegative, its sum is $S$, its $k$-th coefficient is $e_k=M$, and one entry is less than one. 
Its preceding coefficient is smaller, contradicting minimality.
Therefore $z_1=z_{d-1}=a<1$. The first $d-1$ entries are equal to $a$, and $M>0$ rules out $a=0$. The minimizing tuple is consequently
$$(a^{d-1},S-(d-1)a),\qquad 0<a<1.$$

(ii): Suppose next that $z_1=1$. If $d\ge4$ and $z_2<z_{d-1}$, the same perturbation applies to $(u,v,w)=(z_2,z_{d-1},z_d)$, while the first entry remains fixed at one. 
All entries of $R$ are positive and $k-3\le d-3$, so $C>0$; moreover $u\ge1$. 
The replacement is positive, preserves the sum and $e_k$, and preserves the entry one. 
It again contradicts minimality. Thus $z_2=\cdots=z_{d-1}=a\ge1$, and
$$(z_1,\ldots,z_d)=(1,a^{d-2},S-1-(d-2)a).$$
The ordering of the last two entries yields $a\le\frac{S-1}{d-1}$.
When $d=3$, the tuple already has this form with $a=z_2$.
Thus we have $(z_1,z_2,z_3)=(1,a,S-1-a)$.

This proves that every minimizing tuple belongs to one of the two branches defining $T_j(S,a)$, and in particular has positive entries.

It remains to prove uniqueness of the parameter $a$.
We compute the partial derivatives: $\partial_aT_k(S,a)$. 
Note that $e_k(x_1,\ldots,x_n)$ is linear in every variable $x_i$. Therefore, we have
$$\frac{\partial e_k(x_1,\ldots,x_n)}{\partial x_i}= e_{k-1}(x_1,\ldots,x_{i-1},x_{i+1},\ldots,x_n).$$

(i): For the ordinary branch, let $b=S-(d-1)a$. Here $0<a\leq 1$. We have
\begin{align*}
\partial_a T_k(S,a) &= \sum_{i=1}^{d-1} \left( \frac{\partial T_k}{\partial a} \cdot 1 \right) + \frac{\partial T_k}{\partial b} \cdot \frac{db}{da}
=(d-1) \cdot e_{k-1}(a^{d-2}, b) -(d-1)\cdot e_{k-1}(a^{d-1})
\\ &= (d-1)\left( e_{k-1}(a^{d-2}, b)-e_{k-1}(a^{d-2},a)\right)
\\ &= (d-1)\left( b\cdot e_{k-2}(a^{d-2}) +e_{k-1}(a^{d-2}) -a\cdot e_{k-2}(a^{d-2})-e_{k-1}(a^{d-2}) \right)
\\ &= (d-1)(b-a)e_{k-2}(a^{d-2}).
\end{align*}
Since $b-a=S-da\geq S-d>0$, we have $\partial_a T_k(S,a)>0$.

(ii) For the active branch, let $b=S-1-(d-2)a$. 
Similarly, one obtains: 
$$\partial_aT_k(S,a)=(d-2)(b-a)e_{k-2}(1,a^{d-3})>0\qquad\left(1<a<\frac{S-1}{d-1}\right).$$
Here $b-a=S-1-(d-1)a>0$. 

The derivative may vanish at the final endpoint, where $b=a$. 
The two branches agree at $a=1$, so $T_k(S,a)$ is continuous and strictly increasing on its full parameter interval.
Since $T_k(S,a)$ is strictly increasing, the equation $T_k(S,a)=M$ has a unique solution $a$.

In the compact set of all feasible tuples, there necessarily exists an extremal tuple at which $e_{k-1}$ attains its global minimum, i.e., $e_{k-1}=T_{k-1}(S,a)$.
Therefore, we have $e_{k-1}(x) \ge T_{k-1}(S,a)$ for any feasible tuple $x$.

If equality holds, the original tuple attains the minimum and must therefore coincide with the classified form for this unique parameter. Conversely, that tuple clearly attains equality. Finally, strict monotonicity gives $a\le1$ precisely when $T_k(S,a)\le T_k(S,1)$, proving the last assertion.
\end{proof}

\begin{proposition}\label{prop:sharp-envelope-shape}
Let $d\ge k\ge3$ and $M>0$.
On the interval of $S>d$ for which $T_k(S,a)=M$ has a solution, the sharp lower bound
$$\mathcal L_{d,k}(S,M):=T_{k-1}(S,a)$$
is increasing with $S$.
\end{proposition}
\begin{proof}
For fixed $S>d$, the ordinary branch satisfies
\[T_k(S,a)=\binom{d-1}k a^k +\binom{d-1}{k-1}a^{k-1}(S-(d-1)a)\longrightarrow0
\qquad(a\longrightarrow0).
\]
Since $a\in \left(0,\frac{S-1}{d-1}\right]$, the function increases continuously to its value at $a=\frac{S-1}{d-1}$.
If $q=\frac{S-1}{d-1}>1$, its endpoint tuple is $(1,q^{d-1})$, and
\[
 T_k(S,q)=\binom{d-1}k q^k+\binom{d-1}{k-1}q^{k-1}.
\]
This value is continuous and strictly increasing in $S$.
It tends to $\binom dk$ as $S$ decreases to $d$, and tends to infinity as $S$ tends to infinity. 

Thus the feasible $S$ form an interval. 
(i): If $M\le\binom dk$, this interval is $(d,\infty)$. Equivalently, for every $S\in (d,\infty)$, there exists $a$ such that $T_k(S,a)=M\le\binom dk$.
(ii): if $M>\binom dk$, it is $[S_0,\infty)$, where the unique endpoint satisfies $T_k(S_0,(S_0-1)/(d-1))=M$.

Consider an interior feasible $S$ for which the parameter $a$ is in the interior of one of the two branches. 
Let $E_j$ denote the elementary symmetric function of degree $j$ after deleting the last entry and one varying copy of $a$ from the defining tuple. 
Thus the remaining tuple is $(a^{d-2})$ on the ordinary branch and $(1,a^{d-3})$ on the active branch. 
Its entries are positive, so $E_{k-2}>0$.
Form derivative calculation in \cref{thm:fixed-trace-envelope}, we get 
\[\frac{\partial_aT_{k-1}(S,a)}{\partial_aT_k(S,a)}=\frac{E_{k-3}}{E_{k-2}}.
\]
At fixed $a$, an increase in $S$ changes only the last entry.
Since $\partial_ST_k(S,a)=e_{k-1}(a^{d-1})$ or $\partial_ST_k(S,a)=e_{k-1}(1,a^{d-2})$, 
we have 
\[\partial_ST_k(S,a)=E_{k-1}+aE_{k-2},\qquad \partial_ST_{k-1}(S,a)=E_{k-2}+aE_{k-3}.
\]
In the proof of \cref{thm:fixed-trace-envelope}, we know that except for the endpoint $a=\frac{S-1}{d-1}$, the derivative $\partial_aT_k(S,a)$ is positive. 
The implicit function theorem therefore applies to $T_k(S,a)=M$, and yields
$\partial_S T_k(S,a) + \partial_a T_k(S,a) \cdot a'(S) = 0$.
Therefore, we have 
\[
 a'(S)=-\frac{\partial_ST_k(S,a)}{\partial_aT_k(S,a)}<0.
\]
The chain rule now yields
\begin{align*}
 \frac{\partial\mathcal L_{d,k}(S,M)}{\partial S}
 &=\partial_ST_{k-1}(S,a)-\partial_aT_{k-1}(S,a)\frac{\partial_ST_k(S,a)}{\partial_aT_k(S,a)}\\
 &=E_{k-2}+aE_{k-3}-\frac{E_{k-3}}{E_{k-2}}(E_{k-1}+aE_{k-2})\\
 &=\frac{E_{k-2}^2-E_{k-3}E_{k-1}}{E_{k-2}}>0.
\end{align*}
The last inequality follows from \eqref{NMI-Ejjij2}, including the case $E_{k-1}=0$.

The unique parameter $a(S)$ depends continuously on $S$: the function $T_k(S,a)$ is jointly continuous, strictly increasing in $a$, and its solution stays away from zero near any feasible $S$ because $M>0$.
The two branch formulas agree at $a=1$. Furthermore, $a'(S)<0$ on each branch, thus $a(S)$ is a decreasing function of $S$.
So the parameter $a$ can cross one $a=1$ at most once. 
The lower bound $\mathcal L_{d,k}(S,M)$ is therefore continuous and strictly increasing across that junction as well. 

If the feasible interval has a left endpoint $S_0$, continuity extends the lower bound there. For $S>S_0$, an intermediate  $S_1\in(S_0,S)$ gives $\mathcal L_{d,k}(S,M)>\mathcal L_{d,k}(S_1,M) \ge\mathcal L_{d,k}(S_0,M)$ by the interior monotonicity and its one-sided limit. This includes the endpoint and completes the proof.
\end{proof}

\begin{lemma}\label{comp:aligned-exceptions}
Let $k\ge3$. Suppose that the positive tuple $(u^{k-2},v,w)$ has product one, where $v\le u\le w$ and $u\ge1$. 
Its reciprocal mean is at least its arithmetic mean, i.e., 
$$\frac{1}{k}((k-2)u^{-1}+v^{-1}+w^{-1})\geq\frac{1}{k}((k-2)u+v+w).$$
\end{lemma}
\begin{proof}
By the product condition $u^{k-2}vw=1$, we have $v=\frac{u^{2-k}}{w}$. Hence the reciprocal sum minus the ordinary sum equals
\[(k-2)u^{-1}+v^{-1}+w^{-1}-(k-2)u-v-w=(u^{k-2}-1)w+\frac{1-u^{2-k}}w-(k-2)(u-u^{-1}).
\]
For fixed $u\ge1$, the derivative of this expression with respect to $w$
is
\[(u^{k-2}-1)-\frac{1-u^{2-k}}{w^2}\ge (u^{k-2}-1)-(1-u^{2-k})\ge0.
\]
The first inequality uses $w\ge u\ge1$, and the second follows from $u^{k-2}+u^{2-k}\ge2$. 
Thus, the difference is monotonically increasing with respect to $w$.
Its least value on $w\ge u$ occurs at $w=u$. That value is
\[ u^{k-1}-u^{1-k}-(k-1)(u-u^{-1}).
\]
It vanishes at $u=1$, and its derivative is
\[ \frac{k-1}{u}\bigl(u^{k-1}+u^{1-k}-u-u^{-1}\bigr)\ge0.
\]
Indeed, $x+x^{-1}$ has derivative $1-x^{-2}\ge0$ for $x\ge1$, and $u^{k-1}\ge u\ge1$. The reciprocal sum is consequently at least the ordinary sum. This completes the proof.
\end{proof}

For an active tuple $\lambda=(1,a^{d-2},b)$ with $1\le a\le b$ and $3\le k\le d$, let $P(X) = (X-1)(X-a)^{d-2}(X-b)$.
Set
\[
\mu=\frac{e_1(\lambda)}d,\qquad p=\left(\frac{e_k(\lambda)}{\binom dk}\right)^{1/k},\qquad
 A=\frac{d-k+1}{k}\frac{e_{k-1}(\lambda)}{e_k(\lambda)}.
\]
Recall \cref{prop:adjacent-discriminant}, these are the arithmetic, geometric, and reciprocal means of the roots of the normalized degree-$k$ derivative, respectively. 
The coefficient calculation leading to \eqref{Equation-K1-Ekb} applies also to repeated roots, since it is an identity of polynomial coefficients.

We now consider the roots of the $(d-k)$-th derivative of $P(X)$.
When $1<a<b$, the derivative $P'(X)$ has a root at $a$ of multiplicity $d-3$ and, by Rolle's theorem, one root in each of $(1,a)$ and $(a,b)$.
The same reasoning at every subsequent derivative leaves two roots on opposite sides of $a$ and decreases the multiplicity at $a$ by one.
The endpoint cases $a=1$ or $a=b$ follow by continuity, or directly from Rolle's theorem with multiplicities.
Consequently, $P^{d-k}(X)$ has $a$ as a root of multiplicity $k-2$, along with two further roots on opposite sides of $a$, allowing equality at an endpoint.

Suppose that these $k$ roots are $(\overline{u}^{k-2},\overline{v},\overline{w})$, where $\overline{u}=a$, $\overline{v}\leq a$, and $\overline{w}\geq a$.  All these roots remain positive. After division by $p$, we have $\left((\frac{\overline{u}}{p})^{k-2},\frac{\overline{v}}{p},\frac{\overline{w}}{p}\right)$.
According to the proof \cref{prop:adjacent-discriminant}, their product is one. 

If $a\ge p$, \cref{comp:aligned-exceptions} applies with repeated entry $\frac{a}{p}\ge1$.
The arithmetic and reciprocal means of the divided tuple are $\frac{\mu}{p}$ and $pA$. Thus, we have
\begin{align}\label{Equation-Foum-54-Lemma}
a\ge p\quad\Longrightarrow\quad pA\ge \frac{\mu}{p} \quad\Longrightarrow\quad p^2A\ge\mu \quad \text{for}\quad 3\leq k\leq d.
\end{align}

We emphasize that the $\Delta$ introduced below should not be confused with the one in the definition of a simplicial complex.
\begin{lemma}\label{comp:joint-unit-root}
Let $d\ge k\ge3$ and $\lambda=(1,a^{d-2},b)$, where $1\le a\le b$. The quantities $\mu,p,A$ are defined above. Suppose $a<p$, and define
\[X=\frac{p-a}{p}>0,\qquad \Delta=d(\mu-p)>0.
\]
For fixed $d,k,p,\Delta$, the residual function $\mathcal R(X)$ satisfies
\begin{equation}\label{eq:unit-root-residual}
\mathcal R(X):=\frac{(k-1)(d-2)pX^2}{2}+\frac{(k-1)(p-1+\Delta)}{d-1}(1-p^{-1}-X)+(k-1)(p-1)X-\Delta(1-X)\le0.
\end{equation}
Moreover, $d(\mu-p^2A)\le(k-2)\Delta X$.
\end{lemma}

\begin{proof}
The condition $a<p$ implies $p>1$ and $0<X\le1-p^{-1}<1$. 
Since $p=\left(\frac{e_k(\lambda)}{\binom dk}\right)^{1/k}>1$, the tuple $\lambda=(1,a^{d-2},b)\neq (1,1^{d-2},1)$.
By \cref{Newton--Maclaurin-Ine} and $p>1$, we have $\mu>p$.
Thus, we have $\Delta=d(\mu-p)>0$.

We now consider the generating function
\begin{align*}
\sum_{j=0}^d e_j(\lambda) t^j&=(1+t)(1+at)^{d-2}(1+bt)
\\ & =(1+at)^d+(1+b-2a)t(1+at)^{d-1}+(1-a)(b-a)t^2(1+at)^{d-2}.
\end{align*}
By comparing the coefficient of $t^j$ and dividing by $\binom{d}{j}a^j$, we obtain 
\begin{align}
\frac{e_j(\lambda)}{\binom dj a^j}
&=1+\frac jd\left(a^{-1}+\frac{b}{a}-2\right)+\frac{j(j-1)}{d(d-1)}(a^{-1}-1)\left(\frac{b}{a}-1\right)\notag\\
&=1+j\left(\frac{\mu}{a}-1\right)+\frac{j(j-1)}{d(d-1)}(a^{-1}-1)\left(\frac{b}{a}-1\right)\label{Equation-AEj-k-1}
\end{align}
for $1\le j\le d$.
For the repeated calculations below, let $u=\frac{p}{a}-1>0$ and $q=1-\frac{1}{a}\in[0,1)$. 
Note that $\frac{b}{a}-1=d(\frac{\mu}{a}-1)+q$. 
At $j=k$, we have
$$\frac{e_k(\lambda)}{\binom dk a^k}=\left(\frac{p}{a}\right)^k=(1+u)^k=1+k\left(1-\frac{k-1}{d-1}q\right)\left(\frac{\mu}{a}-1\right)-\frac{k(k-1)}{d(d-1)}q^2.$$
The factor $1-\frac{(k-1)q}{d-1}$ is positive because it is at least $1-q=\frac{1}{a}$. 
Since $\frac{\mu}{a}-1=\frac{\mu-p}{a}+u$, we have
\begin{align*}
(1+u)^k&=1+k\left(1-\frac{k-1}{d-1}q\right)\left(\frac{\mu-p}{a}+u\right)-\frac{k(k-1)}{d(d-1)}q^2
\\ &= 1 + k\left(1-\frac{k-1}{d-1}q\right)\frac{\mu-p}{a} + ku - \frac{k(k-1)}{d-1}qu - \frac{k(k-1)}{d(d-1)}q^2
\end{align*}
Therefore, we have
\begin{align*}
k\left(1-\frac{k-1}{d-1}q\right)\frac{\mu-p}{a} = (1+u)^k - 1 - ku + \frac{k(k-1)}{d-1}qu + \frac{k(k-1)}{d(d-1)}q^2
\end{align*}
Thus, we get 
\begin{align*}
 \left(1-\frac{k-1}{d-1}q\right)\frac{\mu-p}{a}&=\frac{(1+u)^k-1-ku}{k}+\frac{k-1}{d-1}qu+\frac{k-1}{d(d-1)}q^2\\
 &=\frac1k\sum_{j=2}^k\binom kj u^j+\frac{k-1}{d-1}qu+\frac{k-1}{d(d-1)}q^2\\
 &\ge\frac{k-1}{2}u^2 +\frac{k-1}{d-1}qu+\frac{k-1}{d(d-1)}q^2.
\end{align*}
Multiplying both sides of the above equation by $a^2$, we obtain
\begin{align*}
 \left(1-\frac{k-1}{d-1}q\right)(\mu-p)a\geq \frac{k-1}{2}(au)^2 + \frac{k-1}{d-1}(aq)(au) + \frac{k-1}{d(d-1)}(aq)^2.
\end{align*}
Since $au=p-a=pX$ and $aq=a-1=p-1-pX$, we have 
$$ \left(1-\frac{k-1}{d-1}q\right)(\mu-p)a\geq\frac{k-1}{2}(pX)^2 + \frac{k-1}{d-1}(p-1-pX)(pX) + \frac{k-1}{d(d-1)}(p-1-pX)^2.$$
Since $a=p(1-X)$, $aq=a-1=p-1-pX$, and $\mu-p=\frac{\Delta}{d}$, we have
$$ \left(1-\frac{k-1}{d-1}q\right)(\mu-p)a= \left(a - \frac{k-1}{d-1}aq\right)(\mu-p)
= \left( p(1-X) - \frac{k-1}{d-1}(p-1-pX) \right) \frac{\Delta}{d}$$
We now obtain
\begin{align*}
\frac{(d-k)p(1-X)+k-1}{d-1}\frac\Delta d\ge\frac{k-1}{2}p^2X^2+\frac{k-1}{d-1}(p-1-pX)pX+\frac{k-1}{d(d-1)}(p-1-pX)^2.
\end{align*}
By multiplying both sides by $\frac{d}{p}$ and then subtracting the left-hand side from the right-hand side, we obtain
\begin{small}
\begin{align*}
&\frac{d(k-1)pX^2}{2}+\frac{d(k-1)}{d-1}(p-1-pX)X+\frac{k-1}{(d-1)p}(p-1-pX)^2-\frac{(d-k)p(1-X)+k-1}{(d-1)p}\Delta
\\=&\frac{(k-1)(d-2)pX^2}{2}+\frac{(k-1)(d-2)(p-1)}{d-1}X+\frac{(k-1)(p-1)^2}{(d-1)p}-\left(\frac{d-k}{d-1}(1-X)
+\frac{k-1}{(d-1)p}\right)\Delta
\\=&\frac{(k-1)(d-2)pX^2}{2}+\frac{(k-1)(p-1+\Delta)}{d-1}(1-p^{-1}-X)+(k-1)(p-1)X-\Delta(1-X)
\\=&\mathcal R(X)\leq 0.
\end{align*}
\end{small}
This proves \eqref{eq:unit-root-residual}.

For the second assertion, by \eqref{Equation-AEj-k-1}, we have 
\begin{align*}
\frac{e_{k-1}(\lambda)}{\binom d{k-1}a^{k-1}}-\frac{k-2}{k}\frac{e_k(\lambda)}{\binom dk a^k}=1-\frac{k-2}{k}+\bigl((k-1)-(k-2)\bigr)\left(\frac{\mu}{a}-1\right)=\frac\mu a-\frac{k-2}{k}.
\end{align*}
Since $e_k(\lambda)/\binom dk=p^k$ and $\frac{p}{a}=1+u>1$, this yields
\[\frac{e_{k-1}(\lambda)}{\binom d{k-1}a^{k-1}}=\frac{k-2}{k}(1+u)^k+\frac\mu a-\frac{k-2}{k}.
\]
The identity $\binom d{k-1}/\binom dk=k/(d-k+1)$ and 
$\frac{e_k(\lambda)}{\binom dk a^k}=\left(\frac{p}{a}\right)^k$
implies
\begin{align*}
p^2A&=p^2\frac{d-k+1}{k}\frac{e_{k-1}(\lambda)}{e_k(\lambda)}=a\left(\frac{p}{a}\right)^{2-k}\frac{e_{k-1}(\lambda)}{\binom d{k-1}a^{k-1}}\\
&=\frac{k-2}{k}a\left(\frac{p}{a}\right)^2+\mu \left(\frac{p}{a}\right)^{2-k}-\frac{k-2}{k}a\left(\frac{p}{a}\right)^{2-k}\\
&=p+(\mu-p)\left(\frac{p}{a}\right)^{2-k} +\frac{a}{k\left(\frac{p}{a}\right)^{k-2}}\left((k-2)\left(\frac{p}{a}\right)^k
-k\left(\frac{p}{a}\right)^{k-1}+k\left(\frac{p}{a}\right)-k+2\right).
\end{align*}
We expand the expression in parentheses on the right-hand side of the above equation in a series at $\frac{p}{a}-1=u$.
The constant and linear terms of the expression in parentheses vanish. 
Its coefficient of $(\frac{p}{a}-1)^j=u^j$ for $2\le j\le k$ is
$$(k-2)\binom kj-k\binom{k-1}j=(j-2)\binom kj.$$
The expression is consequently $\sum_{j=3}^k(j-2)\binom kj(\frac{p}{a}-1)^j\ge0$, so
$$p^2A = p + (\mu-p)\left(\frac{p}{a}\right)^{2-k} + \frac{a}{k\left(\frac{p}{a}\right)^{k-2}} \sum_{j=3}^k (j-2)\binom{k}{j}\left(\frac{p}{a}-1\right)^j\geq p + (\mu-p)\left(\frac{p}{a}\right)^{2-k} .$$
Therefore, we have
$$\mu-p^2A\leq \mu-p -(\mu-p)\left(\frac{p}{a}\right)^{2-k} =(\mu-p)\left(1-\left(\frac{p}{a}\right)^{2-k}\right).$$
Finally, according to $\left(\frac{p}{a}\right)^{-1}=1-X$, $(1-X)^{k-2}\ge1-(k-2)X$ for $0\le X<1$, and $\mu-p>0$, we obtain
$$\mu-p^2A\le(\mu-p)\bigl(1-(1-X)^{k-2}\bigr)\le(k-2)(\mu-p)X.$$
That is $d(\mu-p^2A)\leq (k-2)d(\mu-p)X=(k-2)\Delta X$
This completes the proof of the second assertion.
\end{proof}

We shall also need the monotonicity of the residual function $\mathcal R(X)$ when its parameters vary. 
In each derivative below, $d,k$ and the other parameters are held fixed. 
For $X\ge0$, $p>1$ and $\Delta\ge0$, direct differentiation of \eqref{eq:unit-root-residual} yields
$$\partial_X\mathcal R=(k-1)(d-2)pX+\frac{(k-1)(d-2)}{d-1}(p-1)+\frac{d-k}{d-1}\Delta>0.$$
The inequality $\partial_X\mathcal R >0$ holds because every term is nonnegative and the middle term is positive.
For $0\le X\le1-p^{-1}$, the derivatives in the other parameters are
\begin{align*}
\partial_p\mathcal R={}&\frac{(k-1)(d-2)X^2}{2}+\frac{k-1}{d-1}(1-p^{-1}-X)+\frac{(k-1)(p-1+\Delta)}{(d-1)p^2}+(k-1)X
\\ \ge{}&\frac{(k-1)(p-1+\Delta)}{(d-1)p^2}>0,  \quad (\text{since}\quad p>1, \Delta >0.)
\end{align*}
and
\begin{align*}
\partial_\Delta\mathcal R&=\frac{k-1}{d-1}(1-p^{-1}-X)-(1-X)\\
 &=-\frac1p-\frac{d-k}{d-1}(1-p^{-1}-X)\le-\frac1p<0.
\end{align*}
Thus the residual function $\mathcal R(X)$ increases with $X$ and $p$, and decreases with $\Delta$ on the specified domains.
For a real number $x$, we write $[x]_+=\max\{x,0\}$.

\begin{lemma}\label{comp:positive-loss}
Let $d\ge k\ge3$ and let $(1,a^{d-2},b)$ be an active minimizing tuple for fixed $S$ in \cref{thm:fixed-trace-envelope},  
with $\mu,p,A$ defined above. 
Suppose $p\ge\frac{5}{2}$ and $0\le\Delta=d(\mu-p)\le\frac{9}{4}$. Then
\begin{align}\label{Eqaution-lemma-Dmu}
[d(\mu-p^2A)]_+\le\frac{(k-2)\Delta^2}{12(k-1)(p-1)/5+\Delta}.
\end{align}
The inequality is strict when $\Delta>0$. If $k\ge4$, $p\ge4$ and $p>k-1$, the right side is at most $\frac{\Delta^2}{9}$.
\end{lemma}

\begin{proof}
In this proof, let $s=k-1\ge2$ and $u=p-1\ge\frac{3}{2}$.
It is clear that the denominator in \eqref{Eqaution-lemma-Dmu} is positive.
If $a\ge p$, \cref{comp:aligned-exceptions} and the discussion following it give
$p^2A\ge\mu$. Thus the left side in \eqref{Eqaution-lemma-Dmu} is zero. 
The asserted bound follows, and it is strict whenever $\Delta>0$.

Suppose $a<p$. Thus, $X=\frac{p-a}{p}$ is positive. Form the strict Newton--Maclaurin inequality (\cref{Newton--Maclaurin-Ine}), one has $\Delta=d(\mu-p)>0$.
By \cref{comp:joint-unit-root}, we have 
$$\mathcal R(X)\le0,\qquad d(\mu-p^2A)\le(s-1)\Delta X.$$
According to \eqref{Eqaution-lemma-Dmu}, we shall prove that $X$ is smaller than the explicit value
$$X_0=\frac{\Delta}{\frac{12su}{5}+\Delta}.$$
For this purpose, the parameters $t=\frac{\Delta}{u}$ and $h=\frac{pX_0}{u}$ satisfy
$$0<t\le\frac{9/4}{3/2}=\frac32,\qquad \frac pu=1+\frac1u\le\frac53,$$
and
$$h=\frac{p}{u}\cdot\frac{\Delta}{\frac{12su}{5}+\Delta} =\frac{(p/u)t}{\frac{12s}{5}+t}\le\frac{5t/3}{\frac{24}{5}+t}\le\frac{25t}{72}\le\frac{25}{48}<1.$$
In particular, $X_0=\frac{u}{p}\cdot h<\frac{u}{p}=1-p^{-1}$, and the factors in the next
arithmetic--geometric mean inequality are nonnegative:
\[\frac{(d-1)pX_0^2}{2}+\frac{u+\Delta}{d-1}\left(\frac up-X_0\right)\ge X_0\sqrt{2(u+\Delta)(u-pX_0)}.
\]
The product of the two summands is
$X_0^2(u+\Delta)(u-pX_0)/2$, which gives the displayed right side.
The function $\mathcal R(X_0)$ can be decomposed exactly as
\begin{align*}
\frac{\mathcal R(X_0)}s=\frac{(d-1)pX_0^2}{2}-\frac{pX_0^2}{2}+\frac{u+\Delta}{d-1}\left(\frac up-X_0\right)
 +uX_0-\frac\Delta s(1-X_0).
\end{align*}
It follows form the definition of $X_0$ that $\Delta(1-X_0)=\frac{12suX_0}{5}$. 
Therefore, we obtain
\begin{align*}
\frac{\mathcal R(X_0)}{sX_0u}&=\frac{1}{X_0u}\left(\frac{(d-1)pX_0^2}{2}+\frac{u+\Delta}{d-1}\left(\frac up-X_0\right)\right)
 -\frac{pX_0}{2u}+1-\frac{\Delta(1-X_0)}{sX_0 u}
\\ & \geq \frac{1}{u}\sqrt{2(u+\Delta)(u-pX_0)} -\frac h2-\frac75
=\sqrt{2(1+t)(1-h)}-\frac h2-\frac75.
\end{align*}
By $h \le \frac{5t/3}{24/5 + t}$, we have
\begin{align*}
(1+t)(1-h)-1-\frac t3=\frac{2t}{3} - h(1+t)&\ge \frac{2t}{3} - \frac{5t/3}{24/5 + t}(1+t)
=\frac{t}{3} \left( 2 - \frac{5(1+t)}{24/5 + t} \right)
\\&  =\frac{t(23/15-t)}{24/5+t}\ge0,
\end{align*}
since $0<t\le\frac{3}{2}<\frac{23}{15}$. 
Therefore, we have $\sqrt{2(1+t)(1-h)}\geq \sqrt{2+\frac{2t}{3}}$.

By $h\le\frac{25t}{72}<\frac{2t}{5}$ and
\begin{align*}
2+\frac{2t}{3}-\left(\frac75+\frac t5\right)^2=\frac1{25}+\frac{8t}{75}-\frac{t^2}{25}\ge\frac1{25}+\left(\frac8{75}-\frac3{50}\right)t
=\frac1{25}+\frac{7t}{150}>0,
\end{align*}
we obtain 
$$\sqrt{2(1+t)(1-h)}\ge\sqrt{2+\frac{2t}{3}}>\frac75+\frac t5>\frac75+\frac h2.$$
So we have $\mathcal R(X_0)>0$. The residual function $\mathcal R(X)$ is increasing in $X$,
whereas $\mathcal R(X)\le0$. Thus $X<X_0$.
By \cref{comp:joint-unit-root}, we now get
$$ [d(\mu-p^2A)]_+\le(s-1)\Delta X <(s-1)\Delta X_0 =\frac{(s-1)\Delta^2}{\frac{12su}{5}+\Delta},$$
which proves the first assertion, including its strictness.

For the last assertion, $p\ge4$ and $p>s=k-1$ imply
$$su=s(p-1)=p(s-1)+(p-s)>4(s-1).$$
Consequently, we have $\frac{12su}{5}+\Delta>\frac{48(s-1)}{5}>9(s-1)$ and
$\frac{(s-1)\Delta^2}{12su/5+\Delta}\le\frac{\Delta^2}{9}$.
This completes the proof.
\end{proof}

\section{Canonical remainders and shadow support bounds}\label{Section-Canon-Rem-SSB}

For integers $0\le R<D$, the quantity $B_R(D)$ is the support defined in \cref{fd:low-count-support}; in particular, $B_0(D)=0$.
The next lemma bounds this support.
These estimates will control the contribution of a canonical remainder.

\begin{lemma}\label{hd:support}
Let $q,R$ be positive integers. If $1\le q\le R$, then
\begin{equation}\label{hd:half-support}
 (R+1)B_R(q+R)<\binom{q+R}q.
\end{equation}
If $q\ge R+1$, then 
\begin{equation}\label{hd:half-support-2}
(R+1)B_R(q+R)<\binom{q+R}{R+1}.
\end{equation}
If $k\ge5$ and $r\ge1$ are integers, and
\[
 b=\frac{(r+1)B_r(k+r-1)}{k\binom{k+r}{k}},\qquad \theta=\frac{k-1}{k+r-1},
\]
then $\frac{b}{\theta}\le \frac{9}{35}$.
\end{lemma}

\begin{proof}
For positive integers $q,R$, let
\[
 S(q,R)=(R+1)B_R(q+R) =\sum_{j=1}^R\max_{n\ge j}\left\{q\binom nj-(R+1)\binom n{j+1}\right\},
\]
where the maxima are over integers. 
For convenience, we set
$$f_j(n)=q\binom nj-(R+1)\binom n{j+1}.$$
The finite difference in the $j$-th expression of $f_j(n)$ is 
\begin{align*}
f_j(n+1)-f_j(n)=q\binom n{j-1}-(R+1)\binom nj=\binom n{j-1}\left(q-\frac{(R+1)(n-j+1)}j\right).
\end{align*}
The outside factor is positive for $n\ge j$. 
According to $q-\frac{(R+1)(n-j+1)}j=0$, we know that the increments are positive before $n=\frac{j(q+R+1)}{R+1}-1$, and negative after it. A maximizing index is consequently
\[
 n_j=\left\lceil\frac{j(q+R+1)}{R+1}-1\right\rceil.
\]
If the unrounded quantity is an integer, the next index has the same value (i.e., $f_j(n+1)=f_j(n)$); this does not affect the maximum.

Suppose first that $q\le R$. At $j=R$, the maximizing index is
$$n_R=\left\lceil\frac{R(q+R+1)}{R+1} - 1 \right\rceil= \left\lceil R - 1 + \frac{Rq}{R+1}\right\rceil 
= \left\lceil R - 1 + \left(q - \frac{q}{R+1}\right)\right\rceil=q+R-1.$$
Therefore, we obtain 
\begin{align*}
f_R(n_R)=q\binom{q+R-1}R-(R+1)\binom{q+R-1}{R+1}=\left(q-(q-1)\right)\binom{q+R-1}R=\binom{q+R-1}{q-1}.
\end{align*}
For $q<R$, we have
\begin{align*}
 S(q,R) &=\sum_{j=1}^{R-1}\max_{n\ge j}\left\{q\binom nj-(R+1)\binom n{j+1}\right\}+\binom{q+R-1}{q-1}
\\ &\leq \sum_{j=1}^{R-1}\max_{n\ge j}\left\{q\binom nj-R\binom n{j+1}\right\}+\binom{q+R-1}{q-1}=S(q,R-1)+\binom{q+R-1}{q-1}.
\end{align*}

In order to prove \eqref{hd:half-support}, we shall begin this recurrence on the diagonal $q=R$. 

(i): In the case $q=R$, we have $n_j=2j-1$ for $1\le j\le R$. 
Let $C_j=\frac{1}{j+1}\binom{2j}{j}$ be the Catalan numbers for $j\ge1$. The identities
\[
 \binom{2j-1}j=\frac{j+1}{2}C_j,\qquad \binom{2j-1}{j+1}=\frac{j-1}{2}C_j
\]
show that
$$S(R, R)=\sum_{j=1}^R \left( R\frac{j+1}{2}C_j - (R+1)\frac{j-1}{2}C_j \right) =\frac{1}{2}\sum_{j=1}^R (2R - j + 1)C_j.$$
We have $S(1,1)=1<2=\binom21$. For $R\ge2$, we have
\[
S(R,R)-S(R-1,R-1)=\sum_{j=1}^{R-1}C_j+\frac{R+1}{2}C_R, \qquad \frac{C_R}{C_{R-1}}=\frac{2(2R-1)}{R+1}.
\]
The latter ratio shows that $C_j\le C_{R-1}$ for $1\le j<R$.
By the induction hypothesis that $S(R-1,R-1)<\binom{2R-2}{R-1}=RC_{R-1}$, it follows that
\begin{align*}
S(R,R)&<RC_{R-1}+(R-1)C_{R-1}+\frac{R+1}{2}C_R\\
 &=(2R-1)C_{R-1}+\frac{R+1}{2}C_R=(R+1)C_R=\binom{2R}R.
\end{align*}
Induction proves the diagonal bound for every $R$. 

(ii): In the case $1\leq q\leq R$. For fixed $q$, the bound $S(q, q) < \binom{2q}{q}$ at $R=q$ starts another induction. 
The recurrence for $R>q$ give at each step
$$S(q, R) \le S(q, R-1) + \binom{q+R-1}{q-1} < \binom{q+R-1}{q} + \binom{q+R-1}{q-1} = \binom{q+R}{q}.$$
This proves \eqref{hd:half-support}.

We now prove \eqref{hd:half-support-2} as follows.

(i): At $q=R+1$, the same maximizing indices $n_j=2j-1$ yield
$$S(R+1, R) = \sum_{j=1}^R (R+1)\left(\binom{2j-1}{j} - \binom{2j-1}{j+1}\right) = (R+1)\sum_{j=1}^R C_j.$$
The sum satisfies
\[
\sum_{j=1}^R C_j<\frac{2R+1}{R+1}C_R.
\]
For $R=1,2$, this follows from $1<\frac{3}{2}$ and $3<\frac{10}{3}$, respectively. 
If $R\ge3$ and the bound holds at $R-1$, we have
$$\sum_{j=1}^R C_j < \frac{2R-1}{R}C_{R-1} + C_R = \left(1 + \frac{R+1}{2R}\right)C_R < \frac{2R+1}{R+1}C_R,$$
The last inequality is a consequence of $\frac{2R+1}{R+1} - \left(1 + \frac{R+1}{2R}\right) = \frac{R^2 - 2R - 1}{2R(R+1)}>0$
for all $R\geq 3$.
Therefore, we obtain
$$ S(R+1,R)<(2R+1)C_R=\binom{2R+1}{R+1}.$$

(ii): For a step from $q$ to $q+1$, where $q\ge R$, a maximizing index at parameter $q+1$ is $n_j=\left\lceil \frac{j(q+R+2)}{R+1}-1\right\rceil$.
It is at most $q+j-1$, since
\[
 \frac{j(q+R+2)}{R+1}-1-(q+j-1)=\frac{j(q+1)-q(R+1)}{R+1}\leq \frac{R(q+1)-q(R+1)}{R+1}=\frac{R-q}{R+1}\le0.
\]
At this maximizing index, we obtain
\begin{align*}
S(q+1,R)= S(q,R)+\sum_{j=1}^R\binom{n_j}{j}\le S(q,R)+\sum_{j=1}^R\binom{q+j-1}j=S(q,R)+\binom{q+R}R-1.
\end{align*}
The last equality is the binomial summation identity obtained by successive applications of Pascal's identity.
By the induction hypothesis that $S(q,R)<\binom{q+R}{R+1}$, we get
$$S(q+1,R)<\binom{q+R}{R+1}+\binom{q+R}{R}-1=\binom{q+R+1}{R+1}-1.$$
This completes the proof of \eqref{hd:half-support-2}.

We now prove the second assertion. Note that $(r+1)B_r(k+r-1) = S(k-1, r)$.
The proof is divided into the following five cases. 

(i): If $r\ge k$, \eqref{hd:half-support} at $(q,R)=(k-1,r)$ yields
\[
(r+1)B_r(k+r-1)= S(k-1, r)<\binom{k+r-1}{k-1}=\frac{k}{k+r}\binom{k+r}{k},\qquad b<\frac{1}{k+r}.
\]
Since $(k+r)\theta=\frac{(k+r)(k-1)}{k+r-1}>k-1\ge4$, we obtain
$\frac{b}{\theta}<\frac{1}{4}<\frac{9}{35}$. It remains to consider $k>r$.

(ii): If $r\ge3$ and $k\ge r+2$ (i.e., $q = k-1 \ge r+1 = R+1$), 
the bound on the other side of the diagonal at $(q,R)=(k-1,r)$ yields
$$\frac b\theta =\frac{(r+1)B_r(k+r-1)}{k\binom{k+r}{k} \theta} <\frac{\binom{k+r-1}{r+1}}{k\binom{k+r}{k}\,\theta}
 =\frac{k+r-1}{(k+r)(r+1)}<\frac1{r+1}\le\frac14<\frac{9}{35}.$$

(iii): If instead $k=r+1\ge5$, then $r\ge4$, $k+r=2r+1$. By $q=R=r$ and \eqref{hd:half-support}, we have
$$\frac b\theta=\frac{(r+1)B_r(k+r-1)}{k\binom{k+r}{k} \theta} <\frac{\binom{2r}r}{(r+1)\binom{2r+1}{r+1}\cdot\frac{1}{2}}
 =\frac2{2r+1}\le\frac29<\frac14<\frac{9}{35}.$$

(iv): For $r=1$ and $k+r-1=k\ge5$. By the definition of $B_R(q+R)$, we have 
\[B_1(k+r-1)=\max_{n\ge1}\frac{n(k+r-1-n)}2=\frac12\left\lfloor\frac{(k+r-1)^2}{4}\right\rfloor
=\frac12\left\lfloor\frac{k^2}{4}\right\rfloor.
\]
Form substitution into $b$ and $\theta$, we get 
\[
 \frac b\theta=\frac{(r+1)B_r(k+r-1)}{k\binom{k+r}{k} \theta}=\frac{\left\lfloor \frac{k^2}{4}\right\rfloor}{k^2-1}.
\]
For odd $k$, this equals $\frac{1}{4}$. For even $k\ge6$, it is $\frac{1}{4}+\frac{1}{4(k^2-1)}\le \frac{1}{4}+\frac{1}{140}=\frac{9}{35}$.

(v): For $r=2$ and $k+r=k+2\ge7$. The two expressions whose independent maxima define $B_2(k+1)$ (i.e., $R=r=2$ and $q=k-1$) are
\begin{align*}
 \frac{k-1}{3}n-\binom n2 &=\frac{k+1/2}{3}n-\frac{n^2}{2}\quad \text{for}\quad j=1,\\
 \frac{k-1}{3}\binom n2-\binom n3 &=\frac{n(n-1)(k+1-n)}6 \quad \text{for}\quad j=2.
\end{align*}
The first has real maximum $\frac{(k+1/2)^2}{18}$, which is also an upper bound for its integer maximum. 
The second is nonpositive for $n>k+1$.
For $2\le n\le k+1$, let $v=n-\frac{1}{2}$. Then
$n(n-1)=v^2-\frac{1}{4}\le v^2$ and $k+1-n=k+1-\frac{1}{2}-v\ge0$, so the expression is at most $\frac{v^2(k+1-1/2-v)}{6}$. 
Its derivative is $\frac{v(2(k+1/2)-3v)}{6}$, and its maximum on $0\le v\le k+1/2$ is $\frac{2(k+1/2)^3}{81}$. Therefore
\[
 B_2(k+1)\le\frac{(k+1/2)^2}{18}+\frac{2(k+1/2)^3}{81}=\frac{(2(k+2)-3)^2(4(k+2)+3)}{648}.
\]
Since $\theta=\frac{k-1}{k+1}$, we have
\[
\frac b\theta=\frac{6B_2(k+1)}{(k+2)(k)(k-1)}\le\frac{(2(k+2)-3)^2(4(k+2)+3)}{108(k+2)(k)(k-1)}<\frac14.
\]
The final inequality follows by checking that
\begin{align*}
 &27(k+2)(k)(k-1)-(2(k+2)-3)^2(4(k+2)+3)\\
 =&11((k+2)-7)^3+132(k-5)^2+393(k-5)+29>0,
\end{align*}
for every $k+2\ge7$. 

These cases exhaust $r\ge1$ and prove the second assertion.
\end{proof}

\begin{lemma}\label{hd:canonical-parameters}
Let $d\ge k\ge2$ and $M\ge\binom dk$ be integers. 
By \cref{Lemma-df-canonical}, we have the colored canonical representation
$$M = C_d(n, k) + C_{d-1}(n_{k-1}, k-1) + \dots.$$
Suppose that $H=C_d(n,k)$ is the leading canonical block of $M$ and the remainder $R=M-H>0$.
Note that $C_d(n,k)=e_k(a_d(n))$, where $a_d(n) = (q+1, \dots, q+1, q, \dots, q)$.
Define
$$p=\left(\frac{M}{\binom dk}\right)^{1/k},\qquad \text{and}\qquad
 p_H=\left(\frac{H}{\binom dk}\right)^{1/k}.$$
Then the smallest part of $a_d(n)$ is $\left\lfloor \frac{n}{d} \right\rfloor=\lfloor p\rfloor$, and
\[
 \lfloor p\rfloor\le p_H<p<\lfloor p\rfloor+1,\quad 
 0<\frac{R}{H}<\frac{k}{d\lfloor p\rfloor},\quad
 0<y:=\frac{p_H R d}{H k}<\frac{p_H}{\lfloor p\rfloor},\quad
 p=p_H\left(1+\frac{R}{H}\right)^{1/k}.
\]
\end{lemma}

\begin{proof}
We prove the inequalities mentioned in the lemma separately as follows

(i): We first prove $\left\lfloor \frac{n}{d}\right\rfloor=\lfloor p\rfloor$ and $\lfloor p\rfloor\le p_H<p<\lfloor p\rfloor+1$.
Since $M\ge\binom dk$, we have $p\ge1$ and $\lfloor p\rfloor\ge1$. 
By the definition of $\lfloor p\rfloor$, we obtain
\[
\binom dk (\lfloor p\rfloor)^k\le M<\binom dk(\lfloor p\rfloor+1)^k.
\]
The balanced tuples $a_d(n)$ with $n=d\lfloor p\rfloor$ and $n=d(\lfloor p\rfloor+1)$ vertices have all their
parts equal to $\lfloor p\rfloor$ and $\lfloor p\rfloor+1$, respectively.
In other words, we have
$$a_d(d\lfloor p\rfloor)=(\lfloor p\rfloor,\lfloor p\rfloor,\ldots, \lfloor p\rfloor), \quad C_d(d\lfloor p\rfloor, k) = \binom{d}{k}\lfloor p\rfloor^k,$$
and 
$$a_d(d(\lfloor p\rfloor+1))=(\lfloor p\rfloor+1,\lfloor p\rfloor+1,\ldots, \lfloor p\rfloor+1),\quad C_d(d(\lfloor p\rfloor+1), k) = \binom{d}{k}(\lfloor p\rfloor+1)^k$$
Therefore, we have
$$C_d(d\lfloor p\rfloor, k)\leq M< C_d(d(\lfloor p\rfloor+1), k).$$
The greedy choice of the leading canonical index satisfies
\[
 C_d(n,k)\le M<C_d(n+1,k).
\]

For $n \ge d$, adding a vertex to the balanced tuple (i.e., passing from $n$ to $n+1$) increases the size of a single color class by one. The resulting increment in $C_d(n, k)$ equals the elementary symmetric function of degree $k-1$ evaluated at the remaining $d-1$ positive parts, and hence $C_d(n, k)$ is strictly increasing in $n$.
It follows that $d\lfloor p\rfloor\le n<d(\lfloor p\rfloor+1)$. 

The balanced tuple $a_d(n)$ therefore has smallest part $\left\lfloor \frac{n}{d}\right\rfloor=\lfloor p\rfloor$. 
Every part is at least $\lfloor p\rfloor$. Thus $H\ge\binom dk \lfloor p\rfloor^k$ and $p_H\ge \lfloor p\rfloor$. 
The positive remainder yields $H<M$, hence $p_H<p<\lfloor p\rfloor+1$.

(ii) We then prove that $0<R<C_{d-1}(n-\lfloor p\rfloor,k-1)$.

Adding a vertex to a smallest color class changes that part from $\lfloor p\rfloor$ to $\lfloor p\rfloor+1$. 
After deleting the selected part, the remaining $d-1$ parts are balanced and have total $n-\lfloor p\rfloor$. 
Let $B:= C_{d-1}(n-\lfloor p\rfloor, k-1)$ and $E_0:=C_{d-1}(n-\lfloor p\rfloor, k)$ be their coefficients of degrees $k-1$ and $k$, respectively. 
Form the linearity of an elementary symmetric function in any individual entry, we obtain
$$H = C_d(n, k) = \lfloor p\rfloor B + E_0\quad\text{and}\quad C_d(n+1, k) =(\lfloor p\rfloor+1)B + E_0.$$
Therefore, we have 
\[
 C_d(n+1,k)-H=C_d(n+1,k)-C_d(n,k)=B.
\]
The inequality $C_d(n,k)\le M<C_d(n+1,k)$ consequently yields $0<R=M-H<B$.

(iii): We next complete the proof of the remaining inequalities.
Let $c=(c_1,\ldots,c_{d-1})$ denote the $d-1$-tuple, each $c_i$ at least $\lfloor p\rfloor$,
and let $c_{\widehat j}$ be the tuple obtained by deleting $c_j$.
Thus
\begin{align*}
kE_0=\sum_{j=1}^{d-1}c_j e_{k-1}(c_{\widehat j})\ge \lfloor p\rfloor\sum_{j=1}^{d-1}e_{k-1}(c_{\widehat j})
=(d-k)\lfloor p\rfloor B.
\end{align*}
The first equality holds because every product of $k$ distinct parts occurs $k$ times in the first sum, once for each selected index. 
The second equality holds because every product of $k-1$ distinct parts occurs $(d-1)-(k-1)=d-k$ times in the second sum, once for each excluded index. 
The same identities hold for $k=d$, when both sides are zero.

Consequently, we have 
$$H=\lfloor p\rfloor B+E_0\ge \lfloor p\rfloor B+\frac{d-k}{k}\lfloor p\rfloor B=\frac{d\lfloor p\rfloor}{k}B.$$
Therefore, 
$$0<\frac{R}{H}<\frac{B}{H}\le\frac{k}{d\lfloor p\rfloor}.$$
The bounds on $y$ follows by multiplying both sides of the above inequality by $\frac{p_H d}{k}>0$.
Finally, $M=H(1+\frac{R}{H})$ implies
$p^k=p_H^k(1+\frac{R}{H})$, so $p=p_H(1+\frac{R}{H})^{1/k}$.

The head classification remains valid when $R=0$; in that case, $p=p_H$ and $\frac{R}{H}=y=0$. 
This observation explains the corresponding zero-remainder conventions in the subsequent estimates.
This completes the proof.
\end{proof}

\section{Profiles for colored lower shadows}\label{Section-Seven}

This section gives explicit upper bounds for the minimum lower-shadow cardinality $D_{k,d}(M)$ defined in \eqref{fd:operators}.
We call these bounds \emph{shadow profiles}; they estimate $D_{k,d}$ and are distinct from the upper-growth operator $U_{k,d}$. Throughout the section, we follow some of the notation from \cref{Section-Canon-Rem-SSB}. For $1\le k\le d$ and $M\ge1$, let 
\[p=\left(\frac{M}{\binom dk}\right)^{1/k},\qquad \theta=\frac{k-1}{d-1}\quad(d\ge2).
\]
The support $B_{d-k}(d)$ is defined in \cref{fd:low-count-support}. 
Its properties there do not depend on the profiles proved here. 
In particular, $B_0(d)=0$, $B_r(d)$ is nondecreasing in $d$ for each fixed $r$, and
\[
D_{k,d}(M)\le\frac{kM}{d-k+1}+B_{d-k}(d)\qquad\left(0\le M\le\binom dk\right).
\]
When $k=d$, the only inputs $M$ in this range are 0 and 1, and the estimate is an equality.

\subsection{An upper bound for a balanced head}\label{Sub-Section-71-Root}

Let $a=(a_1,\ldots,a_d)$ be a tuple whose entries belong to $\{m,m+1\}$, where $m$ is a positive integer. 
For $2\le k\le d$, consider the monic polynomial
\[
Q_k(X)=\frac{k!}{d!}\left(\prod_{i=1}^d(X-a_i)\right)^{(d-k)}=\prod_{i=1}^k(X-b_i).
\]
The $k$ roots $b_1,\ldots,b_k$, counted with multiplicity, belong to $[m,m+1]$ by Rolle's theorem. 
The original tuple has $d$ entries; the tuple of differentiated roots has $k$ entries.
Let $x$ denote the proportion of entries of $a$ equal to $m+1$; the mean $\mu$ and variance $V=\mathrm{Var}(a)$ of the original tuple are then given by
\[
 x=\frac{1}{d}\#\{i\in\{1,\ldots,d\}:a_i=m+1\},\qquad \mu=m+x,\qquad V=x(1-x).
\]
For the single balanced tuple $a$ considered in this subsection, we write
$$p=\left(\frac{e_k(a)}{\binom{d}{k}}\right)^{1/k},\qquad
 A=\frac{d-k+1}{k}\frac{e_{k-1}(a)}{e_k(a)}.$$
Both quantities are positive since every $a_i$ is positive; as shown immediately below, $p$ and $A$ coincide with the geometric mean and the reciprocal mean of the differentiated roots $b_1,\ldots,b_k$, respectively.

\begin{lemma}\label{Lemma-MU-P-A}
With the same notation as above, $\mu$, $p$, and $A$ are precisely the arithmetic, geometric, and reciprocal means of the differentiated roots $b_1,\ldots,b_k$, respectively.
\end{lemma}
\begin{proof}
For a real number $t$, the notation $a-t$ means $(a_1-t,\ldots,a_d-t)$, and $b-t$ means $(b_1-t,\ldots,b_k-t)$. 
Then we have 
\begin{align*}
\prod_{i=1}^k(X-(b_i-t))=\frac{k!}{d!}\left(\prod_{i=1}^d(X-(a_i-t))\right)^{(d-k)}
 =\sum_{j=0}^k(-1)^j\frac{k!(d-j)!}{d!(k-j)!}\,e_j(a-t)X^{k-j}.
\end{align*}
Consequently,
\begin{align}\label{Equation-Ej-ABT}
e_j(b-t)=\frac{\binom kj}{\binom dj}e_j(a-t)\qquad(0\le j\le k).
\end{align}
By setting $t=0$ and specializing to $j=1$, $j=k$, and $j=k-1$, we obtain 
\begin{align*}
 \frac1k\sum_{i=1}^k b_i =\frac{e_1(a)}d=\mu,\qquad 
 \left(\prod_{i=1}^k b_i\right)^{1/k} =\left(\frac{e_k(a)}{\binom dk}\right)^{1/k}=p,
\end{align*}
and
\begin{align*}
\frac1k\sum_{i=1}^k b_i^{-1}=\frac{e_{k-1}(b)}{k e_k(b)} =\frac{\binom dk}{\binom d{k-1}}\frac{e_{k-1}(a)}{e_k(a)}=A.
\end{align*}
Thus $\mu$, $p$, and $A$ are precisely the arithmetic, geometric, and reciprocal means of the differentiated roots $b_1,\ldots,b_k$, respectively.
\end{proof}

For the original tuple $a$, averaging the second, third, and fourth powers of the deviations $a_i-\mu$ yields
\begin{align}
 \frac{1}{d}\sum_{i=1}^d(a_i-\mu)^2 &=(1-x)x^2+x(1-x)^2=V,\label{Equation-DA2}\\
 \frac{1}{d}\sum_{i=1}^d(a_i-\mu)^3 &=-(1-x)x^3+x(1-x)^3=V(1-2x),\label{Equation-DA3}\\
 \frac{1}{d}\sum_{i=1}^d(a_i-\mu)^4 &=(1-x)x^4+x(1-x)^4=V(1-3V).\label{Equation-DA4}
\end{align}
For $j=2,3,4$, we set 
$$v_j = k^{-1}\sum_{i=1}^k(b_i-\mu)^j$$
for the corresponding averages of the differentiated roots.
For any tuple $y=(y_1,\ldots,y_n)$ satisfying $\sum_{i=1}^n y_i = 0$, the elementary symmetric functions of degrees two, three, and four are related to the power sums by the standard identities
\begin{align}\label{Equation-E234-Y}
 e_2(y)=-\frac12\sum_{i=1}^n y_i^2,\quad
 e_3(y)=\frac13\sum_{i=1}^n y_i^3,\quad 
 e_4(y)=\frac18\left(\sum_{i=1}^n y_i^2\right)^2-\frac14\sum_{i=1}^n y_i^4.
\end{align}
The above formulas follows from the well-known Newton identities \cite[Equation~(2.11')]{Macdonald}:
$$k e_k(y) = \sum_{i=1}^k (-1)^{i-1} e_{k-i}(y) p_i(y),$$
where $p_k(y) = \sum_{i=1}^n y_i^k$ ($k \ge 1$) denote the power sum symmetric polynomials.
These formulas also hold when the degree of an elementary function exceeds $n$, with the conventions of \cref{Section-Two-CFNSB}.

Both tuples $a-\mu$ and $b-\mu$ have mean zero.
Next, we compute the values of $v_2,v_3,v_4$.
We compute $v_2$ as follows.
\begin{align*} 
v_2 &= -\frac{2}{k} e_2(b-\mu) \qquad \text{By \eqref{Equation-E234-Y}.}
\\ &= -\frac{2}{k} \frac{\binom{k}{2}}{\binom{d}{2}} e_2(a-\mu) \qquad \text{By \eqref{Equation-Ej-ABT} with }t=\mu.
\\ &= -\frac{2}{k} \cdot \frac{k(k-1)}{d(d-1)} \cdot \left(-\frac{d}{2}V\right) \qquad \text{By \eqref{Equation-E234-Y} and \eqref{Equation-DA2}.}
\\ &= \frac{k-1}{d-1}V. 
\end{align*}
Similarly, we obtain
\begin{align*} 
v_3 &= \frac{3}{k} e_3(b-\mu) = \frac{3}{k} \frac{\binom{k}{3}}{\binom{d}{3}} e_3(a-\mu) 
= \frac{3}{k} \cdot \frac{k(k-1)(k-2)}{d(d-1)(d-2)} \cdot \left(\frac{d}{3}V(1-2x)\right) 
\\ &= \frac{(k-1)(k-2)}{(d-1)(d-2)}V(1-2x)  \qquad(d>2)
\end{align*}
and 
\begin{align*}
v_4=\frac{k}{2}v_2^2-\frac4k e_4(b-\mu)=\frac{k}{2}\left(\frac{k-1}{d-1}\right)^2V^2-\frac{(k-1)(k-2)(k-3)}{(d-1)(d-2)(d-3)}
\left(\frac d2V^2-V(1-3V)\right).
\end{align*}
It is convenient to record these identities in the following form:
\begin{equation}\label{eq:balanced-head-moments}
 v_2=\theta V,\qquad v_3=\theta\eta V(1-2x),\qquad \frac{v_4}{\theta^2}=gV+\frac{k-(d+6)g}{2}V^2,
\end{equation}
where
\begin{equation*}
\eta=\frac{k-2}{d-2}\quad(d>2),\qquad g=\frac{(k-2)(k-3)(d-1)}{(k-1)(d-2)(d-3)}\quad(k\ge4).
\end{equation*}
When $d=k=2$, we set $\eta=0$.
The tuple is then constant or has $x=\frac{1}{2}$, so $v_3=0$.
The equality of $v_3$ in \eqref{eq:balanced-head-moments} still holds. 
The identity for $v_4$ is used only when $k\ge4$, for which all its denominators are positive.
For $d>2$,
$$\theta - \eta = \frac{k-1}{d-1} - \frac{k-2}{d-2}  = \frac{d - k}{(d-1)(d-2)} \ge 0,$$
hence $0\le\eta\le\theta\le1$ in every case under consideration.

\begin{lemma}\label{lem:balanced-head}
Let $a_1,\ldots,a_d\in\{m,m+1\}$, where $m$ is a positive integer, and let $2\le k\le d$. If $p=(e_k(a)/\binom dk)^{1/k}$ and
$\theta=\frac{k-1}{d-1}$, then
\[e_{k-1}(a)<\frac{k e_k(a)}{d-k+1}\,p^{-1}\sqrt{1+\frac{\theta}{3p^2}}.
\]
\end{lemma}
\begin{proof}
Let $b_1,\ldots,b_k$ be the roots of the normalized degree-$k$ derivative introduced above, and retain the notation $\mu,V,A,v_j$,
and $\eta$. By \eqref{Equation-Ej-ABT}, $\mu$, $p$, and $A$ are their arithmetic, geometric, and reciprocal means, respectively.
Since
$$A=\frac{(d-k+1)e_{k-1}(a)}{k e_k(a)}>0,$$
the assertion is equivalent to
$$F:=p^4(A^2-p^{-2})<\frac\theta3.$$
If the original tuple is constant, then all differentiated roots have the same value, $A=p^{-1}$, and $F=0<\frac{\theta}{3}$.
We may therefore assume $0<x<1$. 
By \eqref{eq:balanced-head-moments}, $v_2=\theta V=\theta x(1-x)>0$, so the differentiated roots are not constant.

We proceed in the following steps to complete the proof.

\textbf{Step 1: We first compare the arithmetic and reciprocal means with the geometric mean.} 
Set
$$u=\mu A-1,\qquad \ell=\log\left(\frac{\mu}{p}\right),\qquad h=u-\ell.$$
According to the strict arithmetic--geometric mean inequality
$$\frac{1}{k}\sum_{i=1}^k b_i > \left(\prod_{i=1}^k b_i\right)^{1/k},$$
we have $\mu > p > 0 \implies \frac{\mu}{p} > 1$, i.e, $\ell>0$.
The Cauchy–Schwarz inequality is given by
\begin{align}\label{Eqaution-Cauchy-Schwarz}
\left(\sum_{i=1}^k x_i^2\right)\left(\sum_{i=1}^k y_i^2\right) \ge \left(\sum_{i=1}^k x_i y_i\right)^2.
\end{align}
By setting $x_i = \sqrt{b_i}$ and $y_i = \frac{1}{\sqrt{b_i}}$ for $1 \le i \le k$, we obtain
$$\left(\sum_{i=1}^k b_i\right)\left(\sum_{i=1}^k b_i^{-1}\right) > k^2.$$
That is 
$$\left(\frac{1}{k}\sum_{i=1}^k b_i\right)\left(\frac{1}{k}\sum_{i=1}^k b_i^{-1}\right) > 1 \implies \mu A > 1,\quad u>0.$$
For $z>0$, consider
\[
R(z)=\frac{z(z-1-\log z)}{(z-1)^2}=\int_0^1\frac{sz}{1+s(z-1)}\,ds,\qquad R(1)=\frac12.
\]
This is because
\begin{align*}
\int_0^1\frac{sz}{1 + s(z - 1)}ds &=\int_0^1 \frac{z}{z - 1} \cdot \frac{s(z - 1)}{1 + s(z - 1)} ds
= \frac{z}{z - 1}\int_0^1 \left(1 - \frac{1}{1 + s(z - 1)}\right) ds
\\ &= \frac{z}{z - 1}\left(1- \left( \frac{\log(1 + s(z - 1))}{z - 1} \right)_{s=0}^{s=1} \right)
=  \frac{z}{z - 1}\left(1- \frac{\log z}{z - 1} \right).
\end{align*}
At $z=1$, the integral is $\frac{1}{2}$, which gives the continuous extension. 
Its denominator $1+s(z-1)=(1-s)+sz$ is positive for $0\le s\le1$.
The derivative of the integrand with respect to $z$ is $\frac{s(1-s)}{(1+s(z-1))^2}\geq 0$, so $R(z)$ is increasing.
A direct substitution yields $R\left(\frac{1}{z}\right)=1-R(z)$. 
In particular, we have
$$R\left(\frac{1}{2}\right)=2\log2-1 > 2 \times \frac{9}{13}-1= \frac{5}{13} \qquad R(2)=2(1-\log2)<\frac8{13},$$
where the logarithm bound $\log2>\frac{9}{13}$ was established in \cref{SubSection43-log-2}.

The bounds $m\le b_i\le m+1$ and $m\le\mu\le m+1$ imply
$$\frac{1}{2} \le \frac{m}{m+1} \le z_i:=\frac{b_i}{\mu} \le \frac{m+1}{m} \le 2.$$
These normalized roots $z_i$ have mean one, so $k^{-1}\sum_{i=1}^k(z_i-1)=0$. 
By \cref{Lemma-MU-P-A}, we obtain
\begin{small}
\begin{align*}
u &= \mu A - 1= \frac{\mu}{k}\sum_{i=1}^k b_i^{-1}-1 = \frac{1}{k}\sum_{i=1}^k (z_i^{-1} - 1)
=\frac{1}{k}\sum_{i=1}^k (z_i^{-1} - 1)+\frac{1}{k}\sum_{i=1}^k(z_i-1)= \frac1k\sum_{i=1}^k\frac{(z_i-1)^2}{z_i},
\\ \ell&=\log\left(\frac{\mu}{p}\right)=-\log\left(\prod_{i=1}^k \frac{b_i}{\mu}\right)^{1/k}=-\frac1k\sum_{i=1}^k\log z_i
=\frac1k\sum_{i=1}^k(z_i-1-\log z_i)=\frac1k\sum_{i=1}^k\frac{(z_i-1)^2}{z_i}R(z_i).
\end{align*}
\end{small}
Set $w_i := \frac{1}{k}\frac{(z_i - 1)^2}{z_i} \ge 0$.
Since the differentiated roots $b_i$ are not constant, there exists at least one $z_i\neq 1$.
Therefore, we have $u = \sum_{i=1}^k w_i > 0$.
Consequently,
\begin{align}\label{Equation-CU}
\frac{5}{13} < R\left(\frac{1}{2}\right) \le\frac{\ell}{u} = \frac{\sum_{i=1}^k w_i R(z_i)}{\sum_{i=1}^k w_i}\le R(2) < \frac{8}{13}.
\end{align}
The interval $m\le b_i\le m+1$ also yields
\[
 b_i+\frac{m(m+1)}{b_i}\le2m+1,
\]
because $(b_i-m)(b_i-m-1)\le0$ and $b_i>0$. 
We have
$$\mu + m(m+1)A =\frac{1}{k}\sum_{i=1}^k \left(b_i+\frac{m(m+1)}{b_i} \right)\le2m+1$$
By $\mu =m+x$, we obtain
$$(m + x) + m(m+1)A \le 2m + 1 \implies  A\le\frac{m+1-x}{m(m+1)}$$
and 
\begin{align}\label{Equation-CU-2}
u = \mu A - 1 \le \frac{(m+x)(m+1-x)}{m(m+1)} - 1 = \frac{x(1-x)}{m(m+1)}=\frac{V}{m(m+1)}\le\frac18.
\end{align}
The last inequality follows from $V = x(1-x) \le \frac{1}{2}\left(x + (1-x)\right)^2 = \frac{1}{4}$ and $m \ge 1$.

\textbf{Step 2: We derive an upper bound on $F$.}
For the next calculation, set $c=\frac{\ell}{u}$. 
Form the arithmetic--geometric mean inequality for $b_i^{-1}$, we have $\frac{1}{k}\sum_{i=1}^k b_i^{-1}=A\ge p^{-1}=(\prod_{i=1}^k b_i^{-1})^{\frac{1}{k}}$. Thus $F=p^4(A^2-p^{-2})\ge0$. 
Since 
$$\frac{p}{\mu}=e^{-\ell}\qquad \text{and} \qquad \mu A=1+u,$$
we have 
$$\frac F{\mu^2}=e^{-4\ell}((1+u)^2-e^{2\ell}).$$
The expression in braces is nonnegative since $F\ge 0$. 
Moreover, since $\ell>0$, the exponential series yields
$$(1+u)^2 - e^{2\ell} \le (1 + 2u + u^2) - (1 + 2\ell + 2\ell^2) = 2(u - \ell) + u^2 - 2\ell^2
\qquad e^{4\ell}\ge1+4\ell+8\ell^2>0.$$
Therefore, we have 
$$\frac F{\mu^2}\le\frac{2h+u^2-2\ell^2}{1+4\ell+8\ell^2}.$$
We now claim that $F<2\mu^2h-\frac{10}{9}\mu^2u^2$.
It suffices to prove that 
$$\frac{2h + u^2 - 2\ell^2}{1 + 4\ell + 8\ell^2} < 2h - \frac{10}{9}u^2.$$
This is equivalent to 
$$\left(2h - \frac{10}{9}u^2\right)(1 + 4\ell + 8\ell^2) - (2h + u^2 - 2\ell^2) > 0.$$
We know that $\ell=cu$ and $h = u - \ell = u(1-c)$.
By substituting into the above equation, it suffices to prove
$$P(c, u) = \left(8c - 6c^2 - \frac{19}{9}\right) - 4c\left((2c-1)^2 + \frac{1}{9}\right)u - \frac{80}{9}c^2u^2>0.$$
By \eqref{Equation-CU} and \eqref{Equation-CU-2}, we know that $c \in [\frac{5}{13}, \frac{8}{13}]$ and $u \in [0, \frac{1}{8}]$.
For fixed $c$, this polynomial decreases as $u$ increases on $[0,\frac{1}{8}]$. 
At $u=\frac{1}{8}$, we have
$$\frac{\partial P}{\partial c}\left(c, \frac{1}{8}\right) = \frac{(c+2)(67 - 108c)}{18}>0$$
because $c\le \frac{8}{13} < \frac{67}{108}$. 
Its minimum on the indicated rectangle is thus at $u=\frac{1}{8}$, $c=\frac{5}{13}$, where its value is
$P(\frac{5}{13}, \frac{1}{8})=\frac{2063}{79092}>0$. We have proved
\begin{align}\label{Equation-FV2MUH}
F<2\mu^2h-\frac{10}{9}\mu^2u^2.
\end{align}

\textbf{Step 3: We next bound $h$ in terms of $v_2$, $v_3$, and $v_4$.} For $t\ge-\frac{1}{2}$, define
$$\phi(t)=(1+t)^{-1}-1+\log(1+t).$$ 
Then
\[
\phi(t)\le\frac{t^2}{2}-\frac{2t^3}{3}+\frac{4t^4}{5(1+t)}.
\]
Indeed, the difference between the right side and $\phi(t)$ vanishes at zero and has derivative $\frac{t^3(2t+1)}{5(1+t)^2}$. 
This derivative is non-positive on $[-\frac{1}{2},0]$ and nonnegative on $[0,\infty)$.

For $t_i=\frac{b_i-\mu}{\mu}$, by $b_i \ge m$ and  $\mu = m+x$, we have $t_i \ge \frac{m - (m+x)}{m+x} = \frac{-x}{m+x}$.
Since $m\ge1$ and $x<1$, we have $t_i>-\frac{1}{2}$.
Moreover 
$$h=\mu A-1-\log\left(\frac{\mu}{p}\right)=\frac{1}{k}\sum_{i=1}^k\left(\frac{\mu}{b_i}-1+\log \frac{b_i}{\mu} \right)=\frac{1}{k}\sum_{i=1}^k\phi(t_i).$$
We obtain
$$h \le \frac{1}{k}\sum_{i=1}^k \left( \frac{1}{2}\left(\frac{b_i-\mu}{\mu}\right)^2 - \frac{2}{3}\left(\frac{b_i-\mu}{\mu}\right)^3 + \frac{4(b_i-\mu)^4}{5\mu^4(b_i/\mu)} \right).$$
According to $v_j = k^{-1}\sum_{i=1}^k(b_i-\mu)^j$, we get 
\begin{align}
 2\mu^2h &\le v_2-\frac{4v_3}{3\mu}+\frac8{5\mu k}\sum_{i=1}^k\frac{(b_i-\mu)^4}{b_i}\notag\\
 &\le v_2-\frac{4v_3}{3\mu}+\frac8{5\mu}v_4,\label{Equation-VVV234}
\end{align}
where the last inequality uses $b_i\ge m\ge1$.
Recall that $b_i \in [m, m+1]$ and $\mu = m+x$.
If $y=b_i-\mu$, then $-x\le y\le1-x$. 
Thus
\[ 0\le y^2(y+x)(1-x-y) =Vy^2+(1-2x)y^3-y^4=V(b_i-\mu)^2+(1-2x)(b_i-\mu)^3-(b_i-\mu)^4.
\]
By 
$$\frac{1}{k}\sum_{i=1}^k  (b_i-\mu)^4 \le \frac{1}{k}\sum_{i=1}^k \left(V(b_i-\mu)^2+(1-2x)(b_i-\mu)^3 \right),$$
we have $v_4\le Vv_2+(1-2x)v_3$.

\textbf{Step 4: We prove $F<\frac{\theta}{3}$ as follows.}
Set $\alpha=2x-1$. 
By \eqref{eq:balanced-head-moments}, we have $v_2=\theta V$ and $v_3=-\theta\eta V\alpha$.
Then we get $v_4\le\theta(V^2+\eta V\alpha^2)$. 
Consequently, by \eqref{Equation-VVV234}, 
$$2\mu^2 h \le \theta V - \frac{4(-\theta\eta V\alpha)}{3\mu} + \frac{8\theta(V^2 + \eta V\alpha^2)}{5\mu}.$$
By \eqref{Equation-FV2MUH}, we get
\begin{align}
 \frac F\theta< \frac{2\mu^2h-\frac{10}{9}\mu^2u^2}{\theta}
 &<V+\frac{4\eta V\alpha}{3\mu}+\frac8{5\mu}(V^2+\eta V\alpha^2)-\frac{10\mu^2u^2}{9\theta}\notag\\
 &=V+\frac{V}{\mu}\left(\frac{8V}{5}+\eta\left(\frac{4\alpha}{3}+\frac{8\alpha^2}{5}\right)\right)-\frac{10\mu^2u^2}{9\theta}.
 \label{Equation-FTheta-Bound}
\end{align}
Here $V= x(1-x) \le \frac{1}{2}\left(x + (1-x)\right)^2 = \frac{1}{4}$ and
\[
 0<\frac{V}{\mu}\le\frac{V}{1+x}\le\frac15,
\]
since $\mu=m+x\ge1+x$ and
$1+x-5x(1-x)=5x^2-4x+1>0$.

We prove $F<\frac{\theta}{3}$ by considering the following two cases.

(i): Suppose first that $x\le\frac{1}{2}$.
Dropping the nonpositive term $\frac{-10\mu^2u^2}{9\theta}$ leaves a bound 
\begin{align*}
\frac F\theta<V+\frac{V}{\mu}\left(\frac{8V}{5}+\eta\left(\frac{4\alpha}{3}+\frac{8\alpha^2}{5}\right)\right).
\end{align*}
The right-hand side is linear in $\eta\in[0,1]$, so it suffices to bound its two endpoint values.
At $\eta=0$, it is at most
\[
V+\frac{V}{\mu}\left(\frac{8V}{5}+\eta\left(\frac{4\alpha}{3}+\frac{8\alpha^2}{5}\right)\right)
=\frac14+\frac15\frac{8}{5}\frac14=\frac{33}{100}<\frac13.
\]
At $\eta=1$, the coefficient of $\frac{V}{\mu}$ equals
\[
\frac{8V}{5}+\frac{4\alpha}{3}+\frac{8\alpha^2}{5}=\frac{8x(1-x)}{5}+\frac{4\alpha}{3}+\frac{8\alpha^2}{5} =\frac25+\frac{4\alpha}{3}+\frac{6\alpha^2}{5}.
\]
We have $-1\le \alpha\le0$ since $x\le\frac{1}{2}$. 
Thus we get
$$\frac25+\frac{4\alpha}{3}+\frac{6\alpha^2}{5}\leq \max\left\{\frac25+\frac{4\cdot 0}{3}+\frac{6\cdot 0^2}{5},\  \frac25+\frac{4(-1)}{3}+\frac{6(-1)^2}{5} \right\}=\frac{2}{5}.$$
Since $V\le\frac{1}{4}$ and $\frac{V}{\mu}\le \frac{1}{5}$, 
we obtain
$$V+\frac{V}{\mu}\left(\frac{8V}{5}+\eta\left(\frac{4\alpha}{3}+\frac{8\alpha^2}{5}\right)\right)
=\frac{1}{4} + \frac{1}{5} \times \frac{2}{5} =\frac{33}{100}<\frac13.$$
Thus $\frac{F}{\theta}<\frac{1}{3}$ when $x\le \frac{1}{2}$.

(ii): It remains to consider $x\ge \frac{1}{2}$. 
From the Cauchy–Schwarz inequality \eqref{Eqaution-Cauchy-Schwarz}, we have 
\begin{align*}
v_2^2=\left( \frac{1}{k}\sum_{i=1}^k \left( \frac{b_i-\mu}{\sqrt{b_i}} \cdot \sqrt{b_i}(b_i-\mu) \right)\right)^2
&\le\left(\frac1k\sum_{i=1}^k\frac{(b_i-\mu)^2}{b_i}\right)\left(\frac1k\sum_{i=1}^k b_i(b_i-\mu)^2\right)\\
&=\mu u(\mu v_2+v_3)=\mu u v_2(\mu-\eta \alpha).
\end{align*}
The two factors in this application are
\begin{align*}
\frac1k\sum_{i=1}^k\frac{(b_i-\mu)^2}{b_i}&=\mu-2\mu+\mu^2A=\mu u,\\
\frac1k\sum_{i=1}^k b_i(b_i-\mu)^2&=\frac1k\sum_{i=1}^k (b_i-\mu+\mu)(b_i-\mu)^2=\mu v_2+v_3=v_2(\mu-\eta\alpha) \quad \text{by \eqref{eq:balanced-head-moments}}.
\end{align*}
Since $0\le \alpha\le1$ and $0\le\eta\le1$,
\[\mu-\eta \alpha\ge m+x-\alpha=m+1-x\ge1,\qquad \mu-\eta \alpha\le\mu.
\]
Therefore, we have 
$$v_2^2 \le \mu u \cdot v_2(\mu-\eta\alpha) \implies \mu u \ge \frac{v_2}{\mu-\eta\alpha}.$$
By $v_2=\theta V$ and $\theta\ge\eta$, we get 
\[\frac{\mu^2u^2}{\theta}\ge\frac{\theta V^2}{(\mu-\eta \alpha)^2}\ge\frac{\eta V^2}{\mu^2}=\eta \left(\frac{V}{\mu}\right)^2.
\]
Together with \eqref{Equation-FTheta-Bound}, this yields
$$\frac{F}{\theta}<V+\frac{V}{\mu}\left(\frac{8V}{5}+\eta\left(\frac{4\alpha}{3}+\frac{8\alpha^2}{5}\right)\right)
-\frac{10}{9}\eta \left(\frac{V}{\mu}\right)^2.$$             
The bound is a linear function of $\eta$.
Its value at $\eta=0$ was already bounded by $\frac{33}{100}<\frac{1}{3}$.
At $\eta=1$ it becomes
\[
V+\left(\frac25+\frac{4\alpha}{3}+\frac{6\alpha^2}{5}\right)\frac{V}{\mu}-\frac{10}{9}\left(\frac{V}{\mu}\right)^2.
\]
Since $x=\frac{1+\alpha}{2}$, $V=\frac{1-\alpha^2}{4}$, and $\mu = m+x \ge 1+x = \frac{3+\alpha}{2}$, we get 
\[
 \frac{V}{\mu}\le\frac{1-\alpha^2}{2(3+\alpha)}\le\frac{9-7\alpha}{50},\qquad
 \frac{9-7\alpha}{50}-\frac{1-\alpha^2}{2(3+\alpha)}=\frac{(3\alpha-1)^2}{25(3+\alpha)}\ge0.
\]
The last quadratic expression is increasing as a function of $\frac{V}{\mu}$ on this interval. 
Its derivative decreases with $\frac{V}{\mu}$, and at the right endpoint $\frac{V}{\mu}=\frac{9-7\alpha}{50}$ the derivative equals
$\frac{2\alpha(27\alpha+37)}{45}\ge0$. 
It is therefore enough to substitute this right endpoint. 
Therefore, we have
$$\frac{F}{\theta}< \frac{1-\alpha^2}{4}+\left(\frac25+\frac{4\alpha}{3}+\frac{6\alpha^2}{5}\right)\frac{9-7\alpha}{50}
-\frac{10}{9}\left(\frac{9-7\alpha}{50}\right)^2.$$
In order to obtain $\frac{F}{\theta}<\frac{1}{3}$, we need to prove 
\begin{align*}
&\frac13-\left(\frac{1-\alpha^2}{4}+\left(\frac25+\frac{4\alpha}{3}+\frac{6\alpha^2}{5}\right)\frac{9-7\alpha}{50}
-\frac{10}{9}\left(\frac{9-7\alpha}{50}\right)^2\right)
\\&\qquad=\frac{756\alpha^3+1091\alpha^2-1080\alpha+213}{4500}>0 \qquad \text{for}\quad 0\le \alpha\le1.
\end{align*}
To prove that the numerator is positive, set $z=\alpha-\frac{1}{3}$, so $z\ge-\frac{1}{3}$. 
We have
\begin{align*}
756\alpha^3+1091\alpha^2-1080\alpha+213
&=756z^3+1847z^2-\frac{302}{3}z+\frac{20}{9}\ge1595z^2-\frac{302}{3}z+\frac{20}{9}\\
&=1595\left(z-\frac{151}{4785}\right)^2+\frac{1011}{1595}>0.
\end{align*}
The inequality uses $z^3\ge-\frac{z^2}{3}$. 
This proves $F<\frac{\theta}{3}$ in the case $x\ge \frac{1}{2}$.

This completes the proof.
\end{proof}

\subsection{The binary profile}

\begin{lemma}\label{comp:binary-entropy-profile}
Let $d,k,M$ be integers with $2\le k\le d$ and $\binom dk\le M\le2^k\binom dk$, and set $p=(M/\binom dk)^{1/k}$. 
Define
$$\psi(p)=1-\frac{\log p}{2\log2},\qquad c=\frac{\log(4/3)}{2\log2}<\frac5{24}.$$
Then
\begin{align}\label{Equation-Leema-73-DKDM}
D_{k,d}(M)\le\frac{kM}{d-k+1}\left(\psi(p)+\frac cd\right)+B_{d-k}(d-1).
\end{align}
When $k=d$, the support is zero. Moreover $\psi(p)\le p^{-1}\sqrt{1+1/(3p^2)}$ for $1\le p\le2$.
\end{lemma}
\begin{proof}
It is easy to verify that $c<\frac{5}{24}$. Set $C=\binom dk$ and the corank $r=d-k$.
We divide the proof into the following steps.

\textbf{Step 1: We first estimate one balanced block.} 
Let $a_d(N)=(a_1,a_2,\ldots,a_d)$ and $C_d(N,k)=e_k(a_d(N))$, with all
head parts $a_i\in \{1,2\}$, and write $C_d(N,k-1)$ for its lower-shadow count. 
In \cref{Sub-Section-71-Root}, the roots $b_1, \dots, b_k$ of the normalized degree-$k$ derivative belong to $[1,2]$.
Moreover, we have product 
$$\prod_{i=1}^k b_i=p^k=\frac{C_d(N,k)}{\binom{d}{k}}=\frac{C_d(N,k)}{C}$$ 
and reciprocal mean 
$$\frac1k\sum_{i=1}^k b_i^{-1}=\frac{(r+1)C_d(N,k-1)}{k C_d(N,k)}$$
by \eqref{Equation-Ej-ABT}.
For $0\le z\le\log2$, $e^{-z}$ is a strictly convex function since $(e^{-z})''>0$.
Its chord function is 
$$y - 1 = \frac{e^{-\log 2} - e^0}{\log 2 - 0}(z - 0) \implies y = 1 - \frac{z}{2\log 2}.$$
Thus we have 
$$e^{-z}\le1-\frac{z}{2\log2}.$$
We apply this inequality at $z=\log b_i \in[0, \log 2]$ and average. This yields
\begin{align}
\frac{r+1}{k}\frac{C_d(N,k-1)}{C_d(N,k)}&=\frac1k\sum_{i=1}^k b_i^{-1}=\frac1k\sum_{i=1}^k e^{-\log b_i}
\le \frac{1}{k}\sum_{i=1}^k \left(1 - \frac{\log b_i}{2\log 2}\right)\notag\\
 &= 1-\frac1{2k\log2}\sum_{i=1}^k\log b_i=1-\frac{\log(C_d(N,k)/C)}{2k\log2}.\label{Equation-CDNK-1NK}
\end{align}
This block estimate also holds at rank one, i.e., $k=1$. 
In palette $s$, the normalized linear derivative has the single root $\frac{C_d(N,1)}{C}=\frac{C_d(N,1)}{s}$, while
$C_d(N,k-1)=C_s(N,0)=1$. Thus the same calculation yields its reciprocal $\frac{r+1}{k}\frac{C_d(N,k-1)}{C_d(N,k)}=\frac{s}{C_d(N,1)}$.

\textbf{Step 2: We now prove that every balanced block extracted in its colored canonical expansion has all its parts in $\{1, 2\}$ when $M\leq2^k\binom{d}{k}$.}
By \cref{Lemma-df-canonical}, starting from $M$, extract successive leading blocks in the canonical expansion. 
At level $i$ ($i=0,1,\ldots,j$), denote the extract leading block as $M_i=C_{d-i}(N_i,k-i)$.
The palette is $d-i$, the rank is $k-i$, and the simplex count is $C_i = \binom{d-i}{k-i}$. 
Note that the condition $C_i=C_{d-i}(d-i, k-i) = \binom{d-i}{k-i}$ is assumed.

If the current remainder lies in $[1,C_i-1]$, retain it as one final term and stop; 
if it is zero, stop without retaining a term. 
Otherwise, extract its leading block and proceed to the next level. 
A rank-one ($k-i=1$) input is itself a single block, so this procedure stops by level $k-1$.
Let $M_0,\ldots,M_j$ be the extracted blocks, together with the final positive remainder when one is retained. Thus
\[
 M_i>0\quad(0\le i\le j),\qquad \sum_{i=0}^j M_i=M,\qquad 0\le j\le k-1.
\]

When $M<2^kC=2^k\binom{d}{k}$, the initial index satisfies $N_0\le2d-1$, because the block with all $d$ parts equal to $2$ is $C_d(2d,k)=2^kC$.
Every extracted block has size at least $C_i$, so its index satisfies $N_i\ge d-i$ and all its parts are positive. 
For consecutive extracted blocks, induction and the canonical gap condition \eqref{fd:canonical-gaps} give
\[
 N_{i+1}<N_i-\left\lfloor\frac{N_i}{d-i}\right\rfloor\le2(d-i)-2,\quad (\text{Induction step:} 1 \le \frac{N_i}{d-i} < 2)
\]
so its integral index satisfies $N_{i+1}\le2(d-i-1)-1$.
Therefore, for any $i$, we have
$$d-i \le N_i \le 2(d-i) - 1.$$
This proves that every extracted block has parts in $\{1,2\}$. 
The block estimate therefore applies in palette $d-i$ and rank $k-i$, whose difference is always $r=d-k$.
At the endpoint $M=2^kC$, the canonical expansion consists of the single block with all parts equal to $2$. 

\textbf{Step 3: We consider the remainder.}
If the final term is a remainder $M_j<C_j$, then $j\ge1$, since the initial input $M\geq C=\binom{d}{k}$. 
Such a positive remainder requires $r=d-k\ge1$: when $r=0$, every $C_i=\binom{d-i}{d-i}=1$. 
The affine estimate of \cref{fd:low-count-support}, in palette $d-j$ and rank $k-j$, yields
\[ D_{k-j,d-j}(M_j)\le\frac{k-j}{r+1}M_j+B_r(d-j).
\]
Since $M_j<C_j$, the logarithm $\log\left(\frac{M_j}{C_j}\right)$ is negative.
So we have 
\begin{align}\label{Equation-Dk-j-BRd-1}
D_{k-j,d-j}(M_j)\le\frac{k-j}{r+1}M_j+B_r(d-j)\leq \frac{M_j}{r+1}\left(k-j-\frac{\log(M_j/C_j)}{2\log2}\right)+B_r(d-1).
\end{align}
The support comparison follows from $d-j\le d-1$ and the monotonicity of $B_r$. 
If the expansion ends without a remainder, its support contribution is 0, which is also at most $B_r(d-1)$.

\textbf{Step 4: We now prove \eqref{Equation-Leema-73-DKDM}.}
According to the canonical formula \eqref{fd:operators}, the total lower-shadow count is the sum of the contributions from the extracted blocks and the final remainder, if any.
In particular, only this final remainder contributes a support term.
Denote the positive weights $w_i$ as $w_i=\frac{M_i}{M}$. The sum $\sum_{i} w_i=1$.
Applying inequality \eqref{Equation-CDNK-1NK} with $k:=k-i$, $C=C_i$, and $C_d(N,k):=C_{d-i}(N_i, k-i)=M_i$, we obtain:
\begin{align*}
C_{d-i}(N_i, k-i-1)\leq \frac{M_i\cdot (k-i)}{r+1}\left(1-\frac{\log(M_i/C_i)}{2(k-i)\log2}\right)
=\frac{M_i}{r+1}\left(k-i-\frac{\log(M_i/C_i)}{2\log2}\right).
\end{align*}
Combining the above equation with \eqref{Equation-Dk-j-BRd-1}, we obtain
$$D_{k,d}(M) \le \sum_{i=0}^{j} \left( \frac{M_i}{r+1} \left( k-i - \frac{\log(M_i/C_i)}{2\log 2} \right) \right) + B_r(d-1).$$
Thus, we have 
\[
\frac{D_{k,d}(M)-B_r(d-1)}M\le\frac1{r+1}\sum_{i=0}^j w_i\left(k-i-\frac{\log(M_i/C_i)}{2\log2}\right).
\]
Since $k\log p=\log(M/C)$, we have
$$\frac{k\psi(p)}{r+1} = \frac{k}{r+1}\left(1 - \frac{\log p}{2\log 2}\right) = \frac{k}{r+1} - \frac{\log(M/C)}{2(r+1)\log 2}.$$
Therefore, we get 
\begin{align*}
\frac{D_{k,d}(M)-B_r(d-1)}M- \frac{k\psi(p)}{r+1}&\le\frac1{r+1}\sum_{i=0}^j w_i\left(-i-\frac{\log(M_i/C_i)}{2\log2}+ \frac{\log(M/C)}{2\log 2}\right)
\\ & = \frac1{2(r+1)\log2}\sum_{i=0}^j w_i\left(-2i\log2-\log\left(\frac{M_i}{C_i}\right)+\log\left(\frac{M}{C}\right)\right)
\\ &=\frac1{2(r+1)\log2}\sum_{i=0}^j w_i\log\frac{4^{-i}C_i}{Cw_i}
\\ &\le\frac1{2(r+1)\log2}\log\left(\sum_{i=0}^j4^{-i}\frac{C_i}C\right).
\end{align*}
The last inequality follows from concavity of the logarithm:
$$\sum_{i=0}^j w_i \log(x_i) \le \log\left( \sum_{i=0}^j w_i x_i \right).$$
The weighted arithmetic mean of its positive arguments is $\sum_{i=0}^j\frac{4^{-i}C_i}{C}$, because $\sum_{i=0}^j w_i=1$.

Set $\rho=\frac{k}{d}\in(0,1]$. For $0\le i<j$, we have 
\[
\frac{C_{i+1}}{C_i}=\frac{k-i}{d-i}\le\frac kd=\rho,
\]
because $k\le d$ and $d-i>0$. Since $C_0=C$, induction yields $\frac{C_i}{C}\le\rho^i$. Consequently,
\[\sum_{i=0}^j4^{-i}\frac{C_i}C\le\sum_{i=0}^j\left(\frac{\rho}{4}\right)^i=\frac{1-(\rho/4)^{j+1}}{1-\rho/4}\le\frac1{1-\rho/4}.
\]
The denominator is at least $\frac{3}{4}$. The convex function $-\log\left(1-\frac{\rho}{4}\right)$ lies below the chord joining its values at 0 and $1$, so
$$-\log\left(1-\frac{\rho}{4}\right)\le\rho\log\left(\frac{4}{3}\right).$$
We get
\begin{align*}
\frac1{2(r+1)\log2}\log\left(\sum_{i=0}^j4^{-i}\frac{C_i}C\right) & \leq
\frac{1}{2(r+1)\log 2} \left( \rho \log\left(\frac{4}{3}\right) \right) = \frac{\rho \log(4/3)}{2(r+1)\log 2}
\\ & = \left(\frac{k}{r+1}\right) \cdot \left(\frac{1}{d}\right) \cdot \frac{\log(4/3)}{2\log 2} =\frac{k}{r+1}\frac cd.
\end{align*}
Therefore, we obtain
$$\frac{D_{k,d}(M)-B_r(d-1)}M- \frac{k\psi(p)}{r+1} \le \frac{k}{r+1}\frac cd$$
This proves the stated profile, i.e, \eqref{Equation-Leema-73-DKDM}. 
When $k=d$, its support is $B_0(d-1)=0$.

\textbf{Step 5: Finally, we prove the remaining assertion.}
For the pointwise comparison, first let $p=2^\nu$, where $\nu\in[0,1]$ is rational. 
Choose an integer $n\ge2$ such that $n\nu$ is integral, and take a tuple of length $n$ with $n\nu$ entries equal to 2 and the remaining entries equal to 1.
Its geometric mean is 
$$\left( 2^{n\nu} \cdot 1^{n(1-\nu)} \right)^{1/n} = (2^{n\nu})^{1/n} = 2^\nu = p,$$
and its reciprocal mean is
$$\frac{1}{n} \left( n\nu \cdot \frac{1}{2} + n(1-\nu) \cdot 1 \right) = \frac{\nu}{2} + 1 - \nu = 1 - \frac{\nu}{2}
=1 - \frac{\log p}{2\log 2} = \psi(p).$$
In \cref{lem:balanced-head}, by the choice $d=k=n$, we have $\theta=1$.
For this tuple, we have
$$\psi(p)=\frac{e_{n-1}}{n e_n}<p^{-1}\sqrt{1+1/(3p^2)}$$
for these values of $p$.
Rational numbers are dense in $[0,1]$, and both functions in the comparison are continuous on $[1,2]$. 
Taking limits proves the stated weak inequality at every point of that closed interval, including its endpoints.
This completes the proof.
\end{proof}

\subsection{The initial ranks}

In this subsection, we seek an upper bound for $D_{k,s}(R)$ when $k=2,3,4$.

\begin{lemma}\label{comp:rank-two-half-unit}
Let $s\ge2$ and $R\ge1$ be integers, and set $q=(R/\binom s2)^{1/2}$. Then
$$D_{2,s}(R)-1\le sq+\frac{[s-8]_+}{8(s-1)q},$$
where $[s-8]_+=\max\{s-8,0\}$.
In particular, $D_{2,s}(R)-1\le sq$ when $s\le8$. For every $s\ge2$ and $R\ge1$, one also has 
$$D_{2,s}(R)-1\le sq+\frac{1}{2}.$$
\end{lemma}
\begin{proof}
Let $N$ be the leading canonical index for $R$, with balanced parts $a_1,\ldots,a_s$. 
According to \eqref{fd:canonical}, we have $R = C_s(N, 2) + C_{s-1}(n_1, 1) + \dots$.
Then $N\ge2$, $\sum_{i=1}^s a_i=N$, and the parts differ by at most one by \eqref{Equation--ASN--Q1Q}. 
Write $N=sm+v$, where $0\le v<s$.
There are $v$ parts equal to $m+1$ and $s-v$ equal to $m$; 
their variance is therefore $\frac{v}{s}\left(1-\frac{v}{s}\right)\le \frac{1}{4}$ (by $x(1-x)\leq \frac{1}{4}$). 
Since 
$$\sum_{i=1}^s\left(a_i - \frac{N}{s}\right)^2 = \sum_{i=1}^s \left( a_i^2 - 2a_i\frac{N}{s} + \frac{N^2}{s^2} \right)= \sum_{i=1}^s a_i^2 - \frac{2N}{s} \cdot N + \frac{N^2}{s},$$
we have 
\begin{align*}
\sum_{i=1}^s a_i^2&=\frac{N^2}s+\sum_{i=1}^s\left(a_i-\frac{N}{s}\right)^2
= \frac{N^2}s+v \cdot \left(1 - \frac{v}{s}\right)^2 + (s-v) \cdot \left(-\frac{v}{s}\right)^2
\\& =\frac{N^2}s+ s \cdot \left(\frac{v}{s} \left(1 - \frac{v}{s}\right) \right)
\le\frac{N^2}s+\frac s4.
\end{align*}
The second equality above follows from $\frac{N}{s} = m + \frac{v}{s}$, $(m+1) - (m + \frac{v}{s}) = 1 - \frac{v}{s}$, and $m - (m +\frac{v}{s}) = -\frac{v}{s}$.
By $a_i\le \left\lceil \frac{N}{s}\right\rceil\le \frac{N+s-1}{s}$, we obtain
$$\sum_{i=1}^s a_i^2\le\frac{N+s-1}s\sum_{i=1}^s a_i=\frac{N(N+s-1)}s.$$
Since 
$$2C_s(N,2)=2\left(\binom{N}{2}-\sum_{i=1}^s \binom{a_i}{2}\right)=N^2-\sum_{i=1}^s a_i^2,$$ 
the two bounds yield
\[2C_s(N,2)\ge\frac{s-1}sN^2-\frac s4, \qquad 2C_s(N,2)\ge\frac{s-1}sN(N-1).
\]

By \eqref{fd:operators}, the canonical lower-shadow formula reads
$$ D_{2,s}(R)=N+D_{1,s-1}\bigl(R-C_s(N,2)\bigr).$$
(i): If $R=C_s(N,2)$, then $D_{2,s}(R)=N$, since $D_{1,s-1}(0)=0$.
By definition $q=(R/\binom s2)^{1/2}$, we have $2R=s(s-1)q^2$.
The second bound for $C_s(N,2)$ imply 
$$N(N-1)\leq \frac{2sC_s(N,2)}{s-1}=\frac{2sR}{s-1} = s^2q^2$$ 
Therefore
\[
 D_{2,s}(R)-1=N-1\le\sqrt{N(N-1)}\le sq.
\]
This proves both conclusions of this lemma in the zero-remainder case.

(ii): If $R>C_s(N,2)$, the positive rank-one remainder contributes exactly one, i.e., $D_{1,s-1}(R-C_s(N,2))=1$.
Thus we have $D_{2,s}(R)-1=N$. 
Because $R$ and $C_s(N,2)$ are both integers, we obtain $R\ge C_s(N,2)+1$. 
The first head bound therefore yields
$$s(s-1)q^2=2R\geq 2C_s(N,2)+2\geq\frac{s-1}sN^2-\frac s4+2.$$
Therefore, we obtian
$$N^2\le s^2q^2+\frac{s(s-8)}{4(s-1)}.$$
By replacing the last numerator by its positive part, we get
$$N\le\sqrt{s^2q^2+\frac{s[s-8]_+}{4(s-1)}}\le sq+\frac{[s-8]_+}{8(s-1)q}.$$
The last inequality follows from $\sqrt{a^2+b}\le a+\frac{b}{2a}$ for $a>0$, $b\ge0$: squaring its right side yields $a^2+b+\frac{b^2}{4a^2}\ge a^2+b$.
Here $a=sq>0$, since $R\ge1$. This proves the first bound, including
its improvement when $s\le8$.
We now consider the second bound of this lemma when $R>C_s(N,2)$.
By $R\ge C_s(N,2)+1$ and the second bound for $C_s(N,2)$, we obtain
$$s(s-1)q^2=2R\geq 2C_s(N,2)+2\ge\frac{s-1}sN(N-1)+2.$$
Consequently,
$$\left(N-\frac{1}{2}\right)^2=N(N-1)+\frac14\le s^2q^2-\frac{2s}{s-1}+\frac14<s^2q^2.$$
Both $N-\frac{1}{2}$ and $sq$ are positive. By taking square roots, we have $N<sq+1/2$, which proves the remaining assertion.
\end{proof}

In view of \cref{lem:balanced-head}, for $0\le\theta\le1$ and $p>0$, define
\[\Psi_\theta(p)=p^{-1}\sqrt{1+\frac{\theta}{3p^2}}.
\]

\begin{lemma}\label{comp:rank-three-support-free}
Let $d\ge3$ and $M\ge1$ be integers, and set $p=(M/\binom d3)^{1/3}$ and $\theta=\frac{2}{d-1}$. 
Then
$$D_{3,d}(M)-1\le\binom d2\left(p^2+\frac\theta6\right)+\frac{d-1}{4}p+1.$$
For $M\ge\binom d3$, the sharper bound is
$$D_{3,d}(M)-1\le\frac{3M}{d-2}\Psi_\theta(p)+\frac{d-1}{4}p+\frac12;$$
the last constant may be replaced by $0$ if $d\le9$.
\end{lemma}
\begin{proof}
Similarly to \cref{comp:rank-two-half-unit}, let $N$ be the leading canonical index for $M$, and let $H=C_d(N,3)$ be the leading canonical block. 
Let $R=M-H$, and write $p_H=\left(\frac{H}{\binom d3}\right)^{1/3}$.
By the canonical formula \eqref{fd:operators}, we have
\[
 D_{3,d}(M)=C_d(N,2)+D_{2,d-1}(R).
\]
Here $N\ge3$ and $H>0$. Thus $p_H>0$.

We first prove a bound that applies to every head $H$. 
(i): If all its parts are positive, by \cref{lem:balanced-head}, we obtain
\begin{align*}
 C_d(N,2)\le\frac{3H}{d-2}\Psi_\theta(p_H)&=\frac{3}{d-2}\binom{d}{3}p_H^3\Psi_\theta(p_H) =\frac{3}{d-2} \frac{d(d-1)(d-2)}{6}p_H^3\Psi_\theta(p_H)
\\ &=\binom d2 p_H\sqrt{p_H^2+\frac{\theta}{3}}=\binom d2 p_H^2\sqrt{1+\frac{\theta}{3p_H^2}}\le\binom d2\left(p_H^2+\frac\theta6\right).
\end{align*}
The last step is $\sqrt{1+y}\le1+\frac{y}{2}$ for $y\ge0$.
(ii): If the balanced head has an empty part, every positive part equals $1$. 
Thus $H=\binom N3$ and $C_d(N,2)=\binom N2$. By $H>0$, we have $3\le N<d$. 
So $d-1>N-1\ge2$. Then we have 
$$p_H^3 = \frac{\binom{N}{3}}{\binom{d}{3}} = \frac{N(N-1)(N-2)}{d(d-1)(d-2)}.$$
Therefore, 
$$p_H^2=\left(\frac{(N-1)((N-1)^2-1)}{(d-1)((d-1)^2-1)}\right)^{2/3}\ge\frac{(N-1)^2-1}{(d-1)^2-1}.$$
Since $\theta=\frac{2}{d-1}$, we have
\begin{align*}
& \binom d2\left(p_H^2+\frac\theta6\right)-C_d(N,2)+\frac12 \ge \frac{d(d-1)}{2}\left( \frac{(N-1)^2-1}{(d-1)^2-1} + \frac{2/(d-1)}{6}\right) - \frac{N(N-1)}{2} + \frac{1}{2}
\\= & \frac{(d-1)((N-1)^2-1)}{2(d-2)} + \frac{d}{6} - \frac{N(N-1)}{2} + \frac{1}{2}
\\= & \frac{1}{6(d-2)}\left( 3(d-1)((N-1)^2-1)+((d-1)^2-1)-3(d-2)N(N-1)+3(d-2)\right)
\\= & \frac{1}{6(d-2)}\left((d-1)^2-3(d-1)(N-1)+3(N-1)^2+3(N-1)-4 \right)
\\= &\frac{1}{6(d-2)}\left( \left(d-1-\frac{3(N-1)}{2}\right)^2+\frac{3(N-1)^2}{4}+3(N-1)-4\right)>0.
\end{align*}
The last inequality follows from $N-1\ge2$, and the factor $6(d-2)$ is positive. 
Therefore, every head satisfies
$$C_d(N,2)-\frac12\le\binom d2\left(p_H^2+\frac\theta6\right).$$

We now prove the first inequality in the lemma.
(i): If $R=0$, then $p_H=p$ and
$$D_{3,d}(M)-1=C_d(N,2)-1\le\binom d2\left(p^2+\frac\theta6\right)-\frac12,$$
which implies the first assertion. 
(ii): Suppose $R>0$, and set $q=\left(R/\binom{d-1}2\right)^{1/2}$. 
The function $f(X) = X^{2/3}$ is concavity on $X>0$, since $f''(X) = -\frac{2}{9}X^{-4/3} < 0$.
Therefore, we get 
$$f(X) \le f(p^3) + f'(p^3)(X - p^3) = p^2 + \frac{2}{3p}(X - p^3).$$
By $\frac{M}{\binom d3}=p^3$, $\frac{H}{\binom d3}=p_H^3$, and $M=H+R$, we have 
$p_H^3=p^3-\frac{R}{\binom d3}$. According to the bound of $f(X)$, we get
\begin{align}\label{Equation-PPH223}
p_H^2-p^2=f(p_H^3)-p^2\le \frac{2}{3p}(p_H^3 - p^3)=\frac{2}{3p}\left(-\frac{R}{\binom{d}{3}}\right)=-\frac{2R}{3\binom d3 p}.
\end{align}
By $R=\binom{d-1}2q^2$, we obtain
$$\binom d2(p_H^2-p^2)\le-\frac{2R}{(d-2)p}=-\frac{d-1}{p}q^2.$$
According to \cref{comp:rank-two-half-unit}, 
\begin{align*}
D_{3,d}(M)-1=C_d(N,2)+(D_{2,d-1}(R)-1)\le\binom d2\left(p_H^2+\frac\theta6\right)+\frac12+(d-1)q+\frac12.
\end{align*}
Furthermore, we obtain 
$$D_{3,d}(M)-1-\binom d2\left(p^2+\frac{\theta}{6}\right)\le(d-1)\left(q-\frac{q^2}{p}\right)+1\le\frac{d-1}{4}p+1,$$
because $q-\frac{q^2}{p}=\frac{p}{4}-\frac{(q-p/2)^2}{p}\leq \frac{p}{4}$ and $p>0$.
This proves the first profile.

Next, we prove the second inequality in the lemma.
Assume that $M\ge\binom d3$. 
The leading index satisfies $N\ge d$, so all head parts are positive by $\lfloor \frac{N}{d} \rfloor \ge 1$.
The function $x\sqrt{x^2+\frac{\theta}{3}}-x^2$ is increasing for $x>0$, since
\[\frac{d}{dx}\left(x\sqrt{x^2+\frac{\theta}{3}}-x^2\right)=\frac{\left(\sqrt{x^2+\frac{\theta}{3}}-x\right)^2} {\sqrt{x^2+\frac{\theta}{3}}}>0.
\]
By \cref{lem:balanced-head}, $H = \binom{d}{3}p_H^3 = \frac{d(d-1)(d-2)}{6}p_H^3$, and $\Psi_\theta(p_H) = p_H^{-1}\sqrt{1 + \frac{\theta}{3p_H^2}}$, we have 
$$C_d(N,2) \le \frac{3H}{d-2}\Psi_\theta(p_H)=\binom{d}{2} p_H \sqrt{p_H^2 + \frac{\theta}{3}}.$$
As $p_H\le p$, we obtain 
\begin{align*}
 C_d(N,2) -\frac{3M}{d-2}\Psi_\theta(p) &\le\binom d2\left(p_H\sqrt{p_H^2+\frac{\theta}{3}}-p\sqrt{p^2+\frac{\theta}{3}}\right)
 \\&\le\binom d2(p_H^2-p^2) \qquad(\text{By }x\sqrt{x^2+\frac{\theta}{3}}-x^2\quad \text{is increasing.})
 \\& \le -\frac{2R}{(d-2)p}=-\frac{d-1}{p}q^2 \qquad (\text{By} \eqref{Equation-PPH223}.)
\end{align*}
when $R>0$. Hence the half-unit estimate yields
\begin{align*}
 & D_{3,d}(M)-1-\frac{3M}{d-2}\Psi_\theta(p)=C_d(N,2)+D_{2,d-1}(R)-1-\frac{3M}{d-2}\Psi_\theta(p)
\\ \le& (d-1)q + \frac{1}{2}-\frac{d-1}{p}q^2=(d-1)\left(q-\frac{q^2}{p}\right)+\frac12\qquad (\text{By \cref{comp:rank-two-half-unit}.})
\\ =&\frac{d-1}{4}p-\frac{d-1}{p}\left(q-\frac{p}{2}\right)^2+\frac12 \le \frac{d-1}{4}p+\frac12.
\end{align*}
This completes the proof of the second inequality.

If $d\le9$, the palette $d-1$ is at most eight. It follows from \cref{comp:rank-two-half-unit} that 
$D_{2,d-1}(R)-1\le(d-1)q$. This removes the last constant.
For $R=0$, we have
$$D_{3,d}(M)-1<C_d(N,2)<\frac{3M\Psi_\theta(p)}{d-2},$$ which also proves
the sharper assertion with either value of the final constant.
\end{proof}

\begin{lemma}\label{prop:rank-four-profile}
Let $d\ge5$ and $M\ge\binom d4$ be integers, and set $p=\left(M/\binom d4\right)^{1/4}$ and $\theta=\frac{3}{d-1}$. Then
\begin{small}
\begin{align*}
\frac{(d-3)(D_{4,d}(M)-1)}{4M}\le\Psi_\theta(p)+\frac4{9dp^2}+\frac1{d(d-1)p^3}+\frac1{p^4}\left(\frac1{\binom d3}+\frac1d
\left(\frac9{16(d-1)^2}+\frac1{d-2}\right)\right).
\end{align*}
\end{small}
\end{lemma}
\begin{proof}
Set $t=\frac{4}{d-3}$, so $t\binom{d}{4}=\binom d3$. 
Similarly to \cref{comp:rank-two-half-unit}, let $N$ be the leading canonical index for $M$, and let $H=C_d(N,4)$ be the leading canonical block. 
Set $R=M-H$ and $p_H=\left(H/\binom{d}{4}\right)^{1/4}$.
Since $M\ge \binom{d}{4}$, all head parts are positive and \cref{lem:balanced-head} applies.
If $R=0$, it gives $D_{4,d}(M)=C_d(N,3)<tM\Psi_\theta(p)$, which is stronger than the required bound. 
We assume $R>0$ and set $q=\left(R/\binom{d-1}3\right)^{1/3}$.

The function $x^2\sqrt{x^2+\frac{\theta}{3}}-x^3$ is increasing for $x>0$, since
\begin{align*}
\frac{d}{dx}\left(x^2\sqrt{x^2+\frac{\theta}{3}}-x^3\right)
=\frac{x\left(\sqrt{x^2+\frac{\theta}{3}}-x\right)\left(2\sqrt{x^2+\frac{\theta}{3}}-x\right)}{\sqrt{x^2+\frac{\theta}{3}}}>0.
\end{align*}
In fact, $C_d(N,3)<t\binom{d}{4} p_H^2\sqrt{p_H^2+\frac{\theta}{3}}$ by \cref{lem:balanced-head}, whereas 
$tM\Psi_\theta(p)=t\binom{d}{4} p^2\sqrt{p^2+\frac{\theta}{3}}$.
By the above increasing function for $p_H\le p$, we have
\begin{align*}
C_d(N,3) -tM\Psi_\theta(p)\le t\binom{d}{4}\left(p_H^2\sqrt{p_H^2+\frac{\theta}{3}}-p^2\sqrt{p^2+\frac{\theta}{3}}\right)\le t\binom{d}{4}(p_H^3-p^3).
\end{align*}
The function $f(X) = X^{3/4}$ is concavity on $X>0$, since $f''(X) < 0$.
Therefore, we get 
$$f(X) \le f(p^4) + f'(p^4)(X - p^4) = p^3 + \frac{3}{4p}(X - p^4).$$
By $\frac{M}{\binom d4}=p^4$, $\frac{H}{\binom d4}=p_H^4$, and $M=H+R$, we have 
$p_H^4=p^4-\frac{R}{\binom d4}$. According to the bound of $f(X)$, we get
$$p_H^3-p^3=f(p_H^4)-p^3\le\frac{3}{4p}(p_H^4-p^4)=-\frac{3R}{4\binom{d}{4}p}.$$
Since
$R=\binom{d-1}3q^3=\frac{4}{d}\cdot \binom{d}{4}q^3$, we obtain
$$C_d(N,3) -tM\Psi_\theta(p)\le t\binom{d}{4}(p_H^3-p^3)\le-\frac{3t\binom{d}{4}}{dp}q^3.$$
By \cref{comp:rank-three-support-free} in palette $d-1$, we have 
$$D_{3,d-1}(R)-1\le\binom{d-1}2\left(q^2+\frac1{3(d-2)}\right)+\frac{d-2}{4}q+1.$$
Here $\frac{t}{d}\binom{d}{4}=\frac{(d-1)(d-2)}{6}$, so the same bound reads
$$D_{3,d-1}(R)-1\le\frac{t\binom{d}{4}}{d}\left(3q^2+\frac1{d-2}+\frac{3q}{2(d-1)}\right)+1.$$
The canonical identity $D_{4,d}(M)=C_d(N,3)+D_{3,d-1}(R)$ consequently yields
\begin{align*}
D_{4,d}(M)-1-tM\Psi_\theta(p)&=C_d(N,3)+D_{3,d-1}(R)-1-tM\Psi_\theta(p)
\\& \le\frac{t\binom{d}{4}}{d}\left(3q^2+\frac1{d-2}+\frac{3q}{2(d-1)}-\frac{3q^3}{p}\right)+1.
\end{align*}

To estimate the terms involving $q$, we consider the following equation. The identity
$$3\left(\frac{q}{p}\right)^2\left(1-\frac{q}{p}\right)
=\frac49-\left(\frac{q}{p}-\frac{2}{3}\right)^2\left(3\frac{q}{p}+1\right)\le\frac49-\left(\frac{q}{p}-\frac{2}{3}\right)^2$$
holds for every $\frac{q}{p}\ge0$. Therefore, we have
\begin{align*}
 3q^2-\frac{3q^3}{p}+\frac{3q}{2(d-1)}&\le\frac{4p^2}{9}+\frac p{d-1}-p^2\left(\frac{q}{p}-\frac{2}{3}\right)^2+\frac{3p\left(\frac{q}{p}-\frac{2}{3}\right)}{2(d-1)}\\
 &=\frac{4p^2}{9}+\frac p{d-1}+\frac9{16(d-1)^2}-\left(p\left(\frac{q}{p}-\frac{2}{3}\right)-\frac3{4(d-1)}\right)^2\\
 &\le\frac{4p^2}{9}+\frac p{d-1}+\frac9{16(d-1)^2}.
\end{align*}
The preceding bound for $D_{4,d}(M)-1$ therefore becomes
\begin{align}\label{Equation-Lamme-D4dM-1+1}
D_{4,d}(M)-1\le tM\Psi_\theta(p)+\frac{t\binom{d}{4}}{d}\left(\frac49p^2+\frac p{d-1}+\frac9{16(d-1)^2}+\frac1{d-2}\right)+1.
\end{align}
Since $tM=t\binom{d}{4}p^4$ and $t\binom{d}{4}=\binom d3$, division by $tM>0$ yields the claimed profile.
This completes the proof.
\end{proof}

\subsection{The profile in every rank}

The following lemma will be used to establish later results.

\begin{lemma}\label{lem:canonical-peak}
Let $n\ge4$ and $d\ge n+2$, and set $\rho=\frac{n+1}{d}$ and $\theta'=\frac{n-1}{d-2}$.
If $v\geq u>0$ and $uv^n<\frac{1}{1+\rho}$, then
$$\theta'uv^{n-4}<\frac23.$$
If, in addition, $\rho\le \frac{1}{2}$, then $\theta'uv^{n-4}<\frac{3}{8}$.
\end{lemma}
\begin{proof}
Form the two assumptions $v\ge u$ and $uv^n<\frac{1}{1+\rho}$, we have 
$$uv^{n-4}\le v^{n-3}\qquad\text{and}\qquad uv^{n-4}<\frac1{(1+\rho)v^4}.$$
The function $v^{n-3}$ increases on $v>0$, whereas $\frac{1}{(1+\rho)v^4}$ decreases. 
According to 
$$v^{n-3} = \frac{1}{(1+\rho)v^4} \implies v = (1+\rho)^{-\frac{1}{n+1}},$$
their common value, at $v=(1+\rho)^{-\frac{1}{n+1}}$, is $(1+\rho)^{-\frac{n-3}{n+1}}$. 
Hence
$$uv^{n-4}<(1+\rho)^{-\frac{n-3}{n+1}}.$$
Since $\rho=\frac{n+1}{d}$, we also have
$$\theta'=\frac{(n-1)\rho}{n+1-2\rho}.$$
The denominator is positive, since $0<\rho<1$ and $n\ge4$.
Therefore, we get
$$\theta'uv^{n-4}<f(\rho) := \frac{(n-1)\rho}{n+1-2\rho} (1+\rho)^{-\frac{n-3}{n+1}}.$$
By 
$$\log f(\rho) = \log (n-1) + \log\rho - \log(n+1-2\rho) - \frac{n-3}{n+1}\log(1+\rho),$$
the logarithmic derivative for $f(\rho)$ is
$$\frac{d}{d\rho}\log f(\rho) = \frac{1}{\rho} + \frac{2}{n+1-2\rho} - \frac{n-3}{(n+1)(1+\rho)}>0.$$
Indeed, its first term exceeds $\frac{1}{1+\rho}$, the magnitude of the last term is less than $\frac{1}{1+\rho}$, 
and the middle term is positive.
The upper bound $f(\rho)$ therefore increases with $\rho$.
It follows from the hypothesis $d\ge n+2$ that $\rho\le\frac{n+1}{n+2}$. Thus
$$\theta'uv^{n-4} <f\left(\frac{n+1}{n+2}\right)=\frac{n-1}{n}\left(\frac{n+2}{2n+3}\right)^{(n-3)/(n+1)}.$$

It is clear that $\frac{2n+3}{n+2} = 2 - \frac{1}{n+2}\geq \frac{11}{6}$.
We employ the following power series expansion:
$$\log\frac{1+x}{1-x}=2\sum_{j=0}^{\infty}\frac{x^{2j+1}}{2j+1}>2x+\frac{2x^3}{3}\qquad(0<x<1).$$
For $\frac{1+x}{1-x} = \frac{11}{6}$, we get $x=\frac{5}{17}$.
This yields
$$\log\left(\frac{2n+3}{n+2}\right) \ge \log\left(\frac{11}{6}\right)>2\left(\frac5{17}+\frac13\left(\frac5{17}\right)^3\right) > \frac{3}{5}.$$
The inequality $e^y>1+y+\frac{y^2}{2}$ for $y>0$ thus implies
$$\left(\frac{2n+3}{n+2}\right)^{\frac{n-3}{n+1}} = \exp\left( \frac{n-3}{n+1} \log\left(\frac{2n+3}{n+2}\right) \right) > \exp\left( \frac{n-3}{n+1} \cdot \frac{3}{5} \right)>1+\frac{3(n-3)}{5(n+1)}+\frac{9(n-3)^2}{50(n+1)^2}.$$
Thus we obtain the difference
$$\left(1 + \frac{3(n-3)}{5(n+1)} + \frac{9(n-3)^2}{50(n+1)^2}\right) - \frac{3(n-1)}{2n}=\frac{(n-3)(14n^2-47n-25)}{50n(n+1)^2}>0.$$
Its numerator is positive because $14n^2-47n-25=11+(n-4)(14n+9)>0$, and $n-3>0$. 
Therefore, we have 
$$\left(\frac{2n+3}{n+2}\right)^{\frac{n-3}{n+1}} > \frac{3(n-1)}{2n}\quad \text{and}\quad \left(\frac{n+2}{2n+3}\right)^{\frac{n-3}{n+1}} < \frac{2n}{3(n-1)}.$$
Furthermore, we obtain 
$$\theta' uv^{n-4} < \frac{n-1}{n} \cdot \left(\frac{n+2}{2n+3}\right)^{\frac{n-3}{n+1}} < \frac{n-1}{n} \cdot \frac{2n}{3(n-1)} = \frac{2}{3}.$$

If $\rho\le\frac{1}{2}$, we have 
$$\theta'uv^{n-4}<f\left(\frac{1}{2}\right)= \frac{n-1}{2n}\left(\frac{3}{2}\right)^{-(n-3)/(n+1)}.$$
By$\frac{1+x}{1-x} = \frac{3}{2}$, we get $x=\frac{1}{5}$.
Similarly, by $\log\frac{1+x}{1-x} = 2\sum_{j=0}^{\infty}\frac{x^{2j+1}}{2j+1} > 2x$, 
we have $\log\left(\frac{3}{2}\right) > 2 \times \frac{1}{5} = \frac{2}{5}$.
The inequality $e^y>1+y$ for $y>0$ therefore yields
$$\left(\frac{3}{2}\right)^{\frac{n-3}{n+1}} = \exp\left( \frac{n-3}{n+1} \log\left(\frac{3}{2}\right) \right)>1+\frac{2(n-3)}{5(n+1)}=\frac{7n-1}{5(n+1)}.$$
It follows that
$$\theta'uv^{n-4} < \frac{n-1}{2n} \cdot \frac{5(n+1)}{7n-1} = \frac{5(n^2-1)}{2n(7n-1)}<\frac38,$$
where the final difference is
$$\frac38-\frac{5(n^2-1)}{2n(7n-1)}=\frac{n^2-3n+20}{8n(7n-1)}>0.$$
Every factor in the denominator is positive, and the numerator is positive for $n\ge4$. This proves the stronger bound.
\end{proof}

\begin{proposition}\label{prop:shadow-profile}
Let $d\ge k\ge4$ and $M\ge1$ be integers. Set $p=\left(\frac{M}{\binom dk}\right)^{1/k}$ and $\theta=\frac{k-1}{d-1}$.
Then
\begin{align}\label{Equation-DKDMdkd}
D_{k,d}(M)\le\frac{kM}{d-k+1}\left(\Psi_\theta(p)+\frac1{2dp^2}+\frac{25\theta}{12dp^4}\right)+B_{d-k}(d).
\end{align}
For $M\ge\binom dk$, we have
\begin{align}\label{Equation-DKDMdkd--2}
D_{k,d}(M)\le\frac{kM}{d-k+1}\left(\Psi_\theta(p)+\frac1{2dp^2}+\frac{25\theta}{12dp^4}\right)+B_{d-k}(d-1).
\end{align}
In both bounds, the coefficient $\frac{25}{12}$ may be replaced by $\frac{3}{2}$ if $2k\le d$.
\end{proposition}
\begin{proof}
Fix the corank $r=d-k\ge0$. We prove both coefficient bounds by induction on $k\ge4$, with $d=k+r$. 
The assertion with coefficient $\frac{3}{2}$ is required only when $k\le r$.
Write $t=\frac{k}{r+1}$, so $t\binom{d}{k}=\binom d{k-1}$.
For $M\ge \binom{d}{k}$, let $H=C_d(N,k)$ be the leading canonical block and write
$$R=M-H,\qquad p_H=\left(\frac{H}{\binom{d}{k}}\right)^{1/k}.$$
Then all head parts are positive, $p_H\le p$, and the canonical formula \eqref{fd:operators} is
\begin{align}\label{Equation-DkdMCDNR}
 D_{k,d}(M)=C_d(N,k-1)+D_{k-1,d-1}(R).
\end{align}
The palette and rank of the remainder are $d-1$ and $k-1$; its corank is therefore the same $r$.

Three ranges can be treated directly.
(i):\textbf{ If $M<\binom{d}{k}$}, then $r\ge1$, since $\binom{d}{k}=1$ when $r=0$.
Here $0<p<1$ and $\Psi_\theta(p)\ge p^{-1}>1$.
By the affine estimate in \cref{fd:low-count-support}, we get
$$D_{k,d}(M)\le tM+B_r(d)\le tM\Psi_\theta(p)+B_r(d).$$
Both correction coefficients in the proposition are positive. This proves the global bounds throughout that range.
(ii): \textbf{If $r=0$ and $1\le p\le2$}, then $k=d$ and $\theta=1$.
By \cref{comp:binary-entropy-profile}, we obtain 
$$\frac{D_{d,d}(M)}{dM}\le\Psi_1(p)+\frac cd, \qquad c<\frac5{24}.$$
Both terms of the required correction decrease with $p>0$.
At $p=2$ their sum is $\frac1{2dp^2}+\frac{25\theta}{12dp^4}=\frac{49}{192d}$, so
$$\frac cd<\frac5{24d}<\frac{49}{192d}\le\frac1{2dp^2}+\frac{25}{12dp^4}.$$
The support is zero in this case. When $k=d$ and $2k\le d$, we have $d\leq 0$. This cannot happen.
(iii): \textbf{If $M\ge \binom{d}{k}$ and $R=0$}, then \cref{lem:balanced-head} yields $D_{k,d}(M)=C_d(N,k-1)<tM\Psi_\theta(p)$. Both required coefficient bounds follow, since all correction terms and supports are nonnegative. This observation applies at every rank.

We need to consider the cases $M\ge \binom{d}{k}$ and $R>0$.
We now complete the proof by induction in the following steps.

\textbf{Step 1: We prove the base case $k=4$ for the remaining cases.}
We divide this step into two cases.
\textbf{Case 1:} Suppose first that $d=4$ and $R>0$. Then $d=k=4$, $\binom{d}{k}=1$, $t=4$, and $\theta=1$. 
Since $R$ is a positive integer, $q=R^{\frac{1}{3}}\ge1$.
The sharper bound in \cref{comp:rank-three-support-free}, with palette three and input $R\ge\binom33$, has zero final constant. 
It follows that 
\begin{align}\label{Equation-D33R-LE}
D_{3,3}(R)-1\le3R\Psi_1(q)+\frac q2=3q\sqrt{q^2+\frac{1}{3}}+\frac q2\le3q^2+\frac q2+\frac12.
\end{align}
The second inequality follows from $\sqrt{1+y}\le1+\frac{y}{2}$ for $y\ge0$.
By \cref{lem:balanced-head}, we have
$$C_d(N, k-1) \le t H \Psi_\theta(p_H) = 4H\Psi_1(p_H).$$
Consequently, we obtain
\begin{align*}
C_d(N,k-1) - 4M\Psi_1(p) &\le 4H\Psi_1(p_H) - 4M\Psi_1(p)
\\ & = 4p_H^4 \left(p_H^{-2}\sqrt{p_H^2 + \frac{1}{3}}\right) - 4p^4 \left(p^{-2}\sqrt{p^2 + \frac{1}{3}}\right)
\\ & = 4\left( p_H^2\sqrt{p_H^2 + \frac{1}{3}} - p^2\sqrt{p^2 + \frac{1}{3}} \right),
\end{align*}
since $H = p_H^4$ and $M = p^4$.
The function $x^2\sqrt{x^2+\frac{1}{3}}-x^3$ is increasing on $x>0$, because its derivative is
\[
 \frac{x\left(\sqrt{x^2+\frac{1}{3}}-x\right)\left(2\sqrt{x^2+\frac{1}{3}}-x\right)}{\sqrt{x^2+\frac{1}{3}}}>0.
\]
Therefore, by $p_H\le p$, we get
$$C_d(N,k-1)-4M\Psi_1(p)\le4(p_H^3-p^3)=4\left(H^{\frac{3}{4}}-M^{\frac{3}{4}}\right).$$
The function $g(X) = X^{\frac{3}{4}}$ is a concave function on $X>0$, since $g''(X)<0$.
Therefore, $g(X) \le g(X_0) + g'(X_0)(X - X_0)$ for some $X_0>0$. 
For $X=H$ and $X_0=M$, we obtain
\[
 H^{\frac{3}{4}}\le M^{\frac{3}{4}}+\frac34M^{-\frac{1}{4}}(H-M).
\]
As $M=p^4$ and $H-M=-R$, these bounds imply
$$C_d(N,k-1)-4M\Psi_1(p)\le 3M^{-\frac{1}{4}}(H-M)\le-\frac{3R}{p}=-\frac{3q^3}{p}.$$
By \eqref{Equation-D33R-LE}, the canonical identity $D_{4,4}(M)=C_d(N,k-1)+D_{3,3}(R)$ therefore yields
$$ D_{4,4}(M)-4M\Psi_1(p)\le3q^2-\frac{3q^3}{p}+\frac q2+\frac32.$$
Set $v=\frac{q}{p}>0$. The identity
$$\frac{3q^2}{p^2}-\frac{3q^3}{p^3}=3v^2(1-v)=\frac49-\left(v-\frac{2}{3}\right)^2(3v+1)\le\frac49-\left(v-\frac{2}{3}\right)^2$$
and completion of the square yield 
\begin{align*}
 3q^2-\frac{3q^3}{p}+\frac q2&\le\frac{4p^2}{9}+\frac p3-p^2\left(v-\frac{2}{3}\right)^2+\frac p2\left(v-\frac{2}{3}\right)\\
 &=\frac{4p^2}{9}+\frac p3+\frac1{16}-\left(p\left(v-\frac{2}{3}\right)-\frac{1}{4}\right)^2\\
 &\le\frac{4p^2}{9}+\frac p3+\frac1{16}.
\end{align*}
By $4M=4p^4$, we obtain 
\[\frac{D_{4,4}(M)}{4M}\le\Psi_1(p)+\frac1{9p^2}+\frac1{12p^3}+\frac{25}{64p^4}.\]
Observing \eqref{Equation-DKDMdkd} and \eqref{Equation-DKDMdkd--2} with $d=4$ and $\theta=1$,
the difference between the desired correction and this correction has the positive expression
\begin{align*}
\frac1{8p^2}+\frac{25}{48p^4}-\left(\frac1{9p^2}+\frac1{12p^3}+\frac{25}{64p^4}\right)
=\frac1{p^4}\left(\frac{(p-3)^2}{72}+\frac1{192}\right)>0.
\end{align*}
This proves the base case with $d=4$, whose support is $B_0=0$.

\textbf{Case 2:} Suppose $d\ge5$. We have $r=d-4\ge1$ as $k=4$.
Observing \eqref{Equation-DKDMdkd--2}, we first give a lower bound for $B_r(d-1)$.
The ordinary canonical representation $2=\binom33+\binom22$ is also colored canonical in palette $d-1\ge4$: 
its two blocks use at most $3$ and $2$ vertices, respectively, and their indices satisfy $2<3-\left\lfloor\frac{3}{d-1}\right\rfloor=3$, see \cref{Lemma-df-canonical}.
From \eqref{fd:operators}, we have $D_{3,d-1}(2)=\binom32+\binom21=5$.
Since $2\le\binom{d-1}3$, it follows form \cref{fd:low-count-support} (with rank $3$ and corank $r$) that 
$$5=D_{3,d-1}(2)\le\frac{3\cdot 2}{r+1}+B_r(d-1), \qquad B_r(d-1)\ge5-\frac6{r+1}\ge2.$$
Next, we prove the required bound.
By $k=4$, the estimate \eqref{Equation-Lamme-D4dM-1+1} in \cref{prop:rank-four-profile} given 
\begin{align*}
D_{4,d}(M)-1-tM\Psi_\theta(p)\le\frac{t\binom{d}{k}}{d}\left(\frac49p^2+\frac p{d-1}+\frac9{16(d-1)^2}+\frac1{d-2}\right)+1.
\end{align*}
Since $B_r(d-1)\ge2$, by adding $1$ to both sides and then subtracting the support, we obtain
\begin{align*}
D_{4,d}(M)-tM\Psi_\theta(p)-B_r(d-1)\le\frac{t\binom{d}{k}}{d}\left(\frac49p^2+\frac p{d-1}+\frac9{16(d-1)^2}+\frac1{d-2}\right).
\end{align*}
We have $\frac{p}{d-1} \le \frac{p^2}{18} + \frac{9}{2(d-1)^2}$, since 
$$\frac{p^2}{18}-\frac p{d-1}+\frac9{2(d-1)^2}=\frac1{18}\left(p-\frac9{d-1}\right)^2\ge0.$$
Therefore, the expression in braces is at most
$$\frac{4}{9}p^2 + \frac{p}{d-1} + \frac{9}{16(d-1)^2} + \frac{1}{d-2}\leq \frac{p^2}{2} + \frac{81}{16(d-1)^2} + \frac{1}{d-2}<\frac{p^2}{2}+\theta.$$
Indeed,
\[\frac1{d-2}<\frac3{2(d-1)},\qquad\frac{81}{16(d-1)^2}<\frac3{2(d-1)},
\]
because the first inequality is equivalent to $d>4$, and the second to $81<24(d-1)$. 
Both hold for $d\ge5$, and their right-hand sides sum to $\theta=\frac{3}{d-1}$.
Thus we have 
\begin{align*}
D_{4,d}(M)\le tM\Psi_\theta(p)+\frac{t\binom{d}{k}}{d}\left(\frac{p^2}{2}+\theta\right)+B_r(d-1)
=tM\left( \Psi_\theta(p)+\frac{1}{2dp^2} + \frac{\theta}{dp^4}\right)+B_r(d-1).
\end{align*}
This proves the claimed correction with coefficient one in place of $\frac{25}{12}$ or $\frac{3}{2}$.
Both assertions therefore hold at rank $k=4$, including the lower half $2k\le d$.

\textbf{Step 2: For the induction step, let $k\ge5$ and assume the proposition in rank $k-1$ with the same corank $r$.} 
We have already dealt with $M<\binom{d}{k}$ and $R=0$. 
Hence assume $M\ge \binom{d}{k}$ and $R>0$.
Set
$$n=k-1,\qquad q=\left(\frac{R}{\binom{d-1}n}\right)^{1/n}>0.$$
Then $n\ge4$ and
\[
 R=\binom{d-1}n q^n=\frac kd \binom{d}{k}q^n.
\]
We begin by considering the properties of the following function:
$$f(X)=X\Psi_\theta\left(\left(\frac{X}{\binom{d}{k}}\right)^{1/k}\right)\qquad(X>0).$$
For a positive argument $z$, we have 
$f\left(\binom{d}{k}z^k\right)=\binom{d}{k}z^{k-2}\sqrt{z^2+\frac{\theta}{3}}$.
According to the chain rule of differentiation, differentiation with respect to $z$, followed by division by
$k\binom{d}{k}z^{k-1}>0$, we deduce
\begin{align*}
 f'\left(\binom{d}{k}z^k\right)=\frac1k\left(\frac{(k-2)\sqrt{z^2+\frac{\theta}{3}}}{z^2}+\frac1{\sqrt{z^2+\frac{\theta}{3}}}\right)
 =\frac1k\left(\frac{k-1}{\sqrt{z^2+\frac{\theta}{3}}}+\frac{(k-2)\theta}{3z^2\sqrt{z^2+\frac{\theta}{3}}}\right).
\end{align*}
Each term in the last expression decreases with $z>0$.
As $\binom{d}{k}z^k$ increases with $z$, the derivative $f'$ is decreasing,
so $f$ is concave on $(0,\infty)$.
Here $M\ge H\ge \binom{d}{k}>0$ by \cref{hd:canonical-parameters}. Thus the tangent at $M$ yield
\begin{align}\label{Equation=FHM=Deff}
f(H) \le f(M) + f'(M)(H - M), \quad \text{i.e.,}\quad f(H)-f(M)\le -f'(M)R.
\end{align}

Set $c=\frac{\theta}{3p^2}$. At $X=M=\binom{d}{k}p^k$, the derivative is
$$f'(M)=\frac{n+(n-1)c}{kp\sqrt{1+c}}\ge\frac n{kp}.$$
To verify the inequality, both quantities in the numerator comparison are positive, and
$$(n+(n-1)c)^2-n^2(1+c)=n(n-2)c+(n-1)^2c^2\ge0\qquad (n=k-1\geq 4).$$

By \cref{lem:balanced-head}, we have 
$$C_d(N,k-1) \le tH\Psi_\theta(p_H)=tf(H).$$
Therefore, we obtain
\begin{align*}
D_{k,d}(M)& =C_d(N,k-1)+D_{k-1,d-1}(R) \qquad \text{(By \eqref{Equation-DkdMCDNR}.)}
\\ & \le tf(H) +D_{k-1,d-1}(R)
\\ & \le t(f(M) - Rf'(M)) + D_{k-1, d-1}(R)  \qquad \text{(By \eqref{Equation=FHM=Deff}.)}  
\\ & = tM\Psi_\theta(p) - tRf'(M) + D_{k-1, d-1}(R)
\end{align*}
Thus we get  
\begin{align}\label{Equation=DKDM-Konw}
D_{k,d}(M)-tM\Psi_\theta(p)-B_r(d-1)\le-tRf'(M)+D_{k-1,d-1}(R)-B_r(d-1).
\end{align}
Observing the correction term in parentheses in \eqref{Equation-DKDMdkd--2}, we need to prove that
\begin{align}\label{Equation=DKDM-Need}
D_{k,d}(M)-tM\Psi_\theta(p)-B_r(d-1)\le tM\left(\frac1{2dp^2}+\frac{25\theta}{12dp^4}\right)=\frac{t}{d}\binom{d}{k}p^{k-2}\left(\frac12+\frac{25\theta}{12p^2}\right).
\end{align}
In what follows, we distinguish two cases.

\textbf{Case 1: Suppose first that $q<1$.} 
Then $R= \binom{d-1}{n}q^n<\binom{d-1}n$. 
This case forces $r\ge1$, since the $\binom{d-1}{n}=\binom{d-1}{d-1}=1$ when $r=0$ and $R$ is a positive integer. 
By \cref{fd:low-count-support}, the affine profile in rank $n=k-1$ and palette $d-1$ yields
$$D_{k-1,d-1}(R)-B_r(d-1)\le\frac{(k-1)R}{r+1}.$$
Since $t=\frac{k}{r+1}$ and $f'(M)\ge \frac{n}{kp}$, \eqref{Equation=DKDM-Konw} can be written as
\begin{align*}
D_{k,d}(M)-tM\Psi_\theta(p)-B_r(d-1)&\le-tRf'(M)+\frac{(k-1)R}{r+1}
\\ & \le -tR \left(\frac{n}{kp}\right) + \frac{nR}{r+1}= \frac{nR}{r+1}\left(1 - \frac{1}{p}\right).
\end{align*}
Therefore, by $R=\frac{k}{d}\binom{d}{k}q^n$, we obtain 
\begin{align*}
\frac{D_{k,d}(M)-tM\Psi_\theta(p)-B_r(d-1)}{\frac{t}{d}\binom{d}{k}p^{k-2}}
& \le \frac{\frac{n}{d} t \binom{d}{k} q^n (1 - p^{-1})}{\frac{t}{d} \binom{d}{k} p^{k-2}}
= n\left(1-\frac{1}{p}\right)p^{1-n}q^n
\\ & \le n\left(1-\frac{1}{p}\right)p^{1-n}\le\left(\frac{n-1}{n}\right)^{n-1}\le\frac49<\frac12.
\end{align*}
Here $p\ge1$. For the scalar maximum, write $z=\frac{1}{p}\in(0,1]$.
The function $n(1-z)z^{n-1}$ has derivative $nz^{n-2}(n-1-nz)$; its maximum is at $z=\frac{n-1}{n}$.
The powers $\left(\frac{n-1}{n}\right)^{n-1}$ at these maxima decrease with real $n\ge3$, because
\begin{align}\label{Equation=DDN=Small0}
 \frac{d}{dn}\left((n-1)\log\left(1-\frac{1}{n}\right)\right)=\log\left(1-\frac{1}{n}\right)+\frac1n<0.
\end{align}
By comparison with \eqref{Equation=DKDM-Need}, this proves both coefficient bounds whenever $q<1$.

\textbf{Case 2: assume henceforth $q\ge1$.} 
The parameter $\theta$ for rank $n=k-1$ in palette $d-1$ is $\theta'=\frac{n-1}{d-2}$. 
We have
\[\theta-\theta'=\frac{k-1}{d-1}-\frac{n-1}{d-2}=\frac{d-k}{(d-1)(d-2)}\ge0, \qquad 0<\theta'\le\theta\le1.
\]
Since the palette and rank of the remainder $R$ are $d-1$ and $n=k-1\geq 4$, the induction step yields 
\[D_{n,d-1}(R)-B_r(d-1)\le\frac{nR}{r+1}\left(\Psi_{\theta'}(q)+\frac1{2(d-1)q^2}+\frac{25\theta'}{12(d-1)q^4}\right).
\]
We use the inductive bound with support $B_r(d-1)$.
By \eqref{Equation=DKDM-Konw}, we obtain
\begin{small}
\begin{align*}
D_{k,d}(M)-tM\Psi_\theta(p)-B_r(d-1)\le -tRf'(M)+\frac{nR}{r+1}\left(\Psi_{\theta'}(q)+\frac1{2(d-1)q^2}+\frac{25\theta'}{12(d-1)q^4}\right).
\end{align*}
\end{small}
For the next calculation, let $u=\frac{1}{p}$ and $v=\frac{q}{p}$.
Thus $u,v>0$, $c=\frac{\theta u^2}{3}$, and $\theta=\frac{n}{d-1}$.
We now consider the right-hand side of the above inequality term by term:
\begin{align*}
 \frac{-tRf'(M)}{\frac{t}{d}\binom{d}{k}p^{k-2}}&=-v^n\frac{n+(n-1)c}{\sqrt{1+c}},\\
 \frac{nR\Psi_{\theta'}(q)/(r+1)}{\frac{t}{d}\binom{d}{k}p^{k-2}}&=n v^{n-2}\sqrt{v^2+\frac{\theta'u^2}{3}},\\
 \frac{nR/(2(r+1)(d-1)q^2)}{\frac{t}{d}\binom{d}{k}p^{k-2}}&=\frac{\theta u}{2}v^{n-2},\\
 \frac{25nR\theta'/(12(r+1)(d-1)q^4)}{\frac{t}{d}\binom{d}{k}p^{k-2}}&=\frac{25}{12}\theta\theta'u^3v^{n-4}.
\end{align*}
These identities follow from $f'(M)=\frac{n+(n-1)c}{kp\sqrt{1+c}}$, $R=\frac{k}{d}\binom{d}{k}q^n$, $t=\frac{k}{r+1}$,
$k-2=n-1$, and $q=pv$.
Since $\frac{\theta'u^2}{3} \le \frac{\theta u^2}{3} = c$, we obtain 
\begin{align}\label{Equation=FRACDKDM=ReduceNeed}
\frac{D_{k,d}(M)-tM\Psi_\theta(p)-B_r(d-1)}{\frac{t}{d}\binom{d}{k}p^{k-2}}
\le g(c)+\frac{\theta u}{2}v^{n-2}+\frac{25}{12}\theta\theta'u^3v^{n-4},
\end{align}
where the scalar function $g(s)$ is
\[
g(s)=v^{n-2}\left(n\sqrt{v^2+s}-\frac{v^2(n+(n-1)s)}{\sqrt{1+s}}\right)\qquad(s\ge0).
\]
We regard $n$ and $v$ as fixed when differentiating $g(s)$.

We also need the canonical restriction on $u$ and $v$.
Set $\rho=\frac{k}{d}$.
By \cref{hd:canonical-parameters}, we have $\lfloor p\rfloor\ge1$ and $\frac{R}{H}<\frac{\rho}{\lfloor p\rfloor}$.
We know that $M = \binom{d}{k}p^k$ and $R = \frac{k}{d}\binom{d}{k}q^n$.
The function $z\mapsto \frac{z}{1+z}$ is increasing for $z>0$, so
\[
uv^n=\frac{q^n}{p^{n+1}}=\frac{R}{\rho M}=\frac{R/H}{\rho(1+R/H)}< \frac{\rho/\lfloor p\rfloor}{\rho(1 + \rho/\lfloor p\rfloor)} =\frac1{\lfloor p\rfloor+\rho}.
\]
Moreover $\theta\le\rho$, since $\rho-\theta=\frac{d-k}{d(d-1)}\ge0$.

\textbf{Subcase 2-1: we first consider $v\ge1$.} Form the inequality $\sqrt{v^2+c}\le v\sqrt{1+c}$, we have
\begin{align*}
g(c) & \le v^{n-2} \left( \frac{nv(1+c)}{\sqrt{1+c}} - \frac{v^2(n+(n-1)c)}{\sqrt{1+c}} \right)
\\ &= \frac{v^{n-1}}{\sqrt{1+c}} \left( n(1+c) - v(n+(n-1)c) \right)\le c v^{n-1}.
\end{align*}
Indeed, the expression in braces is at most its value $c$ at $v=1$. 
Division by $\sqrt{1+c}\ge1$ preserves the required upper bound, also when that expression is negative.
The canonical restriction implies 
$$u\leq uv^n<\frac{1}{\lfloor p\rfloor+\rho}\le \frac{1}{1+\rho}.$$
Hence we obtain
\begin{align*}
g(c)+\frac{\theta u}{2}v^{n-2}+\frac{25}{12}\theta\theta'u^3v^{n-4}&\le\frac{\theta u^2}{3}v^{n-1}+\frac{\theta u}{2}v^{n-2}+\frac{25}{12}\theta\theta'u^3v^{n-4}\qquad \left(\text{By }  c = \frac{\theta u^2}{3}.\right)
\\ & \le\theta u v^n\left(\frac u3+\frac12\right)+\frac{25}{12}\theta\theta'u^3v^{n-4}
\\ & <\frac{\theta}{\lfloor p\rfloor+\rho}\left(u+\frac12\right)+\frac{25}{12}\theta\theta'u^3v^{n-4}
\\ & \le\frac{\rho}{1+\rho}\left(u+\frac12\right)+\frac{25}{12}\theta\theta'u^3v^{n-4} \qquad (\text{By }\theta \le \rho \text{ and } \lfloor p\rfloor \ge 1.)
\\ & <\frac{\rho}{1+\rho}\left(\frac1{1+\rho}+\frac12\right)+\frac{25}{12}\theta\theta'u^3v^{n-4}
\\ & \le\frac12+\frac{25}{12}\theta\theta'u^3v^{n-4}.
\end{align*}
For the last step,
\[\frac12-\frac{\rho}{1+\rho}\left(\frac1{1+\rho}+\frac12\right)=\frac{1-\rho}{2(1+\rho)^2}\ge0.
\]
We now have
\begin{align*}
g(c)+\frac{\theta u}{2}v^{n-2}+\frac{25}{12}\theta\theta'u^3v^{n-4}\le \frac12+\frac{25}{12}\theta\theta'u^3v^{n-4}
\leq\frac{1}{2} + \frac{25\theta u^2}{12} =\frac{1}{2} + \frac{25\theta}{12p^2},
\end{align*}
because
\[\theta'uv^{n-4}<\frac{\theta'}{(\lfloor p\rfloor+\rho)v^4}\le\frac1{1+\rho}<1.
\]
Furthermore, we obtain
\begin{align*}
\frac{D_{k,d}(M)-tM\Psi_\theta(p)-B_r(d-1)}{\frac{t}{d}\binom{d}{k}p^{k-2}}
\le \frac{1}{2} + \frac{25\theta}{12p^2}
\end{align*}
This proves the desired bound \eqref{Equation=DKDM-Need} when $v\ge1$.
The same argument works if the coefficient $\frac{25}{12}$ is replaced by $\frac{3}{2}$.

\textbf{Subcase 2-2: It remains to consider $0<v\le1$.} 
For $s\ge0$, by differentiation of $g(s)$ , we deduce
\[\frac{4g''(s)}{v^{n-2}}=-\frac n{(v^2+s)^{\frac{3}{2}}}+\frac{v^2(n-4+(n-1)s)}{(1+s)^{\frac{5}{2}}}.
\]
Since $n\ge4$, the numerator $n-4+(n-1)s$ is nonnegative.
The inequality $v^2\le1$ therefore bounds this expression above by
\[
 \frac{4g''(s)}{v^{n-2}}\leq -\frac n{(1+s)^{\frac{3}{2}}}+\frac{n-4+(n-1)s}{(1+s)^{\frac{5}{2}}}=-\frac{4+s}{(1+s)^{\frac{5}{2}}}<0.
\]
Thus $g(s)$ is concave on $[0,\infty)$.
Taking the tangent line at $s=0$, we obtain $g(c)\le g(0)+g'(0)(c-0)$. 
This two coefficients are 
\[
 g(0)=nv^{n-1}(1-v),\qquad g'(0)=\frac12v^{n-3}(n-(n-2)v^3).
\]
Consequently, we have 
\[
g(c)\le nv^{n-1}(1-v)+\frac{\theta u^2}{6}v^{n-3}(n-(n-2)v^3).
\]
On $0<v<1$, the derivative of $h(v):=v^{n-3}(n-(n-2)v^3)$ is
\[h'(v)=nv^{n-4}(n-3-(n-2)v^3).
\]
The function extends continuously to $[0,1]$, and its maximum is at $v^3=\frac{n-3}{n-2}\in (0,1)$ as $n\geq 4$. 
The maximum value is
\[
h\left(\left(\frac{n-3}{n-2}\right)^{\frac{1}{3}}\right)= 3\left(\frac{n-3}{n-2}\right)^{(n-3)/3}\le\frac3{\sqrt[3]2}<\frac{12}{5}.
\]
For the first inequality, write $x=n-3\ge1$. 
Then we consider the monotonicity of  $3 \left( \frac{x}{x+1} \right)^{\frac{x}{3}}$ (or $L(x) = \frac{x}{3} \log \left(\frac{x}{x+1}\right)$).
By 
\[
\frac{d}{dx}\left(x\log\frac{x}{x+1}\right)=\log\left(1-\frac1{x+1}\right)+\frac1{x+1}<0, 
\]
The function $3 \left( \frac{x}{x+1} \right)^{\frac{x}{3}}$ is monotonically decreasing.
Its value is therefore at most its value at $x=n-3=1$. 
This proves the first inequality; the second inequality can be verified directly.
We now have 
\begin{align}\label{Equation-GC=LE=V}
g(c)\le nv^{n-1}(1-v)+\frac{\theta u^2}{6}\cdot \frac{12}{5}.
\end{align}

\textbf{Subsubcase 2-2-1: We first prove the assertion concerning the coefficient $\frac{25}{12}$.}
By \eqref{Equation=FRACDKDM=ReduceNeed}, we obtain 
\begin{align*}
\frac{D_{k,d}(M)-tM\Psi_\theta(p)-B_r(d-1)}{\frac{t}{d}\binom{d}{k}p^{k-2}}
\le nv^{n-1}(1-v)+\frac{2\theta u^2}{5}+\frac{\theta u}{2}v^{n-2}+\frac{25}{12}\theta\theta'u^3v^{n-4},
\end{align*}
Because $q\ge1$, we have $\frac{1}{p}=u\le v=\frac{q}{p}$. 
Together with the canonical restriction this yields
$$uv^n<\frac{1}{\lfloor p\rfloor+\rho}\le \frac{1}{1+\rho}.$$
If $r\ge1$, then $d=n+1+r\ge n+2$, and all hypotheses of \cref{lem:canonical-peak} are satisfied. 
Hence 
$$\theta'uv^{n-4}<\frac{2}{3}.$$
If $r=0$, the range $p\le2$ has already been settled at the start of the proof.
Thus the remaining case has $p>2$, so $u=\frac{1}{p}<\frac{1}{2}$ and $\rho=\frac{k}{d}=\frac{k}{k}=1$. 
It also satisfies
\[
 v^n<\frac{p}{\lfloor p\rfloor+1}<1,
\]
where $p<\lfloor p\rfloor+1$ follows from \cref{hd:canonical-parameters}.
Therefore, we have $v<1$. 
The exponent $n-4$ is nonnegative; for $n=4$ the factor is simply $v^0=1$, with $v>0$.
Furthermore, we have $\theta'=\frac{n-1}{d-2}=\frac{k-2}{d-2}=1$.
Thus we get 
$$\theta'uv^{n-4}\le u<\frac{1}{2}<\frac{2}{3}.$$
We now have
\begin{align*}
\frac{D_{k,d}(M)-tM\Psi_\theta(p)-B_r(d-1)}{\frac{t}{d}\binom{d}{k}p^{k-2}}
& \le nv^{n-1}(1-v)+\frac{2\theta u^2}{5}+\frac{\theta u}{2}v^{n-2}+\frac{25}{12}\theta u^2 \cdot \frac{2}{3}
\\& \le nv^{n-1}(1-v)+\left(\frac{2}{5}+\frac{25}{18}\right)\theta u^2 +\frac{\theta u}{2}v^{n-2},
\end{align*}
In comparison with \eqref{Equation=DKDM-Need}, we only need to prove
\begin{align*}
nv^{n-1}(1-v)+\theta\left(\frac u2v^{n-2}+\left(\frac25+\frac{25}{18}-\frac{25}{12}\right)u^2\right)<\frac{1}{2}
\end{align*}
That is 
\begin{align*}
nv^{n-1}(1-v)+\theta\left(\frac u2v^{n-2}-\frac{53}{180}u^2\right)< \frac{1}{2}.
\end{align*}
According to
\[
\frac u2v^{n-2}-\frac{53}{180}u^2
=\frac{45}{212}v^{2n-4}-\frac{53}{180}\left(u-\frac{45}{53}v^{n-2}\right)^2\le\frac{45}{212}v^{2n-4}
\]
and $\theta\le1$, it remains to prove
$$nv^{n-1}(1-v)+\frac{45}{212}v^{2n-4}<\frac12.$$

For this final uniform estimate, set $W=n(1-v)$, so $0\le W<n$. 
The left side becomes
\[
 W\left(1-\frac{W}{n}\right)^{n-1}+\frac{45}{212}\left(1-\frac{W}{n}\right)^{2n-4}.
\]
For $1\le W<n$, the derivative of the first term is $\left(1-\frac{W}{n}\right)^{n-2}(1-W)\le0$, and the second term also decreases about $W$.
Its values on that interval are therefore at most its value at $W=1$. 
Since $W=1$ lies in the interval $[0,1]$, it suffices to estimate $0\le W\le1$.
For fixed $W$ in this interval $[0,1]$, and $j=1,2$,
\begin{align*}
 \frac{\partial}{\partial n}\log\left(\left(1-\frac{W}{n}\right)^{n-j}\right)
 &=\log\left(1-\frac{W}{n}\right)+\frac{(n-j)W}{n(n-W)}\\
 &\le-\frac Wn+\frac{(n-j)W}{n(n-W)}
   =\frac{W(W-j)}{n(n-W)}\le0.
\end{align*}
Here we use the classical inequality $\log(1-x) \le -x$.
The denominators are positive for real $n\ge4$ and $0\le W\le1$.
Hence $\left(1-\frac{W}{n}\right)^{n-1}$ decreases with $n$. 
The same is true of $\left(1-\frac{W}{n}\right)^{2n-4}$, which is the square of $\left(1-\frac{W}{n}\right)^{n-2}$. 
Therefore, in $0\le W\le1$, we have 
\[
 W\left(1-\frac{W}{n}\right)^{n-1}+\frac{45}{212}\left(1-\frac{W}{n}\right)^{2n-4}\le W\left(1-\frac{W}{4}\right)^3+\frac{45}{212}\left(1-\frac{W}{4}\right)^4.
\]
Set $z=1-\frac{W}{4}\in\left[\frac{3}{4},1\right]$. Since $\frac{45}{212}<\frac{3}{14}$ and $z>0$,
\begin{align*}
W\left(1-\frac{W}{4}\right)^3+\frac{45}{212}\left(1-\frac{W}{4}\right)^4 & =4z^3(1-z)+\frac{45}{212}z^4
\\ &< 4z^3 - 4z^4 + \frac{3}{14}z^4 = 4z^3 - \frac{53}{14}z^4
\le\left(\frac{42}{53}\right)^3<\frac12.
\end{align*}
The polynomial $4z^3 - \frac{53}{14}z^4$ has derivative $12z^2-\left(\frac{106}{7}\right)z^3$, and its maximum is attained at $z=\frac{42}{53}\in\left[\frac{3}{4},1\right]$. Therefore, we have $4z^3 - \frac{53}{14}z^4\leq\left(\frac{42}{53}\right)^3$.
This completes the induction for the coefficient $\frac{25}{12}$.
Therefore, we have proved \eqref{Equation=DKDM-Need}, which is \eqref{Equation-DKDMdkd--2}.

\textbf{Subsubcase 2-2-2: Next, we prove that the coefficient $\frac{25}{12}$ may be replaced by $\frac{3}{2}$ if $2k\le d$.}
In this case, the rank associated with the remainder term $R$ is $n=k-1$.
We also have $2n=2(k-1)\le d-2<d-1$. 
Therefore, we can use the induction step for $R$ when the coefficient is $\frac{3}{2}$.

As shown in the previous proof, both (case $q<1$) and (case $q\geq 1$ with $v\ge 1$) have already been proved for either coefficient.
In the remaining case $q\geq 1$ with $0<v\le1$, we have $\rho=\frac{k}{d}\le \frac{1}{2}$.
Using \cref{lem:canonical-peak}, we get $\theta'uv^{n-4}<\frac{3}{8}$.
Similarly, we obtain \eqref{Equation-GC=LE=V} and 
\begin{align*}
\frac{D_{k,d}(M)-tM\Psi_\theta(p)-B_r(d-1)}{\frac{t}{d}\binom{d}{k}p^{k-2}}
& \le nv^{n-1}(1-v)+\frac{2\theta u^2}{5}+\frac{\theta u}{2}v^{n-2}+\frac{3}{2}\theta\theta'u^3v^{n-4}
\\ &\le  nv^{n-1}(1-v)+\theta\left(\frac u2v^{n-2}+\left(\frac25+\frac32\frac38-\frac32\right)u^2\right) +\frac{3\theta u^2}{2}
\\ & =nv^{n-1}(1-v)+\theta\left(\frac u2v^{n-2}-\frac{43}{80}u^2\right) +\frac{3\theta u^2}{2}.
\end{align*}
The derivative of $nv^{n-1}(1-v)$ is $nv^{n-2}(n-1-nv)$, so its maximum on $[0,1]$ is
\[
n\left(\frac{n-1}{n}\right)^{n-1}\left(1-\frac{n-1}{n}\right)= \left(\frac{n-1}{n}\right)^{n-1}\le\frac{27}{64}\qquad(n\ge4),
\]
We also use 
\[
\frac u2v^{n-2}-\frac{43}{80}u^2=\frac5{43}v^{2n-4}-\frac{43}{80}\left(u-\frac{20}{43}v^{n-2}\right)^2.
\]
Therefore, we obtain
\begin{align*}
\frac{D_{k,d}(M)-tM\Psi_\theta(p)-B_r(d-1)}{\frac{t}{d}\binom{d}{k}p^{k-2}} \le\frac{27}{64}+\frac{5\theta}{43}v^{2n-4}+\frac{3\theta u^2}{2}.
\end{align*}
Here $\theta=\frac{k-1}{d-1}<\frac{1}{2}$ and $v\le1$. Therefore, we get
\begin{align*}
\frac{D_{k,d}(M)-tM\Psi_\theta(p)-B_r(d-1)}{\frac{t}{d}\binom{d}{k}p^{k-2}} \le\frac{27}{64}+\frac{5}{86}+\frac{3\theta u^2}{2}
< \frac{1}{2}++\frac{3\theta u^2}{2}.
\end{align*}
This proves the induction step with coefficient $\frac{3}{2}$ whenever $2k\le d$.

We have proved the support $B_r(d-1)$ for every $M\ge\binom{d}{k}$.
Since $B_r(d-1)\le B_r(d)$, we have proved that all the inequalities hold for $M\ge\binom{d}{k}$.
For $M<\binom{d}{k}$ the bound was proved directly at the beginning. 
The case $r=0$ has both $B_{r}(d-1)=B_r(d)=0$. 
This cover all the cases in the proposition.
\end{proof}

\section{The adjacent comparisons}\label{sec:adjacent-comparisons}

Throughout this section, unless stated otherwise, let $P(X)\in\mathbb Z[X]$ be a monic irreducible polynomial of degree $d\ge4$ with positive roots $\lambda_1,\ldots,\lambda_d$ and $\min_{1\le i\le d}\lambda_i<1$.
For $3\le k\le d$, set
\[
 M=e_k(\lambda),\qquad K=e_{k-1}(\lambda),\qquad
 p=\left(\frac{M}{\binom dk}\right)^{\frac{1}{k}}.
\]
Continuing with the notation introduced above, we set 
\[
 t=\frac{k}{d-k+1},\qquad S=e_1(\lambda),\qquad \mu=\frac{S}{d},\qquad \theta=\frac{k-1}{d-1},\qquad
 A=\frac{K}{tM}.
\]
We call $S$ the \emph{trace} of the tuple $(\lambda_1,\ldots,\lambda_d)$.
By \cref{prop:adjacent-discriminant}, $\mu$, $p$ and $A$ are the arithmetic, geometric and reciprocal means of the roots of the
normalized degree-$k$ derivative of $P(X)$, respectively.
The product $e_d(\lambda)$ is a positive integer, because the product of all roots is exactly the absolute value of the constant term of $P(X)$.
It follows from the Newton--Maclaurin inequalities (\cref{Newton--Maclaurin-Ine}) that 
\[
 p=\left(\frac{e_k(\lambda)}{\binom dk}\right)^{\frac{1}{k}} \ge e_d(\lambda)^{\frac{1}{d}}\ge1.
\]
The irreducibility of $P(X)$ implies that its roots are distinct.
By \cref{lem:effective-schur}, we have
\begin{align}\label{Equation-Section8-MUP2}
 \mu^2-p^2>\frac{8}{5}\theta, \qquad A>\frac{1}{p}\sqrt{1+\frac{8\theta}{5p^2}}.
\end{align}
The minimizing tuple in \cref{thm:fixed-trace-envelope} has the same trace $S$ and coefficient $M$ as the original tuple. 
It therefore has the same $\mu$ and $p$, so the first inequality still holds.
Its coefficient of degree $k-1$ may be smaller. Hence its reciprocal mean $A$ may be smaller.
Thus the second inequality applies to the original tuple.
If the trace $S$ is changed, these discriminant inequalities do not follow for the new minimizing tuple.

Since $S=d\mu$ and $K=tMA$, we have
\[
 K\le D_{k,d}(M)-1\quad\Longrightarrow\quad S-d(\mu-p^2A)=dp^2A=\frac{dp^2K}{tM}\le dp^2\frac{D_{k,d}(M)-1}{tM}.
\]
At fixed $S$ and $M$, \cref{thm:fixed-trace-envelope} bounds $K$ from below by the preceding coefficient of the minimizing tuple.
To prove $K\ge D_{k,d}(M)$, it therefore suffices to show that this coefficient is greater than $D_{k,d}(M)-1$, because $K$ and
$D_{k,d}(M)$ are integers.

For the original tuple, by \eqref{Equation-Section8-MUP2}, the reciprocal inequality gives
\begin{align*}
A-\Psi_\theta(p)>\frac{1}{p}\left(\sqrt{1+\frac{8\theta}{5p^2}}-\sqrt{1+\frac{\theta}{3p^2}}\right)
=\frac{19\theta}{15p^3}\left(\sqrt{1+\frac{8\theta}{5p^2}}+\sqrt{1+\frac{\theta}{3p^2}}\right)^{-1}.
\end{align*}
By $\sqrt{1+x}\le1+\frac{x}{2}$ for $x\ge0$, the sum of the two radicals is at most $2+\frac{29\theta}{30p^2}$. Therefore,
\begin{align}\label{Equation=Sce8=P3APSI}
\frac{p^3}{\theta}(A-\Psi_\theta(p))>\frac{19}{15}\cdot\frac{1}{\sqrt{1+\frac{8\theta}{5p^2}}+\sqrt{1+\frac{\theta}{3p^2}}}
\ge\frac{19}{15}\cdot\frac{1}{2+\frac{29\theta}{30p^2}} =\frac{38p^2}{60p^2+29\theta}.
\end{align}

\subsection{The last comparison}

\begin{theorem}\label{bd:last-comparison}
At $k=d\geq 4$, one has
\[
 K>D_{d,d}(M),\qquad M\le U_{d-1,d}(K).
\]
\end{theorem}
\begin{proof}
Here $\binom{d}{k}=1$, $t=d$ and $\theta=1$. Let $x=\min_{1\le i\le d}\lambda_i<1$. 
We will use the arithmetic--geometric mean inequality. For $a_1, a_2, \dots, a_n \ge 0$, the following inequality holds:
\begin{align}\label{Equation=Arith-Geometr}
\frac{a_1 + a_2 + \dots + a_n}{n} \ge \sqrt[n]{a_1 a_2 \dots a_n}.
\end{align}
Form this inequality for the reciprocals of the other $d-1$ roots (except for $x$), we deduce 
\[
 \frac{K}{M}=\frac{\sum_{i=1}^d \prod_{j \neq i} \lambda_j}{\prod_{i=1}^d \lambda_i}=\sum_{i=1}^d \frac{1}{\lambda_i}\ge\frac{1}{x}+(d-1)\left(\frac{x}{M}\right)^{\frac{1}{d-1}}
 >1+(d-1)p^{-\frac{d}{d-1}}.
\]
We now verify the last inequality above.
By differentiation, we obtain
\[
\frac{d}{dx}\left(\frac{1}{x}+(d-1)\left(\frac{x}{M}\right)^{\frac{1}{d-1}}\right)= -x^{-2}+M^{-\frac{1}{d-1}}x^{-\frac{d-2}{d-1}}\le0 \qquad(0<x\le1).
\]
For $x<1$, this derivative is negative, since $M\geq 1$ and $M^{-\frac{1}{d-1}}x^{\frac{d}{d-1}}<1$. 
The middle expression is therefore greater than its value at $x=1$. 
This proves the last inequality above.

Consequently, we have $dA=\frac{K}{M} > 1 + (d-1)p^{-\frac{d}{d-1}}$. 
That is $dpA > p + (d-1)p^{-\frac{1}{d-1}}$.
Thus, we obtain
\begin{align}\label{Equation-Set8-AP11}
dp(A-p^{-1})>p+(d-1)p^{-\frac{1}{d-1}}-d\ge p-1-\log p.
\end{align}
The second inequality is $e^{-u}\ge1-u$ at $u=\frac{\log p}{d-1}$.
We used the formula $p^{-\frac{1}{d-1}} = (e^{\log p})^{-\frac{1}{d-1}} = e^{-\frac{\log p}{d-1}} = e^{-u}$.

\textbf{Case 1: $1\le p\le2$.} Set $\psi(p)=1-\frac{\log p}{2\log2}$. By
\cref{comp:binary-entropy-profile}, we have 
\[
 \frac{D_{d,d}(M)}{dM}\le\psi(p)+\frac{\log\frac{4}{3}}{2d\log2},
 \qquad \psi(p)\le\sqrt{p^{-2}+\frac{1}{3p^4}} < \frac{1}{p}\sqrt{1+\frac{1}{2p^2}}.
\]
Since $\frac{8}{5}>\frac{3}{2}$, the reciprocal bound and the
pointwise bound for $\psi$ yields
\[
 A-\psi(p)>\frac{1}{p}\left(\sqrt{1+\frac{3}{2p^2}}-\sqrt{1+\frac{1}{2p^2}}\right)
 =\frac{1}{p^2(\sqrt{p^2+\frac{3}{2}}+\sqrt{p^2+\frac{1}{2}})}.
\]
For $p\le2$, the two square roots in the denominator are less
than $\frac{19}{8}$ and $\frac{17}{8}$, respectively. Their sum is less than
$\frac{9}{2}$, and $p^2\le4$. It follows that the gap is
\[
 \frac{1}{p^2(\sqrt{p^2+\frac{3}{2}}+\sqrt{p^2+\frac{1}{2}})}>\frac{1}{18}
 >\frac{5}{96}>\frac{\log\frac{4}{3}}{2d\log2}.
\]
The last inequality follows from
$\frac{\log\frac{4}{3}}{2\log2}<\frac{5}{24}$ and $d\ge4$.
Hence 
$$A> \psi(p)+\frac{\log\frac{4}{3}}{2d\log2}\geq\frac{D_{d,d}(M)}{dM},$$ or equivalently,
$K=AtM=AdM>D_{d,d}(M)$.

\textbf{Case 2: $2\le p\le3$.} Since $k=d$, the support $B_{d-k}(d)$ in \cref{prop:shadow-profile} is zero. Thus
\[
 \frac{D_{d,d}(M)}{dM}-\Psi_1(p) \le\frac{1}{2dp^2}+\frac{25}{12dp^4}.
\]
Since $d\ge4$, we have 
$$p^3\left(\frac{D_{d,d}(M)}{dM}-\Psi_1(p)\right) \le\frac{p}{2d}+\frac{25}{12dp}\leq \frac{p}{8}+\frac{25}{48p}.$$
By \eqref{Equation=Sce8=P3APSI}, we have
\begin{align*}
p^3(A-\Psi_\theta(p))>\frac{38p^2}{60p^2+29\theta}.
\end{align*}
In order to prove $K=AdM>D_{d,d}(M)$, it suffices to prove that the following function is positive:
\[
 f(p)=\frac{38p^2}{60p^2+29}-\frac{p}{8}-\frac{25}{48p}.
\]
This function is strictly concave for $p\ge2$, since $f''(p)=\frac{2204(29-180p^2)}{(60p^2+29)^3}-\frac{25}{24p^3}<0$.
At the endpoints, we have 
\[
 f(2)=\frac{152}{269}-\frac{1}{4}-\frac{25}{96} =\frac{1411}{25824}>0,
 \qquad
 f(3)=\frac{342}{569}-\frac{3}{8}-\frac{25}{144}=\frac{4297}{81936}>0.
\]
The concavity of $f(p)$ implies the $f(p)>0$ on $[2,3]$.

\textbf{Case 3: $p\ge3$.} By \cref{prop:shadow-profile}, we have 
$$\frac{D_{d,d}(M)}{dM} \le \frac{1}{p}\sqrt{1+\frac{1}{3p^2}} + \frac{1}{2dp^2} + \frac{25}{12dp^4}.$$
By $\sqrt{1+x}\le1+\frac{x}{2}$ for $x\ge0$, we obtain
$$\frac{1}{p}\sqrt{1+\frac{1}{3p^2}} \le \frac{1}{p} \left( 1 + \frac{1}{6p^2} \right) = \frac{1}{p} + \frac{1}{6p^3}.$$
Therefore, we get
\[
dp\left(\frac{D_{d,d}(M)}{dM}-p^{-1}\right)
\le\frac{d}{6p^2}+\frac{1}{2p}+\frac{25}{12p^3}
\le\frac{d}{6p^2}+\frac{79}{324}<\frac{d}{6p^2}+\frac{1}{4}.
\]
By \eqref{Equation-Section8-MUP2}, the reciprocal bound yields
\begin{align}\label{Eqaution=Section8=AAA}
dp(A - p^{-1})> d \left( \sqrt{1+\frac{8}{5p^2}} - 1 \right) 
= \frac{8d}{5p^2(\sqrt{1+\frac{8}{5p^2}}+1)}>\frac{8d}{15p^2}>\frac{d}{3p^2},
\end{align}
where $p\ge3$ implies $\sqrt{1+\frac{8}{5p^2}}+1<3$.
By \eqref{Equation-Set8-AP11}, we obtain
\begin{align}\label{Eqaution=Section8=BBB} 
dp(A-p^{-1})>p-1-\log p\ge2-\log3>\frac{1}{2}.
\end{align}
From \eqref{Eqaution=Section8=AAA} and \eqref{Eqaution=Section8=BBB}, it follows that
\[
 dp\left(A-\frac{1}{p}\right)>\frac{1}{2}\left(\frac{d}{3p^2}+\frac{1}{2}\right)
 =\frac{d}{6p^2}+\frac{1}{4}>dp\left(\frac{D_{d,d}(M)}{dM}-\frac{1}{p}\right).
\]
Thus $K>D_{d,d}(M)$ in all three cases.
By \cref{fd:pair-passage}, we have $M\le U_{d-1,d}(K)$. This completes the proof.
\end{proof}

\subsection{The canonical head}

\begin{lemma}\label{hd:head-alignment}
Let $a$ be a balanced positive integer tuple of length $d$, with smallest entry $m$ and a fraction $\nu$ of its entries equal to $m+1$. In other words, the total number of $(m+1)$'s is $d\nu$. 
For $2\le k\le d$, set
\[
 p_H=\left(\frac{e_k(a)}{\binom dk}\right)^{\frac{1}{k}},\qquad\delta_H=m+\nu-p_H,\qquad \theta=\frac{k-1}{d-1}.
\]
Then $0\le\delta_H\le\frac{\theta\nu(1-\nu)}{2m}$.
\end{lemma}
\begin{proof}
The arithmetic mean of this tuple $a$ is clearly $(1-\nu)m + \nu(m+1) = m + \nu$. 
Therefore, this lemma provides a bound for the difference between the arithmetic mean and the geometric mean.
Let $b_1,\ldots,b_k$ be the roots of the normalized degree-$k$ derivative of the polynomial with root tuple $a$. 
Rolle's theorem places each $b_i$ in $[m,m+1]$. 
The identities in \cref{Lemma-MU-P-A} and \eqref{eq:balanced-head-moments} give
\[
 \frac{1}{k}\sum_{i=1}^k b_i=m+\nu,\qquad
 \left(\prod_{i=1}^k b_i\right)^{\frac{1}{k}}=p_H,\qquad
 \frac{1}{k}\sum_{i=1}^k(b_i-m-\nu)^2=\theta\nu(1-\nu).
\]
For $x,b\ge m$,
\[
 \log x\ge\log b+\frac{x-b}{b}-\frac{(x-b)^2}{2mb}.
\]
Indeed, we consider the function
$$f(x) = \log x - \left( \log b + \frac{x-b}{b} - \frac{(x-b)^2}{2mb} \right).$$
The derivative is
$f'(x)=\frac{x-b}{b}\left(\frac{1}{m}-\frac{1}{x}\right)$. 
Since $\frac{1}{m}-\frac{1}{x}\ge0$ for $x\ge m$, the difference attains its minimum zero at $x=b$. That is $f(x)>0$.
By setting $x=b_i$ and $b=m+\nu$, we have
\begin{align*}
\frac{1}{k}\sum_{i=1}^k \log b_i \ge \log(m+\nu) + \frac{1}{m+\nu}\left(\frac{1}{k}\sum_{i=1}^k(b_i - m - \nu) \right)
 - \frac{1}{2m(m+\nu)} \left( \frac{1}{k}\sum_{i=1}^k (b_i - m - \nu)^2 \right)
\end{align*}
Therefore, we obtain 
\begin{align*}
 \log p_H&=\frac{1}{k}\sum_{i=1}^k\log b_i\ge\log(m+\nu)+0-\frac{\sum_{i=1}^k(b_i-m-\nu)^2}{2km(m+\nu)}\\
 &=\log(m+\nu)-\frac{\theta\nu(1-\nu)}{2m(m+\nu)}.
\end{align*}
By exponentiating both sides of the above inequality, we obtain
\[
 p_H\ge(m+\nu) \exp\left(-\frac{\theta\nu(1-\nu)}{2m(m+\nu)}\right).
\]
Using the inequality $1-e^{-u}\le u$ for $u\ge0$, we have 
\[
\delta_H=m+\nu-p_H\le(m+\nu)\left(1-\exp\left(-\frac{\theta\nu(1-\nu)}{2m(m+\nu)}\right)\right)\le\frac{\theta\nu(1-\nu)}{2m}.
\]
It follows from the arithmetic--geometric mean inequality \eqref{Equation=Arith-Geometr} that $m+\nu\geq p_H$. Thus $\delta_H\ge0$. 
This completes the proof.
\end{proof}

\begin{lemma}\label{hd:same-trace}
For every $2\le k\le d$, we have $e_k(\lambda)<C_d(S,k)$, where $S=e_1(\lambda)$.  
In particular the leading canonical index is smaller than $S$.
\end{lemma}
\begin{proof}
For $2\le k\le d$, set $p=\left(\frac{e_k(\lambda)}{\binom dk}\right)^{\frac{1}{k}}$ and $\theta=\frac{k-1}{d-1}$. 
Since $e_d(\lambda)\ge1$, the arithmetic--geometric mean inequality \eqref{Equation=Arith-Geometr} yields
$\frac{S}{d}\ge e_d(\lambda)^{\frac{1}{d}}\ge1$.
The balanced tuple $a_d(S)$ therefore has positive entries.
Set $m=\left\lfloor\frac{S}{d}\right\rfloor$ and $\nu=\frac{S}{d}-m$. Thus $m\ge1$, $0\le\nu<1$ and $\mu=m+\nu$.
Let $p_B=\left(\frac{C_d(S,k)}{\binom dk}\right)^{\frac{1}{k}}$.
This is the geometric mean of the normalized degree-$k$ derivative roots of $a_d(S)$.
Thus, we have $p_B\leq \mu=m+\nu$.
From \cref{hd:head-alignment}, we obtain
\[
 \mu^2-p_B^2=(\mu+p_B)(\mu-p_B)\le2\mu(\mu-p_B)
 \le 2\mu \cdot \frac{\theta\nu(1-\nu)}{2m}= \theta \cdot \frac{\mu}{m} \cdot \nu(1-\nu)\le\frac{\theta}{2}.
\]
Here $\frac{\mu}{m}=1+\frac{\nu}{m}\le2$, because $m\ge1$ and $0\le\nu<1$; also $\nu(1-\nu)\le\frac{1}{4}$.
By \cref{lem:effective-schur}, we have $\mu^2-p^2>\frac{8\theta}{5}$. 
Since $\theta>0$, these inequalities imply
\[
 \mu^2-p^2>\frac{8}{5}\theta>\frac{1}{2}\theta\ge\mu^2-p_B^2\quad\text{and} \quad p<p_B.
\]
Therefore, we have 
\[e_k(\lambda)=\binom dk p^k<\binom dk p_B^k=C_d(S,k).\]
If $N$ is the leading canonical index, then $C_d(N,k)\le e_k(\lambda)<C_d(S,k)$. 
Since $p\ge1$, we have $N\ge d$. 
The strict increase of $C_d(n,k)$ for integers $n\ge d$ then gives $N<S$.
\end{proof}

\subsection{The canonical remainder and balanced heads}

We now recall some notation and results from \cref{hd:canonical-parameters}.
For $3\le k<d$, let $N$ be the leading index in the colored canonical expansion of $M$, and write
\[
 H=C_d(N,k),\qquad R=M-H,\qquad p_H=\left(\frac{H}{\binom dk}\right)^{\frac{1}{k}}.
\]
By the definition of the downward operator, we have
\[
 D_{k,d}(M)=C_d(N,k-1)+D_{k-1,d-1}(R).
\]
The balanced tuple with sum $N$ has smallest entry $m=\left\lfloor \frac{N}{d}\right\rfloor=\lfloor p_H\rfloor$; the fraction of its
entries equal to $m+1$ is $\nu=\frac{N}{d}-m$.
For $R>0$, from \cref{hd:canonical-parameters}, we get 
\[
 m\le p_H\le p<m+1,\qquad 0\le\nu<1.
\]
For the remainder, similar to \cref{hd:canonical-parameters}, define
\[
 \tau=\frac{R}{H},\qquad y=\frac{dp_H\tau}{k}.
\]
When $R=0$, the same bounds hold because $p=p_H$ and $m\le p_H<m+1$. 
Thus 
\begin{align}\label{Equat=Sect83=0LETAU}
0\le\tau<\frac{k}{dm},\quad 0\le y<\frac{p_H}{m},\quad \text{and}\quad
\tau=\frac{ky}{dp_H}.
\end{align}
The difference between the arithmetic mean and the geometric mean is 
$$\delta_H=\frac{N}{d}-p_H$$
The following notation will be used in the proof of the subsequent lemma:
\[
 E=\left[d\left(\frac{p_H^2C_d(N,k-1)}{tH}-\frac{N}{d}\right)\right]_+.
\]

By \cref{hd:head-alignment}, one has $0\le\delta_H\le\frac{\theta\nu(1-\nu)}{2m}$.
By $M = H + R = H(1+\tau)$, we have
\begin{align}\label{Equation=Section83=PMDK}
p=\left(\frac{M}{\binom dk}\right)^{\frac{1}{k}}=\left(\frac{H(1+\tau)}{\binom dk}\right)^{\frac{1}{k}}=p_H(1+\tau)^{\frac{1}{k}}.
\end{align}
For a better estimate of the difference between $p$ and $p_H$, we consider the following equation:
$$d(p-p_H) = d p_H \left((1+\tau)^{\frac{1}{k}} - 1\right) = \frac{dp_H}{k} \int_0^\tau (1+u)^{\frac{1}{k}-1} \,du.$$
Because the integrand is monotonically decreasing on $0\le u\le\tau$, it lies between $(1+\tau)^{-1}$ and $1$ by $(1+\tau)^{\frac{1}{k}-1}>(1+\tau)^{-1}$. 
It follows that
$$ \frac{dp_H}{k} \int_0^\tau (1+\tau)^{-1} \,du \leq d(p-p_H)\leq \frac{dp_H}{k} \int_0^\tau 1 \,du,$$
i.e., 
$$\frac{y}{1+\tau}=\frac{dp_H\tau}{k(1+\tau)}\leq d(p-p_H)\leq \frac{dp_H\tau}{k}=y$$
Since $\tau<\frac{k}{dm}$, it follows that 
\begin{align}\label{Equation=Section83=PPH}
\frac{p}{p_H}=(1+\tau)^{\frac{1}{k}}\le1+\frac{\tau}{k}<1+\frac{1}{dm}
\end{align}
and 
$$\frac{p_H}{p}=(1+\tau)^{-\frac{1}{k}}\geq 1-\frac{\tau}{k}>1-\frac{1}{dm}\geq 1-\frac{1}{d}\quad (m\ge 1).$$
These inequalities also hold when $R=0$, for which
$p=p_H$ and $\tau=y=0$.
For $p\ge4$ and $m = \lfloor p \rfloor$, they imply $m\ge4$ and 
$$\frac{p_H}{m} \le \frac{p}{m} < \frac{m+1}{m} = 1 + \frac{1}{m}\le \frac{5}{4}.$$
If also $p> d\theta = d\cdot \frac{k-1}{d-1} = \frac{(d-1+1)(k-1)}{d-1}=k-1+\theta$, then 
$m = \lfloor p \rfloor \ge \lfloor k-1+\theta \rfloor$, i.e., $m\ge k-1$
By $p_H\ge m$, we obtain $p_H\ge k-1$, i.e., $\frac{k-1}{p_H}\le1$.
The arithmetic and geometric means of the normalized derivative roots are $\mu$ and $p$, respectively, so $p\le\mu$ by \eqref{Equation=Arith-Geometr}.

\begin{lemma}\label{comp:profile-remainder}
Suppose that either $k=3$, $d\ge5$ and $p\ge\frac{5}{2}$, or $4\le k<d$ and $p\ge4$. 
Set $s=k-1$ and $J(y)=sy^{1-\frac{1}{s}}-(s-1)y$, and define
\[
\mathcal T(y)=
\begin{cases}
\displaystyle\frac{1}{(d-1)p},&k=3,\\[2mm]
\displaystyle\frac{d+5}{(d-1)(d-2)p_H^2}+\frac{3y^{\frac{1}{3}}}{2(d-1)p_H},&k=4,\\[2mm]
\displaystyle\frac{s(s-1)y^{1-\frac{3}{s}}}{6(d-2)p_H^2}+\frac{sy^{1-\frac{2}{s}}}{2(d-1)p_H}
       +\frac{25s(s-1)y^{1-\frac{4}{s}}}{12(d-1)(d-2)p_H^3}+\frac{dB_{d-k}(d-1)}{t\binom{d}{k}}p_H^{2-k},&k\ge5.
\end{cases}
\]
For $k=5$, the factor $y^{1-\frac{4}{s}}$ in the third term is interpreted as one, including at $y=0$.
If $k=3$ and $y>0$, we may also take
\[
 \mathcal T(y)=\frac{[d-9]_+}{4(d-1)(d-2)p_H^2\sqrt y},\qquad[d-9]_+=\max(d-9,0).
\]
For $0\le y\le1$ one has
\[
 \frac{dp^2}{tM}(D_{k,d}(M)-1)\le N+E+J(y)+\mathcal T(y).
\]
For every $0\le y<\frac{p_H}{m}$, one also has
\[
 \frac{dp^2}{tM}(D_{k,d}(M)-1) \le N+E+1+\frac{(k-2)y^2}{dp_H}+\mathcal T(y).
\]
\end{lemma}
\begin{proof}
If $R=0$, then $p=p_H$ and $D_{k,d}(M)=C_d(N,k-1)$, so
\[
\frac{dp^2}{tM}(D_{k,d}(M)-1)\le\frac{dp_H^2C_d(N,k-1)}{tH}\le N+E.
\]
Both assertions follow from $\tau=\frac{R}{H}=0$, $y=\frac{dp_H\tau}{k}=0$, $J(0)=0$, and $\mathcal T(0)\ge0$.
We may therefore assume $R>0$. Set
\[
 v=\frac{p}{p_H}=(1+\tau)^{\frac{1}{k}},\qquad
 q=\left(\frac{R}{\binom{d-1}s}\right)^{\frac{1}{s}}=p_Hy^{\frac{1}{s}}.
\]
The last equality follows from
\[
 R=H\tau=\binom dk p_H^k\frac{ky}{dp_H}=\binom{d-1}s p_H^s y.
\]

\textbf{Step 1: We estimate the contribution of the remainder $R$.}
Its palette is $d-1$, its rank is $s=k-1$ and its corank is $d-k$.
For $k=3$, it follows from \cref{comp:rank-two-half-unit} that 
$D_{2,d-1}(R)-1\le(d-1)q+\frac{1}{2}$, and its integer refinement gives $D_{2,d-1}(R)-1\le(d-1)q+\frac{[d-9]_+}{8(d-2)q}$.
For $k=4$, the polynomial bound in \cref{comp:rank-three-support-free}, with palette $d-1$, yields
\[
 D_{3,d-1}(R)-1\le\frac{3}{d-3}\binom{d-1}3\left(q^2+\frac{1}{3(d-2)}\right)+\frac{d-2}{4}q+1.
\]
For $k\ge5$, \cref{prop:shadow-profile} and $\sqrt{1+x}\le1+\frac{x}{2}$ for $x\ge0$ give
\begin{small}
\begin{align*}
D_{s,d-1}(R)-1\le\frac{s}{d-k+1}\binom{d-1}s\left(q^{s-1}+\frac{s-1}{6(d-2)}q^{s-3}
+\frac{q^{s-2}}{2(d-1)}+\frac{25(s-1)q^{s-4}}{12(d-1)(d-2)}\right)+B_{d-k}(d-1).
\end{align*}
\end{small}
Since $M=\binom dk p_H^kv^k$, $q=p_Hy^{\frac{1}{s}}$ and
$t=\frac{k}{d-k+1}$, we have
\[
 \frac{dp^2}{tM}\frac{s}{d-k+1}\binom{d-1}s q^{s-j}=s v^{2-k}p_H^{1-j}y^{1-\frac{j}{s}}\qquad(j=1,2,3,4).
\]
By $M = v^k \left( \binom{d}{k} p_H^k \right) = v^k H$ and $p^2 = v^2 p_H^2$, the contribution of the head satisfies
\[
 \frac{dp^2C_d(N,k-1)}{tM}=v^{2-k}\frac{dp_H^2C_d(N,k-1)}{tH}\le v^{2-k}(N+E)
\]
by the definition of $E$.
Multiplying the remainder bounds by $\frac{dp^2}{tM}$ and using $v^{2-k}\le1$ in their nonnegative error terms, we obtain
\begin{small}
\begin{align}\label{Equatiom=DP2DKDM}
\frac{dp^2(D_{k,d}(M)-1)}{tM} = \frac{dp^2 C_d(N,k-1)}{tM} +\frac{dp^2(D_{k-1,d-1}(R)-1)}{tM}
\le v^{2-k}(N+E+sy^{1-\frac{1}{s}})+\mathcal T(y).
\end{align}
\end{small}
We now explain how $\mathcal T(y)$ is derived in \eqref{Equatiom=DP2DKDM}.
For $k=3$, by $tM = \left( \frac{3}{d-2} \right) \cdot \left( \frac{d(d-1)(d-2)}{6} p^3 \right)= \frac{1}{2} d(d-1) p^3$, 
the two error bounds are obtained from
\[
 \frac{dp^2}{tM}\frac{1}{2}=\frac{1}{(d-1)p},\qquad\frac{dp^2}{tM}\frac{[d-9]_+}{8(d-2)q}
 =\frac{v^{-1}[d-9]_+}{4(d-1)(d-2)p_H^2\sqrt y}.
\]
For $k=4$, the three errors, after omitting $v^{-2}\le1$, are
\[
 \frac{1}{(d-2)p_H^2},\qquad\frac{3y^{\frac{1}{3}}}{2(d-1)p_H},\qquad\frac{6}{(d-1)(d-2)p_H^2}.
\]
Their sum is $\mathcal T(y)$. For $k\ge5$, the first three terms
of $\mathcal T(y)$ follow from the preceding identity with
$j=3,2,4$, respectively. The support term follows from
\[
 \frac{dp^2B_{d-k}(d-1)}{tM}
 =v^{2-k}\frac{dB_{d-k}(d-1)}{t\binom dk}p_H^{2-k}.
\]

\textbf{Step 2: We prove the bound for $0<y\le1$.}
From the arithmetic--geometric mean inequality \eqref{Equation=Arith-Geometr}, one has 
\[
 v^{2k-2}-1=(v^2-1)\sum_{j=0}^{k-2}v^{2j}\ge (v^2-1)(k-1) \sqrt[k-1]{v^{0+2+4+\dots+(2k-4)}}=(k-1)v^{k-2}(v^2-1).
\]
Equivalently,
\[
 \left(1+\frac{s}{k}(v^k-1)\right)(1-v^{2-k})\ge\frac{s-1}{k}(v^k-1).
\]
Indeed, multiplying the difference of the two sides by $kv^{k-2}$ yields $v^{2k-2}-1-(k-1)v^{k-2}(v^2-1)$.
Since $v^k-1=\frac{ky}{dp_H}$, $N\ge dp_H$, (by $\delta_H\geq 0$), $E\ge0$ and
$y^{1-\frac{1}{s}}\ge y$, it follows that
\begin{align*}
(N+E+sy^{1-\frac{1}{s}})(1-v^{2-k}) & \ge(dp_H+sy)(1-v^{2-k})
\\ & =dp_H\left(1 + \frac{sy}{dp_H}\right)(1-v^{2-k})
\\ & = dp_H \left(1+\frac{s}{k}(v^k-1)\right)(1-v^{2-k})
\\ & \ge dp_H\cdot \frac{s-1}{k}(v^k-1) =(s-1)y.
\end{align*}
Therefore, we obtain
$$v^{2-k}(N+E+sy^{1-\frac{1}{s}}) \le N+E+sy^{1-\frac{1}{s}} - (s-1)y.$$
Together with Step 1 and $J(y)=sy^{1-\frac{1}{s}}-(s-1)y$, this proves the first bound.

\textbf{Step 3: We prove the bound for $0<y<\frac{p_H}{m}$.}
It is clear that the function $f(y)=y^{1-\frac{1}{s}}$ is concave.
Therefore, we have
$$sy^{1-\frac{1}{s}}\le f(1)+f'(1)(y-1)=1+(s-1)y.$$
Thus we obtain $v^{2-k}(N+E+sy^{1-\frac{1}{s}})\le v^{2-k}(N+E+1+(k-2)y)$.
Since $v^{2-k}-1\le0$, $N+E+1\ge dp_H$ and
$y=\frac{dp_H(v^k-1)}{k}$, we have
\begin{align*}
 v^{2-k}(N+E+1+(k-2)y)-(N+E+1)
 &=(v^{2-k}-1)(N+E+1)+(k-2)yv^{2-k}\\
 & \le dp_H(v^{2-k}-1)+dp_H \frac{k-2}{k} (v^2 - v^{2-k}) \\
 &\le dp_H\left(\frac{2}{k} v^{2-k}+\frac{k-2}{k}v^2-1\right).
\end{align*}
The derivatives of the function $G(v)=\frac{2}{k} v^{2-k}+\frac{k-2}{k}v^2$ are
\[
 G'(v)=\frac{2(k-2)}{k}(v-v^{1-k}),\qquad
 G''(v)=\frac{2(k-2)}{k}(1+(k-1)v^{-k})\le2(k-2)\quad(v\ge1).
\]
Since $G(1)=1$ and $G'(1)=0$, integration twice gives $G(v) - 1 \le \frac{1}{2} \cdot \max(G'') \cdot (v-1)^2 = (k-2)(v-1)^2$.
From the bound $dp_H(v-1)=d(p-p_H)\le y$, one has 
$$dp_H(G(v)-1) \le dp_H \cdot (k-2)(v-1)^2 \le dp_H(k-2) \left( \frac{y}{dp_H} \right)^2 = \frac{(k-2)y^2}{dp_H}.$$
Therefore, we obtain
$$v^{2-k}(N+E+sy^{1-\frac{1}{s}})\le v^{2-k}(N+E+1+(k-2)y) \le (N+E+1) + \frac{(k-2)y^2}{dp_H}.$$
This proves the second bound by \eqref{Equatiom=DP2DKDM}.
\end{proof}

In the remaining comparisons, we retain the notation $J(y)$ and $\mathcal T(y)$ from \cref{comp:profile-remainder}.

\begin{lemma}\label{comp:cubic-head}
For $k=3$, $d\ge5$ and $m\ge2$, the canonical head satisfies
\[
 d\delta_H<\frac{31}{240}\frac{d\theta}{p_H},\qquad E<\frac{9}{40dp_H^2}.
\]
\end{lemma}
\begin{proof}
Set $\mu_H=\frac{N}{d}$ and $A_H=\frac{C_d(N,2)}{tH}$.
Let $b_1,b_2,b_3$ be the normalized cubic derivative roots of the balanced tuple, and write $v_j=\frac{1}{3}\sum_{i=1}^{3}(b_i-\mu_H)^j$ for $j=2,3$. 
The formulas \eqref{eq:balanced-head-moments} apply with $x=\nu$, $p=p_H$ and $\mu=\mu_H$. 
Thus, with $V=\nu(1-\nu)$, we have $v_2=\theta V$ and $v_3=\frac{\theta V(1-2\nu)}{d-2}$.

\textbf{Step 1: We estimate $\delta_H$.}
Let $y_i=b_i-\mu_H$. 
By $(y_1+y_2+y_3)^2=0 = (y_1^2+y_2^2+y_3^2) + 2(y_1y_2+y_2y_3+y_3y_1)$, we have
$y_1y_2 + y_2y_3 + y_3y_1 = -\frac{3}{2}v_2$.
By $y_1^3+y_2^3+y_3^3 - 3y_1y_2y_3 = (y_1+y_2+y_3)(y_1^2+y_2^2+y_3^2 - y_1y_2 - y_2y_3 - y_3y_1)=0$, we get
$y_1y_2y_3 = v_3$.
The elementary symmetric functions of $b_1,b_2,b_3$ yield
\begin{align*}
e_3(b) = b_1 b_2 b_3 &= (\mu_H + y_1)(\mu_H + y_2)(\mu_H + y_3)
\\ & = \mu_H^3 + (y_1+y_2+y_3)\mu_H^2 + (y_1y_2 + y_2y_3 + y_3y_1)\mu_H + y_1y_2y_3
\\ & = \mu_H^3 - \frac{3\mu_H v_2}{2} + v_3.
\end{align*}
By \cref{Lemma-MU-P-A}, we have
$$e_3(b) = b_1 b_2 b_3 = \frac{H}{\binom{d}{3}} = p_H^3.$$
Thus we obtain
\begin{align}\label{Equation=Sect8=3H3PH3}
p_H^3=\mu_H^3-\frac{3\mu_Hv_2}{2}+v_3,
\end{align}
i.e.,
\begin{align*}
\mu_H^3 - p_H^3 = (\mu_H - p_H)(\mu_H^2 + \mu_H p_H + p_H^2)=\frac{3\mu_Hv_2}{2}+v_3.
\end{align*}
Since $\delta_H=\mu_H-p_H$, $v_2=\theta V$, and $v_3=\frac{\theta V(1-2\nu)}{d-2}$, one has
\[
 \delta_H(\mu_H^2+\mu_Hp_H+p_H^2)=\frac{3}{2}\mu_H\theta V-\frac{\theta V(1-2\nu)}{d-2}.
\]

Since $\mu_H^2+\mu_Hp_H+p_H^2\ge3\mu_Hp_H$, $d\ge5$, and $\mu_H\ge2$, we obtain
\begin{align*}
\frac{p_H \delta_H}{\theta}\leq\frac{\delta_H(\mu_H^2+\mu_Hp_H+p_H^2)}{3\mu_Hp_H}\cdot\frac{p_H}{\theta}
& \le \frac{1}{3\mu_H} \left( \frac{3}{2}\mu_H V - \frac{V(1-2\nu)}{d-2} \right) = \frac{V}{2} - \frac{V(1-2\nu)}{3\mu_H(d-2)}
\\ & \le\frac{V}{2}+\frac{V|1-2\nu|}{18}.
\end{align*}
Since $V=\nu(1-\nu)= \frac{1 - (1-2\nu)^2}{4}$, $V\leq \frac{1}{4}$, we have
$$\frac{V}{2}+\frac{V|1-2\nu|}{18}\le\frac{1 - (1-2\nu)^2}{8}+\frac{|1-2\nu|}{72}
=\frac{1}{8}+\frac{1}{2592}-\frac{(|1-2\nu|-\frac{1}{18})^2}{8}\le \frac{1}{8}+\frac{1}{2592}<\frac{31}{240}.$$
Therefore, we get $\frac{p_H \delta_H}{\theta}< \frac{31}{240}$.
This proves the first assertion.

\textbf{Step 2: We estimate $E$.}
That is
$$E = \left[ d \left( \frac{p_H^2 C_d(N,k-1)}{tH} - \frac{N}{d} \right) \right]_+=[d(p_H^2 A_H - \mu_H)]_+.$$
Similarly, we can obtain $e_2(b) = 3\mu_H^2 - \frac{3}{2}v_2 = 3(\mu_H^2 - \frac{v_2}{2})$.
It follows form \cref{Lemma-MU-P-A} that  
$$A_H=\frac{C_d(N,2)}{tH}=\frac{1}{3} \left( \frac{1}{b_1} + \frac{1}{b_2} + \frac{1}{b_3} \right)=\frac{e_2(b)}{3e_3(b)}.$$
Thus we get
$$p_H^2A_H=p_H^2 \frac{e_2(b)}{3e_3(b)}= \frac{e_2(b)}{3 p_H^2}=\frac{\mu_H^2-\frac{v_2}{2}}{p_H}.$$
By substituting $p_H=\mu_H-\delta_H$ into the identity \eqref{Equation=Sect8=3H3PH3}, one has 
$$(\mu_H - \delta_H)^3 = \mu_H^3 - 3\mu_H^2\delta_H + 3\mu_H\delta_H^2 - \delta_H^3=\mu_H^3-\frac{3\mu_Hv_2}{2}+v_3,$$
i.e.,
$$\frac{v_2}{2}=\mu_H\delta_H-\delta_H^2+\frac{\delta_H^3}{3\mu_H}+\frac{v_3}{3\mu_H}.$$
Therefore, we obtain
\[
 p_H^2A_H-\mu_H= \frac{\mu_H^2-\frac{v_2}{2} - \mu_H p_H}{p_H}
 =\frac{\mu_H\delta_H-\frac{v_2}{2}}{p_H}=\frac{\delta_H^2-\frac{\delta_H^3}{3\mu_H}-\frac{v_3}{3\mu_H}}{p_H}.
\]
Therefore, we have
$$E=[d(p_H^2 A_H - \mu_H)]_+\le \frac{d}{p_H} \left( \delta_H^2 + \frac{\vert{}v_3\vert{}}{3\mu_H} \right)
= \frac{d}{p_H} \left( \delta_H^2 + \frac{\theta V\vert{}1-2\nu\vert{}}{3(d-2)\mu_H} \right).$$

By \cref{hd:head-alignment}, we have $\delta_H \le \frac{\theta\nu(1-\nu)}{2m}\le\frac{\theta}{8m}$, i.e., $\delta_H^2 \le \frac{\theta^2}{64m^2}$.
Let $x = \vert{}1-2\nu\vert{}$. Then $x^2 = 1 - 4(\nu - \nu^2)$ and $0\le x\le1$.
We define the function $f(x) = V \cdot x = \frac{1-x^2}{4} \cdot x = \frac{x - x^3}{4}$.
A simple analysis yields
$$V\vert{}1-2\nu\vert{}=f(x) \le f\left( \frac{1}{\sqrt{3}}\right)= \frac{1}{6\sqrt{3}}$$
These bounds imply
\[
 E\le\frac{d}{p_H}\left(\frac{\theta^2}{64m^2}+\frac{\theta}{18\sqrt3(d-2)\mu_H}\right).
\]
Furthermore, we obtain 
\[
\frac{dp_H^2E}{9}\le\frac{d^2\theta^2p_H}{576m^2}+\frac{d^2\theta p_H}{162\sqrt3(d-2)\mu_H}
<\frac{25}{3072}+\frac{5}{324}<\frac{1}{40}.
\]
The above result uses the following inequalities
\begin{small}
\begin{align*}
\frac{p_H}{m^2}\le\frac{m+1}{m^2}\le\frac{3}{4},\quad d^2\theta^2=\left(\frac{2d}{d-1}\right)^2\le \left(\frac{5}{2}\right)^2=\frac{25}{4}, \quad \frac{d^2\theta}{d-2} = \frac{2d^2}{(d-1)(d-2)}\le\frac{25}{6}, \quad p_H\le\mu_H,
\end{align*}
\end{small}
and $\frac{1}{\sqrt3}<\frac{3}{5}$.
Therefore, $E<\frac{9}{40dp_H^2}$. 
This completes the proof.
\end{proof}

\begin{lemma}\label{comp:lower-head}
Suppose $k\ge4$, $d\ge k+1$ and $p_H\ge4$.
In the canonical notation,
\[ E<\frac{(k-1)^2}{9dp_H^2},\qquad d\delta_H\le\frac{589}{4608}\frac{d\theta}{p_H}.
\]
If $p>d\theta$ and $p\ge4$, then 
$$m\ge\max(4,k-1),\quad \frac{k-1}{p_H}\le1,\quad E<\frac{1}{54},\quad \text{and}\quad d\delta_H<\frac{1}{5}.$$
\end{lemma}
\begin{proof}
Set $\mu_H=\frac{N}{d}$ and $A_H=\frac{C_d(N,k-1)}{tH}$.
Let $b_1,\ldots,b_k$ be the normalized degree-$k$ derivative roots of the balanced tuple, and write $v_j=k^{-1}\sum_{i=1}^{k}(b_i-\mu_H)^j$ for $j=2,3,4$.
The data in \eqref{eq:balanced-head-moments} apply with $x=\nu$, $p=p_H$, $A=A_H$ and $\mu=\mu_H$; $\eta$ and $g$ have the values
specified there. 
Thus $b_i\in[m,m+1]$ for $1\le i\le k$, and $V=\nu(1-\nu)$.
Since $p_H\ge4$, we have $m=\lfloor p_H\rfloor\ge4$.

\textbf{Step 1: We bound the $v_3$ and $v_4$.}
The coefficient $g$ satisfies $g\le1$ and $g=\frac{(k-2)(k-3)(d-1)}{(k-1)(d-2)(d-3)}$.
Since $\frac{(k-2)(k-3)}{k-1}=\frac{k^2-5k+6}{k-1} = k - 4 + \frac{2}{k-1}$, 
we have $g = \frac{f(k)}{f(d)}$, where $f(x) = x - 4 + \frac{2}{x-1}$.
Its derivative is $f'(x) = 1 - \frac{2}{(x-1)^2}>0$.
This shows that $f(x)$ is positive and increasing for $x\geq 4$.
By $d \ge k+1 > k$, we have $g\leq 1$.
Moreover, we get $(d-2)g = f(k) \cdot \frac{d-1}{d-3}>f(k)=k-4+\frac{2}{k-1}$.
Consequently, 
$$k - (d+6)g = k - (d-2)g - 8g< k-(k-4)-\frac{2}{k-1}-8g<4-8g.$$ 
Using \eqref{eq:balanced-head-moments}, we deduce
$$\frac{v_4}{\theta^2} = gV + \frac{k-(d+6)g}{2}V^2\le gV+(2-4g)V^2
 =2V^2+gV(1-4V)\le V-2V^2\le\frac{1}{8}.$$
Here $0\le V\le\frac{1}{4}$ implies $1-4V\ge0$, so $g\le1$ permits the second inequality. 
The function $V-2V^2$ is increasing on this interval and equals $\frac{1}{8}$ at $V=\frac{1}{4}$.

According to $V|1-2\nu|\le\frac{1}{6\sqrt3}<\frac{1}{10}$ and $\eta\le\theta$ (from \cref{Lemma-MU-P-A}), 
Equation \eqref{eq:balanced-head-moments} yields
$v_3 = \theta\eta V(1-2\nu)<\frac{\theta^2}{10}$.
Therefore, we have
$$-\frac{v_3}{3}<\frac{\theta^2}{30}.$$

\textbf{Step 2: We estimate $E$.}
Set $t_i=\frac{b_i-\mu_H}{\mu_H}$ for $1\le i\le k$.
Integrating both sides of the equation:
$$\frac{1}{1+u} = 1 - u + u^2 - \frac{u^3}{1+u},$$
we obtain:
$$\int_0^{t_i} \frac{1}{1+u} \,du =\int_0^{t_i} (1 - u + u^2) \,du - \int_0^{t_i} \frac{u^3}{1+u} \,du,$$
i.e., 
$$\log(1+t_i)=t_i - \frac{t_i^2}{2} + \frac{t_i^3}{3}-\int_0^{t_i} \frac{u^3}{1+u} \,du.$$
Clearly, whether $t_i\geq 0$ or $t_i<0$, we have $\int_0^{t_i} \frac{u^3}{1+u} \,du\geq 0$.
Since $1+u \geq\min(1, 1+t_i)$ and
$1 + t_i = 1 + \frac{b_i - \mu_H}{\mu_H} = \frac{b_i}{\mu_H}\geq\frac{m}{\mu_H}$
Therefore, we obtain
$$0\le t_i-\frac{t_i^2}{2}+\frac{t_i^3}{3}-\log(1+t_i)
 =\int_0^{t_i}\frac{u^3}{1+u}\,du \leq  \int_0^{t_i} \frac{u^3}{m/\mu_H} \,du = \frac{\mu_H}{m} \int_0^{t_i} u^3 \,du \le\frac{\mu_Ht_i^4}{4m}.$$
At this step, we use only the left-hand side of the above inequality.
 
Our goal is to obtain an upper bound for
$$E=[d(p_H^2 A_H - \mu_H)]_+=d\mu_H \left[ \frac{p_H^2 A_H}{\mu_H} - 1 \right]_+.$$
If $\log\left(\frac{p_H^2A_H}{\mu_H}\right)\le0$, then $E=0$.
We now consider $\log\left(\frac{p_H^2A_H}{\mu_H}\right)>0$.
Since 
\begin{align*}
\log\left(\frac{p_H^2A_H}{\mu_H}\right)=\log\left( \mu_H A_H \cdot \left(\frac{p_H}{\mu_H}\right)^2 \right) &= \log(\mu_H A_H) - 2\log\frac{\mu_H}{p_H}
\\ & \le \mu_HA_H-1- 2\log\frac{\mu_H}{p_H},\quad (\text{By } \log x\le x-1.)
\end{align*}
We estimate the value of the right-hand side of the above inequality.
From \cref{Lemma-MU-P-A}, one has  
\begin{align*}
A_H =\frac{C_d(N,k-1)}{tH}& = \frac{1}{k}\sum_{i=1}^k \frac{1}{b_i} = \frac{1}{\mu_H} \frac{1}{k} \sum_{i=1}^k \frac{1}{1+t_i}
\\ &=\frac{1}{\mu_H} \frac{1}{k} \sum_{i=1}^k\left( 1-t_i+t_i^2-t_i^3+\frac{t_i^4}{1+t_i}\right)
\\ & \le\frac{1}{\mu_H}\left(1+0+\frac{v_2}{\mu_H^2}- \frac{v_3}{\mu_H^3}+ \frac{1}{k} \sum_{i=1}^k\frac{\mu_H}{m} t_i^4\right)\quad\left(\text{By } 1 + t_i\geq\frac{m}{\mu_H}.\right)
\\ & =\frac{1}{\mu_H}\left(1+0+\frac{v_2}{\mu_H^2}- \frac{v_3}{\mu_H^3}+ \frac{\mu_H}{m} \frac{v_4}{\mu_H^4}\right).
\end{align*}
Thus we have 
$$\mu_HA_H-1\le\frac{v_2}{\mu_H^2}-\frac{v_3}{\mu_H^3}+\frac{v_4}{m\mu_H^3}.$$
According to $\log(1+t_i) \le t_i - \frac{t_i^2}{2} + \frac{t_i^3}{3}$, we obtain
$$\frac{1}{k}\sum_{i=1}^k \log(1+t_i) = \frac{1}{k}\sum_{i=1}^k \log b_i - \log \mu_H = \log p_H - \log \mu_H\le 0 - \frac{v_2}{2\mu_H^2} + \frac{v_3}{3\mu_H^3}.$$
Therefore, we get
$$\log\frac{\mu_H}{p_H}\ge\frac{v_2}{2\mu_H^2}-\frac{v_3}{3\mu_H^3}.$$
From the two bounds above, we obtain
\begin{align*}
\log\left(\frac{A_H \cdot p_H^2}{\mu_H}\right) &\le \mu_HA_H-1- 2\log\frac{\mu_H}{p_H}
\\ & \le \frac{v_2}{\mu_H^2}-\frac{v_3}{\mu_H^3}+\frac{v_4}{m\mu_H^3}-2\left( \frac{v_2}{2\mu_H^2}-\frac{v_3}{3\mu_H^3}\right)
\\ & =-\frac{v_3}{3\mu_H^3}+\frac{v_4}{m\mu_H^3} 
\\ & \le \frac{\theta^2}{30\mu_H^3}+\frac{v_4}{m\mu_H^3} \quad \left(\text{By } -\frac{v_3}{3}<\frac{\theta^2}{30} \text{ in Step 1}.\right)
\\ & \le \frac{\theta^2}{30\mu_H^3}+\frac{\theta^2}{32\mu_H^3} \quad \left(\text{By }     \frac{v_4}{m}\le\frac{\theta^2}{8m}\le\frac{\theta^2}{32}  \text{ in Step 1}. \right)
\\ &<\frac{\theta^2}{15\mu_H^3}\le\frac{1}{960}. \quad \left(\text{By }  \theta\le1; \mu_H\ge p_H\ge4 .\right)
\end{align*}
We now consider $0<\log\left(\frac{ A_H \cdot p_H^2}{\mu_H}\right)<\frac{\theta^2}{15\mu_H^3}\le\frac{1}{960}$.
Thus we obtain
\begin{align*}
\frac{p_H^2 A_H}{\mu_H} - 1 &=\exp\left(\log\left(\frac{p_H^2A_H}{\mu_H}\right)\right)-1
\\& \leq\frac{1}{1-\log\left(\frac{p_H^2A_H}{\mu_H}\right)}\cdot \log\left(\frac{p_H^2A_H}{\mu_H}\right)\quad \left(\text{By }e^x - 1 < \frac{x}{1-x}. \right)
\\ & < \frac{1}{1-1/960} \cdot \log\left(\frac{p_H^2A_H}{\mu_H}\right)
\\ & < \frac{1}{1-1/960} \cdot\frac{\theta^2}{15\mu_H^3}= \frac{960}{959} \frac{\theta^2}{15\mu_H^3}.
\end{align*}
We derive the following upper bound on $E$:
\[
 E=d\mu_H \left[ \frac{p_H^2 A_H}{\mu_H} - 1
 \right]_+<\frac{960}{959}\frac{d\theta^2}{15\mu_H^2}\le\frac{960}{959}\frac{d(k-1)^2}{15(d-1)^2p_H^2}\qquad (p_H\le\mu_H).
\]
Since $\frac{d}{d-1}\le\frac{5}{4}$, we have
\[
E<\frac{960}{959}\frac{1}{15}\left(\frac{5}{4}\right)^2\frac{(k-1)^2}{dp_H^2}
=\frac{100}{959}\frac{(k-1)^2}{dp_H^2}<\frac{(k-1)^2}{9dp_H^2}.
\]

\textbf{Step 3: We estimate $\delta_H$.}
In fact, we need to find an upper bound for $\frac{p_H\delta_H}{\theta}$.
By $1-e^{-x}\le x$ for $x\ge0$, we have
$$1 - e^{-\log(\mu_H/p_H)} = 1 - \frac{p_H}{\mu_H} = \frac{\mu_H - p_H}{\mu_H}=\frac{\delta_H}{\mu_H}\le \log\frac{\mu_H}{p_H}.$$
It follows that $\delta_H\le\mu_H\log\frac{\mu_H}{p_H}$.
Recall from Step 2 that 
$$t_i - \frac{t_i^2}{2} + \frac{t_i^3}{3} - \log(1+t_i) \le \frac{\mu_H t_i^4}{4m}.$$
We sum both sides of the above inequality and obtain
$$\frac{1}{k}\sum_{i=1}^k t_i - \frac{1}{2k}\sum_{i=1}^k t_i^2 + \frac{1}{3k}\sum_{i=1}^k t_i^3 - \frac{1}{k}\sum_{i=1}^k \log(1+t_i) \le \frac{\mu_H}{4m} \cdot \frac{1}{k}\sum_{i=1}^k t_i^4.$$
By $\frac{1}{k}\sum_{i=1}^k \log(1+t_i) = \frac{1}{k}\sum_{i=1}^k (\log b_i - \log \mu_H)$, we obtain
$$0 - \frac{v_2}{2\mu_H^2} + \frac{v_3}{3\mu_H^3} - \left( -\log\frac{\mu_H}{p_H} \right) \le \frac{\mu_H}{4m} \cdot \frac{v_4}{\mu_H^4},$$
i.e., 
\[
\log\frac{\mu_H}{p_H}\le\frac{v_2}{2\mu_H^2}-\frac{v_3}{3\mu_H^3}+\frac{v_4}{4m\mu_H^3}.
\]
Since $p_H\le\mu_H$ and $m,\mu_H\ge4$, it follows that
\begin{align*}
 \frac{p_H\delta_H}{\theta}&\le \frac{p_H}{\theta} \mu_H\log\frac{\mu_H}{p_H} 
 \le \frac{p_H}{\theta} \left( \frac{v_2}{2\mu_H}-\frac{v_3}{3\mu_H^2}+\frac{v_4}{4m\mu_H^2} \right)
 \le \frac{1}{\theta} \left( \frac{v_2}{2}-\frac{v_3}{3\mu_H}+\frac{v_4}{4m\mu_H} \right)
\end{align*}
By $v_2=\theta V$, $|v_3|=\theta\eta V|1-2\nu|$ with $\eta\le1$ and $\mu_H\ge4$, and
$v_4\le\theta^2(V-2V^2)$ with $m\mu_H\ge16$, we have
\begin{align*}
\frac{p_H\delta_H}{\theta}&\le \frac{V}{2}+ \frac{\eta V\vert{}1-2\nu\vert{}}{3\mu_H} + \frac{\theta(V-2V^2)}{4m\mu_H}
\le\frac{V}{2}+\frac{V|1-2\nu|}{12}+\frac{V-2V^2}{64}
\\ &\le\frac{V}{2}+\frac{|1-2\nu|}{48}+\frac{1}{512} \qquad \left(\text{By }  V \le \frac{1}{4}.\right)
\\ &=\frac{589}{4608}-\frac{(|1-2\nu|-\frac{1}{12})^2}{8} \qquad \left(\text{By } \frac{V}{2}=\frac{1-|1-2\nu|^2}{8} \text{ or } V=\nu(1-\nu).\right)
\\ & \le\frac{589}{4608}.
\end{align*}
Therefore, we obtain $d\delta_H\le\frac{589}{4608}\frac{d\theta}{p_H}$.
This proves the bound on $d\delta_H$.

\textbf{Step 4: We now prove the last assertion of the lemma.}
According to $C_d(N, k) \le M < C_d(N+1, k)$, $C_d(N, k) = \binom{d}{k} p_H^k$, and $M = \binom{d}{k} p^k$, set $C_d(N+1, k) = \binom{d}{k} p_{H'}^k$.
We have
$$p_H \le p < p_{H'}\leq \mu_{H'} = \frac{N+1}{d} = \mu_H + \frac{1}{d}$$ 
If $p>d\theta=k-1+\theta$, we have $\mu_H + \frac{1}{d} > k - 1 + \theta$.
Since $\mu_H = m + \frac{r}{d}$ for some $0\leq r\leq d-1$, it follows that
$$k - 1 + \theta< \mu_H + \frac{1}{d} = m + \frac{r+1}{d}\leq m+1.$$
Therefore, we have $m>k-2$, i.e., $m\ge k-1$. We proved $m\geq \max\{4,k-1\}$.
Since $p_H\geq m\geq k-1$, we get $\frac{k-1}{p_H}\le1$. 
By $d\geq 5$, we obtain 
$$d\delta_H\le\frac{589}{4608}\frac{d}{d-1} \frac{k-1}{p_H} \le\frac{589}{4608}\cdot\frac{5}{4}\cdot\frac{k-1}{p_H}<\frac{1}{5}.$$
When $k\geq 5$, we know that $d \ge k+1 \ge 6$. 
Then we have
$$E < \frac{1}{9d} \times \left( \frac{k-1}{p_H} \right)^2< \frac{1}{9 \times 6} \times 1^2 = \frac{1}{54}.$$
When $k=4$, we know that $d=5$ and $\frac{k-1}{p_H} = \frac{3}{p_H} \le \frac{3}{4}$.
Then we have
$$E < \frac{1}{9 \times 5} \times \left(\frac{3}{4}\right)^2 = \frac{1}{80}<\frac{1}{54}.$$
This completes the proof.
\end{proof}

Recall the definition given at the beginning of \cref{sec:adjacent-comparisons}:
$$M=e_k(\lambda),\qquad K=e_{k-1}(\lambda),\qquad p=\left(\frac{M}{\binom dk}\right)^{1/k}, \qquad S=e_1(\lambda).$$
At the start of this subsection, we introduced the following notation.
Let $N$ be the leading index in the colored canonical expansion of $M$, and write
\[
 H=C_d(N,k),\qquad R=M-H,\qquad p_H=\left(\frac{H}{\binom dk}\right)^{\frac{1}{k}}.
\]

\begin{proposition}\label{hd:trace-gap-two}
With the canonical notation above, suppose that either $k=3$, $d\ge5$, $p\ge\frac{5}{2}=d\theta$, or $4\le k<d$, $p\ge4$, $p>d\theta$.
Suppose that the smallest root is at most $1$ and $S\ge N+2$. Then $K>D_{k,d}(M)-1$.
\end{proposition}
\begin{proof}
Let $a=(\lambda_1,\ldots,\lambda_d)$. We need to prove $e_{k-1}(a) > D_{k,d}(M) - 1$.
Let $b_1,\ldots,b_k$ be the normalized degree-$k$ derivative roots of this tuple.
In the proof of \cref{prop:adjacent-discriminant}, we know that $\frac{e_j(b)}{\binom{k}{j}} = \frac{e_j(a)}{\binom{d}{j}}$. 
When $j=k$, we have $e_k(b) = \frac{e_k(a)}{\binom{d}{k}} = \frac{M}{\binom{d}{k}} = p^k$.
When $j=k-1$, we have $\frac{e_{k-1}(b)}{k} = \frac{e_{k-1}(a)}{\binom{d}{k-1}}$.
Let $A$ be the reciprocal mean of the roots of its normalized degree-$k$ derivative. 
Therefore, we obtain 
$$A = \frac{1}{k}\sum_{i=1}^k \frac{1}{b_i} = \frac{e_{k-1}(b)}{k e_k(b)} = \frac{\binom{d}{k}}{\binom{d}{k-1}} \frac{e_{k-1}(a)}{M} = \frac{e_{k-1}(a)}{tM}=\frac{K}{tM}.$$
Equivalently, it suffices to prove $A >\frac{D_{k,d}(M)-1}{tM}$.

Set $s=k-1$. We first prove the bounds needed for $\mathcal T(y)$ and $E+\mathcal T(y)$.

(i): If $k=3$, then $m\ge k-1=2$, $p_H\ge m\ge 2$ and $d\theta=\frac{2d}{d-1}\le\frac{5}{2}$. 
Form \cref{hd:head-alignment}, we have 
$$d\delta_H \le \frac{d\theta\nu(1-\nu)}{2m}\le\frac{d\theta}{8m}\le\frac{5}{32}<\frac{1}{5};$$ 
By \cref{comp:profile-remainder}, one has $$E<\frac{9}{40dp_H^2}\le\frac{9}{800};$$
By \cref{comp:cubic-head} and $p\geq d\theta=\frac{2d}{d-1}$, it follows that 
$$\mathcal{T}(y) = \frac{1}{(d-1)p}\le \frac{1}{(d-1)\cdot\frac{2d}{d-1}} \le \frac{1}{10}.$$
In particular, $E+\mathcal T(y)<\frac{1}{5}$.

(ii): If $k\ge4$, the conditions $p\ge4$ and $p>d\theta>s$ imply $m\ge\max(4,s)$ and $\frac{s}{p_H}\le1$.
By \cref{comp:lower-head}, we have
\[
 E<\frac{1}{54}<\frac{1}{48},\qquad d\delta_H<\frac{1}{5}.
\]
Recall that $y$ was defined at the beginning of this subsection: $y=\frac{dp_H\tau}{k}$.
The canonical inequality $y<\frac{p_H}{m}$ implies
\[
 \frac{y^\gamma}{p_H^j}\le\frac{1}{m^j} \qquad(0\le\gamma\le1,\ j\ge1).
\]
For $y\le1$, this follows from $p_H\ge m$. For $y>1$, this follows from $y^\gamma\le(\frac{p_H}{m})^\gamma\le(\frac{p_H}{m})^j$.

\textbf{Case (ii)-1:} If $k\ge5$, we consider an upper bound for
\begin{align*}
\mathcal T(y)=\frac{s(s-1)y^{1-\frac{3}{s}}}{6(d-2)p_H^2}+\frac{sy^{1-\frac{2}{s}}}{2(d-1)p_H}
       +\frac{25s(s-1)y^{1-\frac{4}{s}}}{12(d-1)(d-2)p_H^3}+\frac{dB_{d-k}(d-1)}{t\binom{d}{k}}p_H^{2-k}.
\end{align*}
For the first term, we have
$$\frac{s(s-1)y^{1-\frac{3}{s}}}{6(d-2)p_H^2} \le \frac{s(s-1)}{6(d-2)m^2}\le\frac{s(s-1)}{6(d-2)s^2} \le \frac{s-1}{6s^2}, \quad (d>k=s+1).$$
For the second term, we have 
$$\frac{sy^{1-\frac{2}{s}}}{2(d-1)p_H} \le \frac{s}{2(d-1)m}\le \frac{s}{2(d-1)s}= \frac{1}{2(d-1)}.$$
For the third term, we have 
$$\frac{25s(s-1)y^{1-\frac{4}{s}}}{12(d-1)(d-2)p_H^3}\le \frac{25s(s-1)}{12(d-1)(d-2)m^3}\le \frac{25s(s-1)}{12(d-1)(d-2)s^3}
\le\frac{25(s-1)}{12(s+1)s^3},\quad (d>k=s+1).$$
For the fourth term, it follows from \cref{hd:support} that
\[
 \frac{dB_{d-k}(d-1)}{t\binom{d}{k}}\le\frac{9d\theta}{35}=\frac{9d}{35}\cdot\frac{s}{d-1}\le\frac{54s}{175},
\]
since $d\ge s+2\ge6$ and hence $\frac{d}{d-1}\le\frac{6}{5}$.
By $p_H^{2-k}=p_H^{1-s}\le s^{1-s}$, we have
$$\frac{dB_{d-k}(d-1)}{t\binom{d}{k}}p_H^{2-k}\le \frac{54}{175}s^{2-s}.$$
Therefore, we obtain
$$\mathcal T(y) \le\frac{s-1}{6s^2}+\frac{1}{2(d-1)}+ \frac{25(s-1)}{12(s+1)s^3}+\frac{54}{175}s^{2-s}.$$
The first, third and fourth bounds decrease for $s\ge4$, since their derivatives or logarithmic derivatives are
\[
 \frac{2-s}{6s^3}<0,\qquad \frac{2}{s^2-1}-\frac{3}{s}<0,\qquad \frac{2}{s}-1-\log s<0,
\]
respectively. Their values at $s=4$, together with $d\ge6$, therefore yield 
\[
 \mathcal T(y)\le\frac{1}{32}+\frac{1}{10}+\frac{5}{256}+\frac{27}{1400}<\frac{1}{32}+\frac{1}{10}+\frac{2}{48}.
\]
Consequently,
$E+\mathcal T(y)<\frac{1}{48}+\frac{1}{32}+\frac{1}{10}+\frac{2}{48}=\frac{31}{160}<\frac{1}{5}$.

\textbf{Case (ii)-2:} If $k=4$, then $d\geq 5$, $m\ge\max(4,s)$. Form \cref{comp:profile-remainder}, we get
\[
 \mathcal T(y)=\frac{d+5}{(d-1)(d-2)p_H^2}+\frac{3y^{\frac{1}{3}}}{2(d-1)p_H}\le\frac{5}{6m^2}+\frac{3}{2(d-1)m}
 \le\frac{5}{96}+\frac{3}{32}=\frac{7}{48}.
\]
Here $\frac{d+5}{(d-1)(d-2)}\le\frac{5}{6}$ for $d\ge5$.
Thus $E+\mathcal T(y)<\frac{1}{54}+\frac{7}{48}=\frac{71}{432}<\frac{1}{5}$ also in this case.

In view of \cref{comp:profile-remainder}, we aim to obtain an upper bound for $dp^2\frac{D_{k,d}(M)-1}{tM}$. 
Since the above equation already gives an upper bound for $E+\mathcal T(y)$, we now consider the remaining terms.
For every rank $k$ under consideration, by $y<\frac{p_H}{m}$, we have 
\[
 \frac{(s-1)y^2}{dp_H} <\frac{(s-1)p_H}{dm^2} <\frac{(s-1)(m+1)}{dm^2},
\]
since $b_i\in[m,m+1]$, ($p_H\le m+1$).
We know that $m\ge\max(4,s)$ and $d\geq 5$. 
For $s=2$, we have $\frac{(s-1)y^2}{dp_H}<\frac{(s-1)(m+1)}{dm^2}<\frac{3}{20}<\frac{1}{6}$.
For $s=3$, we have $\frac{(s-1)y^2}{dp_H}<\frac{(s-1)(m+1)}{dm^2}<\frac{1}{8}<\frac{1}{6}$.
For $s\ge4$, the inequalities $m\ge s$ and $d\ge6$ yield
$\frac{(s-1)y^2}{dp_H}<\frac{(s-1)(m+1)}{dm^2}\leq\frac{(m-1)(m+1)}{dm^2}<\frac{m^2}{dm^2} <\frac{1}{6}$.

Hence, taking all cases together, we obtain:
\[
d\delta_H<\frac{1}{5},\qquad E+\mathcal T(y)<\frac{1}{5},\qquad \frac{(s-1)y^2}{dp_H}<\frac{1}{6}.
\]
In particular, \cref{comp:profile-remainder} yields
\[
 dp^2\frac{D_{k,d}(M)-1}{tM}\le N+1+E+\frac{(s-1)y^2}{dp_H}+\mathcal T(y)<N+2.
\]

Note that $S$ denote the trace of the tuple $(\lambda_1,\ldots,\lambda_d)$.
We now apply the fixed-trace $S$ bound in \cref{thm:fixed-trace-envelope}.

(i): Suppose that $N+2$ is not feasible trace. Since the original trace $S\ge N+2$ is feasible, from \cref{prop:sharp-envelope-shape}, we obtain a first feasible trace $S_0$: $S\ge S_0>N+2$.
Since $p>1$, one has $M>\binom{d}{k}$, and $\binom{d}{k}$ corresponding tuple $(1,\ldots,1)$.
So this first trace is attained at $(1,Q^{d-1})$ for a unique $Q>1$, with $S_0=1+(d-1)Q$.
Recall that $A$ denote the reciprocal mean of the roots of its normalized degree-$k$ derivative. 
Its $k$-th coefficient satisfies
\[
 p^k=\frac{M}{\binom{d}{k}}=\frac{e_k(1,Q^{d-1})}{\binom dk}=\frac{\binom{d-1}{k}Q^k+\binom{d-1}{k-1}Q^{k-1}}{\binom{d}{k}}=\left(1-\frac{k}{d}\right)Q^k+\frac{k}{d}Q^{k-1}<Q^k.
\]
Thus $Q>p$. The normalized degree-$k$ derivative has $k-1$
roots equal to $Q$ and its remaining root between $1$ and $Q$.
We know that $p^k=e_k(b)=b_1\cdots b_k$.
Set $u= \frac{Q}{p}$.
After division by $p$, then these roots are $u^{-(k-1)},u,\ldots,u$. These roots have product one.
The reciprocal mean of these new roots is $pA$.
Thus we have $p^2 A = \frac{p}{k} \left( \frac{k-1}{u} + u^{k-1} \right)$.
By $p^k = \left(1-\frac{k}{d}\right)Q^k + \frac{k}{d}Q^{k-1}$ and $Q = up$, we obtain
$$1 = \left(1-\frac{k}{d}\right)u^k + \frac{k}{d}u^{k-1}\frac{1}{p},$$
i.e.,
$$p = \frac{ \frac{k}{d}u^{k-1} }{ 1 - \left(1-\frac{k}{d}\right)u^k }.$$
Since $S_0 = 1 + (d-1)Q = 1 + (d-1)up$, we have $\frac{S_0}{d} = \frac{1}{d} + \frac{d-1}{d}up$.
Therefore, we have
$$p^2 A-\frac{S_0}{d}=\frac{u^{2k-2} + (k-1)u^{k-2}-\left(1 - \left(1-\frac{k}{d}\right)u^k + (d-1)u \left(\frac{k}{d}u^{k-1}\right)\right)}{d \left( 1 - \left(1-\frac{k}{d}\right)u^k \right)}.$$
By direct computation, the denominator of the above expression is
$$1 - \left(1-\frac{k}{d}\right)u^k = \frac{k}{d} u^{k-1} \frac{1}{p}.$$
In addition, the numerator is
\begin{align*}
u^{2k-2} + (k-1)u^{k-2} - 1 - (k-1)u^k &= (u^{2k-2} - 1) - (k-1)u^{k-2}(u^2 - 1)
\\ &=(u^2 - 1) \left( (u^{2k-4} + u^{2k-6} + \dots + 1) - (k-1)u^{k-2} \right)\ge 0.
\end{align*}
Thus we obtain $p^2A\ge \frac{S_0}{d}$.
Hence $dp^2A\ge S_0>N+2$, which is larger than the normalized shadow bound: $dp^2\frac{D_{k,d}(M)-1}{tM}$. 
Trace monotonicity transfers the resulting strict coefficient comparison from $S_0$ to $S$.

(ii): Suppose that $N+2$ is feasible trace. For the minimizing tuple at this trace, set
\[
 \mu=\frac{N+2}{d},\qquad A=\frac{e_{k-1}}{tM},\qquad \Delta=d(\mu-p).
\]
The coefficient $M$, its mean $p$, and the canonical parameters retain their original values.
Recall from the beginning of this subsection that $\delta_H=\frac{N}{d}-p_H$.
We have proved that $d\delta_H<\frac{1}{5}$.
The head estimate yields
\[
\mu-p_H=\frac{N+2}{d}-p_H=\frac{2}{d}+\delta_H<\frac{11}{5d}\le\frac{11}{25}<\frac{2}{3}.
\]
Since $p_H\ge2$ and $2^{k-1}>k$ for $k\ge3$, by \eqref{Equation=Section-5-TKS1}, we have 
\[
 \frac{T_k(N+2,1)}{\binom dk}=k(\mu-1)+1<kp_H<p_H^k\le p^k.
\]
Thus we have $T_k(N+2,1)<p^k \binom{d}{k}=M=e_k$.
By \cref{thm:fixed-trace-envelope} (i.e., $a > 1 \iff e_k > T_k(S, 1)$), the minimizing tuple is therefore on the active branch. 
This means that all entries of the minimizing tuple are strictly greater than $1$.
We have 
$0\le\Delta=d(\mu-p)\le d(\mu - p_H)<\frac{11}{5}<\frac{9}{4}$.
Set $L=[d(\mu-p^2A)]_+$. For $k\ge4$, since $p\ge4$ and $p>s$, we may apply \cref{comp:positive-loss}. Thus we have 
\[
 L\le\frac{\Delta^2}{9}<\frac{121}{225}.
\]
For $k=3$, from \cref{comp:positive-loss} and $p-1\ge\frac{3}{2}$, one has 
\[
 L \le\frac{(3-2)\Delta^2}{\frac{12(3-1)(p-1)}{5}+\Delta} \le\frac{\Delta^2}{\frac{36}{5}+\Delta} <\frac{121}{235}<\frac{121}{225}.
\]
The middle inequality follows because $\frac{x^2}{\frac{36}{5}+x}$ has derivative
$\frac{x(\frac{72}{5}+x)}{(\frac{36}{5}+x)^2}\ge0$ for $0\le x\le \frac{11}{5}$.
It follows that
\[
 E+\frac{(s-1)y^2}{dp_H}+\mathcal T(y)+L <\frac{1}{5}+\frac{1}{6}+\frac{121}{225}=\frac{407}{450}<1,
\]
and hence
\[dp^2\frac{D_{k,d}(M)-1}{tM}\le N+1+E+\frac{(s-1)y^2}{dp_H}+\mathcal T(y)<N+2-L\le dp^2A.
\]
The last inequality above follows from the definition of $L$:
$$L = [d(\mu - p^2A)]_+=\max(N+2 - dp^2A, 0).$$
Since $tM>0$ and $dp^2>0$, the minimizing value of $e_{k-1}$ at trace $N+2$ exceeds $D_{k,d}(M)-1$. 
By \cref{prop:sharp-envelope-shape} and $S\ge N+2$, the same lower bound holds for $K$. This completes the proof.
\end{proof}

\begin{proposition}\label{comp:rank-three-arithmetic}
Under the reduced arithmetic hypotheses stated at the beginning of \cref{sec:adjacent-comparisons}, suppose that $d\ge5$ and $k=3$. Then $K\ge D_{3,d}(M)$.
\end{proposition}
\begin{proof}
We divide the proof into two cases.

(i): We recall that $p=\left(\frac{M}{\binom dk}\right)^{1/k}$ and $t=\frac{k}{d-k+1}$.
Suppose that $1\le p\le\frac{5}{2}$. 
Since $M=\binom d3p^3\ge\binom d3$, 
We may use the sharper bound from \cref{comp:rank-three-support-free}. 
It follows that 
\[
 D_{3,d}(M)-1\le tM\Psi_\theta(p)+\frac{(d-1)p}{4}+\frac{1}{2},
\]
i.e.,  
$$ \frac{D_{3,d}(M)-1}{tM}\le \Psi_\theta(p)+\frac{1}{tM}\cdot\left(\frac{(d-1)p}{4}+\frac{1}{2}\right).$$
By \eqref{Equation=Sce8=P3APSI}, we know that 
$$\frac{p^3}{\theta} \left( \frac{K}{tM} - \Psi_\theta(p) \right) > \frac{38p^2}{60p^2+29\theta}.$$
By the identities $t\binom d3=\binom d2$ and $\theta=\frac{2}{d-1}$, we have
\[
 \frac{p^3}{\theta}\frac{\frac{(d-1)p}{4}+\frac{1}{2}}{tM}
 =\frac{1}{\theta}\frac{\frac{(d-1)p}{4}+\frac{1}{2}}{\frac{d(d-1)}{2}} 
 =\frac{(d-1)p}{4d}+\frac{1}{2d}=\frac{p+\theta}{2(2+\theta)}.
\]
Consequently, to prove $K\ge D_{3,d}(M)$, it suffices to prove 
\[
\frac{38p^2}{60p^2+29\theta}>\frac{p+\theta}{2(2+\theta)}.
\]
After multiplication by the positive denominators, it remains to prove that
\[
 Q(p,\theta):=p^2(152-60p+16\theta)-29p\theta-29\theta^2>0.
\]
For fixed $p$, as a quadratic function of $\theta$, $Q(p,\theta)$ has leading term $-29\theta^2$.
It suffices to check whether the function values at the endpoints of the interval $\theta \in [0, \frac{2}{3}]$ are positive.
At $\theta=0$, we have $Q(p,0)=4p^2(38-15p)>0$ on $[1,\frac{5}{2}]$.
At $\theta=\frac{2}{3}$, one has
\[
 \frac{\partial^2}{\partial p}Q\left(p,\frac{2}{3}\right)=\frac{976}{3}-360p<0,
 \qquad Q\left(1,\frac{2}{3}\right)=\frac{634}{9},\qquad
 Q\left(\frac{5}{2},\frac{2}{3}\right)=\frac{323}{18}.
\]
Therefore, $Q(p,\frac{2}{3})$ is a concave function that is positive at the endpoints.
Thus, we have $Q(p,\frac{2}{3})>0$ on $[1,\frac{5}{2}]$.
In particular it holds for $\theta=\frac{2}{d-1}\le\frac{1}{2}$. 
Thus $K>D_{3,d}(M)-1$, i.e., $K\ge D_{3,d}(M)$.

(ii): Suppose that $p\ge\frac{5}{2}$. 
Let $N$ be the leading index in the colored canonical expansion of $M$.
We recall that $H=C_d(N,k)$, $R=M-H$, and $p_H=\left(\frac{H}{\binom dk}\right)^{1/k}$.
Since $S,N$ are integers, by \cref{hd:same-trace}, we have $S\ge N+1$. 
If $S\ge N+2$, then we have $K>D_{3,d}(M)-1$ by \cref{hd:trace-gap-two}. That is $K\ge D_{3,d}(M)$. 

Thus we may assume $S=N+1$.
At the minimizing tuple of trace $S=N+1$ in \cref{thm:fixed-trace-envelope}, denote the reciprocal mean by
$A_*=\frac{e_2}{tM}$. According to the fixed-trace minimality form \cref{thm:fixed-trace-envelope}, we have $K=e_{k-1}\ge tMA_*$.
The quantities $S,M,\mu,p$ remain those of the original tuple. Thus the forward discriminant inequality remains valid.
Now it suffices to prove $tMA_* \ge D_{3,d}(M)$.

We retain the previous notation.
In the colored canonical expansion, $m$ is the least element of the balanced tuple corresponding to the leading block.
By \cref{hd:canonical-parameters}, we have $m = \lfloor p \rfloor\ge2$ and $p_H\ge \lfloor p\rfloor\ge 2$.
It follows form \cref{hd:head-alignment} that 
$$d\delta_H \le \frac{d\theta \cdot \nu(1-\nu)}{2m} \le \frac{1}{4}\frac{d\theta}{2m}
\le  \frac{1}{4}\cdot \frac{1}{4} \cdot d\theta = \frac{1}{16} \frac{2d}{d-1} \le\frac{1}{16}\cdot\frac{5}{2}= \frac{5}{32}.$$
From \cref{comp:cubic-head}, we obtain 
\[
 d\delta_H<\frac{31}{240}\frac{d\theta}{p_H},\qquad E<\frac{9}{40dp_H^2}\le\frac{9}{800}.
\]
Since 
$$\mu-p_H=\frac{S}{d}-p_H=\frac{N+1}{d}-p_H=\delta_H+\frac{1}{d}=\frac{1+d\delta_H}{d}\le\frac{37}{32d}<\frac{2}{3},$$
by \eqref{Equation=Section-5-TKS1}, we have 
\[
T_3(N+1,1)=\binom{d}{3} \left(\frac{3(N+1)}{d}-2\right)=\binom{d}{3}(3\mu-2)<\binom{d}{3}3p_H\le \binom{d}{3}p_H^3\le \binom{d}{3}p^3=M=e_3.
\]
Form \cref{thm:fixed-trace-envelope}, all entries of this minimizing tuple are strictly greater than $1$.
Thus the minimizing tuple lies on the active branch.

Recall that $y=\frac{dp_H\tau}{k}$.
Set $w=1-y$ and $\Delta=d(\mu-p)$.
Thus 
$$\Delta = d(\mu - p) = d\big((\mu - p_H) - (p - p_H)\big) = d(\mu - p_H) - d(p - p_H)=1+d\delta_H-d(p-p_H).$$
To prove $tMA_* \ge D_{3,d}(M)$, we divide the proof into the following two steps.

\textbf{Step 1: We first prove $w>0$ and $\Delta<\frac{17}{12}w$.}
From \cref{hd:head-alignment}, we have $\delta_H \le \frac{\theta\nu(1-\nu)}{2m}\le \frac{\theta}{8m}$.
By $p_H\ge m=\lfloor p\rfloor$, one has 
$$\frac{\mu}{p_H}=1 + \frac{\mu - p_H}{p_H}=1+\frac{\frac{1}{d}+\delta_H}{p_H}\le1+\frac{1}{dm}+\frac{\theta}{8m^2}$$
From \eqref{Equation=Section83=PPH}, we get
\[
 \frac{p+\mu}{p_H}<2+\frac{2}{dm}+\frac{\theta}{8m^2}\le\frac{709}{320}\qquad \left(\text{By } d\geq 5,\quad m\geq 2,\quad \theta = \frac{k-1}{d-1} = \frac{2}{d-1} \le \frac{1}{2}\right).
\]
We know that $\mu^2-p^2>\frac{8}{5}\theta$ from \eqref{Equation-Section8-MUP2}
Therefore, we obtain 
\[
 \Delta=d(\mu - p)>\frac{8d\theta}{5(p+\mu)}>\frac{512}{709}\frac{d\theta}{p_H}.
\]
It follows from the Taylor expansion of $(1+\tau)^{\frac{1}{3}}$ that 
$$ (1+\tau)^{\frac{1}{3}}\ge1+\frac{\tau}{3}-\frac{\tau^2}{9}.$$
Form \eqref{Equation=Section83=PMDK}, one has 
$$d(p - p_H) = dp_H\left((1+\tau)^{\frac{1}{3}} - 1\right) \ge dp_H\left(\frac{\tau}{3} - \left(\frac{\tau}{3}\right)^2\right) = dp_H\left(\frac{y}{dp_H} - \frac{y^2}{d^2 p_H^2}\right) = y - \frac{y^2}{dp_H}.$$
Thus
\begin{align*}
\Delta = 1 + d\delta_H - d(p - p_H) & \le 1  + \frac{31}{240}\frac{d\theta}{p_H}- y + \frac{y^2}{dp_H} 
\\ &= w + \frac{1}{p_H}\left(\frac{31}{240}d\theta + \frac{y^2}{d}\right)
 = w+\frac{1}{p_H}\left(\frac{31d}{120(d-1)}+\frac{y^2}{d}\right).
\end{align*}
Therefore, we obtain
$$0<\frac{512}{709}\frac{d\theta}{p_H} < \Delta \le w + \frac{31}{240}\frac{d\theta}{p_H} + \frac{y^2}{dp_H}.$$
These two bounds imply
$$p_H w > \left(\frac{512}{709} - \frac{31}{240}\right) d\theta - \frac{y^2}{d}> \frac{7d}{6(d-1)}-\frac{y^2}{d},$$
since $\frac{512}{709}-\frac{31}{240}>\frac{7}{12}$.
We know that $m \le p_H < m+1$.
Form \eqref{Equat=Sect83=0LETAU}, we have $0 \le y < \frac{p_H}{m}<\frac{3}{2}$.
Therefore, we get
\[
p_H w>\frac{7}{6}-\frac{9}{4d}\ge\frac{7}{6}-\frac{9}{20}=\frac{43}{60}>0.
\]
It follows that $w>0$ and $y=1-w<1$. Consequently,
\[
 p_Hw>\frac{7}{6}+\frac{7}{6(d-1)}-\frac{1}{d}>\frac{7}{6}.
\]
Thus
\[
 \frac{1}{p_Hw}<\frac{6}{7}<\frac{8}{9}\qquad \text{and} \qquad pw\ge p_Hw>\frac{7}{6}.
\]
The upper bound for $\Delta$ also yields
\begin{align*}
\frac{\Delta}{w} & \le 1 + \frac{1}{p_H w}\left(\frac{31d}{120(d-1)} + \frac{y^2}{d}\right)
< 1 + \frac{\frac{31d}{120(d-1)} + \frac{y^2}{d}}{\frac{7d}{6(d-1)} - \frac{y^2}{d}}
=1+\frac{31d^2+120(d-1)y^2}{140d^2-120(d-1)y^2}
\\ & =\frac{171d^2}{140d^2-120(d-1)y^2}=\frac{171}{140 - \frac{120(d-1)y^2}{d^2}}\le\frac{855}{604}<\frac{17}{12}.
\end{align*}
The penultimate inequality holds because $\frac{d-1}{d^2}$ is decreasing for $d\ge5$, and $y<1$.
Therefore, we have proved that $w>0$ and $\Delta<\frac{17}{12}w$.

\textbf{Step 2: We complete the proof by contradiction.}
Since $k=3$, $d\ge 5$, $p\ge \frac{5}{2}$, and $0<\Delta\le1+d\delta_H\le\frac{37}{32}\le 1+ \frac{5}{32}<\frac{9}{4}$, 
all the conditions of \cref{comp:positive-loss} are satisfied.
Thus we have 
\[
 L:=[d(\mu-p^2A_*)]_+<\frac{\Delta^2}{\frac{24(p-1)}{5}+\Delta}.
\]
From \cref{comp:profile-remainder}, one has 
$$\frac{dp^2}{tM}\bigl(D_{3,d}(M) - 1\bigr) \le N + E + J(y) + \mathcal{T}(y).$$
Following \cref{comp:profile-remainder}, we can choose $\mathcal{T}(y)$ as follows: 
\[
 \mathcal{T}(y)=\begin{cases}
 0,&R=0,\\
 \displaystyle\frac{1}{(d-1)p},&0<y<\frac{1}{16},\\[1mm]
 \displaystyle\frac{[d-9]_+}{4(d-1)(d-2)p_H^2\sqrt y},&\frac{1}{16}\le y<1.
 \end{cases}
\]

We need to prove $tMA_* \ge D_{3,d}(M)$.
We prove this by contradiction.
If $tM A_* \le D_{3,d}(M) - 1$, then
\[
 N+1-L=d\mu-L\le dp^2A_* \le dp^2\frac{D_{3,d}(M)-1}{tM} \le N+E+J(y)+\mathcal{T}(y).
\]
Therefore
\[
 F\le E+\mathcal{T}(y)+L,\qquad F:=1-J(y)=(1-\sqrt y)^2=\frac{w^2}{(1+\sqrt y)^2}>0.
\]
We next show that $E+\mathcal{T}(y)<\frac{1}{5}F$ and $L<\frac{4}{5}F$, thereby obtaining a contradiction.

\textbf{Case 1: We prove $E+\mathcal{T}(y)<\frac{1}{5}F$.}
From \cref{comp:cubic-head}, we have $E < \frac{9}{40dp_H^2} \le \frac{9}{800}$.
If $0\le y<\frac{1}{16}$, then $F\ge\frac{9}{16}$ and
$E+\mathcal{T}(y)<\frac{9}{800}+\frac{1}{10}=\frac{89}{800}$, including $R=0$. Hence
\[
 \frac{E+\mathcal{T}(y)}{F}<\frac{89}{450}<\frac{1}{5}.
\]
If $\frac{1}{16}\le y<1$, then $d\ge5$ and $\frac{1}{p_Hw}<\frac{8}{9}$ yield
\[
 \frac{E}{F}< \frac{9}{40d p_H^2}\frac{(1+\sqrt y)^2}{w^2}
 =\frac{9}{40d}\left(\frac{1}{p_Hw}\right)^2(1+\sqrt y)^2<\frac{9}{40 \times 5} \times\frac{8^2}{9^2} \times (1+1)^2 =\frac{32}{225}.
\]
We next need an upper bound for $\frac{\mathcal{T}(y)}{F}$. 
For this purpose, we prove the following inequality.
\[
 \frac{[d-9]_+}{(d-1)(d-2)}\le\frac{1}{30}.
\]
For $d\le9$, the numerator is zero. For integer $d\ge10$, since $(d-1)(d-2)-30(d-9)=(d-16)(d-17)\ge0$, the above inequality holds.
Since $\frac{1}{p_Hw}<\frac{8}{9}$, we deduce 
\[
 \frac{\mathcal{T}(y)}{F}= \frac{[d-9]_+}{4(d-1)(d-2)p_H^2\sqrt y} \cdot \frac{1}{F}
 \le\frac{1}{120}\left(\frac{1}{p_Hw}\right)^2
              \frac{(1+\sqrt y)^2}{\sqrt y}
 <\frac{8}{1215}\frac{(1+\sqrt y)^2}{\sqrt y}
 \le\frac{10}{243}.
\]
For $\frac{1}{4}\le\sqrt y\le1$, the function $\sqrt y+2+\frac{1}{\sqrt y}$ decreases from $\frac{25}{4}$ to $4$. 
This yields the last inequality.
Thus $\frac{E+\mathcal{T}(y)}{F}<\frac{32}{225}+\frac{10}{243}<\frac{1}{5}$ in this second range.
Therefore, one has 
\[
 \frac{E+\mathcal{T}(y)}{F}<\frac{1}{5}\qquad(0\le y<1).
\]

\textbf{Case 2: We prove $L<\frac{4}{5}F$.}
We now consider the inequality 
\[
 L=[d(\mu-p^2A_*)]_+<\frac{\Delta^2}{\frac{24(p-1)}{5}+\Delta}.
\]
For positive $a$ and nonnegative $x$, the function $\frac{x^2}{a+x}$ increases with $x$ and decreases with $a$.
This is because 
\[
 \frac{\partial}{\partial x}\frac{x^2}{a+x}=\frac{x(2a+x)}{(a+x)^2}\ge0,\qquad
 \frac{\partial}{\partial a}\frac{x^2}{a+x}=-\frac{x^2}{(a+x)^2}\le0.
\]
We know that the inequalities $p-1\ge\frac{3}{2}$ and $p-1>\frac{7}{6w}-1$ since $pw > \frac{7}{6}$.
Thus we have 
$$p - 1 = \frac{3}{4}(p - 1) + \frac{1}{4}(p - 1) > \frac{3}{4}\cdot\frac{3}{2} + \frac{1}{4}\left(\frac{7}{6w} - 1\right) = \frac{9}{8} - \frac{1}{4} + \frac{7}{24w} = \frac{7}{8} + \frac{7}{24w}.$$
Therefore, we have 
$$a = \frac{24(p-1)}{5} > \frac{24}{5}\left(\frac{7}{8} + \frac{7}{24w}\right) = \frac{21}{5} + \frac{7}{5w}.$$
Since $\Delta<\frac{17}{12}w$, we obtain 
$$L < \frac{\left(\frac{17}{12}w\right)^2}{\frac{21}{5} + \frac{7}{5w} + \frac{17}{12}w} = \frac{\left(\frac{17}{12}\right)^2 w^2}{\frac{21}{5} + \frac{7}{5w} + \frac{17}{12}w}.$$
Using $(1+\sqrt{1-w})^2\le4-2w$ for $0<w\le1$, we get 
\[
\frac{L}{F}<\frac{\left(\frac{17}{12}\right)^2(4-2w)}{\frac{21}{5}+\frac{7}{5w}+\frac{17}{12}w}<\frac{4}{5}.
\]
For the final inequality, the denominator minus $\frac{5}{4}$ times the numerator is
\begin{align*}
\frac{1853}{288}w+\frac{7}{5w}-\frac{4201}{720}
&>\frac{25}{4}w+\frac{7}{5w}-\frac{47}{8}\\ &\ge\sqrt{35}-\frac{47}{8}>0.
\end{align*}
The second line is the arithmetic--geometric mean inequality.
Thus $E+T+L<F$. This contradicts $F\le E+T+L$.

Therefore $tMA_*>D_{3,d}(M)-1$. Since $K\ge tMA_*$ and $K$ is an integer, we have $K\ge D_{3,d}(M)$.
This completes the proof.
\end{proof}

\begin{proposition}\label{comp:small-degree-rank-three}
Let $d=3$ or $d=4$ and let a positive tuple of length $d$ have product at least one and smallest entry at most one. 
Set $M=e_3$, $K=e_2$, and $p=\left(\frac{M}{\binom d3}\right)^{1/3}$.
If $M,K$ are integers and
\begin{align}\label{Equation=Sect87=D-23}
\frac{d-2}{3}\frac{K}{M}>\frac{1}{p}\sqrt{1+\frac{3}{(d-1)p^2}},
\end{align}
then $K\ge D_{3,d}(M)$. 
In particular, the conclusion holds for the roots of every monic irreducible polynomial in $\mathbb Z[X]$ of
degree three or four with positive roots and smallest root at most one.
\end{proposition}
\begin{proof}
Set $\theta=\frac{2}{d-1}$ and $A=\frac{(d-2)K}{3M}$. Then we get $A > \frac{1}{p}\sqrt{1 + \frac{3\theta}{2p^2}}$.
Form \cref{Newton--Maclaurin-Ine}, we have
$$p = \left(\frac{e_3}{\binom{d}{3}}\right)^{\frac{1}{3}} \ge e_d^{\frac{1}{d}}\ge 1.$$
Thus $M = \binom{d}{3}p^3 \ge \binom{d}{3}$.
It follows from \cref{comp:rank-three-support-free} that 
\[
 D_{3,d}(M)-1\le\frac{3M}{d-2}\Psi_\theta(p)+\frac{d-1}{4}p,
\]
i.e., 
$$\frac{(d-2)\bigl(D_{3,d}(M) - 1\bigr)}{3M}-\Psi_\theta(p) \le \frac{\frac{(d-1)p}{4}}{\frac{3M}{d-2}}= \frac{1}{2dp^2}.$$
We divide the argument into the following two cases.

(i): Suppose that $1\le p\le3$. 
According to the definition of $\Psi_\theta(p)$, we have 
\begin{small}
\begin{align*} 
A - \Psi_\theta(p) > \frac{1}{p}\left(\sqrt{1 + \frac{3\theta}{2p^2}} - \sqrt{1 + \frac{\theta}{3p^2}}\right) 
= \frac{1}{p} \cdot \frac{\left(1 + \frac{3\theta}{2p^2}\right) - \left(1 + \frac{\theta}{3p^2}\right)}{\sqrt{1 + \frac{3\theta}{2p^2}} + \sqrt{1 + \frac{\theta}{3p^2}}} 
= \frac{\theta}{p^3} \cdot \frac{\frac{7}{6}}{\sqrt{1 + \frac{3\theta}{2p^2}} + \sqrt{1 + \frac{\theta}{3p^2}}}. 
\end{align*}
\end{small}
Using $\sqrt{1+x}\le1+\frac{x}{2}$ for $x\ge0$, we obtain
\[
\frac{p^3}{\theta}\left(\frac{(d-2)K}{3M}-\Psi_\theta(p)\right)=\frac{p^3}{\theta}(A-\Psi_\theta(p))>\frac{\frac{7}{6}}{\sqrt{1+\frac{3\theta}{2p^2}}+\sqrt{1+\frac{\theta}{3p^2}}}
\ge\frac{14p^2}{24p^2+11\theta}.
\]
In order to prove $K\ge D_{3,d}(M)$, it suffices to prove
\begin{align*}
\frac{14p^2}{24p^2+11\theta}>\frac{p^3}{\theta}\cdot\frac{1}{2dp^2}=\frac{p}{2d\theta}=\frac{p}{2(2+\theta)}.
\end{align*}
The last equality above follows from $\theta = \frac{2}{d-1}$ (i.e., $d\theta = 2 + \theta$).
Therefore, we need to prove
$$h(p, \theta) := 28p(2+\theta) - 24p^2 - 11\theta >0.$$
By $\frac{\partial h}{\partial \theta} = 28p - 11>0$, $h(p, \theta)$ is an increasing function of $\theta$.
Since $\theta = \frac{2}{d-1}\in \{1, \frac{2}{3}\}$ ($d=3,4$), we need to prove 
$$h\left(p, \frac{2}{3}\right) = 28p\left(2 + \frac{2}{3}\right) - 24p^2 - 11\cdot\frac{2}{3} = -24p^2 + \frac{224}{3}p - \frac{22}{3}>0.$$
This is obvious for $1\le p\le3$.

(ii): Suppose that $p\ge3$. 
We know that 
$$\frac{(d-2)\bigl(D_{3,d}(M) - 1\bigr)}{3M} - p^{-1} \le \bigl(\Psi_\theta(p) - p^{-1}\bigr) + \frac{\frac{d-1}{4}p}{\frac{3M}{d-2}}=\bigl(\Psi_\theta(p) - p^{-1}\bigr) + \frac{1}{2dp^2}.$$
Using the inequality $\sqrt{1+x} \le 1 + \frac{x}{2}$, we have 
$$\Psi_\theta(p) - p^{-1} = p^{-1}\left(\sqrt{1 + \frac{\theta}{3p^2}} - 1\right) \le p^{-1}\cdot\frac{\theta}{6p^2} = \frac{\theta}{6p^3}.$$
Thus we obtain
\[
 dp\left(\frac{(d-2)(D_{3,d}(M)-1)}{3M}-p^{-1}\right)\le\frac{1}{2p}+\frac{d\theta}{6p^2} \le\frac{1}{2p}+\frac{1}{2p^2}\le\frac{2}{9},
\]
since $d\theta=\frac{2d}{d-1}\le3$.
In order to prove $K\ge D_{3,d}(M)$, it suffices to prove $dp(A-p^{-1})>\frac{2}{9}$.

\textbf{Case 1:} When $d=3$, let the positive tuple of length $3$ be $(x_1,x_2,x_3)$ and the smallest entry $x=x_1\le 1$. 
Then 
$$\frac{K}{M}=\frac{e_2}{e_3} = \frac{x_1 x_2 + x_2 x_3 + x_3 x_1}{x_1 x_2 x_3} 
= \frac{1}{x_1} + \frac{1}{x_2} + \frac{1}{x_3}.$$
Since $\frac{1}{x_2} \cdot \frac{1}{x_3} = \frac{x_1}{x_1 x_2 x_3} = \frac{x}{M}$, we have
\[
 \frac{K}{M}\ge x^{-1}+2\sqrt{\frac{x}{M}}\ge1+2M^{-\frac{1}{2}}.
\]
For the second inequality, this is because the middle expression is a decreasing function of $x$: 
\[-x^{-2}+M^{-\frac{1}{2}}x^{-\frac{1}{2}}\le0\qquad(0<x\le1,\ M\ge1).
\]
Since $M=p^3$ and $A=\frac{K}{3M}$, we deduce
$$3p(A - p^{-1}) = 3p\left(\frac{K}{3M} - \frac{1}{p}\right) = p\frac{K}{M} - 3\ge p\left(1 + 2p^{-\frac{3}{2}}\right) - 3 = p + 2p^{-\frac{1}{2}} - 3 \ge\frac{2}{\sqrt3}>\frac{2}{9}.$$
The expression $p + 2p^{-\frac{1}{2}}$ increases for $p\ge3$, because its derivative is $1-p^{-\frac{3}{2}}>0$.

\textbf{Case 2:} When $d=4$, in order to prove $4p(A-p^{-1})>\frac{2}{9}$, we consider the extremal lower bounds for fixed trace $S$ in \cref{thm:fixed-trace-envelope,prop:sharp-envelope-shape}.
We consider the auxiliary function $f(Q)=Q^2(Q+3)$,
which is exactly the third elementary symmetric function \(e_3\) of the tuple \((1,Q,Q,Q)\).
Since $f'(Q) = 3Q^2 + 6Q = 3Q(Q+2)>0$ on $Q\ge 1$, $f(Q)$ is increasing and its values lie in the interval $[4,\infty]$.
Since $M=\binom{4}{3}p^3=4p^3\ge108$, there is a unique $\overline{Q}>1$ such that $M=\overline{Q}^2(\overline{Q}+3)$. 
The inequality $Q^2(Q+3)\le4Q^3$ gives $\overline{Q}\ge p\ge3$.

Write $S=e_1$ and $q=\frac{S-1}{3}$. 
Form \cref{Newton--Maclaurin-Ine}, we have
$$\frac{S}{4} = \frac{e_1}{4} \ge \left(\frac{e_3}{\binom{4}{3}}\right)^{\frac{1}{3}} = p.$$
Thus $S\ge4p>4$ and $q>1$. 
By \cref{thm:fixed-trace-envelope}, for a fixed trace $S$, there exists a unique parameter $a\in(0,q]$ such that $T_3(S,a)=e_3=M$, and $T_3(S,a)$ is strictly increasing in $a$.
Since \(q>1\), the right endpoint lies in the active branch $(1,a,a,S-1-2a)$.
By substituting \(a=q\) and \(S-1=3q\), we obtain
\[
 M\le e_3(1,q,q,q)=q^2(q+3).
\]
According to the monotonicity of $q^2(q+3)$, we know that $q\ge \overline{Q}$ or $S\ge1+3\overline{Q}$. 
For the tuple $(1,\overline{Q},\overline{Q},\overline{Q})$, one has 
$e_1(1, \overline{Q}, \overline{Q}, \overline{Q}) = 1 + 3\overline{Q}$, 
$e_2(1, \overline{Q}, \overline{Q}, \overline{Q}) = 3\overline{Q} + 3\overline{Q}^2 = 3\overline{Q}(\overline{Q}+1)$, 
and 
$e_3(1, \overline{Q}, \overline{Q}, \overline{Q}) = \overline{Q}^2(\overline{Q}+3) = M$.
By \cref{prop:sharp-envelope-shape}, the fixed-trace lower bound at $S$ is at least this endpoint value. 
$$K = e_2 \ge T_2(S,a)=\mathcal{L}_{4,3}(S, M) \ge \mathcal{L}_{4,3}(1+3\overline{Q}, M) = 3\overline{Q}(\overline{Q}+1).$$
Using $M=\overline{Q}^2(\overline{Q}+3)$, $p=\left(\frac{\overline{Q}^2(\overline{Q}+3)}{4}\right)^{\frac{1}{3}}$, we obtain 
\begin{align*}
4p(A-p^{-1})=\frac{8pK}{3M}-4\ge2^{\frac{7}{3}}\frac{\overline{Q}+1}{\overline{Q}^{\frac{1}{3}}(\overline{Q}+3)^{\frac{2}{3}}}-4
\end{align*}
Let $\varphi(Q) = \frac{Q+1}{Q^{\frac{1}{3}}(Q+3)^{\frac{2}{3}}} > 0$. Then we have 
$$\log \varphi(Q) = \log(Q+1) - \frac{1}{3}\log Q - \frac{2}{3}\log(Q+3).$$
Since
$$\frac{d}{dQ}\log\varphi(Q) = \frac{1}{Q+1} - \frac{1}{3Q} - \frac{2}{3(Q+3)} = \frac{Q-1}{Q(Q+1)(Q+3)}>0,$$
Consequently, $\varphi(Q)$ is strictly increasing on $[3,\infty)$.
Furthermore, we get
\begin{align*}
 4p(A-p^{-1})\ge\frac{4}{3}(2\cdot2^{\frac{2}{3}}-3)>\frac{2}{9}.
\end{align*}
Thus $K>D_{3,d}(M)-1$ also for $p\ge3$.

Finally, let the tuple $\lambda = (\lambda_1, \dots, \lambda_d)$ consist of the roots of a monic irreducible integer polynomial $P$ of degree three or four. 
According to $P(X) = \sum_{j=0}^d (-1)^j e_j(\lambda) X^{d-j}\in \mathbb{Z}[X]$, we know that $M=e_3(\lambda)$ and $K=e_2(\lambda)$ are positive integers. 
We now verify inequality \eqref{Equation=Sect87=D-23}.
For $d=4$, from \cref{lem:effective-schur} (or \eqref{eq:arithmetic-forward-reciprocal}) with $k=3$, we obtain 
$$\frac{d-2}{3}\frac{K}{M} > \frac{1}{p}\sqrt{1 + \frac{8(3-1)}{5(d-1)p^2}} = \frac{1}{p}\sqrt{1 + \frac{2 \cdot \frac{8}{5}}{(d-1)p^2}}> \frac{1}{p}\sqrt{1 + \frac{2 \cdot \frac{3}{2}}{(d-1)p^2}}.$$
For $d=3$, since \(P(X)\in\mathbb{Z}[X]\) is an irreducible cubic polynomial whose roots are all real,
the field $\mathbb Q(\lambda_1)$ is totally real of degree three. 
The unconditional bound in \cite[Section~1.1, Table~1]{Voight} gives
\[
 |\operatorname{disc}(\mathbb Q(\lambda_1))|^{\frac{1}{3}}>\frac{361}{100}>\frac{18}{5}.
\]
From \cref{SubSection43-log-2}, we have the formula 
$$\operatorname{disc}(P) = [\mathcal{O}_L : \mathbb{Z}[\lambda_1]]^2 \operatorname{disc}(\mathbb{Q}(\lambda_1)).$$
Since the index $[\mathcal{O}_L:\mathbb{Z}[\lambda_1]]$ is a positive integer, we get 
$\operatorname{disc}(P)\ge|\operatorname{disc}(\mathbb Q(\lambda_1))|$.
Recalling the definition of $c_n$ given at the beginning of \cref{Section=Four}, we have $c_3=\frac{2}{108^{\frac{1}{3}}}$.
Therefore, we obtain 
\[
c_3\operatorname{disc}(P)^{\frac{1}{3}} >\frac{36}{5\cdot108^{\frac{1}{3}}}>\frac{3}{2}.
\]
From \eqref{eq:forward-reciprocal-discriminant2}, we have 
\begin{align*}
\frac{d-k+1}{k}\frac{e_{k-1}(\lambda)}{e_k(\lambda)}&\ge\sqrt{p^{-2}+\frac{k-1}{d-1}c_d\Delta(\lambda)^{2/[d(d-1)]}p^{-4}}, 
\end{align*}
where $\Delta(\lambda) = \operatorname{disc}(P)$ and $k = d = 3$.
It follows that
$$\frac{1}{3}\frac{K}{M} \ge \frac{1}{p}\sqrt{1 + c_3 \operatorname{disc}(P)^{\frac{1}{3}} p^{-2}} > \frac{1}{p}\sqrt{1 + \frac{3}{2p^2}}.$$
This is the inequality \eqref{Equation=Sect87=D-23} for $d=3$.

This completes the proof.
\end{proof}

\subsection{The small means at higher ranks}

\begin{proposition}\label{comp:small-means}
Let $d>k\ge5$ and $M\ge\binom dk$ be integers, let $K>0$, and set $p=\left(\frac{M}{\binom dk}\right)^{1/k}$.
If $1\le p\le \frac{d(k-1)}{d-1}$ and
\[\frac{d-k+1}{k}\frac{K}{M}>\sqrt{p^{-2}+\frac{8(k-1)}{5(d-1)}p^{-4}},
\]
then $K>D_{k,d}(M)$.
\end{proposition}
\begin{proof}
Set
\[
 \theta=\frac{k-1}{d-1},\qquad b=\frac{(d-k+1)B_{d-k}(d-1)}{k\binom dk}.
\]
Here $B_{d-k}(d-1)$ is given by \eqref{Equation=25=BRD}.
From \cref{hd:support}, we have $\frac{b}{\theta}\le\frac{9}{35}$.
By the assumed inequality, one has 
\begin{align*}
\frac{(d-k+1)K}{kM} - \Psi_\theta(p) &> \sqrt{p^{-2} + \frac{8\theta}{5}p^{-4}}-\Psi_\theta(p)
> \frac{1}{p}\left(\sqrt{1 + \frac{8\theta}{5p^2}} - \sqrt{1 + \frac{\theta}{3p^2}}\right) 
\\ &= \frac{1}{p} \cdot \frac{\left(1 + \frac{8\theta}{5p^2}\right) - \left(1 + \frac{\theta}{3p^2}\right)}{\sqrt{1 + \frac{8\theta}{5p^2}} + \sqrt{1 + \frac{\theta}{3p^2}}} 
= \frac{\theta}{p^3} \cdot \frac{\frac{19}{15}}{\sqrt{1 + \frac{8\theta}{5p^2}} + \sqrt{1 + \frac{\theta}{3p^2}}}. 
\end{align*}
It follows from the inequality $\sqrt{1+x}\le1+\frac{x}{2}$ that 
$$\sqrt{1 + \frac{8\theta}{5p^2}} + \sqrt{1 + \frac{\theta}{3p^2}} \le 2 + \left(\frac{4}{5} + \frac{1}{6}\right)\frac{\theta}{p^2} = \frac{60p^2 + 29\theta}{30p^2}.$$
Consequently, we obtain 
\[
\frac{p^3}{\theta}\left(\frac{(d-k+1)K}{kM}-\Psi_\theta(p)\right)>\frac{38p^2}{60p^2+29\theta}.
\]
Since $M\ge\binom dk$, using \cref{prop:shadow-profile}, we get 
$$\frac{(d-k+1)D_{k,d}(M)}{kM}-\Psi_\theta(p)\le\frac{1}{2dp^2}+\frac{25\theta}{12dp^4}+bp^{-k}.$$
By $\frac{p^3}{\theta}>0$, we obtain
$$\frac{p^3}{\theta}\left(\frac{(d-k+1)D_{k,d}(M)}{kM} - \Psi_\theta(p)\right) \le \frac{p}{2d\theta} + \frac{25}{12dp} + \frac{b}{\theta}p^{3-k}.$$

In order to prove $K>D_{k,d}(M)$, we compare these bounds in three cases.

(i): Suppose that $1\le p\le2$ and $d\ge2k$. Then $\theta<\frac{1}{2}$. 
It follows that $\frac{38p^2}{60p^2+29\theta}>\frac{76p^2}{120p^2+29}$.
we obtain 
\[
\frac{p^3}{\theta}\left(\frac{(d-k+1)K}{kM}-\Psi_\theta(p)\right)>\frac{76p^2}{120p^2+29}.
\]
By $d\ge2k$, it is clear that $d-k\ge k>k-1\ge 4$. 
From \eqref{hd:half-support} with $q=k-1$ and $R=d-k$, we get 
\[
b=\frac{(d-k+1)B_{d-k}(d-1)}{k\binom dk}<\frac{1}{k\binom dk}\cdot\binom{d-1}{k-1}
=\frac{1}{k\binom dk}\cdot\frac{k}{d}\binom dk=\frac{1}{d}.
\]
Set $n=k-1\ge4$. Using \cref{prop:shadow-profile}, $\theta = \frac{k-1}{d-1} = \frac{n}{d-1}$, $3 - k = 2 - n$, and
$b < \frac{1}{d}$, we obtain 
\begin{align*}
\frac{p^3}{\theta}\left(\frac{(d-k+1)D_{k,d}(M)}{kM} - \Psi_\theta(p)\right) \le \frac{p}{2d\theta} + \frac{3}{2dp} + \frac{b}{\theta}p^{3-k} & < \frac{d-1}{dn}\cdot\frac{p}{2} + \frac{d-1}{dn}p^{2-n} + \frac{3}{2dp} 
\\& = \frac{d-1}{dn}\left(\frac{p}{2} + p^{2-n}\right) + \frac{3}{2dp}.
\end{align*}
In order to prove $K>D_{k,d}(M)$, we only need to prove  
\begin{align}\label{Equation8-76P2}
\frac{76p^2}{120p^2+29}>\frac{d-1}{dn}\left(\frac{p}{2} + p^{2-n}\right) + \frac{3}{2dp}= \frac{\frac{p}{2} + p^{2-n}}{n} + \frac{1}{d}\left(\frac{3}{2p} - \frac{\frac{p}{2} + p^{2-n}}{n}\right).
\end{align}
Since $1 \le p \le 2$ and $n \ge 4$, we know that $\frac{p}{2} \le 1$, $p^{2-n} \le 1$, and 
$\left(\frac{3}{2p} - \frac{\frac{p}{2} + p^{2-n}}{n}\right)\le\frac{3}{4} - \frac{1}{2}> 0$.

Consequently, the right-hand side of \eqref{Equation8-76P2} decreases with $d$.
Therefore, we only need to prove
\begin{align*}
\frac{76p^2}{120p^2+29}>\frac{2n+1}{2n(n+1)}\left(\frac{p}{2} + p^{2-n}\right) + \frac{3}{2p}\cdot\frac{1}{2n+2}.
\end{align*}
In the right-hand side of the above expression, each of the positive factors $\frac{2n+1}{2n(n+1)}= \frac{1}{2(n+1)} + \frac{1}{2n}$, $p^{2-n}$ and $\frac{1}{2n+2}$ is nonincreasing with $n\ge 4$.
It suffices to prove 
$$g(p):=\frac{76p^2}{120p^2+29}-\left(\frac{2(4)+1}{2(4)(5)}\left(\frac{p}{2} + p^{-2}\right) + \frac{3}{2p}\cdot\frac{1}{10}\right) = \frac{76p^2}{120p^2+29}-\frac{9p}{80}- \frac{3}{20p}-\frac{9}{40p^2}>0.$$
The function $g(p)$ is concave on $[1,2]$ since $g''(p)<0$.
From $g(1)>0$ and $g(2)>0$, we obtain $g(p)>0$ on $[1,2]$.

(ii): Suppose that $1\le p\le2$ and $d<2k$. 
Then $\theta\ge\frac{1}{2}$ and $d\theta = (d - 1 + 1)\frac{k-1}{d-1} = k - 1 + \theta\ge 4+\frac{1}{2}=\frac{9}{2}$.
By \cref{comp:binary-entropy-profile}, we have
$$\frac{(d-k+1)D_{k,d}(M)}{kM} \le \psi(p) + \frac{c}{d} + bp^{-k} < \psi(p) + \frac{5}{24d} + bp^{-k},$$
where $\psi(p)=1-\frac{\log p}{2\log2}$.
Once again using the inequality in \cref{comp:binary-entropy-profile} and the assumed inequality, we obtain
\begin{align*} 
\frac{(d-k+1)K}{kM} - \psi(p) > \frac{1}{p}\left(\sqrt{1 + \frac{8\theta}{5p^2}} - \sqrt{1 + \frac{1}{3p^2}}\right) 
= \frac{1}{p} \cdot \frac{\frac{\frac{8\theta}{5} - \frac{1}{3}}{p^2}}{\sqrt{1 + \frac{8\theta}{5p^2}} + \sqrt{1 + \frac{1}{3p^2}}} \end{align*}
Using $\sqrt{1+x} \le 1 + \frac{x}{2}$, we have 
$$\sqrt{1 + \frac{8\theta}{5p^2}} + \sqrt{1 + \frac{1}{3p^2}} \le \left(1 + \frac{4\theta}{5p^2}\right) + \left(1 + \frac{1}{6p^2}\right) = \frac{2p^2 + \frac{4\theta}{5} + \frac{1}{6}}{p^2}.$$
Therefore, 
\[
\frac{p^3}{\theta}\left(\frac{(d-k+1)K}{kM}-\psi(p)\right)>\frac{(\frac{8}{5}-\frac{1}{3\theta})p^2}{2p^2+\frac{4\theta}{5}+\frac{1}{6}}
\ge\frac{28p^2}{60p^2+17}.
\]
For the second inequality, this is because 
$$\frac{\left(\frac{8}{5} - \frac{1}{3\theta}\right)p^2}{2p^2 + \frac{4\theta}{5} + \frac{1}{6}}-\frac{28p^2}{60p^2+17}
= \frac{(48\theta - 10)p^2}{\theta(60p^2 + 24\theta + 5)}-\frac{28p^2}{60p^2+17}=\frac{2p^2(2\theta - 1)(300p^2 - 168\theta + 85)}{\theta(60p^2 + 24\theta + 5)(60p^2 + 17)}>0.$$
In order to prove $K>D_{k,d}(M)$, we only need to prove  
$$\frac{28p^2}{60p^2+17}>\frac{5p^3}{24d\theta} + \frac{b}{\theta}p^{3-k}\ge\frac{5p^3}{108}+ \frac{9}{35p^2} \qquad \left(\text{By } d\theta\ge\frac{9}{2},\quad \frac{b}{\theta} \le \frac{9}{35}\text{ and }3 - k \le -2\right).$$
It therefore suffices to prove
\[
g(p):= \frac{28p^2}{60p^2+17}-\frac{5p^3}{108}-\frac{9}{35p^2}>0.
\]
The function $g(p)$ is concave on $[1,2]$ since $g''(p)<0$.
Since $g(1)>0$ and $g(2)>0$, we have $g(p)>0$ on $[1,2]$.

(iii): Suppose that $2\le p\le d\theta$. We know that $d \ge k + 1 \ge 6$, $\theta = \frac{k-1}{d-1} \in (0, 1)$, and $\frac{b}{\theta} \le \frac{9}{35}$.
To prove $K > D_{k,d}(M)$, it suffices to prove 
\[
 F(p):=\frac{38p^2}{60p^2+29\theta}-\frac{p}{2d\theta}-\frac{25}{12dp}-\frac{b}{\theta} p^{3-k}>0.
\]
The function $F(p)$ is concave on $[2,d\theta]$ since $F''(p)<0$.
At $p=2$, we have
\begin{align*}
F(2) & = \frac{152}{240 + 29\theta} - \left(\frac{1}{d\theta} + \frac{25}{24d}\right) - \frac{b\,2^{3-k}}{\theta}
\\ & >\frac{152}{269}-\left( \frac{1}{4} + \frac{19}{24d}\right) -\frac{b\,2^{3-k}}{\theta}\qquad \left(\text{By } \frac{1}{d\theta} = \frac{d-1}{d(k-1)} \le \frac{d-1}{4d} = \frac{1}{4} - \frac{1}{4d}.\right)
\\ & \ge \frac{152}{269}- \frac{55}{144}-\frac{b\,2^{3-k}}{\theta}\qquad \left(\text{By } \frac{1}{4} + \frac{19}{24d} \le \frac{1}{4} + \frac{19}{24 \times 6}.\right)
\\ & \ge \frac{152}{269} - \frac{55}{144} - \frac{9}{140}>0. \qquad \left(\text{By } \frac{b}{\theta} \le \frac{9}{35},\quad k\ge 5.\right)
\end{align*}
Since $\theta < 1$ and $p = d\theta = \frac{d(k-1)}{d-1} > k - 1 \ge 4$, we have 
$$\frac{38p^2}{60p^2 + 29\theta} = \frac{38}{60 + \frac{29\theta}{p^2}} > \frac{38}{60 + \frac{29}{16}} = \frac{608}{989}.$$
From $\frac{b}{\theta} \le \frac{9}{35}$, $3 - k \le -2$, and $p > 4$, we get $\frac{b}{\theta}p^{3-k} < \frac{9}{35} \cdot \frac{1}{16} = \frac{9}{560}$.
Since $dp = \frac{d^2(k-1)}{d-1} > (d + 1)(k - 1) \ge 7 \times 4 = 28$, we obtain
\begin{align*}
F(d\theta)>\frac{608}{989}-\frac{d\theta}{2d\theta}-\frac{25}{12 \times 28}-\frac{9}{560}>0
\end{align*}
Therefore, $F(p)>0$ for $2\le p\le d\theta$. 
These three cases prove $K>D_{k,d}(M)$ for $1\le p\le d\theta$.
\end{proof}

\begin{proposition}\label{hd:rank-four-small}
Let $P(X)\in\mathbb Z[X]$ be a monic irreducible polynomial of degree $d\ge4$ with positive roots $\lambda_1,\ldots,\lambda_d$ and $\min_{1\le i\le d}\lambda_i<1$.
Suppose $d\ge5$, $k=4$, and $1\le p\le4$. Then $K>D_{4,d}(M)-1$, hence $K\ge D_{4,d}(M)$.
\end{proposition}
\begin{proof}
Recalling the notation introduced at the beginning of this section, we have
$t = \frac{4}{d-3}$, $A = \frac{K}{tM} = \frac{(d-3)K}{4M}$, $\theta = \frac{3}{d-1}$, and $M = \binom{d}{4}p^4$. 
By \eqref{Equation=Sce8=P3APSI}, we have 
\begin{align*}
\frac{p^3}{\theta}(A-\Psi_\theta(p))>\frac{38p^2}{60p^2+29\theta}.
\end{align*}
From \cref{prop:rank-four-profile}, we have 
\begin{small}
\begin{align*}
\frac{p^3}{\theta}\left(\frac{(d-3)\bigl(D_{4,d}(M) - 1\bigr)}{4M} - \Psi_\theta(p)\right) & \le \frac{p^3}{\theta}\left(\frac{4}{9dp^2} + \frac{1}{d(d-1)p^3} + \frac{1}{p^4}\left(\frac{1}{\binom{d}{3}} + \frac{9}{16d(d-1)^2} + \frac{1}{d(d-2)}\right)\right)
\\ & =\frac{d-1}{3}\left(\frac{4p}{9d} + \frac{1}{d(d-1)}\right)+ \frac{1}{\theta p}\left(\frac{1}{\binom{d}{3}} + \frac{9}{16d(d-1)^2} + \frac{1}{d(d-2)}\right)
\\ & = \frac{4(d-1)p}{27d} + \frac{1}{3d} + \frac{1}{p}\left(\frac{d+5}{3d(d-2)} + \frac{3}{16d(d-1)}\right).
\end{align*}
\end{small}
In order to prove $K > D_{4,d}(M) - 1$, we only need to prove 
\begin{align*}
 f_d(p):&=\frac{38p^2}{60p^2+29\theta}-\frac{4(d-1)p}{27d}-\frac{1}{3d}
 -\frac{1}{p}\left(\frac{d+5}{3d(d-2)}+\frac{3}{16d(d-1)}\right)
\\&  =\frac{38p^2}{60p^2+29\theta}-\frac{4p}{27} -\frac{1}{d}G_d(p) >0,
\end{align*}
where 
$$G_d(p) := \frac{1}{3} - \frac{4p}{27} + \frac{d+5}{3(d-2)p} + \frac{3}{16(d-1)p}
=\frac{1}{3} - \frac{4p}{27} + \frac{1}{3p}\left(1 + \frac{7}{d-2}\right)+ \frac{3}{16(d-1)p}.$$

Since $\theta = \frac{3}{d-1}$, $\frac{38p^2}{60p^2 + 29\theta}$ is a increasing function of $d\ge 5$.
It is clear that, for fixed $p$, $G_d(p)$ is decreasing in $d$. Thus, $G_d(p) \le G_5(p)$.
If $G_d(p) \ge 0$, then we have $f_d(p)\ge f_5(p)$ for fixed $p$.
We now consider the case $G_d(p) < 0$.
Since 
$$\frac{\partial G_d(p)}{\partial p} = -\frac{4}{27} - \frac{d+5}{3(d-2)p^2} - \frac{3}{16(d-1)p^2} < 0,$$
$G_d(p)$ is decreasing in $p \in [1, 4]$ for fixed $d$.
By $G_5(4)>0$, we have $G_5(p) > 0$ for all $p\in [1,4]$.
Hence, we get 
$$\frac{4p}{27} +\frac{1}{d}G_d(p)< \frac{4p}{27}<\frac{4p}{27} + \frac{1}{5}G_5(p).$$
Therefore, we still have  $f_d(p)\ge f_5(p)$ for fixed $p$.

We now consider the function 
$$f_5(p) = \frac{38p^2}{60p^2 + \frac{87}{4}} - \frac{16p}{135} - \frac{1}{15} - \frac{667}{2880p}.$$
The function $f_5$ is concave since $f_5''(p)<0$.
According to $f_5(1)>0$ and $f_5(4)>0$, we have $f_5(p)>0$ for $p \in [1, 4]$.
This completes the proof.
\end{proof}

\subsection{Larger coefficient means}

\begin{proposition}\label{hd:trace-one}
Let $P(X)\in\mathbb Z[X]$ be a monic irreducible polynomial of degree $d\ge4$ with positive roots $\lambda=(\lambda_1,\ldots,\lambda_d)$ and $\min_{1\le i\le d}\lambda_i<1$.
Let $4\le k<d$, $S=e_1(\lambda)=N+1$, $p\ge4$, and $p>d\theta$. Then $K>D_{k,d}(M)-1$.
\end{proposition}
\begin{proof}
From \cref{thm:fixed-trace-envelope}, among all positive real $d$-tuples $x=(x_1,\dots,x_d)$ with fixed trace $\sum_{i=1}^d x_i=S$, fixed $e_k(x)=M$, and $\min_i x_i\le 1$, the quantity $e_{k-1}(x)$ has a global minimum $T_{k-1}(S,a)$, which is attained by an explicit one-parameter tuple (ordinary or active branch).
Therefore, it suffices to prove the inequality for the tuple minimizing $K=e_{k-1}$. 
In this proof, $K$ denotes this minimum and $A=\frac{K}{tM}$. The quantities $S,M,p,\mu$ and the canonical head are unchanged.
For \eqref{Equation-Section8-MUP2}, the inequality $\mu^2-p^2>\frac{8}{5}\theta$ still holds. However, 
the inequality $A>\frac{1}{p}\sqrt{1+\frac{8\theta}{5p^2}}$ is no longer applicable, since $A = \frac{K}{tM}=\frac{e_{k-1}}{tM}$ has become smaller.

Recall that $m=\left\lfloor \frac{N}{d}\right\rfloor=\lfloor p_H\rfloor$ and $\delta_H=\frac{N}{d}-p_H$.
By \cref{comp:lower-head}, we have
\[
 m\ge\max(4,k-1),\qquad E<\frac{(k-1)^2}{9dp_H^2},\qquad
 \frac{k-1}{p_H}\le1,\qquad d\delta_H<\frac{1}{5}.
\]
Since $4 \le k < d$, we have
$$\mu-p_H=\frac{S}{d}-p_H=\frac{1}{d}+\delta_H<\frac{1}{d} + \frac{1}{5d} =\frac{6}{5d}<\frac{3}{4}\le\frac{k-1}{k}.$$
From \cref{hd:canonical-parameters}, we have $\lfloor p \rfloor \le p_H \le p$. Thus $p_H\ge4$.
It follows that
\begin{align*}
\frac{T_k(N+1,1)}{\binom{d}{k}}& =k(\mu-1)+1 \qquad \left(\text{By \eqref{Equation=Section-5-TKS1},}\quad S = N+1, \text{ and } \mu = \frac{S}{d}.\right)
\\ & <kp_H \qquad \left(\text{By }\mu - p_H < \frac{k-1}{k}.\right)
\\ & <p_H^k \qquad \left(\text{By }p_H\ge4 \text{ and } k\ge 4.\right)
\\ & \le\frac{M}{\binom{d}{k}}. \qquad \left(\text{By } p_H^k\binom{d}{k}=H \le M.\right)
\end{align*}
Thus $M>T_k(S,1)$.
\cref{thm:fixed-trace-envelope} yields the active minimizing tuple
\[
 \left(1,a^{d-2},S-1-(d-2)a\right),\qquad 1<a\le\frac{S-1}{d-1}.
\]
We divide the proof into the following steps.

\textbf{Step 1: We exclude $k=4$ with $d=5,6$.}
We recall that $m = \lfloor \frac{N}{d} \rfloor \ge 4$, $\nu = \frac{N}{d} - m \in [0, 1)$, $\theta = \frac{k-1}{d-1} = \frac{3}{d-1}$, and $\tau = \frac{M}{H} - 1 = \frac{R}{H} \ge 0$.
By \cref{hd:head-alignment}, we have $\delta_H\le\frac{\theta\nu(1-\nu)}{2m}$.
Then we obtain
\begin{align*}
\frac{H}{\binom{d}{4}\left(\frac{N}{d}\right)^4} & =\frac{\binom{d}{4}p_H^4}{\binom{d}{4}\left(\frac{N}{d}\right)^4} 
 = \left(\frac{p_H}{N/d}\right)^4
\\ &=\left(1-\frac{d\delta_H}{N}\right)^4 \qquad \left(\text{By }  \delta_H=\frac{N}{d}-p_H.\right)
\\ &  \ge 1-\frac{4d\delta_H}{N} \qquad \left(\text{By }  (1 - x)^4 \ge 1 - 4x.\right)
\\ & \ge 1- \frac{2}{m}\cdot\frac{d\theta\nu(1-\nu)}{N}  \qquad \left(\text{By }  \delta_H\le\frac{\theta\nu(1-\nu)}{2m}.\right)
\\ & \ge 1-\frac{d\theta\nu(1-\nu)}{2N}. \qquad \left(\text{By }  m\ge 4.\right)
\end{align*}
Since $\nu(1-\nu)\le \frac{1}{4}$ and $\theta = \frac{3}{d-1} < 1$, we have 
$\frac{\theta}{2}\nu(1-\nu) \le \frac{1}{2} \cdot 1 \cdot \frac{1}{4} = \frac{1}{8}$.
Form $\frac{N}{d}\ge4$, we get $\frac{N}{d} - \frac{\theta}{2}\nu(1-\nu) \ge 4 - \frac{1}{8} = \frac{31}{8} > 0$.
Therefore, we have $1-\frac{d\theta\nu(1-\nu)}{2N} = \frac{d}{N}\left(\frac{N}{d} - \frac{\theta}{2}\nu(1-\nu)\right) > 0$.

By \cref{thm:fixed-trace-envelope}, among all positive real $d$-tuples with fixed trace $S=N+1$ and minimum component $\le1$, the value of $e_4$ is bounded above by the maximum of $T_4(N+1,a)$ over $a\in(0,\frac{S-1}{d-1}]$. 
Moreover, since $T_4(N+1,a)$ is strictly increasing in $a\in(0,\frac{S-1}{d-1}]=(0,\frac{N}{d-1}]$, its maximum is attained at the right endpoint $a=\frac{N}{d-1}$.
Therefore, we have 
$$\bigl(1, a^{d-2}, S - 1 - (d-2)a\bigr)=\left(1, a^{d-2}, N - (d-2)\frac{N}{d-1}\right)=\left(1, \left(\frac{N}{d-1}\right)^{d-1}\right)$$
and 
$$T_4\left(N+1, \frac{N}{d-1}\right) = \binom{d-1}{4}a^4 + \binom{d-1}{3}a^3.$$
It follows that 
\begin{align*}
 \frac{T_4\left(N+1,\frac{N}{d-1}\right)}{\binom{d}{4}\left(\frac{N}{d}\right)^4}
 =\frac{d^3(d-4)}{(d-1)^4}+\frac{4d^3}{(d-1)^3N}
 =1-\frac{6d^2-4d+1}{(d-1)^4}+\frac{4d^3}{(d-1)^3N}.
\end{align*}
Since $H\le M=e_4\le T_4\left(N+1,\frac{N}{d-1}\right)$ and $\frac{N}{d}=m+\nu\ge4+\nu$, we obtain 
\begin{align*}
 0\le\tau& =\frac{M}{H}-1
  =\frac{\frac{M}{\binom{d}{4}\left(\frac{N}{d}\right)^4}
 -\frac{H}{\binom{d}{4}\left(\frac{N}{d}\right)^4}}{\frac{H}{\binom{d}{4}\left(\frac{N}{d}\right)^4}} 
 \le \frac{\frac{M}{\binom{d}{4}\left(\frac{N}{d}\right)^4}
 -\frac{H}{\binom{d}{4}\left(\frac{N}{d}\right)^4}}{1-\frac{d\theta\nu(1-\nu)}{2N}}  
\\& \le \frac{1-\frac{6d^2-4d+1}{(d-1)^4}+\frac{4d^3}{(d-1)^3N}-(1-\frac{d\theta\nu(1-\nu)}{2N})}{1-\frac{d\theta\nu(1-\nu)}{2N}} 
\\ & =  \frac{\frac{4d^2}{(d-1)^3}-\frac{6d^2-4d+1}{(d-1)^4}\frac{N}{d}
+\frac{\theta}{2}\nu(1-\nu)}{\frac{N}{d}-\frac{\theta}{2}\nu(1-\nu)}
 \le  \frac{\frac{4d^2}{(d-1)^3}-\frac{6d^2-4d+1}{(d-1)^4}(4+\nu)
+\frac{\theta}{2}\nu(1-\nu)}{\frac{N}{d}-\frac{\theta}{2}\nu(1-\nu)}
\\ &=
 \begin{cases}
 \displaystyle
 \frac{-\frac{31}{64}-\frac{35\nu}{256}-\frac{3\nu^2}{8}}{\frac{N}{5}-\frac{3}{8}\nu(1-\nu)},&d=5,\\[3mm]
 \displaystyle
 \frac{-\frac{52}{625}-\frac{11\nu}{1250}-\frac{3\nu^2}{10}}{\frac{N}{6}-\frac{3}{10}\nu(1-\nu)},&d=6.
 \end{cases}
\end{align*}
Since $\frac{N}{d} - \frac{\theta}{2}\nu(1-\nu) \ge 4 - \frac{1}{8} = \frac{31}{8} > 0$, both denominators are positive.
Both numerators are negative for $0\le\nu<1$.
This yields a contradiction.

Hence the remaining cases satisfy $k\ge5$ or $k=4$ with $d\ge7$. In particular, $d\ge6$.

\textbf{Step 2: Set $w=1-y=1-\frac{dp_H\tau}{k}$. We prove $0<w\le1$ and estimate $dw^2$.} Set $\Delta=d(\mu-p)$. 

\textbf{(i): We first consider a lower bound for $\Delta$.}
From \eqref{Equation=Section83=PPH}, we have $\frac{p}{p_H}<1+\frac{1}{dm}$ and $\tau < \frac{k}{dm}$.
We deduce 
\begin{align*}
 \frac{\mu}{p_H}&=1+\frac{\frac{1}{d}+\delta_H}{p_H} \qquad \left(\text{By } \mu =\frac{N+1}{d} \text{ and }\delta_H = \frac{N}{d} - p_H.\right)
\\& \le1+\frac{1}{dm}+\frac{\theta}{8m^2}. \qquad \left(\text{By } \delta_H \le \frac{\theta\nu(1-\nu)}{2m} \le \frac{\theta}{8m} \text{ and }p_H \ge m > 0.\right)
\end{align*}
Consequently, from $\theta<1$ and $m\ge 4$, we have 
$$\frac{p+\mu}{p_H} < 2 + \frac{2}{dm} + \frac{\theta}{8m^2} \le 2 + \frac{1}{2d} + \frac{\theta}{8m^2}< 2 + \frac{1}{2d} + \frac{1}{128}.$$
It follows that 
\begin{align*}
 \Delta=\frac{d(\mu^2-p^2)}{\mu+p} &>\frac{8d\theta}{5(\mu+p)}\qquad \left(\text{By } \mu^2-p^2>\frac{8}{5}\theta.\right)
 \\ & = \frac{8d\theta}{5}\cdot \frac{1}{p_H}\cdot\frac{p_H}{\mu+p}
 \ge \frac{8d\theta}{5}\cdot \frac{1}{p_H}\cdot \left(\frac{1}{2 + \frac{1}{2d} + \frac{1}{128}} \right)
 \\ & \ge \frac{8d\theta}{5}\cdot \frac{1}{p_H}\cdot \left( \frac{1}{2}-\frac{1}{4}\left( \frac{1}{2d} + \frac{1}{128}\right)\right)
 \qquad \left(\text{By } \frac{1}{2+x}\ge\frac{1}{2}-\frac{x}{4}.\right)
 \\ & =\left(\frac{51}{64}-\frac{1}{5d}\right)\frac{d\theta}{p_H}.
\end{align*}

\textbf{(ii): We now consider an upper bound for $\Delta$.}
We have 
$$\Delta = d(\mu - p_H) - d(p - p_H) = d\left(\frac{1}{d} + \delta_H\right) - d(p - p_H) = 1 + d\delta_H - d(p - p_H).$$
By $M = \binom{d}{k}p^k$, $H = \binom{d}{k}p_H^k$, and $\tau = \frac{M}{H} - 1$, we get 
$\left(\frac{p}{p_H}\right)^k = \frac{M}{H} = 1 + \tau$, i.e., $p=p_H(1+\tau)^{\frac{1}{k}}$.

We now consider the function $g(\tau) = (1+\tau)^{\frac{1}{k}}$. Then we have
$g(0) = 1$, $g'(\tau) = \frac{1}{k}(1+\tau)^{\frac{1}{k} - 1}$, and 
$g''(\tau) = \frac{1}{k}\left(\frac{1}{k} - 1\right)(1+\tau)^{\frac{1}{k} - 2} = -\frac{k-1}{k^2}(1+\tau)^{\frac{1}{k} - 2}$.
Since $k \ge 4 > 1$ and $1 + \tau \ge 1$, it follows that $0 < (1+\tau)^{\frac{1}{k} - 2} \le 1$. Then 
$g''(\tau) = -\frac{k-1}{k^2}(1+\tau)^{\frac{1}{k} - 2} \ge -\frac{k-1}{k^2}$.
Therefore, there exists some $\xi \in [0, \tau]$ such that
$$(1+\tau)^{\frac{1}{k}} = g(0) + g'(0)\tau + \frac{1}{2}g''(\xi)\tau^2 = 1 + \frac{\tau}{k} + \frac{1}{2}g''(\xi)\tau^2
\ge 1 + \frac{\tau}{k} - \frac{k-1}{2k^2}\tau^2.$$
It follows that 
\begin{align*}
d(p - p_H) = dp_H\Bigl((1+\tau)^{\frac{1}{k}} - 1\Bigr) & \ge dp_H\left(\frac{\tau}{k} - \frac{k-1}{2k^2}\tau^2\right)
\\ & = y - \frac{(k-1)y^2}{2dp_H}. \qquad \left(\text{By } \tau=\frac{ky}{dp_H}.\right)
\end{align*}
Thus, we obtain
\begin{align*}
\Delta & = 1 + d\delta_H - d(p - p_H)  \le 1+ d\delta_H -y + \frac{(k-1)y^2}{2dp_H}= w + d\delta_H + \frac{k-1}{p_H}\cdot\frac{(1-w)^2}{2d}
\\ & \le w + \frac{589}{4608}\frac{d\theta}{p_H} + \frac{k-1}{p_H}\cdot\frac{(1-w)^2}{2d}
\qquad \left(\text{By \cref{comp:lower-head}}.\right)
\\ & \le\overline\Delta:=w+\frac{k-1}{p_H}\left(\frac{9d}{70(d-1)}+\frac{(1-w)^2}{2d}\right).
\qquad \left(\text{By }\frac{589}{4608}\frac{d\theta}{p_H} < \frac{9}{70}\frac{d(k-1)}{(d-1)p_H}.\right)
\end{align*}

\textbf{(iii): We now prove $0<w\le1$.}
The upper and lower bounds on $\Delta$ together yield
$$\left(\frac{51}{64} - \frac{1}{5d}\right)\frac{d(k-1)}{(d-1)p_H} < \Delta \le w + \frac{k-1}{p_H}\left(\frac{9d}{70(d-1)} + \frac{y^2}{2d}\right).$$
Equivalently, one has
$$\left(\frac{51}{64} - \frac{1}{5d}\right)\frac{d}{d-1} < \frac{p_H w}{k-1} + \frac{9}{70}\frac{d}{d-1} + \frac{y^2}{2d},$$
i.e., 
\[
 \frac{p_Hw}{k-1}>\left(\frac{1497}{2240}-\frac{1}{5d}\right)\frac{d}{d-1}-\frac{y^2}{2d}.
\]
According to $y = \frac{dp_H \tau}{k}$ and $\tau = \frac{R}{H} \ge 0$, we have $y \ge 0$.
Since $\tau < \frac{k}{dm}$, we have $0\le y = \frac{dp_H \tau}{k} < \frac{p_H}{m}$
From $p_H \le \frac{N}{d} = m + \nu < m + 1$ and $m \ge 4$, we get $\frac{p_H}{m} < 1 + \frac{1}{m} \le 1 + \frac{1}{4} = \frac{5}{4}$.
By $d\ge 6$, we have 
$$ \frac{p_Hw}{k-1}>\left(\frac{1497}{2240}-\frac{1}{5d}\right)\frac{d}{d-1}-\frac{y^2}{2d}> \left(\frac{1497}{2240}-\frac{1}{5d}\right)-\frac{y^2}{2d}> \frac{1497}{2240}-\frac{1}{5\cdot 6}- \frac{25/16}{2 \times 6}>0.$$
Since $p_H > 0$  and $k - 1 > 0$, one has $w > 0$.
Moreover, by $w = 1 - y$ and $y \ge 0$, we obtain $w \le 1$ and $0 \le y < 1$.

\textbf{(iv): We now estimate $dw^2$.}
Once again, by substituting $y^2<1$ into the same bound, we get
$$\frac{p_H w}{k-1} > \left(\frac{1497}{2240} - \frac{1}{5d}\right)\frac{d}{d-1} - \frac{1}{2d}=\frac{2}{3}+\frac{11d^2-224d+3360}{6720d(d-1)}>\frac{2}{3}.$$
Set
\[
z=\frac{k-1}{p_Hw}<\frac{3}{2},\qquad q(w)=\frac{19}{14}-\frac{w}{4}+\frac{w^2}{8}.
\]
It follows from \cref{comp:lower-head} that $zw=\frac{k-1}{p_H}\le1$. 
Therefore, we have
\begin{align*}
\frac{\overline\Delta}{w} &=1+z\left(\frac{9d}{70(d-1)}+\frac{(1-w)^2}{2d}\right)
\\ & < 1+\frac{3}{2}\left(\frac{9}{70}\cdot\frac{6}{5}+\frac{(1-w)^2}{2\cdot 6}\right)
\qquad \left(\text{By }z < \frac{3}{2},\ d \ge 6.\right)
\\&=1+\frac{81}{350}+\frac{(1-w)^2}{8}
 =q(w)-\frac{1}{1400}<q(w)\le\frac{19}{14}<\frac{7}{5}.
\end{align*}
The penultimate inequality follows from $q'(w)=\frac{w-1}{4}\le0$ on $[0,1]$. 
Consequently, we have $\overline\Delta<\frac{7w}{5}$ and
\begin{align*}
\frac{k\Delta}{p_H w^2} = \frac{k}{k-1} \cdot \frac{k-1}{p_H w} \cdot \frac{\Delta}{w} 
& = \frac{k}{k-1} \cdot z \cdot \frac{\Delta}{w}
< \frac{kzq(w)}{k-1} \qquad \left(\text{By }\Delta \le \overline{\Delta},\ \frac{\overline{\Delta}}{w} < q(w).\right)
\\ & < \frac{3k}{2(k-1)}\cdot\frac{7}{5} \qquad \left(\text{By }z < \frac{3}{2},\ q(w) < \frac{7}{5}.\right)
\\ & \le\frac{14}{5}<\frac{45}{16}. \qquad \left(\text{By }k \ge 4.\right)
\end{align*}

We next obtain a lower bound for $\Delta$ from the endpoint of \cref{thm:fixed-trace-envelope}. 
Set $Q=\frac{S-1}{d-1}>1$.
By substituting $a = Q$, the endpoint tuple is $\left(1,a^{d-2},S-1-(d-2)a\right)=(1,Q^{d-1})$.
Thus, by $M = T_k(S, a) \le T_k(S, Q)$, we have
\begin{align*}
p^k=\frac{M}{\binom{d}{k}}\le\frac{e_k(1,Q^{d-1})}{\binom{d}{k}}=\frac{\binom{d-1}{k}Q^k + \binom{d-1}{k-1}Q^{k-1}}{\binom{d}{k}}
= \left(1 - \frac{k}{d}\right)Q^k + \frac{k}{d}Q^{k-1} = Q^k\left(1 - \frac{k}{d}\left(1 - \frac{1}{Q}\right)\right)
\end{align*}
and 
$$\mu = \frac{S}{d} = \frac{(d-1)Q + 1}{d} = Q - \frac{Q - 1}{d} = Q\left(1 - \frac{1}{d}\left(1 - \frac{1}{Q}\right)\right).$$
By an argument similar to the preceding one, using the Taylor expansion, we obtain
\[
 (1-x)^{\frac{1}{k}}\le1-\frac{x}{k}-\frac{k-1}{2k^2}x^2
\]
for $0\le x<1$.
By set $0<x:=\frac{k}{d}\left(1-\frac{1}{Q}\right)<1$, we obtain
\begin{align*}
p \le Q\left(1 - \frac{k}{d}\left(1-\frac{1}{Q}\right)\right)^{\frac{1}{k}}  \le Q\left(1 - \frac{\frac{k}{d}\left(1-\frac{1}{Q}\right)}{k} - \frac{k-1}{2k^2}\left(\frac{k}{d}\left(1-\frac{1}{Q}\right)\right)^2\right)
\end{align*}
Thus, we have 
\begin{align*}
 \mu-p\ge Q\left(1-\frac{1}{d}\left(1-\frac{1}{Q}\right)\right)-Q\left(1-\frac{1}{d}\left(1-\frac{1}{Q}\right)
          -\frac{k-1}{2d^2}\left(1-\frac{1}{Q}\right)^2\right)
 =\frac{(k-1)Q}{2d^2}\left(1-\frac{1}{Q}\right)^2.
\end{align*}
Since $\Delta = d(\mu - p) > 0$, we have $\mu>p\ge4$ and $Q - \mu = \frac{d\mu - 1}{d-1} - \mu = \frac{\mu - 1}{d-1} > 0$.
Thus, we have $Q>\mu\ge p\ge p_H\ge m\ge4$.
It follows that 
$$\Delta = d(\mu - p)\ge \frac{(k-1)Q}{2d}\left(1-\frac{1}{Q}\right)^2 \ge \frac{(k-1)p}{2d}\left(1 - \frac{1}{p}\right)^2.$$
Furthermore, by $p \ge 4$ and $1 - \frac{1}{p} \ge \frac{3}{4}$, we have 
$$\frac{45}{16}w^2> \frac{k\Delta}{p_H}\ge \frac{k(k-1)}{2d} \cdot \frac{p}{p_H} \cdot \left(1 - \frac{1}{p}\right)^2\ge \frac{k(k-1)}{2d} \cdot 1 \cdot \frac{9}{16} = \frac{9k(k-1)}{32d}.$$
The first inequality above follows from the preceding proof.
It follows that
$$dw^2 > \frac{9k(k-1)}{32} \cdot \frac{16}{45} = \frac{k(k-1)}{10}.$$

\textbf{(v): Set $\eta=\frac{1}{d-1}$. We refine the case $k=4$ and $7\le d\le9$.}
By $dw^2 > \frac{6}{5}$ and $d \le 9$, we have $w^2 > \frac{6}{5d} \ge \frac{6}{45} >\frac{1}{9}$, i.e., $w>\frac{1}{3}$.
Because $q(w)$ is strictly decreasing on $[0,1]$ and $w>\frac{1}{3}$, we have
\[
q(w)<q\left(\frac{1}{3}\right)=\frac{649}{504}<\frac{13}{10}.
\]
As we previously proved $\frac{k\Delta}{p_H w^2} < \frac{kzq(w)}{k-1}$ and $z = \frac{k-1}{p_H w} < \frac{3}{2}$, substituting $k=4$ into it yields 
\[
\frac{4\Delta}{p_Hw^2}<\frac{4}{3}zq(w)<\frac{13}{5}.
\]
As we previously proved $\frac{k\Delta}{p_H} \ge \frac{9k(k-1)}{32d}$, substituting $k=4$ into it yields $\frac{4\Delta}{p_H}\ge\frac{27}{8d}$.
Thus, we obtain 
$$\frac{27}{8d} < \frac{13}{5}w^2 \implies dw^2 > \frac{27}{8} \cdot \frac{5}{13} = \frac{135}{104}.$$
Since $\eta = \frac{1}{d-1} \le \frac{1}{6}$, we have $d\eta^2 = \eta(1+\eta) \le \frac{1}{6}\left(1 + \frac{1}{6}\right) = \frac{7}{36}$.
Furthermore, 
$$\left(\frac{\eta}{w}\right)^2 = \frac{d\eta^2}{dw^2} = \frac{\eta(1+\eta)}{dw^2} < \frac{104}{135}\eta(1+\eta)\le \frac{104}{135} \cdot \frac{7}{36} <\left(\frac{7}{18}\right)^2.$$
As $w^2 > \frac{135}{104d} \ge \frac{135}{104 \times 9} = \frac{15}{104}>\frac{9}{64}$, 
it follows that $w>\frac{3}{8}$ and $y = 1 - w<\frac{5}{8}$.
We now deduce 
\begin{align*}
 \frac{1}{z}= \frac{p_H w}{k-1} & > \left(\frac{1497}{2240} - \frac{1}{5d}\right)\frac{d}{d-1} - \frac{y^2}{2d}
 \\ & = \frac{1497}{2240} + \frac{1497/2240}{d-1} - \frac{1}{5(d-1)} - \frac{y^2}{2d}
 \\ &\ge  \frac{1497}{2240} + \frac{1497/2240}{d-1} - \frac{1}{5(d-1)} -\frac{25}{128(d-1)}\qquad \left(\text{By }  \frac{y^2}{2d} < \frac{25}{128d} < \frac{25}{128(d-1)} .\right)
\\ & = \frac{1497}{2240}+\frac{\frac{1497}{2240}-\frac{1}{5}-\frac{25}{128}}{d-1}
\ge\frac{1497}{2240}+\frac{\frac{1497}{2240}-\frac{1}{5}-\frac{25}{128}}{8}
 >\frac{7}{10}.
\end{align*}
Hence $z<\frac{10}{7}$ in these dimensions.

With the notation in \cref{comp:profile-remainder}, we have $s=k-1$ and $J(y)=sy^{1-\frac{1}{s}}-(s-1)y$.
Set $L=1+\frac{w}{3}$ and $f=\frac{s-1}{2s}$.

\textbf{Step 3: We estimate the head and remainder terms.}
For $0\le w<1$, let $g(w) := 1 - J(1 - w)$.
By computing the second derivative, we obtain
$$g''(w) = 2f(1-w)^{-1-\frac{1}{s}}.$$
We now consider the function $\phi(w) = (1-w)^{-\alpha}$, where $\alpha = 1 + \frac{1}{s} > 1$.
Since $\phi''(w) = \alpha(\alpha+1)(1-w)^{-\alpha-2} > 0$, one has 
$$(1-w)^{-1-\frac{1}{s}} \ge \phi(0) + \phi'(0)w = 1 + \left(1 + \frac{1}{s}\right)w.$$
Thus, 
\[g''(w)=2f(1-w)^{-1-\frac{1}{s}}\ge2f\left(1+\left(1+\frac{1}{s}\right)w\right)\ge2f(1+w).
\]
From $g(0) = g'(0) = 0$, we have $g'(t) = \int_0^t g''(u)\,du$.
Moreover, 
\begin{align*}
g(w) &= \int_0^w \left(\int_0^t g''(u)\,du\right)dt = \int_0^w g''(u)\left(\int_u^w dt\right)du = \int_0^w (w - u)g''(u)\,du
\\ & \ge 2f\int_0^w (w - u)(1 + u)\,du = 2f\int_0^w \bigl(w + (w-1)u - u^2\bigr)\,du 
\\ &= 2f\left[wu + \frac{w-1}{2}u^2 - \frac{u^3}{3}\right]_0^w  
= 2f\left(\frac{w^2}{2} + \frac{w^3}{6}\right) = fw^2\left(1 + \frac{w}{3}\right) = fw^2 L.
\end{align*}
When $w=1$, we also have $1 - J(0) = 1 > \frac{2(s-1)}{3s} = f \cdot 1^2 \cdot \frac{4}{3}$.

In order to prove $K > D_{k,d}(M) - 1$, we only need to prove $dp^2 A > \frac{dp^2}{tM}\bigl(D_{k,d}(M) - 1\bigr)$, where
$A = \frac{K}{tM}$. 
From $S = N + 1$ and $\mu = \frac{S}{d}$, we get
$$[d(\mu - p^2 A)]_+ \ge d\mu - dp^2 A = N + 1 - dp^2 A,$$
i.e.,
$$dp^2 A \ge N + 1 - [d(\mu - p^2 A)]_+.$$
By $0 \le y < 1$, it follows from \cref{comp:profile-remainder} that
$$\frac{dp^2}{tM}\bigl(D_{k,d}(M) - 1\bigr) \le N + E + J(y) + \mathcal{T}(y).$$
Therefore, it suffices to prove
$$N + 1 - [d(\mu - p^2 A)]_+ > N + E + J(y) + \mathcal{T}(y).$$
Furthermore, we need only prove
$$E + \mathcal{T}(y) + [d(\mu - p^2 A)]_+ < 1 - J(y).$$
Since $0<fw^2 L \le 1 - J(y)$ is already established, it is enough to prove
$$\frac{E + \mathcal{T}(y) + [d(\mu - p^2 A)]_+}{fw^2 L} < 1.$$
To prove the above inequality, we consider an upper bound for its left-hand side separately.

Define
\[
 Q_s(\eta)=\begin{cases}
 \displaystyle
 \frac{1}{L}\left(\frac{17z^2}{15}+\frac{3z(1-w)^{\frac{1}{3}}}{2w}\right)\eta,&s=3\ (k=4),\\[3mm]
 \displaystyle
 \frac{1}{L}\left(\left(\frac{77z^2}{108}+\frac{4z\sqrt{1-w}}{3w}+\frac{25z^3w}{96}+\frac{3z^3w}{70}\right)\eta
 +\frac{3z^3w}{70}\right),&s\ge4\ (k\ge 5).
 \end{cases}
\]
We prove that
\[
 \frac{E+\mathcal T(y)}{fw^2L}\le Q_s(\eta).
\]
From \cref{comp:lower-head}, we have $E<\frac{(k-1)^2}{9dp_H^2}$.
Therefore, 
\begin{align*}
\frac{E}{fw^2 L} < \frac{(k-1)^2}{9dp_H^2 \cdot fw^2 L} & = \frac{1}{9f} \cdot \left(\frac{k-1}{p_H w}\right)^2 \cdot \frac{1}{dL}
\\ & < \frac{2s}{9(s-1)}\frac{z^2}{dL} \qquad \left(\text{By } \frac{k-1}{p_H w} = z,\  f = \frac{s-1}{2s}.\right)
\\ & <\frac{2s}{9(s-1)}\frac{z^2\eta}{L}\qquad \left(\text{By } \frac{1}{d} < \frac{1}{d-1} = \eta.\right)
\\ & = \frac{2}{9}\left(1 + \frac{1}{s-1}\right)\frac{z^2\eta}{L}.
\end{align*}
Its coefficient is $\frac{2s}{9(s-1)}=\frac{1}{3}$ for $s=3$ and $\frac{2s}{9(s-1)} \le \frac{2 \times 4}{9 \times (4-1)} = \frac{8}{27}$ for $s\ge4$.
We now consider an upper bound for $\frac{\mathcal T(y)}{fw^2 L}$ in the following two cases.

(i): If $s=3$, then $k=4$. We only need to consider $d\ge 7$. 
Then we have $\eta=\frac{1}{d-1}\le\frac{1}{6}$, $f = \frac{s-1}{2s} =\frac{1}{3}$,
$p_H=\frac{3}{zw}$, $d - 2= \frac{1}{\eta} - 1 = \frac{1-\eta}{\eta}$, and 
$d + 5 = \frac{1}{\eta} + 6 = \frac{1+6\eta}{\eta}$.
By \cref{comp:profile-remainder}, we have 
\begin{align*}
\frac{\mathcal{T}(y)}{fw^2 L} &= \frac{1}{fw^2 L}\left(\frac{d+5}{(d-1)(d-2)p_H^2} + \frac{3y^{\frac{1}{3}}}{2(d-1)p_H}\right)
\\ & =\frac{1}{fL} \cdot \frac{1}{(p_H w)^2} \cdot \frac{1}{d-1} \cdot \frac{d+5}{d-2} +\frac{1}{f} \cdot \frac{1}{2wL} \cdot \frac{3}{p_H w} \cdot \frac{1}{d-1} \cdot y^{\frac{1}{3}} 
\\ & =\frac{3}{L} \cdot \frac{z^2}{9} \cdot \eta \cdot \frac{1+6\eta}{1-\eta}
+3 \cdot \frac{1}{2wL} \cdot z \cdot \eta \cdot (1-w)^{\frac{1}{3}}
 =\frac{z^2\eta(1+6\eta)}{3(1-\eta)L}+\frac{3z\eta(1-w)^{\frac{1}{3}}}{2wL}
\\ & \le \frac{4}{5}\frac{z^2\eta}{L}+\frac{3z\eta(1-w)^{\frac{1}{3}}}{2wL}. \qquad \left(\text{By } 0 < \eta \le \frac{1}{6}.\right)
\end{align*}
Therefore, we obtain 
$$\frac{E + \mathcal{T}(y)}{fw^2L} < \frac{1}{3}\frac{z^2\eta}{L}+\frac{4}{5}\frac{z^2\eta}{L} + \frac{3z\eta(1-w)^{\frac{1}{3}}}{2wL} = \frac{1}{L}\left(\frac{17z^2}{15} + \frac{3z(1-w)^{\frac{1}{3}}}{2w}\right)\eta = Q_3(\eta).$$
This proves the claim for $s=3$.

(ii): If $s\ge4$, then $\eta=\frac{1}{d-1}\le\frac{1}{5}$, $d - 2 = \frac{1-\eta}{\eta}$, $p_H=\frac{s}{zw}$, and $\frac{1}{f} = \frac{2s}{s-1}$.
By \cref{comp:profile-remainder}, we have 
\begin{align*}
\frac{\mathcal{T}(y)}{fw^2 L} &=\frac{1}{fw^2 L} \left(\frac{s(s-1)y^{1-\frac{3}{s}}}{6(d-2)p_H^2}+\frac{sy^{1-\frac{2}{s}}}{2(d-1)p_H}
+\frac{25s(s-1)y^{1-\frac{4}{s}}}{12(d-1)(d-2)p_H^3}+\frac{dB_{d-k}(d-1)}{t\binom{d}{k}}p_H^{2-k} \right).
\end{align*}
The first three terms yield 
\begin{align*}
 \frac{1}{fw^2L}\frac{s(s-1)y^{1-\frac{3}{s}}}{6(d-2)p_H^2}
 &=\frac{1}{f} \cdot \frac{s(s-1)}{6} \cdot \frac{1}{(d-2)L} \cdot \frac{1}{(p_H w)^2} \cdot y^{1-\frac{3}{s}}
 \\ & =\frac{2s}{s-1} \cdot \frac{s(s-1)}{6} \cdot \frac{\eta}{(1-\eta)L} \cdot \frac{z^2}{s^2} \cdot y^{1-\frac{3}{s}}
 =\frac{z^2\eta}{3(1-\eta)L}y^{1-\frac{3}{s}}
 \\ & \le\frac{5}{12}\frac{z^2\eta}{L}, \qquad \left(\text{By } 1 - \eta \ge \frac{4}{5},\ \ y^{1-\frac{3}{s}} \le 1.\right)
\end{align*}
\begin{align*}
 \frac{1}{fw^2L}\frac{sy^{1-\frac{2}{s}}}{2(d-1)p_H}
& = \frac{1}{f} \cdot \frac{s}{2} \cdot \frac{1}{d-1} \cdot \frac{1}{p_H w} \cdot \frac{1}{wL} \cdot y^{1-\frac{2}{s}}
 =\frac{2s}{s-1} \cdot \frac{s}{2} \cdot \eta \cdot \frac{z}{s} \cdot \frac{1}{wL} \cdot y^{1-\frac{2}{s}}
\\ &=\frac{s}{s-1}\frac{z\eta}{wL}y^{1-\frac{2}{s}}
\\ & \le\frac{4z\eta\sqrt{1-w}}{3wL}, \qquad \left(\text{By } \frac{s}{s-1} \le \frac{4}{3},\ 1 - \frac{2}{s} \ge 1 - \frac{2}{4} = \frac{1}{2}.\right)
\end{align*}
and 
\begin{align*}
 \frac{1}{fw^2L}\frac{25s(s-1)y^{1-\frac{4}{s}}}{12(d-1)(d-2)p_H^3}
&  =\frac{2s}{s-1} \cdot \frac{25s(s-1)}{12} \cdot \eta \cdot \frac{\eta}{1-\eta} \cdot \frac{z^3 w}{s^3 L} \cdot y^{1-\frac{4}{s}} 
\qquad \left(\text{By } p_H^3 w^2 = \frac{s^3}{z^3 w}.\right)
\\ &=\frac{25z^3w\eta^2}{6s(1-\eta)L}y^{1-\frac{4}{s}}=\frac{25z^3 w\eta}{L} \cdot \frac{\eta}{6s(1-\eta)} \cdot y^{1-\frac{4}{s}}
\\ & \le\frac{25z^3w\eta}{96L}.\qquad \left(\text{By }\frac{1}{6s} \le \frac{1}{24},\ \frac{\eta}{1-\eta} \le \frac{1/5}{4/5} = \frac{1}{4}.\right)
\end{align*}
When $s=4$, the factor $y^{1-\frac{4}{s}}$ is one, including at $y=0$; when $s>4$, it lies in $[0,1]$.
The remaining support term satisfies
\begin{align*}
\frac{1}{fw^2L}\frac{dB_{d-k}(d-1)}{t\binom{d}{k}}p_H^{2-k}&=\frac{d}{fw^2L}\cdot p_H^{2-k}\cdot \frac{(d-k+1)B_{d-k}(d-1)}{k\binom{d}{k}}
\\ & \le \frac{d}{fw^2L}\cdot p_H^{2-k}\cdot \frac{9}{35}\theta = \frac{d}{fw^2L}\cdot p_H^{2-k}\cdot \frac{9s}{35(d-1)}
\qquad \left(\text{By \cref{hd:support}}.\right)
\\ & = \frac{1}{fw^2L}\cdot p_H^{2-k}\cdot \frac{9s}{35}(1+\eta)\qquad \left(\text{By }\frac{d}{d-1} = 1 + \frac{1}{d-1} = 1 + \eta.\right)
\\ & =\frac{1}{fw^2L}\cdot \left(\frac{z}{s}\right)^{s-1} w^{s-1}\cdot \frac{9s}{35}(1+\eta)\quad \left(\text{By }2 - k = -s+1,\ p_H = \frac{s}{zw}.\right)
\\ &\le\frac{18s^2}{35(s-1)L}\left(\frac{z}{s}\right)^{s-1}w^{s-3}(1+\eta)\qquad \left(\text{By }\frac{1}{fw^2L} = \frac{2s}{(s-1)w^2L}.\right)
\\&\le \frac{18s^2}{35(s-1)L}\left(\frac{z}{s}\right)^{s-1}w(1+\eta)\qquad \left(\text{By }w^{s-3}\le w.\right)
\\ & \le\frac{3z^3w(1+\eta)}{70L}. \qquad \left(\text{By }\frac{s^2}{s-1}\left(\frac{z}{s}\right)^{s-1}\le \frac{z^3}{12}.\right)
\end{align*}
For the last inequality above, we consider the function $h(s) = \frac{s^2}{s-1}\left(\frac{z}{s}\right)^{s-1}$.
Then we have
$$\frac{h'(s)}{h(s)} = \frac{d}{ds}\log h(s) = -\log s + \frac{3-s}{s} - \frac{1}{s-1} + \log z = \log\left(\frac{z}{s}\right) - \frac{s-3}{s} - \frac{1}{s-1}.$$
By $s \ge 4$  and $0 < z < \frac{3}{2}$, we have $\frac{h'(s)}{h(s)} < 0$ and $h'(s) < 0$.
Thus, we get $h(s) \le h(4) = \frac{z^3}{12}$.

Therefore, we obtain
\begin{align*} 
\frac{E + \mathcal{T}(y)}{fw^2L} \le \frac{1}{L}\left(\frac{77z^2}{108} + \frac{4z\sqrt{1-w}}{3w} + \frac{25z^3w}{96}\right)\eta + \frac{1}{L}\left(\frac{3z^3w}{70}\eta + \frac{3z^3w}{70}\right) 
= Q_s(\eta). 
\end{align*}

\textbf{Step 4: We consider $a\ge p$.}
By \cref{comp:aligned-exceptions} or \eqref{Equation-Foum-54-Lemma}, we have $p^2A\ge\mu$. 
Thus, $[d(\mu - p^2A)]_+ = 0$.
It suffices to prove $Q_s(\eta)<1$.

(i): Suppose $s=3$ (i.e., k=4). We have proved $d\eta^2 = \eta(1+\eta)$ and $dw^2 > \frac{k(k-1)}{10}$ in Step 2.
If $d\ge10$, then we have $\eta = \frac{1}{d-1} \le \frac{1}{9}$ and 
$$\left(\frac{\eta}{w}\right)^2 = \frac{d\eta^2}{dw^2} = \frac{\eta(1+\eta)}{dw^2} < \frac{10\eta(1+\eta)}{12}\le \frac{5}{6} \cdot \frac{1}{9}\left(1 + \frac{1}{9}\right) = \frac{25}{243}<\frac{1}{9}.$$
Together with $z<\frac{3}{2}$, this implies $\frac{z\eta}{w}<\frac{3}{2}\cdot \frac{1}{3}=\frac{1}{2}$ and $\frac{z^2\eta}{w}<\frac{3}{4}$.
If $7\le d\le9$, then using the bounds $\frac{\eta}{w}<\frac{7}{18}$ and $z<\frac{10}{7}$ (proved at the end of Step 2), we get
$$\frac{z\eta}{w} < \frac{10}{7} \cdot \frac{7}{18} = \frac{5}{9}, \qquad \frac{z^2\eta}{w} < \frac{10}{7} \cdot \frac{5}{9} = \frac{50}{63}.$$
Thus, for every $d\ge 7$, we have $\frac{z\eta}{w} < \frac{5}{9}$ and $\frac{z^2\eta}{w} < \frac{50}{63}$.
For $0<w\le\frac{1}{2}$, we deduce 
\begin{align*} 
Q_3(\eta) &= \frac{1}{L}\left(\frac{17}{15}\cdot\frac{z^2\eta}{w}\cdot w + \frac{3}{2}\cdot\frac{z\eta}{w}(1-w)^{\frac{1}{3}}\right) 
\\ &< \frac{1}{L}\left(\frac{17}{15}\cdot\frac{50}{63}w + \frac{3}{2}\cdot\frac{5}{9}\left(1 - \frac{w}{3}\right)\right)
\qquad \left(\text{By }(1-w)^{\frac{1}{3}}\le1-\frac{w}{3}.\right)
\\ &  =\frac{\frac{5}{6}+\frac{235w}{378}}{L}<1.  \qquad \left(\text{By }L = 1 + \frac{w}{3},\ 0 < w \le \frac{1}{2}.\right)
\end{align*}
By $p_H \ge m \ge 4$, we have $zw = \frac{3}{p_H} \le \frac{3}{4}$ and $\eta = \frac{1}{d-1} \le \frac{1}{6}$.
For $\frac{1}{2}\le w\le1$, we obtain
\begin{align*}
Q_s(\eta) &= \frac{1}{L}\left(\frac{17z^2\eta}{15}+\frac{3z\eta(1-w)^{\frac{1}{3}}}{2w}\right)
=\frac{1}{L}\left(\frac{17}{15}\cdot\frac{(zw)^2}{w^2}\cdot\eta  + \frac{3(zw)\eta(1-w)^{\frac{1}{3}}}{2w^2}\right)
\\ & \le\frac{1}{L}\left( \frac{17}{15}\cdot\frac{9}{16w^2}\cdot\frac{1}{6} +\frac{3}{2w^2}\cdot\frac{3}{4}\cdot\frac{1}{6}\left(1 - \frac{w}{3}\right) \right)\qquad \left(\text{By }(1-w)^{\frac{1}{3}}\le1-\frac{w}{3}.\right)
\\ & = \frac{1}{L}\left(\frac{17}{160w^2}+\frac{3}{16w^2}\left(1-\frac{w}{3}\right)\right)=\frac{\frac{47}{160}-\frac{w}{16}}{w^2L}
\qquad \left(\text{The last quotient decreases with }w.\right)
\\ & \le\frac{9}{10}<1.  \qquad \left(\text{By setting } w=\frac{1}{2}.\right)
\end{align*}

(ii): Suppose $s\ge4$. Then we have $\eta = \frac{1}{d-1} \le \frac{1}{5}$ and $dw^2 > \frac{k(k-1)}{10}$.
Similarly, one has 
$$\left(\frac{\eta}{w}\right)^2 = \frac{d\eta^2}{dw^2} = \frac{\eta(1+\eta)}{dw^2} < \frac{10\eta(1+\eta)}{k(k-1)} 
\le \frac{10\cdot \frac{1}{5}(1+\frac{1}{5})}{5\cdot 4}= \frac{3}{25}< \left(\frac{7}{20}\right)^2,$$
i.e., $\eta < \frac{7w}{20}$. It follows that 
\begin{align*}
Q_s(\eta) &= \frac{1}{L}\left(\left(\frac{77z^2}{108} + \frac{25z^3w}{96}\right)\eta + \frac{4z\eta\sqrt{1-w}}{3w} + \frac{3z^3w(1+\eta)}{70}\right)
\\ & =\frac{1}{L}\left( z^2\left(\frac{77}{108} + \frac{25}{96}(zw)\right)\eta+\frac{4z\eta\sqrt{1-w}}{3w} + \frac{3z^3w(1+\eta)}{70}\right)
\\ & < \frac{1}{L}\left(z^2 \cdot 1 \cdot \eta +\frac{4z\eta\sqrt{1-w}}{3w} + \frac{3z^3w(1+\eta)}{70}\right) 
 \qquad \left(\text{By } zw \le 1.\right)
\\ & < \frac{1}{L}\left(\frac{9}{4}\cdot\frac{7w}{20}+\frac{4z\eta\sqrt{1-w}}{3w} + \frac{3z^3w(1+\eta)}{70}\right)
\qquad \left(\text{By }z < \frac{3}{2},\ \eta < \frac{7w}{20}.\right)
\\ & < \frac{1}{L}\left(\frac{9}{4}\cdot\frac{7w}{20}+\frac{7}{10}\left(1 - \frac{w}{2}\right) + \frac{3z^3w(1+\eta)}{70}\right)
\quad \left(\text{By }z < \frac{3}{2},\ \frac{\eta}{w} < \frac{7}{20},\ \sqrt{1-w} \le 1 - \frac{w}{2}.\right)
\\ & < \frac{1}{L}\left(\frac{9}{4}\cdot\frac{7w}{20}+\frac{7}{10}\left(1 - \frac{w}{2}\right) +\frac{81}{700} \right)
\qquad \left(\text{By }z^2 < \frac{9}{4},\ zw \le 1,\ 1 + \eta \le 1 + \frac{1}{5}.\right)
\\ & =\frac{\frac{7}{10}+\frac{7w}{16}+\frac{81}{700}}{L}\le\frac{\frac{7}{10}+\frac{7w}{16}+\frac{81}{700}L}{L}
=\frac{\frac{571}{700}+\frac{1333w}{2800}}{L}
\qquad \left(\text{By }L = 1 + \frac{w}{3} \ge 1.\right)
\\ & <\frac{\frac{5}{6}+\frac{w}{2}}{1+\frac{w}{3}}\le1. \qquad \left(\text{By }\frac{571}{700}<\frac{5}{6},\ \frac{1333}{2800}<\frac{1}{2},\ w\le1.\right)
\end{align*}
This proves the required comparison when $a\ge p$.

\textbf{Step 5: We consider $a<p$.}
Set $X=\frac{p-a}{p}$. Since $a\ge1$, we have $0<X\le1-\frac{1}{p}$. It follows from \cref{comp:joint-unit-root} that 
$\mathcal R(X)\le0$. Since the residual function $\mathcal R(X)$ increases with $X$, we have $\mathcal R(0)<0$.
Write $\mathcal R(X;p,\Delta)$ to indicate its parameters in \eqref{eq:unit-root-residual}.
Then we have 
\begin{align*}
\mathcal{R}(0; p, \Delta) = \frac{s\eta(p-1)(p-1+\Delta)}{p} - \Delta
&=s\eta\left(1 - \frac{1}{p}\right)(p - 1 + \Delta)-\Delta
\\& =\frac{s\eta(p-1)^2}{p} - \left(1 - s\eta\left(1 - \frac{1}{p}\right)\right)\Delta.
\end{align*}
Since $0 < s\eta= \frac{k-1}{d-1} = \theta< 1$ and $0 < 1 - \frac{1}{p} < 1$, 
$\mathcal{R}(0; p, \Delta)$ is increasing with respect to $p>1$ and decreasing with respect to $\Delta\ge0$.
From $p \ge p_H \ge 4 > 1$ and $0 < \Delta \le \overline{\Delta}$, we obtain 
$$\frac{s\eta(p_H-1)(p_H-1+\overline{\Delta})}{p_H} - \overline{\Delta} = \mathcal{R}(0; p_H, \overline{\Delta}) \le \mathcal{R}(0; p_H, \Delta) \le \mathcal{R}(0; p, \Delta) < 0.$$
Thus, we have 
$$\eta<\frac{\overline\Delta p_H}{s(p_H-1)(p_H-1+\overline\Delta)}$$
and
\begin{align*}
\frac{\eta}{w} &< \frac{\overline{\Delta}}{w} \cdot \frac{p_H}{s(p_H-1)(p_H-1+\overline{\Delta})}
< \frac{\overline{\Delta}}{w} \cdot\frac{p_H}{s(p_H-1)^2}\qquad \left(\text{By }\overline{\Delta} > 0.\right)
\\ & < \frac{q(w)p_H}{s(p_H-1)^2}\qquad \left(\text{By }\frac{\overline{\Delta}}{w} < q(w).\right)
\\ & \le \frac{4q(w)}{9s}\qquad \left(\text{By }\frac{p_H}{(p_H-1)^2} \le \frac{4}{9},\ p_H \ge 4.\right)
\\ & < \frac{28}{45s}.\qquad \left(\text{By }q(w)<\frac{7}{5}.\right)
\end{align*}
By $p\ge4$ and
$$0<\Delta=d(\mu-p)\le d(\mu-p_H)=(N + 1) - d p_H = 1 + d\left(\frac{N}{d} - p_H\right)
 =1+d\delta_H<\frac{6}{5}<\frac{9}{4},$$
we may apply \cref{comp:positive-loss}. Thus, we obtain
\begin{align*}
\frac{[d(\mu-p^2A)]_+}{fw^2L} &\le\frac{(s-1)\Delta^2}{fw^2L\left(\frac{12s(p-1)}{5}+\Delta\right)}
<\frac{(s-1)\Delta^2}{fw^2L\left(\frac{12s(p-1)}{5}\right)}=\frac{5\Delta^2}{6(p-1)w^2L}
\qquad \left(\text{By }f=\frac{s-1}{2s}.\right)
\\ & = \frac{5}{6(p-1)L}\left(\frac{\Delta}{w}\right)^2 < \frac{5q(w)^2}{6(p_H - 1)L}.
\qquad \left(\text{By }\frac{\Delta}{w} < q(w),\ p \ge p_H.\right)
\end{align*}
We now consider the $q(w)$ with $0 < w \le 1$.
Then we have
$$0<q(w) = \frac{19}{14} - \frac{w}{4} + \frac{w^2}{8}\le \frac{19}{14} - \frac{w}{4} + \frac{w}{8} = \frac{19}{14} - \frac{w}{8}.$$
Thus, 
$$q(w)^2 \le \left(\frac{19}{14} - \frac{w}{8}\right)^2 = \frac{361}{196} - \frac{19w}{56} + \frac{w^2}{64}
\le\frac{361}{196} - \frac{19w}{56} + \frac{w}{64}=\frac{361}{196} - \frac{145w}{448} < \frac{15}{8} - \frac{3w}{10}.$$
From $p_H - 1 \ge 3$, we obtain 
\begin{align*}
\frac{[d(\mu-p^2A)]_+}{fw^2L} < \frac{5q(w)^2}{6(p_H - 1)L}< \frac{5}{6(p_H - 1)L}\left( \frac{15}{8} - \frac{3w}{10}\right)
\le \frac{5}{18L}\left(\frac{15}{8} - \frac{3w}{10}\right)= \frac{\frac{25}{48} - \frac{w}{12}}{L}.
\end{align*}

According to $\frac{E + \mathcal{T}(y)}{fw^2L} \le Q_s(\eta)$, we consider an upper bound for $Q_s(\eta)$.
If $s=3$, then we have  
$$Q_3(\eta) = \frac{1}{L}\left(\frac{17}{15}z^2\frac{\eta}{w}\,w + \frac{3}{2}z\frac{\eta}{w}(1-w)^{\frac{1}{3}}\right).$$
By $\frac{\eta}{w} < \frac{28}{45s}=\frac{28}{135}$, $z < \frac{3}{2}$, and $(1-w)^{\frac{1}{3}} \le 1 - \frac{w}{3}$, we obtain
$$Q_3(\eta) < \frac{1}{L}\left(\frac{17}{15}\cdot\frac{9}{4}\cdot\frac{28}{135}w + \frac{3}{2}\cdot\frac{3}{2}\cdot\frac{28}{135}\left(1 - \frac{w}{3}\right)\right)=\frac{\frac{7}{15}+\frac{28w}{75}}{L}.$$
If $s\ge4$, then $\frac{\eta}{w}< \frac{28}{45s}\le \frac{7}{45}$. 
Similar to Step 4, we obtain 
\begin{align*}
Q_s(\eta) & =\frac{1}{L}\left( z^2\left(\frac{77}{108} + \frac{25}{96}(zw)\right)\eta+\frac{4z\eta\sqrt{1-w}}{3w} + \frac{3z^3w(1+\eta)}{70}\right)
\\ & < \frac{1}{L}\left(z^2 \cdot 1 \cdot \eta +\frac{4z\eta\sqrt{1-w}}{3w} + \frac{3z^3w(1+\eta)}{70}\right) 
 \qquad \left(\text{By } zw \le 1.\right)
\\ & < \frac{1}{L}\left(\frac{9\eta}{4}+\frac{2\eta\sqrt{1-w}}{w} + \frac{3z^3w(1+\eta)}{70}\right)
\qquad \left(\text{By }z < \frac{3}{2}.\right)
\\ & < \frac{1}{L}\left(\frac{9\eta}{4}+\frac{2\eta}{w}\left(1 - \frac{w}{2}\right) + \frac{3z^3w(1+\eta)}{70}\right)
\quad \left(\text{By } \sqrt{1-w} \le 1 - \frac{w}{2}.\right)
\\ & < \frac{1}{L}\left(\frac{9\eta}{4}+\frac{2\eta}{w}\left(1 - \frac{w}{2}\right) +\frac{81}{700} \right)
\qquad \left(\text{By }z^2 < \frac{9}{4},\ zw \le 1,\ 1 + \eta \le 1 + \frac{1}{5}.\right)
\\ & < \frac{1}{L}\left(\frac{7w}{20}+\frac{14}{45}\left(1-\frac{w}{2}\right)+\frac{81}{700}\right)
=\frac{\frac{14}{45}+\frac{7w}{36}+\frac{81}{700}}{L}. \qquad \left(\text{By }\eta < \frac{7w}{45}.\right)
\end{align*}

We now combine the upper bounds for $\frac{E + \mathcal{T}(y)}{fw^2L} \le Q_s(\eta)$ and $\frac{[d(\mu - p^2A)]_+}{fw^2L} < \frac{\frac{25}{48} - \frac{w}{12}}{L}$.
If $s=3$, then we have 
$$\frac{E+\mathcal T(y)+[d(\mu-p^2A)]_+}{fw^2L}< \frac{\frac{7}{15}+\frac{28w}{75}}{L}+\frac{\frac{25}{48} - \frac{w}{12}}{L}=\frac{\frac{79}{80}+\frac{29w}{100}}{1+\frac{w}{3}}<1.$$
If $s\ge 4$, then we have 
$$\frac{E+\mathcal T(y)+[d(\mu-p^2A)]_+}{fw^2L}<\frac{\frac{14}{45}+\frac{7w}{36}+\frac{81}{700}}{L}+ \frac{\frac{25}{48} - \frac{w}{12}}{L} <\frac{\frac{79}{80}+\frac{29w}{100}}{1+\frac{w}{3}}<1.$$

Therefore, we conclude that $K>D_{k,d}(M)-1$ at the minimizing tuple. 
The original preceding coefficient is at least this value by \cref{thm:fixed-trace-envelope}. 
Thus it satisfies the same inequality.
This completes the proof.
\end{proof}

\begin{theorem}\label{hd:all-comparisons}
Let $P\in\mathbb Z[X]$ be monic and irreducible of degree $d\ge5$, with positive roots and smallest root less than one. Then
\[e_k\le U_{k-1,d}(e_{k-1})\qquad(4\le k<d).
\]
\end{theorem}
\begin{proof}
Fix $4\le k<d$. 
The product $e_d(\lambda)$ is a positive integer, since $e_d(\lambda) = \prod_{i=1}^d \lambda_i = (-1)^d P(0)\ge 1$.
From the Newton--Maclaurin inequalities \eqref{Lemma-NMI}, we have 
\[
 p=\left(\frac{M}{\binom dk}\right)^{\frac{1}{k}}\ge e_d(\lambda)^{\frac{1}{d}}\ge1,\qquad M\ge\binom dk.
\]
The roots are distinct by irreducibility, and the smallest root is less than one. 
Hence, it follows from \cref{lem:effective-schur} that 
$$\mu^2 - p^2 > \frac{8}{5}\theta\quad \text{ and }\quad A=\frac{K}{tM} > \frac{1}{p}\sqrt{1 + \frac{8\theta}{5p^2}}.$$
By \cref{hd:same-trace}, we have $M<C_d(S,k)$.
Since $N$ is the leading index in the colored canonical expansion of $M$, 
we know that the canonical index $N$ is the largest integer with $C_d(N,k)\le M<C_d(S,k)$.
Thus, we have $N<S$. Since $N$ and $S$ are integers, one has $S-N\ge1$.

We consider the following cases.

(i): When $k=4$ and $1\le p\le4$, from \cref{hd:rank-four-small}, we have $K>D_{k,d}(M)-1$. 
When $k\ge5$ and $1\le p\le d\theta$, from \cref{comp:small-means}, we obtain $K>D_{k,d}(M)$.

(ii): When $k=4$ and $p>4$, from $d>k$, we have 
$$d\theta=d\cdot\frac{k-1}{d-1} = \frac{3d}{d-1} = 3 + \frac{3}{d-1}\le\frac{15}{4} < 4 < p.$$
When $k\ge 5$ and $p>d\theta$, we have $p>d\theta=k-1+\theta>4$.
Thus $p\ge4$ and $p>d\theta$ holds in every case.
If $S-N=1$, then we have $K>D_{k,d}(M)-1$ by \cref{hd:trace-one}.
If $S-N\ge2$, then same inequality $K>D_{k,d}(M)-1$ follows from \cref{hd:trace-gap-two}.

Since $K$ and $D_{k,d}(M)$ are integers, we obtain $K\ge D_{k,d}(M)$ in every case.
By \cref{fd:pair-passage}, we get $M\le U_{k-1,d}(K)$. This completes the proof.
\end{proof}

\section{Proof of the irreducible realization theorem}\label{Section-nine}

\begin{theorem}{\em (Same as \cref{thm:reduced-irreducible-realization})}
Let $P(X)\in\mathbb Z[X]$ be monic and irreducible of degree $d\ge2$, with positive real roots $\lambda_1,\ldots,\lambda_d$ and
$\min_{1\le i\le d}\lambda_i<1$.  Then
\[ G(t)=(-t)^dP\left(-\frac{1}{t}\right)=\prod_{i=1}^d(1+\lambda_it)
\]
is the face polynomial of a balanced simplicial complex of dimension $d-1$.
\end{theorem}
\begin{proof}
Let $\lambda=(\lambda_1,\ldots,\lambda_d)$ be the tuple of roots of $P(X)$.
Since
$$P(X)=\sum_{j=0}^d(-1)^j e_j(\lambda)X^{d-j}\in\mathbb Z[X],$$
$e_j(\lambda)$ is a positive integer for $1\le j\le d$. 
Moreover, $e_0(\lambda)=1$ and
$$G(t)=(-t)^dP\left(-\frac{1}{t}\right)=\sum_{j=0}^d e_j(\lambda)t^j=\prod_{i=1}^d(1+\lambda_i t).$$
By \cref{fd:ffk}, it suffices to prove that
$$e_j(\lambda)\le U_{j-1,d}(e_{j-1}(\lambda)) \qquad(2\le j\le d).$$
The product $e_d(\lambda)$ is a positive integer. By \cref{Newton--Maclaurin-Ine}, we have
\[
 \left(\frac{e_j(\lambda)}{\binom{d}{j}}\right)^{\frac{1}{j}} \ge e_d(\lambda)^{\frac{1}{d}}\ge1 \qquad(1\le j\le d).
\]
Thus $e_j(\lambda)\ge\binom{d}{j}$ for every $1\le j\le d$.
Set $S=e_1(\lambda)\in\mathbb Z$. The arithmetic--geometric mean inequality yields 
$$\frac{S}{d} = \frac{\lambda_1 + \dots + \lambda_d}{d} \ge (\lambda_1 \cdots \lambda_d)^{\frac{1}{d}} = e_d(\lambda)^{\frac{1}{d}} \ge 1,$$
i.e., $S\ge d$. 
If equality holds, then $\lambda_1 = \dots = \lambda_d = 1$, which contradicts the irreducibility of $P(X)$ and $d\ge2$.
Thus, $S>d$. 

Recall that the balanced integer tuple $a_d(n)=(x_1,\dots,x_d)$ is the tuple of nonnegative integers summing to $n$ (i.e., $\sum_{i=1}^d x_i=n$) whose entries differ by at most $1$.
Moreover, we have $C_d(n,k):=e_k\bigl(a_d(n)\bigr)$.
When $k=1$, we have $C_d(n, 1) = e_1\bigl(a_d(n)\bigr) = \sum_{i=1}^d x_i = n$.
Thus, $S=C_d(S,1)$.
By the definition of $U_{k, d}(M)$ in \eqref{fd:operators}, we have $U_{1,d}(S)=C_d(S,2)$.
We now consider the following cases.

\textbf{Case 1: $d=2$.}
By $2\le j\le d$, it suffices to prove that $e_2(\lambda) \le U_{1, 2}(S)$.
We have
$$\sqrt{\lambda_1\lambda_2} \le \frac{\lambda_1 + \lambda_2}{2} = \frac{S}{2} \implies e_2(\lambda) \le \frac{S^2}{4}.$$
As $e_2(\lambda)$ is an integer, we get
\[
e_2(\lambda)\le\left\lfloor\frac{S^2}{4}\right\rfloor=\left\lfloor\frac{S}{2}\right\rfloor\left\lceil\frac{S}{2}\right\rceil
=C_2(S,2)=U_{1,2}(S).
\]
This proves the required inequality.

\textbf{Case 2: $d=3$.}
By $2\le j\le d$, it suffices to prove that $e_2(\lambda) \le U_{1, 3}(S)$ and $e_3(\lambda) \le U_{2, 3}\bigl(e_2(\lambda)\bigr)$.
By \cref{Newton--Maclaurin-Ine}, we have $\left(\frac{e_2(\lambda)}{\binom{3}{2}}\right)^{\frac{1}{2}} \le \frac{e_1(\lambda)}{\binom{3}{1}}$. Thus, 
$$\frac{e_2(\lambda)}{3} \le \left(\frac{S}{3}\right)^2 = \frac{S^2}{9} \implies e_2(\lambda) \le \frac{S^2}{3}.$$
Write $S=3q+v$, where $q,v\in\mathbb Z$ and $0\le v<3$.
In this case, the balanced integer triple $a_3(S)$ with sum $S$ consists of $v$ copies of $q+1$ and $3-v$ copies of $q$.
Let $x_i = q + \varepsilon_i$, $\varepsilon_i \in \{0, 1\}$ and $\varepsilon_1 + \varepsilon_2 + \varepsilon_3 = v$.
Then we have 
\begin{align*} 
C_3(S, 2) &=e_2(x_1, x_2, x_3)= \sum_{1 \le i < j \le 3} (q + \varepsilon_i)(q + \varepsilon_j)
= 3q^2 + q\sum_{1 \le i < j \le 3} (\varepsilon_i + \varepsilon_j) + \sum_{1 \le i < j \le 3} \varepsilon_i\varepsilon_j
\\ & =3q^2+2qv+\frac{v(v-1)}{2}. 
\end{align*}
Since $\frac{S^2}{3} = \frac{9q^2 + 6qv + v^2}{3} = 3q^2 + 2qv + \frac{v^2}{3}$, we have  
$\left\lfloor \frac{S^2}{3} \right\rfloor = 3q^2 + 2qv + \left\lfloor \frac{v^2}{3} \right\rfloor$.
By direct computation, one verifies that $\left\lfloor \frac{v^2}{3} \right\rfloor=\frac{v(v-1)}{2}$.
Thus, we have $C_3(S, 2) =\left\lfloor\frac{S^2}{3}\right\rfloor$.
Since $e_2(\lambda)$ is an integer, it follows that
$$e_2(\lambda) \le \left\lfloor \frac{S^2}{3} \right\rfloor = C_3(S, 2) = U_{1, 3}(S).$$
From \cref{comp:small-degree-rank-three}, we have $e_2(\lambda)\ge D_{3,3}(e_3(\lambda))$.
By \cref{fd:pair-passage}, we obtain $e_3(\lambda)\le U_{2,3}(e_2(\lambda))$.
This proves the required inequality.

\textbf{Case 3: $d\ge4$.}
The polynomial $P(X)$ satisfies the hypotheses of \cref{sec:adjacent-comparisons}: it is monic and irreducible with
integer coefficients, its roots are positive, and its smallest root is less than one. 
\begin{enumerate}
\item[(i)] When $j=2$, form \cref{hd:same-trace}, we have $e_2(\lambda)<C_d(S,2)=U_{1,d}(S)$.

\item[(ii)] When $j=3$, using \cref{comp:small-degree-rank-three} with $d=4$ and \cref{comp:rank-three-arithmetic} with $d\ge5$, we get $e_2(\lambda)\ge D_{3,d}(e_3(\lambda))$. By \cref{fd:pair-passage}, we obtain $e_3(\lambda)\le U_{2,d}(e_2(\lambda))$

\item[(iii)] When $4 \le j < d$, (i.e., $d\ge5$), it follows from \cref{hd:all-comparisons} that 
$$e_j(\lambda)\le U_{j-1,d}(e_{j-1}(\lambda)) \qquad(4\le j<d).$$

\item[(iv)] When $j=d$,  it follows from \cref{bd:last-comparison} that $e_{d-1}(\lambda)>D_{d,d}(e_d(\lambda))$. Thus, from \cref{fd:pair-passage}, we have $e_d(\lambda)\le U_{d-1,d}(e_{d-1}(\lambda))$.
\end{enumerate}

Therefore, the vector $(1,e_1(\lambda),\ldots,e_d(\lambda))$ satisfies all the inequalities in \cref{fd:ffk}.
There exists a finite $d$-colored simplicial complex $\Delta$ with this face vector.
Hence, 
$$f_\Delta(t) = \sum_{j=0}^{d} f_{j-1}(\Delta)\,t^j = 1 + \sum_{j=1}^d e_j(\lambda)\,t^j = G(t).$$
Since $e_d(\lambda)>0$, the complex contains a face with $d$ vertices. Thus, $\dim \Delta \ge d - 1$.
Since $\Delta$ admits a proper coloring with $d$ colors, the vertices in any face must receive distinct colors. 
Hence every face contains at most $d$ vertices, and therefore $\dim \Delta \le d-1$.
Thus, $\dim\Delta=d-1$, i.e., $d=\dim\Delta +1$. The coloring is balanced. 
This completes the proof.
\end{proof}





\section*{Acknowledgments:}

Thanks to Professor Lili Mu for the valuable suggestions and guidance.
Feihu Liu was partially supported by the Postdoctoral Fellowship Program and China Postdoctoral Science Foundation (No. BX2026002).

\section*{Declaration of AI Assistance}

During the preparation of this work, the authors used ChatGPT (GPT-6.2 Astra) to assist with checking the correctness of some mathematical results and with English language editing. In particular, ChatGPT provided references \cite{GarzaVargasSrivastavaStier}, \cite{vanderLinden1982}, and \cite{Voight} for the relevant material on discriminants in \cref{Section42-Discrim} and \cref{SubSection43-log-2}. The authors reviewed the relevant literature and checked its correctness.
\cref{lem:balanced-head,comp:binary-entropy-profile,prop:shadow-profile,comp:profile-remainder,hd:trace-one} were proved with the assistance of ChatGPT. All AI-assisted arguments were independently verified and revised by the authors.
The authors take full responsibility for the accuracy, validity, and originality of all mathematical results and for the final content of the manuscript.

\end{document}